\documentclass[11pt]{article}

\usepackage{secdot}

\usepackage[shortlabels]{enumitem}

\usepackage{bbm,amsmath, amsfonts, amsthm, amssymb}
\usepackage{dsfont}
\usepackage{bm}
\usepackage[margin=3cm]{geometry}
\usepackage{xcolor}
\usepackage{mathrsfs}
\numberwithin{equation}{section}
\usepackage[disable]{todonotes}
\usepackage{array}
\usepackage{multirow}
\usepackage{graphicx}

\usepackage{mathtools}
\usepackage[
hypertexnames=false,
bookmarks=true,
bookmarksnumbered=true,
colorlinks=true,
pdfstartview=FitV,
linkcolor=blue,
citecolor=blue,
urlcolor=blue
]{hyperref}

\usepackage[nameinlink,capitalize]{cleveref}

\newcommand{\nn}{\nonumber}

\newcommand\E{\hskip.15ex\mathsf{E}\hskip.10ex}
\renewcommand\P{\mathsf{P}}
\DeclareMathOperator{\var}{Var}

\newcommand{\A}{\mathcal{A}}
\newcommand{\mB}{\mathbf{B}}
\newcommand{\C}{\mathcal{C}}
\newcommand{\Cc}{\mathbf{C}}
\newcommand{\F}{\mathcal{F}}
\renewcommand{\H}{\mathcal{H}}
\renewcommand{\L}{\mathcal{L}}
\newcommand{\N}{\mathbb{N}}
\newcommand{\R}{\mathbb{R}}
\renewcommand{\S}{\mathcal{S}}
\newcommand{\Z}{\mathbb{Z}}
\renewcommand{\t}{\mathsf{T}}
\newcommand{\T}{\mathbb{T}}

\newcommand{\ms}[1]{\Delta^{shift}_{#1}}

\renewcommand{\d}{\partial}
\newcommand{\wt}{\widetilde}
\newcommand{\wh}{\widehat}

\renewcommand{\sp}{{H^1(D)}}
\newcommand{\spm}{{L^2(D)}}

\newcommand{\per}{\mathrm{per}}

\newcommand{\esssup}{\operatorname*{ess\,sup}}

\def\eps{\varepsilon}
\def\phi{\varphi}

\DeclareMathOperator{\law}{\mathrm{Law}}
\DeclareMathOperator{\spn}{\mathrm{span}}
\usepackage{thmtools}

\newtheorem{theorem}{Theorem}[section]
\newtheorem{corollary}[theorem]{Corollary}
\newtheorem{lemma}[theorem]{Lemma}
\newtheorem{proposition}[theorem]{Proposition}

\theoremstyle{definition}
\newtheorem{definition}[theorem]{Definition}
\newtheorem{remark}[theorem]{Remark}
\newtheorem{assumption}[theorem]{Assumption}
\newtheorem{example}[theorem]{Example}
\theoremstyle{plain}

\title{Stochastic wave equations with irregular coefficients: well-posedness and Smoluchowski-Kramers approximation with explicit rate}

\makeatletter
\renewcommand*{\@fnsymbol}[1]{\ensuremath{\ifcase#1\or *\or **\or \ddagger\or
   \mathsection\or \mathparagraph\or \|\or **\or \dagger\dagger
   \or \ddagger\ddagger \else\@ctrerr\fi}}
\makeatother

\author{Oleg Butkovsky\thanks{Weierstrass Institute and Humboldt Universit\"at zu Berlin, Germany; \texttt{oleg.butkovskiy@gmail.com}}\and
Ioannis Gasteratos\thanks{Technische Universit\"at Berlin, Germany; \texttt{i.gasteratos@tu-berlin.de}}\and 
Michael Salins\thanks{Boston University, USA; \texttt{msalins@bu.edu}}}

\AddToHook{env/abstract/end}{
\par\smallskip
    \noindent\textbf{MSC2020 subject classification.}
    Primary 60H15, 60H50. Secondary 35L05, 35K05.
}

\date{}
\begin{document}

\maketitle

\begin{abstract}  We study nonlinear stochastic wave (SWE) and stochastic damped wave equations (SDWE)
\begin{align*}
&\d^2_{tt} u(t,x)=\Delta u(t,x)+ b(u(t,x))+(I-\Delta)^{-\frac{d-\beta}{4}}\xi(t,x);\\
&\mu\d^2_{tt} u(t,x)+\d_t u(t,x)=\Delta u(t,x)+ b(u(t,x))+(I-\Delta)^{-\frac{d-\beta}{4}}\xi(t,x);
\end{align*}
posed on a bounded domain $D\subset \R^d$, where the drift $b$ is a generalized function in the Besov space $\C^\gamma(\R)$, $\xi$ is space-time
white noise, $\beta\in(0,2)$, $\beta\le d$, $\mu\in(0,1]$.
Combining pointwise regularization effects of the noise  with the
spatial smoothing properties of the corresponding Duhamel operators, we obtain strong existence and pathwise uniqueness for both equations whenever $\gamma>\frac{2-\beta}{3-\beta}$ and $d\leq 4$. For $\gamma>\frac{1-\beta}{2(3-\beta)}\wedge 0$ we obtain existence of a weak solution for both equations for any $d\in\N$; in particular, when $\beta>1$, this allows for distributional drifts
of negative regularity.

Furthermore, in the whole weak existence regime, we establish a quantitative
Smolu\-chow\-ski--Kramers approximation. That is, we show that a weak solution of the stochastic damped wave equation converges, in the small-mass limit, to the strong solution of a  stochastic reaction-diffusion equation driven by the same noise, and we identify an explicit strong rate of convergence in any dimension.

The proofs combine a shifted version of L\^e's stochastic sewing lemma
in Hilbert spaces, mixed moment estimates in Banach spaces, and
a priori estimates in conditional H\"older seminorms. Our results improve the currently known
well-posedness theory for S(D)WE, in particular the results of Masiero and Priola (2017), and
extend the seminal Smoluchowski--Kramers approximation results of Cerrai and Freidlin (2006) to H\"older continuous and even distributional nonlinearities, with explicit
strong rates of convergence.
\end{abstract}
\tableofcontents

\section{Introduction}\label{sec:Intro}
We study regularization-by-noise for the stochastic wave (SWE) and damped wave equations (SDWE) 
\begin{align}\label{wave}
&\d^2_{tt} u(t,x)=\Delta u(t,x)+ b(u(t,x))+(I-\Delta)^{-\frac{d-\beta}{4}}\xi(t,x); \quad t\in[0,1],\,\,x\in D;\\&\label{damped}
\mu\d^2_{tt} u(t,x)+\d_t u(t,x)=\Delta u(t,x)+ b(u(t,x))+(I-\Delta)^{-\frac{d-\beta}{4}}\xi(t,x);\quad t\in[0,1],\,\,x\in D,
\end{align}
where $b$ is a generalized function (distribution) in the Besov-H\"older space $\C^\gamma(\R), \gamma\in\R.$ Here,  $\mu\in(0,1],$ $\beta\in (0,2), \beta\leq d,$ $D\subset\R^d$ is an open, bounded, connected set with Lipschitz boundary and $\xi$ is space-time white noise on $[0,1]\times D$. Physically, the solution $u$ of SDWE can be viewed as the displacement field of a medium $D$ with mass $\mu$ that is subject to a 
random forcing, a nonlinear state-dependent force $b(u)$ and constant friction that is proportional to the velocity field $\partial_tu.$ The random forcing is white in time and, for $\beta<d$, its spatial covariance kernel blows up like $|x-y|^{-\beta}$ near the diagonal. The case $\beta=d=1$ corresponds to space-time white noise.

The first main result of the paper is well-posedness for equations \eqref{wave}, \eqref{damped} in the irregular regime $\gamma<1$ with initial data $(u(0),\d_t u(0))\in L^2(D)\times H^{-1}(D)$. \cref{thm:SWP} shows that there exists a unique  strong solution to \eqref{wave}, \eqref{damped} whenever $d\leq 4$ and $b\in\C^\gamma(\R)$,  with  $\gamma>1-\frac1{3-\beta}$. We also show that if 
$\gamma>(\frac12-\frac1{3-\beta})\wedge0$, then both equations have a weak solution (\cref{thm:WeakExistence}). Note that for $\beta>1$ this regime includes negative values of $\gamma$, when $b$ might be not a function but a tempered distribution. In this case, the composition $b(u(t,x))$ is not well-defined directly,
and we introduce an appropriate definition of a solution
(\cref{def:ssol}).

The second main result of the paper is quantitative small-mass asymptotics of weak solutions $u\equiv u^\mu$ of the SDWE \eqref{damped} in the whole weak existence regime. \cref{t:ks} establishes a strong rate of convergence in the Smoluchowski-Kramers approximation for $u^\mu,$ which is valid also for distributional $b$ and in any spatial dimension. That is, we show that for any $m\geq 1, d\in\N$ and $\gamma>(\frac12-\frac1{3-\beta})\wedge 0$, there exists $C>0$ such that for any $\mu\in(0, 1]$
\begin{equation*}
\sup_{t\in[0,1]}\|u^\mu(t,\cdot)-u^0(t,\cdot)\|_{L^m(\Omega;L^2(D))}\leq C\mu^{r},    
\end{equation*}
where $r=r(\beta,\gamma)>0$ is an explicitly identified rate and $u^0$ is the unique (probabilistically) strong solution of the stochastic reaction-diffusion equation (SRDE) 
\begin{equation}\label{heat}
\d_{t} u(t,x)=\Delta u(t,x)+ b(u(t,x))+(I-\Delta)^{-\frac{d-\beta}{4}}\xi(t,x)\quad t\in[0,1],\,\,x\in D,
\end{equation}
that is defined on the same probability space and driven by the same noise.

\subsection{State of the art and our contributions}

First results on the stochastic wave and damped wave equations appeared in the 1970s \cite{cabana1970vibrating}.
A generic approach introduced by  Walsh  
in his Saint Flour lecture notes \cite{Walsh} and developed further in Dalang's note \cite{dalang2009minicourse} allows one to show well-posedness 
of stochastic wave and damped wave equations with  Lipschitz continuous  nonlinearity $b$. For a very recent exposition of the theory we recommend an excellent book of Dalang and Sanz-Sol\'e \cite{DalangSS}. 
For a representative but non-exhaustive sample of the related literature dealing with the case when $b$ is globally Lipschitz,
see also 
 \cite{carmona1988random, dalang1998stochastic, karczewska1997stochastic, peszat2000nonlinear, ondrejat2004existence, cerrai2006smoluchowski, conus2008non} and \cite[Chapter 13.21] {da2014stochastic}. A more general case when the nonlinearity $b$ is only locally but not globally Lipschitz was studied, e.g., in  \cite{huang2026three, millet2001nonlinear, gasteratos2025uniform}.

Thus, in all the aforementioned literature, well-posedness for \eqref{wave}, \eqref{damped} has been established in the case of Lipschitz or at least locally smooth nonlinearity $b$. In contrast, well-posedness results for hyperbolic stochastic partial differential equations (SPDEs) in the case of irregular coefficients are quite limited. To the best of our knowledge, this problem was first considered by Masiero and Priola \cite{masiero2017well, masiero2024partial}. Using Kolmogorov equations and backward stochastic differential equations (SDEs), they were able to establish strong well-posedness for \eqref{damped} with $b\in\C^\gamma(\R)$, $d=1$, $\beta=1$ and $\gamma\in(2/3,1)$    (see also \cite{bechtold2024non} for well-posedness of a related, yet different, Goursat-type PDE with rough boundary conditions in $d=2$ and \cite{addona2026pathwise} for strong well-posedness of \eqref{damped} in $d=1$ under a structure condition on the drift). Weak well-posedness of SDWE with  multiplicative noise and bounded drift in $d=1$ was established in 
\cite{han2024stochastic}. We are not aware of any results regarding regularization by noise for SWE and SDWE in $d\ge2$.

Similarly, with very few exceptions (see below), the Smoluchowski--Kramers
approximation for SPDEs has so far been established only for Lipschitz (or at least locally Lipschitz)  coefficients.  The small-mass approximation of second-order (or kinetic) stochastic equations from a (first-order) diffusion originates, in statistical physics, from works of Smoluchowski \cite{smoluchowski1916drei} and Kramers \cite{kramers1940brownian}. In these works it is first proposed that small-particle motion can be effectively described by a diffusion equation. A first rigorous proof was given, in the setting of stochastic differential equations, by Freidlin \cite{freidlin2004some}, and by Cerrai and Freidlin \cite{cerrai2006smoluchowski} in the setting of  SPDEs. Subsequently, several extensions (such as small particle dynamics with magnetic forces, variable friction, reflection) and interplay of the Smoluchowski-Kramers approximation with large deviations and long-time behavior were investigated; see \cite{chen2005smoluchowski,  spiliopoulos2007note, cerrai2011small, freidlin2012smoluchowski,  friz2015physical} and \cite{CF2, cerrai2016smoluchowski, cerrai2017smoluchowski, salins2019smoluchowski, cerrai2022smoluchowski, cerrai2025smoluchowski} for related works in finite and infinite dimensions respectively. Very recently, Br\'ehier and Lei \cite{brehier2026strong}  sharpened the convergence results of \cite{salins2019smoluchowski} by obtaining strong and weak rates in the small-mass limit of \eqref{damped}, for any $d\in\N,$ and Lipschitz continuous $b.$

The only cases of the Smoluchowski-Kramers approximation, obtained for systems with irregular (not locally Lipschitz) coefficients, of which we are aware are the works \cite{xie2022smoluchowski, birrell2018homogenization} (where it was obtained in the context of SDEs) and the result of Han \cite{han2024stochastic} (where it was obtained for equations \eqref{damped}-\eqref{heat} in $d=1$ and for H\"older continuous $b$).

Let us note however that there is an extensive literature and quite a lot is known about regularization by noise for SDEs. The pioneering works \cite{zvonkin1974transformation,veretennikov1981strong} established strong well-posedness for SDEs driven by Brownian motion with measurable bounded drift. These results were later expanded to even more irregular drifts and more general driving noises in, e.g.,  \cite{kr_rock05,catellier2016averaging,gerencser2023regularisation, galeati2025solution}. We refer to a monograph of Flandoli \cite{F11} for the detailed exposition of the subject. 

Furthermore, quite a lot is known about SRDE 
with non-Lipschitz coefficients.  \cite{gyongy1993quasi,da2013strong}
obtained strong well-posedness for \eqref{heat} with bounded drift $b$. When $d=\beta=1,$ the conditions on $b$ were further relaxed in \cite{athreya2024well}, and the multiplicative noise case was considered in \cite{dareiotis2026regularisation}.

Thus, from the discussion above, the reader may notice the following gap between the results available for SDEs or SRDEs and for the stochastic wave or damped wave equations. While well-posedness for \eqref{heat} is understood even for distributional drifts $b$, not so much is known regarding well-posedness for \eqref{wave} and \eqref{damped} beyond the locally Lipschitz case.
This paper substantially narrows this gap. \cref{thm:SWP} shows strong well-posedness for stochastic wave and damped wave equations for H\"older-continuous drifts. \cref{thm:WeakExistence} shows weak existence for stochastic wave and damped wave equations with distributional drifts. \cref{t:ks} shows convergence (with explicit rate) of the solution to the damped
wave equation \eqref{damped} to the solution to the reaction-diffusion equation \eqref{heat} as $\mu\to0$ for distributional drift $b$ (Smoluchowski–Kramers approximation).

\subsection{Main challenges}\label{sec:challenges}
Let us explain the main challenges in establishing
regularization-by-noise results for SWE/SDWE and why
the existing techniques for stochastic reaction-diffusion
equations cannot be applied directly here.

As we mentioned above, Gy\"ongy and Pardoux \cite{gyongy1993quasi}
established strong well-posedness for SRDE \eqref{heat} with bounded drift. However, their strategy heavily relied on the
comparison principle. Since the comparison principle does not hold 
for the stochastic wave and damped
wave equations even in dimension one, their strategy cannot be used to treat equations \eqref{wave} and \eqref{damped}.

Another approach was developed in
\cite{athreya2024well,dareiotis2026regularisation,butkovsky2024weak}
and utilizes L\^e's stochastic sewing lemma \cite{10.1214/20-EJP442}. An important property
used there is that the Green function of the heat
equation is integrable and the heat semigroup maps $L^\infty(D)$ to $L^\infty(D)$.
This allowed the authors to construct a random field solution
to \eqref{heat} which was understood pointwise
in $(t,x)$. Fixing a point $x\in D$, they applied the stochastic
sewing lemma to real-valued random variables and obtained estimates
which are uniform in $x$.

If $d\le 3$, then the same strategy (with certain technical
modifications) would work for SWE/SDWE.
Unfortunately, this approach breaks down for stochastic
wave or damped wave equations in higher dimensions. Indeed, when $d\ge4$, the corresponding Green functions are
not genuine functions (or at least measures) but tempered
distributions. Therefore, the associated Duhamel operators
 do not, in general,
map $L^\infty(D)$ to $L^\infty(D)$. Hence, the above pointwise approach cannot be directly applied in this setting.

A possible alternative to this is to express equations \eqref{wave} and \eqref{damped} as first-order systems in position/velocity coordinates and treat them as stochastic evolution equations posed on the Hilbert space $L^2(D)\times H^{-1}(D)$. This was done in \cite{masiero2017well, masiero2024partial}  for the SWE in the case $d=1=\beta$, and possible extensions to higher dimensions can be obtained along the lines of \cite{anzeletti2025uniqueness}. 
However, this approach treats the drift
$B\colon L^2(D)\to L^2(D)$, given by
\begin{equation}\label{nemytskii}
B(u)(x):=b(u(x)),\quad u\in L^2(D),\,    x\in D,
\end{equation}
as a generic H\"older continuous map between Hilbert spaces,
completely losing its Nemytskii structure. Therefore,
this approach  inevitably leads to
suboptimal regularity requirements on the drift, as shown in the following example.
\begin{example}
Consider a stochastic evolution equation in a separable Hilbert space $H=L_2([0,1])$
\begin{equation}\label{evoleq}
dX_t = (\Delta X_t + B(X_t))dt+ (I-\Delta)^{-{\frac{d-\beta}4}}dW_t,
\end{equation}
where $W$ is a cylindrical Wiener process, and $B\in\C^\gamma(H,H)$. In the Nemytskii case, when $B$ is given by  \eqref{nemytskii}, this equation becomes \eqref{heat}, and strong well-posedness holds even with very irregular $b$  (if $d=\beta=1$, one can take $b\in\C^{-1+\eps}$, $\eps>0$, see \cite{athreya2024well}). On the other hand, handling such irregular drifts is not possible in the general setting of \eqref{evoleq}. Indeed, let $e_1,e_2$ be eigenfunctions of
$-\Delta$ corresponding to eigenvalues $\lambda_1$, $\lambda_2$. Then 
writing $u^1=\langle u, e^1\rangle$, $u^2=\langle u, e_2\rangle$ take 
\begin{equation*}
B(u)= h_1(u_1,u_2)e_1+h_2(u_1,u_2)e_2,    
\end{equation*}
where $u\in H$ and $h_1,h_2\in\C^\gamma(\R^2;\R)$.  Then \eqref{evoleq} becomes a $2$-dimensional SDE 
\begin{equation*}
dX_t^i=(-\lambda_i X_t^i+h_i(X_t^1,X_t^2))dt+dW_t^i,
\quad i=1,2,
\end{equation*}
where $W^1,W^2$ are independent  Brownian motions.
For this SDE  the optimal threshold for strong well-posedness is $\gamma=0$ \cite{hess2026sharp}. 
Therefore, by considering too general drifts (more general than Nemytskii-type), one has to significantly restrict the admissible range of $\gamma$.

The situation for the stochastic wave equation is very similar. Taking a pathological, non-Nemytskii drift as above, one ends up with an SDE
\begin{equation*}\label{mpsde}
d X_t =V_t dt \;;\quad 
dV_t =(-\lambda X_t+h(X_t))dt+dW_t,
\end{equation*}
for which well-posedness is known for $h\in\C^\gamma$, $\gamma>2/3$ \cite{chaudru2022strong}, and as explained in the same paper this threshold is considered to be optimal; a scaling derivation of this threshold can be found in Section \ref{sec:Heuristics} below. Since \eqref{mpsde} is a particular case of stochastic wave equation studied in Masiero and Priola \cite{masiero2017well}, it is almost impossible  
to improve  their regularity threshold  $2/3$
without taking advantage of the Nemytskii
structure of the drift.
\end{example}

Thus, we have to pass between Scylla and Charybdis. On the one hand, we cannot work directly with the random field formulation of equations \eqref{wave}, \eqref{damped}, and have to consider them as stochastic evolution equations taking values in an appropriate Hilbert space. On the other hand, we have to profit somehow from the Nemytskii structure of the drift and use more delicate regularization properties of the noise.

The solution is to note that even in high dimensions, when the Green function is a tempered distribution and stochastic convolution (denoted by $V^{wave}$) takes values in $L^2(D)$, the local non-determinism bound  holds \textit{pointwise} a.e. in $x$ (see \cref{l:lndw}):
\begin{equation}\label{eq:waveLNDintro}
\var\bigl(V^{wave}(t,x)-\E[ V^{wave}(t,x)|\F_s]\bigr)\ge C (t-s)^{3-\beta},\quad \text{for a.e. $x\in D$}.
\end{equation}
A similar estimate for the stochastic convolution $V^\mu$ corresponding to the damped wave equation \eqref{damped} is proved in \cref{l:lnddw}. Remarkably, in both cases, we were able to establish these inequalities by estimating the conditional variances, from below, by the Green function of the heat equation.  Such lower bounds cannot be found elsewhere in the literature and hence may be of independent interest.

Combining local non-determinism with the smoothing properties of the
Duhamel wave operator (i.e. that it maps $L^2(D)$ to $H^1(D)$), we manage to verify all the conditions of  
stochastic sewing lemma in Hilbert spaces and eventually 
derive the integral estimates
that are at the heart of our proofs of strong well-posedness and weak existence.

Another difficulty (which eventually leads to the restriction $d\le4$ for strong well-posedness) occurs in  the so-called ``4 point bound'', which appears when bounding the difference between the drift integrals along two solutions via stochastic sewing; while this obstacle is roughly explained here, a more detailed explanation is provided in \cref{s:proofstr} below.

When bounding this difference, one gets a term which is the product of an increment of one of the solutions and the difference between the two solutions. 

For the stochastic reaction-diffusion equation this is not a problem:
each
of the two factors can  be controlled in $L^\infty(D)$ and since
$
L^\infty(D)\cdot L^\infty(D)\subset L^\infty(D),
$
the product can also be controlled in $L^\infty(D)$, and we can buckle. 

However, for the SWE/SDWE this is no longer the case. The increment of the solution  and the difference between the two solutions
are naturally controlled in $L^2(D)$, which of course is not sufficient to get  an $L^2(D)$ bound on their product.

The way out is to estimate the difference between the two
solutions in a \textit{stronger} norm, namely $H^1(D)$.
Then the smoothing property of the Duhamel wave operator  helps us twice. First, it allows us to obtain an a priori bound on the increment of the solution in $H^1(D)$.
Next, since  
$$
H^1(D)\cdot H^1(D)\subset L^2(D),
$$
for $d\le4$, we can  bound the $L^2(D)$ norm of the
product, and upgrade it to $H^1(D)$ norm thanks again to smoothing property of the Duhamel wave operator. This allows us to close the buckling estimate.

The Smoluchowski-Kramers approximation presents additional difficulties. To start, this buckling strategy is both limited to spatial dimension $d\leq 4$ and not applicable for the purpose of obtaining estimates for SDWE solutions $u^\mu$ that are uniform over $\mu\in(0,1].$ Indeed, while in this case the corresponding Duhamel operator does map $L^2(D)$ into $H^1(D)$, its norm blows up as the mass $\mu\to0;$ see Remark \ref{rem:psimubuckling} below for a more detailed explanation. The solution here is to estimate terms involving increments of $u^\mu$ \eqref{damped}, in $L^2(D),$ uniformly in $\mu;$ see Lemma \ref{l:psimu} for the corresponding uniform estimates. However, this idea alone does not suffice to treat products of $u^\mu-u$ increments and the solution $u$ of SRDE \eqref{heat}. Such products appear, once again, very naturally from "$4$ point bounds" that arise in application of the stochastic sewing lemma (see term $I_2$ in \eqref{bigsplit}). The solution here is to estimate such "damped wave minus heat $\times$ heat" products using
$$ L^2(D)\cdot L^\infty(D)\subset L^2(D)    $$
which of course holds in any spatial dimension. This argument relies heavily on $L^\infty(D)-$a priori bounds for $u$ (as in \cref{heatapriori} below) which, fortunately, are available by virtue of smoothing properties of the heat equation. By following this approach, we were once again able to buckle and close the Smoluchowski-Kramers estimates in $L^2(D).$

Finally, let us conclude this section by mentioning yet another technical challenge that appears in the Smoluchowski-Kramers approximation. Apart from the aforementioned a priori estimates for $u, u^\mu$ and the standard "4 point bounds", we must establish new bounds for differences of integral functionals along the trajectories of $V^\mu$ and the solution of the linear stochastic heat equation (SHE) $V^{heat};$ see e.g. term $I_3$ in \eqref{bigsplit}. In fact, such differences determine the explicit rate of convergence as $\mu\to 0.$ In order to deal with them, we establish generic sewing estimates with two sources of noise (Lemma \ref{lem:Z1Z2}) which rely on upper bounds for the corresponding conditional variances as well as regularity estimates for their differences. However, when $\gamma>0,$ the conditional variance upper bound for $V^\mu$ with exponent $3-\beta$ also blows up as $\mu\to 0.$ Nevertheless, it is still possible to obtain a uniform bound with the worse "heat-like" exponent $1-\beta/2.$ This change in increment regularity for $u^\mu,$ as the regularity of $b$ crosses the threshold $\gamma=0,$ leads to different rates of convergence in different regions of $(\beta, \gamma).$ This will be explained in more detail in Section \ref{sec:SK}, after Proposition \ref{lem:SKv} and in Remark \ref{rem:I3strategy}. 

\subsection{Heuristics}\label{sec:Heuristics}

Before we describe our approach in technical terms, let us first explain our strong and weak existence regimes via elementary scaling arguments. Such arguments are useful because they also explain why we can improve upon existing literature. 

The starting point of the heuristics lies in the works \cite{catellier2016averaging,gerencser2023regularisation, galeati2025solution}. There, the authors were able to prove strong and weak well-posedness (in an appropriate sense) for the SDE
\begin{equation}\label{eq:fractionalSDE}
    X_t=\int_0^t b(X_s)ds+B^H_t,  
\end{equation}
driven by a fractional Brownian motion (fBm) $B^H$ with Hurst parameter $H\in(0,\infty)\setminus\N,$ and $b\in\C^\gamma(\R^d)$ for all 
\begin{align}\label{eq:fBmregimes}
    \gamma>\gamma_{\textnormal{strong}}:=1-\frac{1}{2H}\;,\;\textnormal{and}\;\; \gamma>\gamma_{\textnormal{weak}}:=\frac{1}{2}-\frac{1}{2H}\;\;;
\end{align}
$\gamma_{\textnormal{strong}}$ was recently proved to be sharp \cite{hess2026sharp}. The values $\gamma_{\textnormal{strong}}, \gamma_{\textnormal{weak}}$ lie in the subcritical regime where, at small scales, the regularity of the drift term is higher than that of the driving noise. Well-posedness is then established by translating the irregularity of $B^H$ to higher regularity estimates for the drift term.

Moving on to the domain of SPDEs with irregular coefficients, a first natural case to consider is that of the SRDE \eqref{heat}. In analogy to \eqref{eq:fractionalSDE} we may write the equation in mild formulation, i.e.
\begin{equation}\label{heatw}
u(t,x)=\int_0^tG_{t-s}b(u(s,\cdot))(x)\,ds+V^{heat}(t,x)
\end{equation}
(where $G$ is the heat semigroup). Hence the role of $B^H$ is played here by the solution $V^{heat}=(\partial_t-\Delta)^{-1}\xi(t,x)$ of the linear stochastic heat equation (SHE). Letting $\lambda>0$ and taking for a moment $\beta=d,$ the parabolic rescaling ($1$ spatial derivative = $2$ temporal derivatives) $V^{heat}_\lambda(t,x)=V^{heat}(\lambda t,\lambda^{\frac{1}{2}}x)$ leads to
\begin{equation}\label{eq:heatscaling}
 V^{heat}_\lambda(t,x)=(\partial_t-\Delta)^{-1}\xi(\lambda t, \lambda^{\frac{1}{2}}x\big)\approx\lambda^{1-\frac{1}{2}-\frac{1}{2}(\frac{d}{2})}(\partial_t-\Delta)^{-1}\xi(t,x)=\lambda^{\frac{1}{2}-\frac{d}{4}}V^{heat}(t,x).
\end{equation}  
Heuristically, the scaling exponent gains $1$ degree of regularity from the inverse of the heat operator and loses $1/2$ (respectively $d/2$) degrees from the temporal (respectively spatial) regularity of the space-time white noise $\xi;$ the spatial derivatives are then exchanged for $\frac{d}{4}$ temporal derivatives according to the parabolic scaling. Similarly, letting $\beta<d$ results in spatially smoother noise and yields a scaling exponent $\beta/2$ instead of $d/2.$ 

From this computation, $V^{heat}$ can be viewed as an fBm with Hurst parameter $H^{heat}=\frac{1}{2}-\frac{\beta}{4}.$ Substituting this value to the strong well-posedness regime in \eqref{eq:fBmregimes}, it is thus reasonable to expect that \eqref{heat} admits a unique strong solution for all $b\in\C^\gamma$ with 
$$ \gamma>1-\frac{1}{2H^{heat}}=-\frac{\beta}{2-\beta}.$$
Indeed, this heuristic was first rigorously verified in the case $d=\beta=1$ in \cite{athreya2024well} (with additive noise) and later in \cite{dareiotis2026regularisation} (with multiplicative noise). In the present work, we also obtain a strong well-posedness result for \eqref{heat} in any spatial dimension with $\beta<d$ and $b$ lying in this regularity regime; see Proposition \ref{prop:SHE}.

Building on these scaling arguments, we are now ready to explain our strong well-posedness and weak existence results (Theorems \ref{thm:SWP}, \ref{thm:WeakExistence} below) for the wave equations \eqref{wave}, \eqref{damped}. From the perspective of well-posedness, both equations behave the same and can be treated in a unified manner.  Similar to the case of the parabolic SPDE \eqref{heat}, the mild formulation of the SWE \eqref{wave} is given by 
$$ u(t,x)=  \int_0^t\Pi_1S^{wave}_{t-s}\begin{pmatrix}
0\\b(u(s,\cdot))
\end{pmatrix}(x)\,ds+V^{\textnormal{wave}}(t,x),    $$
where $S^{wave}_t$ denotes the wave group on $L^2(D)\times H^{-1}(D)$ and $\Pi_1: L^2(D)\times H^{-1}(D)\rightarrow L^2(D)$ is the projection operator to the first coordinate.
Hence, the role of $B^H$ in \eqref{eq:fractionalSDE} is played here by the solution $V^{\textnormal{wave}}=(\partial_{tt}^2-\Delta)^{-1}\xi$ of the linear SWE. Considering, for a moment that $\beta=d,$ the hyperbolic rescaling ($1$ spatial derivative= $1$ temporal derivative) $V^{\textnormal{wave}}_\lambda(t,x)=V^{\textnormal{wave}}(\lambda t, \lambda x)$ satisfies 
  \begin{equation}\label{eq:wavescaling}
      V^{\textnormal{wave}}_\lambda(t,x)=(\partial_t-\Delta)^{-1}\xi(\lambda t, \lambda x\big)\approx\lambda^{2-\frac{1}{2}-\frac{d}{2}}(\partial^2_{tt}-\Delta)^{-1}\xi(t,x)=\lambda^{\frac{3-d}{2}}V^{\textnormal{wave}}(t,x).
  \end{equation}   
  Here, the scaling exponent gains two degrees of regularity from the inverse of the wave operator and loses $1/2$ (respectively $d/2$) degrees from the temporal (respectively spatial) regularity of the space-time white noise $\xi.$ For the case of spatially colored noise we may then replace $d$ by $\beta<d.$
   In turn, we may view $V^{\textnormal{wave}}$ as an fBm with Hurst parameter $H^{wave}=(3-\beta)/2.$ Substituting this value to \eqref{eq:fBmregimes} we expect to obtain strong and weak existence for $b\in\C^\gamma(\R)$ with 
   $$ \gamma>1-\frac{1}{2H^{wave}}=1-\frac{1}{3-\beta}\;\;\;\textnormal{and}\;\; \gamma>\frac{1}{2}-\frac{1}{2H^{wave}}=\frac{1}{2}-\frac{1}{3-\beta}    $$
   respectively. These are precisely the regimes for which our main results hold. The reason why we are only able to prove strong well-posedness for spatial dimensions $d\leq 4$ is technical and related to the Hilbert spaces in which we solve \eqref{wave}, \eqref{damped} (see Remark \ref{r:four} for more details).

   At this point, the reader may wish to compare our strong well-posedness results (Theorem \ref{thm:SWP}) with the current state-of-the art results of Masiero-Priola \cite{masiero2017well, masiero2024partial}. As mentioned above, these works obtain unique strong solutions to the SDWE in $d=1=\beta$ for all $\gamma\in(2/3, 1).$   To do so, the authors recast the SDWE as an abstract evolution equation on $L^2(D)$ with a generic, non-composition (or non-Nemytskii) nonlinearity $B:L^2(D)\rightarrow L^2(D).$ In this setting, the exponent $2/3$ is, in some sense, optimal since their framework allows for nonlinearities of the form $B(u)= b(\langle u, e_1\rangle)e_1,$ where $b:\R\rightarrow\R$ and $e_1$ is the first Fourier eigenvector of the Laplacian on $D.$ With this nonlinearity, it is then possible to take the Fourier projection of the SDWE in the direction of $e_1$ and see that $u_1:=\langle u, e_1\rangle_{L^2(D)}$ satisfies a second-order SDE driven by a Brownian motion $W^1$. In such equations, the noise only perturbs the velocity component. In turn, the position component $u_1$ only "feels" the anti-derivative $\int_0^t W^1_s\,ds$ of the noise which scales as an fBm with $H=1+\frac{1}{2}=\frac{3}{2}.$ Thus, in view of \eqref{eq:fBmregimes}, $u_1$ is expected to be well-posed when $\gamma>1-1/3=2/3.$ 
   
   In contrast, our approach exploits the composition structure of the Nemytskii-type nonlinearity $b(u)(x)=b(u(x)).$ Our framework excludes the previous example, allows us to take advantage of the full pointwise regularization effect of $V^{\textnormal{wave}}(t,x)$ and   leads to unique strong solutions in the improved regime $\gamma\in(1/2, 1).$

\textbf{Outline}. The rest of this paper is organized as follows. The main results of this article, along with all the necessary notation and a technical overview of our proof strategy are all given in \cref{sec:MainResults}. In \cref{s:3}, we list the main technical tools that we use throughout the paper, including the precise statements of the stochastic sewing lemmas. In the first part of \cref{sec:WP} we present and prove the key regularization bounds for integral functionals of the noise. Then, in the same section we use these  bounds to provide proofs of strong well-posedness and weak existence for SWE and SDWE. The Smoluchowski–Kramers approximation is shown in  \cref{sec:SK}. Auxiliary technical results  are collected in Appendices \ref{App:SGroupBnds}-\ref{app:D}. In particular, Appendix \ref{App:SGroupBnds} contains notation and estimates for Fourier coefficients of SWE and SDWE and related semigroup bounds. Estimates for conditional variances and temporal H\"older regularity of stochastic convolutions can be found in Appendix \ref{app:B}. Appendix \ref{app:SSSL} is devoted to a shifted stochastic sewing lemma in Hilbert spaces (\cref{lem:shiftedmodifiedSSL}). Strictly speaking, this variant cannot be found elsewhere in the literature and a proof sketch is contained therein for the sake of completeness.  Finally, in Appendix \ref{app:D} we present the strong well-posedness theory for SRDE \eqref{heat} which is required for the Smoluchowski-Kramers approximation.

\textbf{Convention on constants}. Throughout the paper $C$ denotes a positive constant whose value may change from line to line; its dependence is always specified in the corresponding statement. In arguments where constants are unimportant, we use $\lesssim$ to denote inequality up to a multiplicative positive constant $C.$

\textbf{Acknowledgments}. The authors are very grateful to Sandra Cerrai for helpful discussions. OB acknowledges funding by the Deutsche
Forschungsgemeinschaft (DFG, German Research Foundation) — CRC TRR SFB 388
“Rough Analysis, Stochastic Dynamics and Related Fields” - Project ID 516748464, subprojects A02 and B08. This paper is based upon work supported by the National Science Foundation under Grant No. DMS-2424139, while OB and MS were in residence and IG was a visitor at the Simons Laufer Mathematical Sciences Institute in Berkeley, California, during the Fall 2025 semester. MS was supported by Simons Foundation Grant 962543.

\textbf {Statement on the use of AI}. This paper is the result of a project that lasted more than 2 years and predates the most recent AI-powered breakthroughs. The authors finalized the main ideas and ingredients for the well-posedness results (\cref{thm:SWP,thm:WeakExistence}) during a special semester ``Recent Trends in Stochastic Partial Differential Equations'' at the Simons Laufer Mathematical Sciences Institute in Berkeley, California (formerly MSRI) from September-December 2025. The proof strategy and ingredients for the Smoluchowski-Kramers approximation with explicit convergence rate (\cref{t:ks}) were finalized in April 2026, shortly after the appearance of the paper \cite{brehier2026strong} (which covers the case of Lipschitz continuous coefficients) on arXiv. These ideas and results were presented by the authors at conference and  seminar talks in 2025 and early 2026, including at the conference Stochastic \& Rough Analysis in Berlin (April 2025), SLMath research seminar (Berkeley, California, October 2025), 
WIAS Berlin (January 2026)  and at TU Berlin (May 2026). From that time until the appearance of this work on arXiv, the authors carefully formulated the theory and proofs  with no use of AI. AI was used only for literature review support and proofreading and language editing to improve grammar, spelling, and readability without altering scholarly content.

\section{Main results}\label{sec:MainResults}
First, we introduce the necessary notation. Fix $d\in\N$. 
For $\gamma\in(0,1]$, a set $V\subset\R^d$, and a metric space $E$ let $\C^\gamma(V;E)$ be the space of bounded $\gamma$-H\"older continuous functions $V\to E$ equipped with the following norm and seminorm:
\begin{align*}
&\|f\|_{\C^0(V;E)}:=\sup_{x\in V} \|f(x)\|_E;\quad [f]_{\C^\gamma(V;E)}:=\sup_{x,y\in V}\frac{\|f(x)-f(y)\|_E}{|x-y|^\gamma};\\
&\|f\|_{\C^\gamma(V;E)}:=\|f\|_{\C^0(V;E)}+[f]_{\C^\gamma(V;E)}.
\end{align*}
In case $V=\R^d$, $E=\R$, we will use the simplified notation $\C^\gamma=\C^\gamma(\R^d)=\C^\gamma(\R^d;\R)$. If $\gamma\in(1,2]$, $V=\R^d$, $E=\R$, we define  $\|f\|_{\C^\gamma}:=\|f\|_{0}+\|\nabla f\|_{\C^{\gamma-1}}$.

Let $\S'=\S'(\R^d)$ be the space of  tempered distributions.
If $\gamma<0$, then we denote by $\C^\gamma=\mathcal{B}^\gamma_{\infty,\infty}(\R^d)\subset \S'$ the Besov space of distributions on $\R^d$ of regularity $\gamma$ with integrability parameters $\infty$ and $\infty$, see, e.g., \cite[Section 2.7]{BCD11}. If $\gamma=0,$ $\C^0(\R^d)$ is the space of real-valued bounded continuous functions. 

Given sets $B_1$, $B_2$, we denote by $\Pi_i: B_1\times B_2\to B_i$, where $i\in\{1,2\}$, the projection on the $i$th coordinate, that is $\Pi_1(u,v)^{\t}=u$, $\Pi_2(u,v)^{\t}=v$ for $(u,v)^\t\in B_1\times B_2$.

Let $D\subset \R^d$ be an open bounded connected set  with Lipschitz boundary. Let $\C^\infty(D)$ be the space of  infinitely diﬀerentiable
real functions on $D$ which are bounded and have bounded derivatives, and let $H^1(D)=W^{1,2}(D)$ denote the Sobolev space of functions $D\to\R$. In the case when $D$ is a rectangle $(0,L_1)\times\hdots\times(0,L_d)$, where $L_i>0$, we denote by $\C^{\infty,\per}(D,\R)$ the space of smooth periodic functions and by $H^{1,\per}(D)$ the closure of $\C^{\infty,\per}(D,\R)$ in the $H^1(D)$ norm.

 Let $\Delta_{N}$ be the Neumann Laplacian on $D$ (see, e.g., \cite[Section~7]{Dav}, \cite[Section~3.1.1]{Lapti}). That is, we say that a function $f\in H^1(D)$ belongs to the domain of $\Delta_{N}$ if there exists a function $g\in L^2(D)$ such that for any test function $\phi\in H^1(D)$ we have 
\begin{equation}\label{neumandef}
\int_D (\nabla f(x))^\t\nabla \phi(x)\,dx =- \int_D g(x) \phi(x)\,dx,
\end{equation}
in which case we write $\Delta_Nf:=g$.
When $D$ is a rectangle, we denote by  $\Delta_{\per}$  the periodic Laplacian on $D$, that is,
a function $f\in H^{1,\per}(D)$ belongs to the domain of $\Delta_{\per}$
if there exists $g\in L^2(D)$ such that \eqref{neumandef} holds for any test function $\phi\in H^{1,\per}(D)$.

Our main results are valid in two different setups: when the equations \eqref{wave} and \eqref{damped} are considered on a Lipschitz
domain $D$ with Neumann boundary conditions, or when these equations are considered on a rectangular domain with  periodic boundary conditions. Therefore, to simplify the notation, we introduce the following convention.

\begin{assumption}\label{twosettings}
From now on the pair $(D,\Delta)$ will stand for one of the two options: 1) $D$ is an open bounded connected set  with Lipschitz boundary and $\Delta:=\Delta_N$; 2) $D$ is a rectangular domain and $\Delta:=\Delta_{\per}$. 
\end{assumption}

It is well known (see, e.g., \cite[Lemma 3.4 and Section 3.3]{Lapti}) that in the setting of \cref{twosettings} there exists a
complete orthonormal basis $(e_k)_{k\in\N}$ of $L^2(D)$ consisting of
eigenfunctions of $\Delta$, and
\begin{equation}\label{eq:eigenpairs}
-\Delta e_k=\lambda_k e_k,\quad k\in\N,
\end{equation}
for a non-decreasing sequence $(\lambda_k)_{k\in\N}$ of nonnegative numbers such that
$\lambda_k\sim k^{\frac2d}$ as $k\to\infty$. To simplify our calculations and highlight the main ideas, we impose that 
\begin{equation}\label{spectrum}
    \begin{aligned}
        \sup_{k\in\N}\sup_{x\in D}|e_k(x)|\leq C,
    \end{aligned}
\end{equation}
for a constant $C>0$. This is the same assumption on the domain that was imposed e.g. in \cite[Hypothesis 1]{cerrai2004large}, \cite[Hypothesis 1]{cerrai2003stochastic}. As discussed in the aforementioned references (see also \cite[Remark 2.3]{salins2019smoluchowski}), this condition holds for the Laplacian on the hypercube and generalized rectangular domains; see also \eqref{eq:eigenLip} and the accompanying Remark \ref{rem:eigenlip} for additional eigenfunction regularity properties, implied by \eqref{spectrum}, on rectangular domains. Nevertheless, our results are expected to hold in more general settings where the right-hand side of \eqref{spectrum} grows with $k$. This will be done elsewhere.

For $\delta\in\R$, we denote by $H^\delta(D)$ the completion of $\spn((e_k)_{k\in\N})$ with respect to the norm
\begin{equation*}
\|h\|_{H^\delta(D)}^2:=\sum_{k=1}^\infty (1+\lambda_k)^{\delta} \langle h,e_k\rangle^2_{L^2(D)}
\end{equation*}
and put 
\begin{equation}\label{eq:StateSpace}
    \H_\delta(D):=H^\delta(D)\times H^{\delta-1}(D).
\end{equation}
Now, following mainly the notation of \cite{cerrai2006smoluchowski,CF2}, let us rigorously define the notions of solutions to the wave and damped wave equations \eqref{wave} and \eqref{damped} with which we will be working  in the sequel. For any $\mu>0$ and $\delta\in\R$ we define the wave and damped wave operators as follows:
\begin{equation*}
A^{wave} \begin{pmatrix}
h \\
k
\end{pmatrix}:=
 \begin{pmatrix}
k \\
\Delta h
\end{pmatrix},
\qquad A^{\mu} \begin{pmatrix}
h \\
k
\end{pmatrix}:=
 \begin{pmatrix}
k \\
\frac1{\mu} \Delta h-\frac1\mu{k}
\end{pmatrix}, \quad \text{where $(h,k)^\t\in\H_\delta$}.
\end{equation*}
The operator $A^{wave}$ (correspondingly $A^\mu$) is a bounded linear operator $\H_\delta\to \H_{\delta-1}$ and it is known (see, e.g., \cite[Section~7.4]{pazy} for the wave equation
and \cite[Section~3.1]{pazy} for the bounded perturbation theorem) that it generates a strongly continuous semigroup $\H_\delta\to\H_\delta$ which will be denoted by $S^{wave}$ (correspondingly $S^\mu$).

Let $(\Omega,\F,\P)$ be a probability space. If $E$ is a separable Banach space, and $X$ is a random variable taking values in $E$, we write for $m\in[1,\infty)$, 
\begin{equation*}
\|X\|_{L^m(\Omega;E)}^m:=\E \|X\|_E^m.
\end{equation*}
In case $E=\R^d$ we will frequently drop the index $E$ and write $\|\cdot\|_{L^m(\Omega)}:=\|\cdot\|_{L^m(\Omega;\R^d)}$.
In this case, if $\mathcal{G}\subset \F$ is a $\sigma$-algebra, we denote the conditional norm
\begin{equation*}
\|X\|_{L^m_\omega|\mathcal{G}}^m:=\E [|X|^m|\mathcal{G}].
\end{equation*}

If $(\F_t)_{t\in[0,1]}$ is a complete filtration on this space, then we recall that a Gaussian process $W\colon\Omega\times[0,1]\times L^2(D)\to\R$
is called an \textit{$(\F_t)$-cylindrical Wiener process} if for any $\phi,\psi\in L^2(D)$ the process $(W_t(\phi))_{t\in[0,1]}$ is an $(\F_t)$--Brownian motion and $\E W_s(\psi)W_t(\phi)=(s\wedge t)\int_D\phi(x)\psi(x)\,dx$.

Next, we introduce the wave and damped wave stochastic convolutions (that is, the solutions of the linear versions of \eqref{wave}, \eqref{damped}) by setting
\begin{equation}\label{eq:V}
V^{wave}(t):=\int_0^t  \Pi_1S^{wave}_{t-r}\begin{pmatrix}
0\\
(I-\Delta)^{-\frac{d-\beta}4}
\end{pmatrix}dW_r;\quad V^\mu(t)=\frac1{\mu}\int_0^t  \Pi_1S^{\mu}_{t-r}\begin{pmatrix}
0\\
(I-\Delta)^{-\frac{d-\beta}4}
\end{pmatrix}dW_r,
\end{equation}
where $t\in[0,1]$ and the stochastic integrals are understood as
$L^2(D)$-valued It\^o integrals with respect to the cylindrical Wiener
process $W$, see, e.g., \cite[Section~4.4]{HairerSPDE}.
\begin{remark}\label{rem:StochConv}
    It is easy to see (in view of \cite[Section 5.5, Condition (5.40)]{da2014stochastic} with $Q=(I-\Delta)^{\frac{d-\beta}{2}}$, $A=\Delta$; see also the discussion preceding Theorem 5.29 therein) that if $\beta<2$, then $V^{wave}$ and $V^{\mu}$ are well-defined and take values in $L^2(D)$. 
\end{remark}

We proceed now to the definition of solutions for SWE and SDWE that will be used throughout this work. To this end, let $c\geq 0$. We say that a continuous process $u\colon\Omega\times[0,1]\to L^2(D)$ is a \textit{mild solution} to SPDE \eqref{wave} with the initial data $(u_0,v_0)^\t\in \H_{c}$ if $\P$-a.s. we have for any $t\in[0,1]$
\begin{equation}\label{wavemild}
u(t)=\Pi_1 S^{wave}_t  \begin{pmatrix}
u_0 \\
v_0
\end{pmatrix}+\int_0^t\Pi_1 S^{wave}_{t-r} 
 \begin{pmatrix}
0 \\
b(u(r,\cdot))
\end{pmatrix}\,dr +V^{wave}(t).
\end{equation}
Very similarly, we say that a continuous process $u\colon\Omega\times[0,1]\to L^2(D)$ is a solution to \eqref{damped}, if $\P$-a.s. it satisfies 
\begin{equation}\label{dmild}
u(t)=\Pi_1 S^{\mu}_t  \begin{pmatrix}
u_0 \\
v_0
\end{pmatrix}+\int_0^t\Pi_1 S^{\mu}_{t-r} 
 \begin{pmatrix}
0 \\
\frac1{\mu}b(u(r,\cdot))
\end{pmatrix}\,dr +V^{\mu}(t).
\end{equation}

Since our theory covers SPDEs with distributional drifts, let us also introduce an appropriate solution concept and corresponding definitions. In this case, following \cite[Definition 2.1]{bass2001stochastic}, \cite[Definition 2.5]{bass2003brownian}, \cite[Definition 3.9]{zhang2017heat} and \cite[Definition 2.3]{athreya2024well}, we understand the ill-defined drift term in \eqref{wavemild}, \eqref{dmild} as the limit of the corresponding smooth approximations. Then, we consider corresponding \textit{regularized mild solutions} for which the limiting drift is independent of the approximating sequence.

\begin{definition}\label{dfn:CgammaConvergence}
Let $f\in \C^\gamma$ for $\gamma\in(-\infty,1]$. 
We say that a sequence of functions $f\colon\R\to\R$, $n\in\Z_+$, converges to  $f$ in $\C^{\gamma-}$, if $\sup_n \|f_n\|_{\C^{\gamma}}<\infty$ and  for any $\gamma'<\gamma$ we have $\|f_n-f\|_{\C^{\gamma'}}\to0$ as $n\to\infty$.
\end{definition}

It is easy to see that for any $f\in\C^{\gamma}$ such approximating sequence  always exists. For example, one can take $f^n:=P_{1/n}f$ where $P$ is the heat semigroup on $\R^d;$ see \eqref{eq:heatsemigroupP} below. 

\begin{definition}\label{def:ssol} Let $b\in\C^\gamma$, $\gamma\in(-\infty,1]$. We say that a continuous process $u\colon\Omega\times[0,1]\to L^2(D)$ is a  solution to \eqref{wave}  with initial conditions $(u_0,v_0)^\t\in \H_0$ \eqref{eq:StateSpace}, 	if there exists a continuous process $K\colon\Omega\times[0,1]\to L^2(D)$ such that 
\begin{enumerate}[(i)]
\item $\P$-a.s. we have $u_t=\Pi_1 S^{wave}_t  \begin{pmatrix}
u_0 \\
v_0
\end{pmatrix}+K(t)+V^{wave}(t)$, $t\in[0,1]$;
\item for any sequence  $(b^n)_{n\in\Z_+}$ of $\C^\infty(\R)$ functions  converging to $b$ in $\C^{\gamma-}$
we have 
\begin{equation*}
\sup_{t\in[0,1]}\bigg\|\int_0^t \Pi_1S^{wave}_{t-r} \begin{pmatrix}
0 \\
b^n(u(r,\cdot))
\end{pmatrix}\,dr-K(t)    \bigg\|_{L^2(D)}
\to0\quad \text{in probability as $n\to\infty$.}
\end{equation*}
\end{enumerate}
\end{definition}
We define a solution to the damped wave equation \eqref{damped} in the case where $b$ is a distribution in a similar way, with the obvious replacements of $S^{wave}$, $V^{wave}$, and $b^n$ by  $S^{\mu}$, $V^{\mu}$, and $\frac1\mu b^n$ correspondingly. It is immediate that for $\gamma>0$ this notion of solution coincides with the usual notion of solution introduced above in \eqref{wavemild} and \eqref{dmild}.

A (probabilistically) weak  solution to stochastic wave equation \eqref{wave} is a couple $(u,W)$ on a complete filtered probability space $(\Omega, \F, (\F_t)_{t\in[0,1]},\P)$ such that $W$ is an $(\F_t)$-cylindrical Wiener process, $u$ is adapted to $(\F_t)$, and $u$ is a  solution to \eqref{wave}  in the sense  of \eqref{wavemild} or \cref{def:ssol}. If, additionally, $u$ is adapted to $(\F_t^W)$ (the augmented natural filtration of $W$), we say that $u$ is a strong solution to \eqref{wave}. We say that \textit{strong uniqueness} holds for \eqref{wave} if whenever   $u$ and $\overline u$ are two weak solutions to this equation defined on the same probability space with the same initial condition and driven by the same cylindrical Wiener process, then   $\P(u_t=\overline{u}_t\, \text{for all $t\in[0,1]$})=1$.

Weak and strong solutions to stochastic damped wave equation \eqref{damped} are defined analogously.

Now we are ready to present our main well-posedness results. 

\begin{theorem}[Strong well-posedness]\label{thm:SWP} Let $d\le 4,$ $\beta\in(0,2)$, $\beta\le d,$ $D\subset\R^d$ satisfy  \cref{twosettings}.
Suppose that 
\begin{equation*}
\gamma>\frac{2-\beta}{3-\beta}.
\end{equation*}
Let $b\in\C^\gamma$. Then for any initial data 
 $(u_0, v_0)\in \H_0$ the following hold:
 \begin{enumerate}[(i)]
 \item stochastic wave equation \eqref{wavemild} has a unique strong solution;
 \item stochastic damped wave equation \eqref{dmild} has a unique  strong solution.
 \end{enumerate}
\end{theorem}

Before we present our results concerning weak existence of mild solutions to \eqref{wave},\eqref{damped}, with distributional nonlinearities $b,$ we introduce an appropriate class of solutions whose drift terms satisfy certain integrability and regularity properties.

\begin{definition}\label{dfn:Vclass} Let $\rho\in[0,1]$, $\mu\in[0,1]$. We say 
 that a function $u:\Omega\times[0,1]\rightarrow L^2(D)$  belongs to the class $\mathcal{V}^{wave}(\rho)$ (respectively  $\mathcal{V^{\mu}}(\rho)$), if, for any $m\in[2,\infty)$, it satisfies
 \begin{align*}
&\sup_{t\in[0,1]}\|u(t)\|_{L^m(\Omega;L^2(D))}<\infty;\\
&[u-V]_{\C^\rho_tL^m_\omega L^2_x}:=\sup_{(s,t)\in\Delta_{[0,1]}}\frac{ \|u(t)-V(t)-\E^s [u(t)-V(t)]\|_{L^m(\Omega;L^2(D))}      }{(t-s)^\rho}<\infty,
 \end{align*}
where $V=V^{wave}$ as in \eqref{eq:V} (resp. $V=V^\mu$).    
\end{definition}

\begin{theorem}[Weak existence]\label{thm:WeakExistence} Let $d\in\N$, $\beta\in(0,2)$, $\beta\le d$ and $D\subset\R^d$ satisfy  \cref{twosettings}. Suppose that 
\begin{equation*}
\gamma>\frac{(1-\beta)}{2(3-\beta)}\wedge0.
\end{equation*}
Let $b\in\C^\gamma$. Then for any initial data 
 $(u_0, v_0)\in \H_0$ the following hold:
 \begin{enumerate}[(i)]
 \item stochastic wave equation \eqref{wavemild} has a weak solution which belongs to the class {$\mathcal{V}^{wave}(1+\frac{(3-\beta)(\gamma\wedge0)}2)$};
 \item for any  $\mu\in(0,1]$ stochastic damped wave equation \eqref{dmild} has a weak solution which belongs to the class {$\mathcal{V}^{\mu}(1+\frac{(3-\beta)(\gamma\wedge0)}2)$}.
 \end{enumerate}
\end{theorem}

The proofs of  \cref{thm:SWP,thm:WeakExistence} are preceded by several preparatory Lemmas and can be found in  \cref{s:prpr}. 

\begin{remark}\label{rem:WEgirsanov} If $b\in\C^\gamma$ with $\gamma\geq 0$ then weak existence for SWE and SDWE is immediate. On the one hand, if $d=\beta=1$ then Girsanov's theorem is applicable and yields existence of a weak solution for bounded measurable $b$ under an equivalent martingale measure; see e.g. \cite[Theorem 1.2 with $g=1$]{han2024stochastic}. In contrast, for $d\geq 1$ and $\beta< d,$ this change of measure is a priori not valid  without further assumptions on the drift. Indeed, letting $Q=(I-\Delta)^{-(d-\beta)/2},$  Girsanov's theorem would require additional Cameron-Martin regularity for the drift term, i.e. that
$$\int_0^T \|Q^{-1/2}b(u_t)\|_{L^2}dt=\int_0^T \|(I-\Delta)^{(d-\beta)/4}b(u_t)\|_{L^2}dt<\infty;        $$
formally this would be true if $x\longmapsto  b(u(x))$ had $(d-\beta)/2$ derivatives which is clearly not the case.

On the other hand, however, weak existence in the regular regime can be proved via straightforward tightness estimates for smooth approximations of drift term; see Remark \ref{rem:TightnessgammaPositive} below. Thus, the truly non-trivial conclusion of Theorem \ref{thm:WeakExistence} lies in the regime $\gamma<0.$  Clearly, when $b$ is distributional, Girsanov arguments and direct estimates on the drift term do not work. We overcome these challenges in Section \ref{s:gt} by employing regularization estimates to obtain tightness of smooth approximations. 
\end{remark}

Next, we present our results on the Smoluchowski-Kramers approximation. Before doing so, we must first define a notion of solution to the SRDE \eqref{heat} with distributional drift $b.$

To this end, and assuming that $(D, \Delta)$ satisfies Assumption \ref{twosettings}, we denote by $\{G_t\}_{t\geq 0}$ the heat semigroup, generated by $\Delta$ on the bounded domain $D\subset\R^d.$  For $t\in[0, 1],$  the solution $V^{heat}$ of the linear SHE is given by the stochastic convolution
\begin{equation}\label{eq:vheatIntro}
V^{heat}(t):=\int_0^t G_{t-r}(I-\Delta)^{-\frac{d-\beta}4}dW_r.
\end{equation}
Per Remark \ref{rem:StochConv}, the latter is understood as an $L^2(D)-$valued It\^o integral with respect to $W.$ 

When $b$ is a function, we recall that a continuous process $u\colon\Omega\times[0,1]\to L^2(D)$ is a mild solution to \eqref{heat} with the initial data $u_0\in L^2(D)$ if $\P$-a.s. we have for any $t\in[0,1]$
\begin{equation}\label{heatmild-intro}
u(t)=G_tu_0+\int_0^t G_{t-r} 
b(u(r,\cdot))\,dr +V^{heat}(t).
\end{equation}
In the case where $b$ is a Schwartz distribution we define, as in the case of wave equations, the following notion of regularised solutions:

\begin{definition}\label{def:ssol-heat} Let $b\in\C^\gamma$, $\gamma\in(-\infty,1]$. We say that a continuous process $u\colon\Omega\times[0,1]\to L^2(D)$ is a  solution to \eqref{heat}  with initial condition $u_0\in L^2(D)$, 	if there exists a continuous process $K\colon\Omega\times[0,1]\to L^2(D)$ such that 
\begin{enumerate}[(i)]
\item $\P$-a.s. we have $u_t=G_t u_0+K(t)+V^{heat}(t)$, $t\in[0,1]$;
\item for any sequence  $(b^n)_{n\in\Z_+}$ of $\C^\infty(\R)$ functions  converging to $b$ in $\C^{\gamma-}$ according to Definition \ref{dfn:CgammaConvergence} we have 
\begin{equation*}
\sup_{t\in[0,1]}\bigg\|\int_0^t G_{t-r}
b^n(u(r,\cdot))\,dr-K(t)    \bigg\|_{L^\infty(D)}
\to0\quad \text{in probability as $n\to\infty$.}
\end{equation*}
\end{enumerate}
\end{definition}
Similar to the case of wave equations, we introduce now an appropriate solution class in which the drift term satisfies certain integrability and regularity properties.

\begin{definition}\label{dfn:Vheatclass} Let $\rho\geq 0$ and $V^{heat}$ as in \eqref{eq:vheatIntro}. We say that a mild solution  $u:\Omega\times[0,1]\rightarrow L^2(D)$  to \eqref{heat} belongs to the class $\mathcal{V}^{heat}(\rho)$  if for any $m\geq 2,$ it satisfies
\begin{align*}
   & \sup_{t\in[0,1]}\|u(t)\|_{L^m(\Omega; L^2(D))}<\infty\nn\;;\\&
[u-V^{heat}]_{\mathcal{V}^\rho_{1,\infty}L^\infty_x}:=\sup_{(s,t)\in\Delta_{[0,1]}}\frac{ \|\E^s\|u(t)-V^{heat}(t)-\E^s [u(t)-V^{heat}(t)]\|_{L^\infty(D)}\|_{L^\infty(\Omega)}}{(t-s)^\rho}<\infty.
\end{align*}

\end{definition}

\begin{remark} In the second estimate of Definition \ref{dfn:Vheatclass}, we take conditional seminorms in $L^\infty(D).$ However, the non-separability of $L^\infty(D)$  does not lead to any measurability issues since $u, V$ take values in $L^2(D).$ In turn, conditional expectations are taken in reference to this space.
\end{remark}

\begin{proposition}\label{prop:SHE}
 Let $d\in\N$, $\beta\in(0,2)$, $\beta\le d$ and $D\subset\R^d$ satisfy  \cref{twosettings}. Suppose that 
\begin{equation*}
\gamma>-\frac{\beta}{2-\beta}.
\end{equation*}
Let $b\in\C^\gamma$ and $\rho\in (0, 1+\tfrac{1}{2}(1-\beta/2)\gamma).$ Then for any initial condition  $u_0\in L^2(D)$, SRDE  \eqref{heat} has a unique strong solution $u$, according to  \cref{def:ssol-heat}, in the class $\mathcal{V}^{heat}(\rho)$.
\end{proposition}

The proof of Proposition \ref{prop:SHE} is postponed to Appendix \ref{app:D}. To formulate the quantitative Smoluchowski-Kramers approximation theorem, let us introduce the following function governing the rate of convergence:
\begin{equation}\label{eq:f1exp}
      f(\beta,\gamma)=  \begin{cases}
                & 2\gamma+\frac{\beta-1}{3-\beta},\;\;\gamma\in (\frac{1-\beta}{2(3-\beta)}, 0],\quad \beta\in[1,2);
             \\&(\gamma+\frac{\beta-1}{3-\beta})\wedge1,\;\;\gamma\in (0, 1],\quad \beta\in[1,2);\\
            & \gamma,\;\;\gamma\in(0,1],\quad \beta\in(0,1).            
            \end{cases}
\end{equation}

Let $c>0$ and let  $(u_0, v_0)\in \H_c$. By \cref{thm:WeakExistence} and \cref{rem:WEgirsanov} for any $\mu\in(0,1],$ there exists a weak solution  $(u^\mu, W)$ of the stochastic damped wave equation \eqref{damped} with the initial data $(u_0, v_0)\in \H_c$ (in the sense of \cref{def:ssol}), which belongs to the class $\mathcal{V}^{\mu}(1+\frac{(3-\beta)(\gamma\wedge0)}2)$. Since, for any $\beta\in(0,2),$ we have 
\begin{equation*}
\frac{1-\beta}{2(3-\beta)}>\frac{-\beta}{2-\beta},
\end{equation*}
\cref{prop:SHE} allows us to construct, on the same probability space, the strong solution of the  stochastic reaction-diffusion equation \eqref{heat} $u$ with the initial data $u_0$ and driven by  the same white noise  $W$, which belongs to the class $\mathcal{V}^{heat}(1+(\frac12-\frac\beta4)\gamma)$.

\begin{theorem}[Smoluchowski-Kramers approximation with rate]\label{t:ks} 
Let $d\in\N$, let $D\subset\R^d$ satisfy  \cref{twosettings}. Let $\eps>0$, $c>0$, $m\ge1$.
Suppose that 
\begin{equation*}
\gamma>\frac{(1-\beta)}{2(3-\beta)}\wedge0.
\end{equation*}
Let $b\in\C^\gamma$. Then there exists a constant $C=C(\|b\|_{\C^\gamma},\beta,\gamma, \eps,  D, d, m)>0$ such that for any initial data  $(u_0, v_0)\in \H_c$, $\mu\in(0,1]$, we have 
\begin{equation}\label{eq:SKstatement}
\sup_{t\in[0,1]}\|u^\mu_t-u_t\|_{L^m(\Omega; L^2(D))}\le C \mu^{((\frac12-\frac\beta4)f(\beta,\gamma)-\eps)\wedge \frac{c}{2}}(1+ \|(u_0,v_0)\|_{\H_c}),
\end{equation}
where $u^\mu$ and $u$ are any weak solution to the SDWE \eqref{damped}, from the class $\mathcal{V}^{\mu}(1+\frac{(3-\beta)(\gamma\wedge0)}2),$ and the unique strong solution to the SRDE \eqref{heat}, in the class $\mathcal{V}^{heat}(1+(\frac12-\frac\beta4)\gamma),$ respectively, constructed on the same probability space and driven by the same white noise as discussed above, and $f(\beta,\gamma)$ is defined  in \eqref{eq:f1exp}.
\end{theorem}

\begin{remark} When $\gamma=1$ our strong convergence rate coincides with the one found in \cite[Theorem 1]{brehier2026strong} (with the corresponding choices $\epsilon=\sqrt{\mu}, \alpha=1-\beta/2)$ which, to our knowledge, is the only strong convergence rate for the Smoluchowski-Kramers approximation that can be found in the literature.
    \end{remark}

    \begin{remark} Even though weak existence for $\gamma\in(0, 1)$ is immediate (see Remark \ref{rem:WEgirsanov}), obtaining a rate of convergence in the Smoluchowski-Kramers approximation for $\gamma\geq 0$ is far from straightforward. Indeed, in the classical case $\gamma=1,$ Theorem \ref{t:ks} relies on Gr\"onwall-type estimates which, in the setting of H\"older continuous coefficients, are not available. Here, we are able to close the estimates by employing a stochastic sewing approach.
\end{remark} 

The proof of Theorem \ref{t:ks} is given in Section \ref{sec:SKproof}. Clearly, the convergence rate $f$ in \eqref{eq:SKstatement} depends on the regularity of initial data, spatial roughness of the noise $\beta$ and regularity $\gamma$ of the drift $b.$ Theorem \ref{t:ks} establishes, for the first time, a small-mass limit with an explicit rate of convergence, as a function of $\gamma, \beta,$ throughout the extended weak existence regime from Theorem \ref{thm:WeakExistence}. 

Assuming smooth initial data (say e.g. $c=2$) the maximal exponents 
$$f^1_\beta(\gamma):=\bigg(\frac{1}{2}-\frac{\beta}{4}\bigg)f(\beta,\gamma)\mathds{1}_{\{\beta\in[1,2)\}}\;,\qquad f^2_\beta(\gamma):=\bigg(\frac{1}{2}-\frac{\beta}{4}\bigg)f(\beta,\gamma){1}_{\{\beta\in(0,1)\}}$$ corresponding to the ``smooth" ($\beta\in(0,1)$)/``rough" ($\beta\in[1,2)$) noise regimes are piecewise linear functions of $\gamma$ given by the following plots:

\begin{figure}[ht]
\centering
\includegraphics[width=0.495\textwidth]
{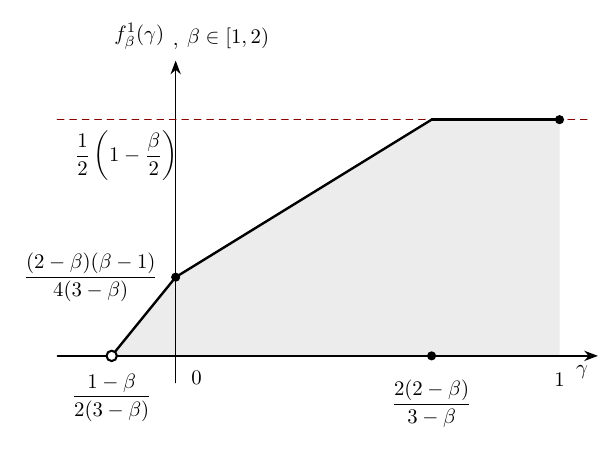}
\hfill
\includegraphics[width=0.495\textwidth]
{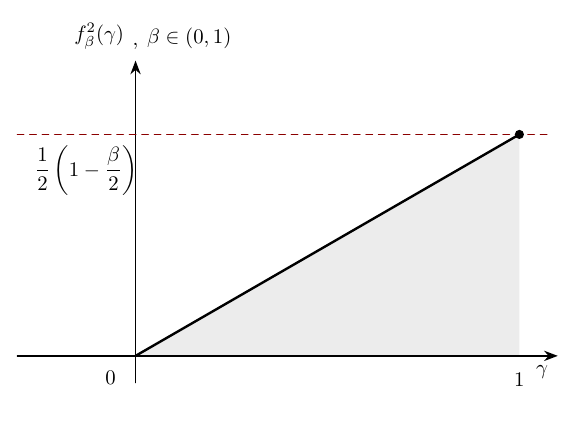}
\caption{Convergence rate exponents in Smoluchowski-Kramers approximation}
\label{fig:SKrates}
\end{figure}
In both plots, the curves (solid black) and area under the curves (grey) represent the maximal and admissible values of convergence rate exponent in \eqref{eq:SKstatement}. The dashed red line corresponds to the maximal exponent in the linear and Lipschitz cases ($b=0$ or $b\neq 0$ and $\gamma=1$). 
The reader is referred to Remarks \ref{rem:psimubuckling}, \ref{rem:I3strategy} for more detailed discussions of the convergence rate analysis.

\subsection{Further notation}
Let us introduce further  notation which will be used in the proofs. 
For Banach spaces $E_1,E_2$, $\mathcal{L}(E_1,E_2)$ denotes
the space of bounded linear operators from $E_1$ to $E_2$ equipped
with the operator norm.

For $0 \le S < T$, consider the simplices
\begin{equation*}
	\Delta_{[S,T]}:=\{(s,t)\in[S,T]^2\colon s< t\};\quad \Delta^3_{[S,T]}:=\{(s,u,t)\in[S,T]^3\colon s< u< t\}.
\end{equation*}

 The action of the heat semigroup $(P_t)_{t>0}$ on $\R^d,$ on  a bounded measurable function $f\colon\R^d\to\R$  is given by
\begin{equation}\label{eq:heatsemigroupP}
P_tf(x):=\int_{\R^d}p_t(x-y)f(y)\,dy, \quad\text{where}\quad p_t(x):=(2\pi t)^{-\frac{d}2}e^{-\frac{|x|^{2}}{2t}},\,\,x\in\R^d.
\end{equation}

Let $(\Omega,\F,(\F_t)_{t\in[0,1]},\P)$ be a probability space. The conditional expectation given $\F_t$, $t\in[0,1]$, will be denoted by $\E^t[\cdot]:=\E[\cdot|\F_t]$.

Let $(S,T)\in \Delta_{[0,1]}$, $\tau>0$, $m\in[1,\infty)$. Let  $E$ be a Banach space and let $f$ be a measurable function $\Omega\times[S,T]\to E$ adapted to $(\F_t)$ and  such that for any $t\in[S,T]$ a.s.  $f(t)$ takes values in a separable subset of $E$ and $\E \|f(t)\|_E<\infty$. Introduce the following H\"older-type norms and seminorms:
\begin{align}
&[f]_{\Cc^\tau_t L^m_\omega E_x([S,T])}:=\sup_{s,t\in [S,T]}\frac{\|f(t)-f(s)\|_{L^m(\Omega;E)}}{(t-s)^\tau};\label{norm3}\\
&[f]_{\C^\tau_tL^m_\omega E_x([S,T])}:=\sup_{s,t\in [S,T]}\frac{\|f(t)-\E^s f(t)\|_{L^m(\Omega;E)}}{(t-s)^\tau};\label{norm1}\\
&\|f\|_{\C^0_tL^m_\omega E_x([S,T])}:=\sup_{t\in [S,T]} \|f(t)\|_{L^m(\Omega;E)}.\nn 
\end{align}

It follows from \cref{p:allcond}, that if a function $f$ is adapted to the filtration $(\F_t)$, then the conditional norm \eqref{norm1} is always smaller (up to a constant) than the H\"older norm \eqref{norm3}:
\begin{equation*}
[\cdot]_{\C^\tau_tL^m_\omega E_x([S,T])}\le 2 [\cdot]_{\Cc^\tau_tL^m_\omega E_x([S,T])}.
\end{equation*}
This will be very relevant for us throughout the whole proof.

\subsection{Proof strategy and novelties}\label{s:proofstr}

Having introduced our main results and necessary notation, we describe here how we overcome the difficulties mentioned in Section \ref{sec:challenges} and explain our proof strategy in more technical terms. Throughout this section, and in order to highlight the main ideas, we take $b$ smooth and bounded. Note, however, that all estimates depend on $b$ only through the weaker norm $\|b\|_{\C^\gamma}.$ The smoothness assumption is then removable by smooth approximations of $b.$ 

 As  mentioned in Section \ref{sec:Intro}, our approach relies on regularization-by-noise techniques via the stochastic sewing lemma. In order to provide a technical overview, let us first fix $E$ a separable Banach space. The proofs of all our main results boil down to estimating integral functionals of the form
$$
 \A_{S,T}=\A_{S,T}(Z,\phi):=\int_S^T L_{T_0-r}b(Z_r+\phi_r)\,dr,\qquad 0\leq S<T\leq T_0\leq1,
$$
where $\phi$ is an $(\F_t)$-adapted, $E$-valued perturbation of the $E-$valued noise process $Z$ and $(L_t)_{t\in[0,1]}$ is either $\Pi_1S_t^{wave}(0,\cdot)$, $\Pi_1S_t^\mu(0,\mu^{-1}\cdot)$ or $G_t$. In particular, if $u$ solves \eqref{wavemild}, \eqref{dmild} or \eqref{heatmild-intro} and $Z$ is the solution of the corresponding linear SPDE, including the initial data per Remark \ref{rem:initialdata}, then $\phi:=u-Z$ is precisely the drift term, i.e
$$
 \phi_t=\int_0^t L_{t-r}b(Z_r+\phi_r)\,dr.
$$
With this notation, all the necessary technical estimates of this paper follow from three basic bounds for
\begin{align}\label{eq:boundcategories}
    \A_{S,T}(Z,\phi)\;,\;\;\qquad
    \A_{S,T}(Z,\phi)-\A_{S,T}(Z,\psi)\;,\;\;\qquad
    \A_{S,T}(Z_1,\psi)-\A_{S,T}(Z_2,\psi)
\end{align}
in terms of appropriate norms for $\phi, \psi$ and $\phi-\psi.$ The first of these bounds is used to establish a priori estimates for all the SPDEs of interest and weak existence for SWE-SDWE. The second is related to the "4-point bounds" described in Section \ref{sec:challenges} and is used to establish pathwise uniqueness for SRDE \ref{heat} (Proposition \ref{prop:SHE}) and SWE-SDWE (Theorem \ref{thm:SWP}) and term $I_2$ \eqref{bigsplit} in Smoluchowski-Kramers approximation. In this last application $\phi,\psi$ are chosen to be the drift of SDWE and SRDE respectively. Finally, the last term is particular to the Smoluchowski-Kramers approximation (see term $I_3$ \eqref{bigsplit}) where $Z_1,Z_2$ are related to the solutions of linear SDWE and linear SHE respectively. Estimates for these quantities are obtained in Section \ref{s:gib}; see Lemmas \ref{l:ubound}, \ref{l:l13} and~\ref{lem:Z1Z2} therein.

The idea of stochastic sewing \cite{10.1214/20-EJP442} is to approximate $\A_{s,t}$ in small intervals $[s,t]\subset[S,T]$ by a random variable $A_{s,t}$ (called the germ) which is easier to estimate. Throughout this paper, our choice of germs is guided by the idea that conditional expectation $\E^s \phi_r$  is, up to a constant, the best possible $\F^s-$measurable approximation of the random variable $\phi_r$ in $L^m(\Omega; E),$ for any $m\geq 2;$ see e.g. \eqref{condexp1}, \eqref{condexp2} below.

More precisely, we set
$$
 A_{s,t}=A_{s,t}(Z,\phi):=\E^s\int_s^t L_{T_0-r}b(Z_r+\E^s\phi_r)\,dr
$$
and then prove in Lemma \ref{lem:SSL(i)}, that
$$
 \A_{S,T}(Z,\phi)\approx\sum_{[s,t]\in\pi}A_{s,t}(Z,\phi)
 \qquad\text{in probability as}\;\; |\pi|\to 0
$$
where $|\pi|$ is the mesh of a partition $\pi$ of $[S,T].$ For a similar choice of "conditional germs" in a different context see e.g. \cite{BDG21}.

In view of the stochastic sewing lemma (SSL), see Proposition \ref{T:SSLst} with $m=n$, we deduce that 
$$
 \|\A_{S,T}\|_{L^m(\Omega;E)}\leq C\big(\Gamma_1(T-S)^{\gamma_1}+\Gamma_2(T-S)^{\gamma_2}\big),
$$
provided that the following two bounds hold
$$
 \|A_{s,t}\|_{L^m(\Omega;E)}\leq C\Gamma_1(t-s)^{\gamma_1},\qquad
 \|\E^s\delta A_{s,u,t}\|_{L^m(\Omega;E)}\leq C\Gamma_2(t-s)^{\gamma_2},
$$
where $\delta A_{s,u,t}:=A_{s,t}-A_{s,u}-A_{u,t}$, $\gamma_1>1/2$ and $\gamma_2>1$. Clearly, when applied to $\mathcal{A}_{s,t}$ the constants $\Gamma_1, \Gamma_2$ will be functions of $\phi,\psi,\phi-\psi.$ As is well known by now, SSL takes advantage of stochastic cancellations and its benefits can be traced to the condition $\gamma_1>1/2$ which is much weaker than the corresponding condition $\gamma_1>1$ that is required by its deterministic counterpart; see e.g. \cite{butkovsky2025lectures} for more details.

As already explained in Section \ref{sec:challenges}, we cannot in general fix $x\in D$ and apply sewing for real-valued random variables. Thus, throughout this work we must apply the SSL in different Hilbert and Banach spaces $E$ of martingale type 2, see Remark~\ref{rem:MartType2}. In particular, we take $E=H^1(D)$ to close the "$4$ point bound" for uniqueness of wave equations, $E=L^2(D)$ to obtain estimates uniform in $\mu,$ and  $E=W^{\eps,q}(D)$ to control the conditional increments of the drift term of the SRDE in $L^\infty(D)$.

The two conditional expectations in $A_{s,t}$ play different roles. Replacing $\phi_r$ by $\E^s\phi_r$ instead of $\phi_s$ leads to the conditional seminorm (\ref{norm1}). Indeed, for $\phi=u-Z$ and $T_0=t$, by (\ref{condexp1}) we have
$$
 \|\phi_t-\E^s\phi_t\|_{L^m(\Omega;E)}
 \leq 2\|\A_{s,t}(Z,\phi)\|_{L^m(\Omega;E)}.
$$
The integral over $[0,s]$ is $\F_s$-measurable. Thus we avoid estimating differences $L_{t-r}-L_{s-r}$ on this interval and the corresponding loss in time regularity, cf.\ \eqref{eq:globalap}, \eqref{eq:uaprioripart}. For the same reason the initial data do not contribute to the conditional increments of $Z$, see \eqref{ZVZ}. Therefore, it is the use of conditional expectations that allows us to include initial data to the noise term.

The outer conditional expectation regularizes $b$. Indeed,  by Proposition~\ref{p:formula}, we have the key identity
$$
 \E^s b(Z(r,x)+\E^s\phi(r,x))
 =P_{\sigma^2(s,r,x)}b\big(\E^s Z(r,x)+\E^s\phi(r,x)\big),
$$
which holds for a.e.\ $x\in D$ and lies at the heart of our regularization estimates; here $P_\cdot$ is the heat semigroup on $\R^d$ and  $\sigma^2(s,r,x)$ is the variance of $Z(r,x)-\E^s Z(r,)$. From this identity, along with the heat kernel estimates from Proposition \ref{p:heat}, it becomes clear that we can exploit irregularity of the noise to bound $A_{s,t}$ for very irregular nonlinearities $b.$ Of course, this requires a pointwise lower bound on $\sigma^2(s,r,x)$ that holds uniformly over $x\in D$ (recall e.g. \eqref{eq:waveLNDintro}). This combination of pointwise local non-determinism bounds with SSL on Hilbert spaces is facilitated by the Nemytskii structure of $b$ and bypasses any problematic application of the SWE/SDWE Duhamel operators in $L^\infty(D).$  As explained in Section \ref{sec:challenges}, this is crucial for our theory since $S_\cdot, S^\mu_\cdot$ do not map $L^\infty$ to $L^\infty$ when $d\geq 2.$

An additional novelty of the present work lies in the application of stochastic sewing to regularization by spatially colored noise. The standing assumptions $\beta\in (0,2), \beta\leq d$ guarantee that $V^{heat}$ \eqref{eq:vheatIntro} and $ V^{wave}, V^\mu$ \eqref{eq:V} remain function-valued in any spatial dimension $d$ while allowing for space-time white noise, i.e. the choice $\beta=1,$ when $d=1.$ Furthermore, since $\beta>0,$ the spatial regularity of the noise is sufficiently low (in particular non-trace class) to guarantee good regularization properties. Thus, we were able to obtain the lower bounds
$$
 \sigma^2(s,r,x)\geq C(r-s)^\kappa,\qquad
 \kappa=3-\beta\ \text{for the SWE and SDWE},\qquad
 \kappa=1-\beta/2\ \text{for the SHE},
$$
(see Lemmas \ref{l:lndw}--\ref{l:shelnd}). Consequently, in view of \eqref{heatbasic}, each differentiation of $P_{\sigma^2(s,r,x)}b$ costs $\kappa/2$ powers of time and that the lower bound deteriorates as $\beta$ gets closer to $0.$ 

Turning to our proof of strong well-posedness (Theorem \ref{thm:SWP}), we note again that pathwise uniqueness follows from a bound on $\A_{s,t}(Z,\phi)-\A_{s,t}(Z,\psi)$ i.e. for the drift terms of different solutions. Here we have to employ a shifted variant of the SSL which can be motivated from the example of the fractional SDE \eqref{eq:fractionalSDE} where $Z=B^H$ is a "regular" fBm with $1/2<H<1,$ and $E=\R$. To this end, consider the germ difference $A_{s,t}=A_{s,t}(Z,\phi)-A_{s,t}(Z,\psi)$ and put $u=(s+t)/2$. To estimate $\E^s\delta A_{s,u,t}$ we apply the "$4$ point bound| \eqref{ubound} to
$$
 F(\E^s\phi_r)-F(\E^s\psi_r)-F(\E^u\phi_r)+F(\E^u\psi_r),
 \qquad F(z)=P_{\sigma^2(u,r)}b(\E^u B_r^H+z).
$$
The bound on the second derivative of $F$ gives rise to the integral $\int_u^t(r-u)^{H(\gamma-2)}\,dr$, which may be infinite even in the strong well-posedness regime \eqref{eq:fBmregimes}. Following \cite{gerencser2023regularisation} (see also \cite[Section 5.5]{butkovsky2025lectures}), the solution to this integrability issue is to modify the germ by shifting the time-variable in the conditional expectation. More precisely, for $(s,t)$ as in \eqref{eq:SimplexShift} we put $v=s-(t-s)$ and use the germ
$$
 A^{shift}_{s,t}:=\E^v\int_s^t L_{T_0-r}
 \big[b(Z_r+\E^v\phi_r)-b(Z_r+\E^v\psi_r)\big]\,dr.
$$
The conditioning time on $[u,t]$ is now $s$ and $r-s\geq(t-s)/2$ throughout this interval; hence the integrability restriction may be removed. In view of the scaling argument \eqref{eq:wavescaling}, the analogy between this example and the case of SWE is that $V^{wave}$ behaves as an fBm with $H=H^{wave}=(3-\beta)/2\in (1/2, 3/2).$ Hence, the noise corresponds to an fBm in the regular regime; see also (\ref{singint}) and Remark \ref{rem:shiftedSSL} below. For this reason, in order to obtain pathwise uniqueness for SWE in the full regime $\gamma>1-\frac{1}{2H^{wave}}$ (recall \eqref{eq:fBmregimes}), we obtain and apply a shifted SSL in Hilbert spaces, \cref{lem:shiftedmodifiedSSL}, which combines shifted sewing with SSL in Banach spaces from \cite{le2023stochastic}; a proof sketch of this shifted SSL has been provided in  Appendix \ref{app:SSSL}.

We turn to the $4$ point bound \eqref{eq:I1} for SWE and SDWE. As mentioned in Section \ref{sec:challenges}, this  requires an $L^2(D)$ bound on the product $(\E^v(\phi_r-\psi_r))(\E^s\psi_r-\E^v\psi_r)$. Here we use twice that $L_t$ maps $L^2(D)$ into $H^1(D)$. First, using also \eqref{large}, we obtain the a priori bound
$$
 \E^s\|\psi_t-\E^s\psi_t\|_{H^1(D)}
 \leq C(t-s)^{1+\kappa\gamma/2},
$$
see Lemma \ref{lem:aprioribbounded} and \eqref{thetacondp}. Next, since $H^1(D)\cdot H^1(D)\subset L^2(D)$ for $d\leq4$, we can estimate the first factor in $H^1(D)$ and, after applying $L_{T_0-r}$, recover an estimate in the very same space. This explains the restriction on $d$; see also Remarks \ref{r:wtf}, \ref{r:four}.

In \eqref{singint} the second derivative gives a term of order $(t-s)^{2+\kappa(\gamma-1)}$. Its exponent exceeds $1$ precisely when $\gamma>1-1/\kappa=1-1/(2H^{wave})$.
The term containing the first derivative involves a conditional increment of $\phi-\psi$. For this reason we choose the exponent $\tau'$ in the contraction argument so that $\kappa(1-\gamma)/2<\tau'<1+\kappa(\gamma-1)/2$. This is possible under precisely the same condition on $\gamma$, see \eqref{mainresult} and \eqref{gammaprime}--\eqref{newsup}.

Up to this point, we have described our strategy for strong well-posedness and explained the corresponding heuristic arguments from Section \ref{sec:Heuristics} in more rigorous terms. Let us now do the same for weak existence.

First, we remark that Theorem \ref{thm:WeakExistence} can be established by a single integral bound of the first type in \eqref{eq:boundcategories}. In view of Remark \ref{rem:WEgirsanov}, it suffices to consider the nontrivial case $\gamma<0.$ Letting $\rho=1+\kappa\gamma/2$ \eqref{goodformulaz} and \eqref{heatbasic} the germ is of order $(t-s)^\rho$. In estimating $\E^s\delta A_{s,u,t}$ we now have only two points, $\E^s\phi_r$ and $\E^u\phi_r$. Thus we lose only one derivative and gain $\rho$ powers of time from their difference, see \eqref{usefulf}. The two conditions of Proposition \ref{T:SSLst} read
$$
 \rho>\tfrac12,\qquad 1+\rho+\kappa(\gamma-1)/2>1.$$
Since $\kappa=3-\beta>1$, the latter is more restrictive and gives $\gamma>1/2-1/(2H^{wave})$, as predicted by \eqref{eq:fBmregimes}. Here we use \eqref{lmainresult} with $m=n$ and $E=H^1(D)$, see Remark \ref{rem:apriorirem}(i). The resulting estimate contains the conditional seminorm of $\phi$ in $L^2(D)$ multiplied, after division by $(t-s)^\rho$, by $(t-s)^{\rho-\kappa/2}$. This power is positive and we can buckle on small intervals, see \eqref{bou1}--\eqref{bou2}. No product estimate is needed and the argument works in any dimension.

It remains to summarize our proof strategy for the Smoluchowski-Kramers approximation. As explained in Section \ref{sec:challenges}, the bound on $L_t^\mu:=\Pi_1S_t^\mu(0,\mu^{-1}\cdot)$ from $L^2(D)$ into $H^1(D)$ deteriorates as $\mu^{-1/2};$ see Remark \ref{rem:psimubuckling}. Therefore, we buckle in $L^2(D)$, where $L_t^\mu$ is bounded uniformly in $\mu,t$. However, even in this space,  gaining a power of $\mu$ in estimating $L_t^\mu-G_t$ must be traded for time regularity per Proposition \ref{lem:SKv}(ii).

Writing $\A^L$ for the integral functional with Duhamel operator $L$, we estimate the strong approximation error in $L^m(\Omega;L^2(D))$ by the following three terms (see \eqref{bigsplit} below):
\begin{align*}
 &I_1=\A^{L^\mu-G}_{S,T}(V^\mu,\psi^\mu),\\
 &I_2=\A^G_{S,T}(V^{heat},\psi^\mu)-\A^G_{S,T}(V^{heat},\psi),\\
 &I_3=\A^G_{S,T}(V^\mu,\psi^\mu)-\A^G_{S,T}(V^{heat},\psi^\mu),
\end{align*}
 where $\psi^\mu:=u^\mu-V^\mu$ and $\psi:=u-V^{heat}$. In this decomposition, $I_1, I_3$ contribute to the rate of convergence, whereas $I_2$ allows us to buckle.

In order to estimate $I_1$ we must deal with the aforementioned loss in time regularity. Indeed, by Proposition \ref{lem:SKv}(ii) and any $a\in(0,1]$ we have
$$
 \|L^\mu_{T_0-r}-G_{T_0-r}\|_{\L(L^2(D))}
 \leq C\mu^{a/2}(T_0-r)^{-a/2}.
$$
 Letting $T<T_0,$ we handle the singular right-hand side by employing the taming singularities technique per Proposition \ref{p:bfg}. This technique (see \cite[Lemma 3.4]{taming}, \cite[Lemma 2.3]{bellingeri2022singular}) yields an estimate of the form
$$
 \|\A^{L^\mu-G}_{S,T}(V^\mu,\psi^\mu)\|_{L^m(\Omega;L^2(D))}
 \leq C\mu^{a/2}(T-S)^{\rho-a/2},
$$
 see Lemma \ref{lem:I1}. Then by taking $a=1-\beta/2$ we still have $\rho-a/2\geq 1/2$ and we are ready for buckling.

As for the term $I_2,$ both perturbations are now evaluated along the same stochastic convolution $V^{heat}$. We can now apply Lemma \ref{l:l13} which results in a product, in \eqref{eq:I1}, that involves the difference $\psi^\mu-\psi$ and a conditional increment of $\psi$ alone. Thus, as anticipated in Section \ref{sec:challenges}, we can use $L^2(D)\cdot L^\infty(D)\subset L^2(D)$ in place of $H^1(D)\cdot H^1(D)\subset L^2(D)$. More precisely, condition \eqref{regrho} requires the mixed moment a priori bound
$$
 \big\|\E^s\|\psi_t-\E^s\psi_t\|_{L^\infty(D)}\big\|_{L^\infty(\Omega)}
 \leq C(t-s)^{1+(1-\beta/2)\gamma/2-\eps},\;
$$ 
for $\eps\in(0, 1)$ sufficiently small,
which must be established for the solution $u$ of the SRDE. This is done in Lemma \ref{heatapriori}. Since $L^\infty(D)$ is not of martingale type $2$, for $\gamma<0$ we apply (\ref{lmainresult}) with $m=1$, $n=p=\infty$ in $W^{\eps,q}(D)$ with $q$ sufficiently large and use (\ref{eq:SobLinftybnd}). The gain in spatial regularity due to $G_{T_0-r}$ again comes at the expense of a singularity at $r=T_0$. Another application of Proposition~\ref{p:bfg} accounts for the loss of $\eps$ in the above estimate, see Proposition \ref{prop:SHEapriori} and Remark \ref{rem:SHEsobolev}. By Corollary \ref{cor:I2} with $\tau=1/2$, we can thus bound $I_2$ by
$$
 C(T-S)^{1+(1-\beta/2)(\gamma-1)/2}
 \big(\|\psi^\mu-\psi\|_{\C_t^0 L_\omega^m L_x^2([S,T])}
 +(T-S)^{1/2}[\psi^\mu-\psi]_{\C_t^{1/2}L_\omega^m L_x^2([S,T])}\big).
$$
Since $1+(1-\beta/2)(\gamma-1)/2>1/2$, both terms still come with a positive power of $T-S$ after division by $(T-S)^{1/2}$, uniformly in $\mu$.

Finally, term $I_3$ involves two sources of noise and thus requires an integral bound of the third type in \eqref{eq:boundcategories}. To this end, we use Lemma \ref{lem:Z1Z2} with $Z_1=V^\mu$, $Z_2=V^{heat}$ and the same perturbation $\psi^\mu$ which is tailored to this setting. In order to apply this integral bound, we need estimates on the difference of the conditional variances of $Z_1$ and $Z_2$ that vanish as $\mu\to 0;$ see (\ref{eq:regsigma1}), (\ref{eq:regsigma2}) and Lemmas~\ref{lem:VmuVspatial}, \ref{lem:VmuVtemporal}.

It is precisely here that the choice of $Z_1,Z_2$ matters. In contrast to the well-posedness proofs of Theorems \ref{thm:SWP}, \ref{thm:WeakExistence}, our proof of Theorem \ref{t:ks} requires us to include the initial data $\Pi_1S_t^\mu(u_0,v_0), G_tu_0,$ which are taken in $H^c(D)$ for $c>0,$ to the drift terms  $\psi_t^\mu, \psi_t$ respectively. In doing so, we avoid additional $L^\infty(D)$ regularity assumptions on the initial data which would otherwise be imposed by condition \eqref{eq:regsigma2} of Lemma \ref{lem:Z1Z2}. Moreover, since $u_0, v_0$ are deterministic, they disappear from the conditional increments of both perturbations.

\section{Main technical tools}\label{s:3}

This is a technical section, where we collect a number of tools that are employed for the proofs of our main results: stochastic sewing lemmas, taming singularity technique, and some conditional expectation and Gaussian estimates.

Let $E$ be a separable Banach space. We recall (see \cite[Definition 2.1]{le2023stochastic}) that $E$ is said to be \textit{of martingale type $2$}, if there exists $m\in(1,\infty)$ and a constant $C>0$ such that for any $N\in\N$ and any $E$-valued martingale $(Z_n)_{0\le n \le N}$ we have
\begin{equation}\label{type2bs}
\|Z_N\|_{L^m(\Omega;E)}\le C \|Z_0\|_{L^m(\Omega;E)}+C\Bigl\|\bigl(\sum_{n=0}^{N-1} \|Z_{n+1}-Z_n\|_E^2\bigr)^{1/2}
\Bigr\|_{L^m(\Omega)}.
\end{equation}

\begin{remark}\label{rem:MartType2}
   It is known that any Hilbert space has martingale type 2 (a consequence of the Pythagorean identity) and the Sobolev space $W^{\eps, q}(D)$ is of type $q\wedge 2$, for any $\eps\in\R, q\in(1,\infty);$ see \cite[Proposition 2.4]{le2023stochastic}. 
\end{remark}

The precise mixed-moment formulation of the stochastic sewing lemma that we employ in this paper is presented below.

\begin{proposition}[Stochastic sewing in Banach spaces, \cite{le2023stochastic}]\label{T:SSLst}
Let  $E$ be a separable Banach space of martingale type-2, $2\leq m\leq n\leq \infty, m<\infty$, $0\le S\le T$. 
Suppose that there exist measurable functions ${\A\colon \Omega\times[S,T]\to E}$, $A\colon\Omega\times \Delta_{[S,T]}\to E$ and a complete filtration $(\F_t)_{t\in[S,T]}$ such that the following hold:
\begin{enumerate}[(i)]
\item 
one has
\begin{equation}\label{con:s3}
\lim_{n\to\infty}\Bigl\|\A_T-\A_S- \sum_{i=0}^{n-1} A_{S+i\frac{T-S}n,S+(i+1)\frac{T-S}n}\Bigr\|_E=0\,\, \text{in probability;}
\end{equation}
    \item for any $(s,t)\in \Delta_{[S,T]}$, the random variable $A_{s,t}$ is $\F_t$--measurable;
	\item there exists $\Gamma_1, \Gamma_2\ge0$, $\gamma_1>\frac12$, $\gamma_2>1$ such that for every $(s,u,t)\in\Delta^3_{[S,T]}$ we have 
	\begin{align}	
		&\|\|  A_{s,t}\|_{E} \|_{L^m_\omega|\F_s}\|_{L^n(\Omega)}\le \Gamma_1(t-s)^{\gamma_1},\label{con:s1}	\\
		&\|\E^s\delta A_{s,u,t}\|_{L^n(\Omega;E)}\le \Gamma_2(t-s)^{\gamma_2}.\label{con:s2}
	\end{align}
\end{enumerate}	
Then there exists a constant $C=C(\gamma_1,\gamma_2,d,m)>0$ such that 
\begin{equation}
\|\|\|\A_{T}-\A_{S}\|_{E}\|_{L^m_\omega|\F_S}\|_{L^n(\Omega)} \le C \Gamma_1 (T-S)^{\gamma_1}+C \Gamma_2 (T-S)^{\gamma_2}.
\label{est:ssl1}
\end{equation}
\end{proposition}

Our uniqueness proof relies on a shifted version of the SSL that we state and prove below. 
For $0\le S\le T$ we introduce a modified simplex 
\begin{equation}\label{eq:SimplexShift}
\ms{[S,T]}:=\{(s, t)\in[S,T]^2:  s< t,\,\, s - (t - s) \ge S\}.
\end{equation}

\begin{lemma}[Shifted stochastic sewing in Hilbert spaces]
\label{lem:shiftedmodifiedSSL}

Let $m\in[2,\infty)$, $0\le S\le T$ and $H$ be a separable Hilbert space. 
Suppose that there exist measurable functions ${\A\colon \Omega\times[S,T]\to H}$, $A\colon\Omega\times \ms{[S,T]}\to H$ and a complete filtration $(\F_t)_{t\in[S,T]}$ such that the following hold:
\begin{enumerate}[(i)]
\item 
one has
\begin{equation}\label{s-limpart}
\lim_{n\to\infty}\Bigl\|\A_T-\A_S- \sum_{i=1}^{n-1} A_{S+i\frac{T-S}n,S+(i+1)\frac{T-S}n}\Bigr\|_H=0 \,\,\text{in probability;}
\end{equation}

	\item for any $(s,t)\in \ms{[S,T]}$, the random variable $A_{s,t}$ is $\F_t$--measurable;
	\item there exist  $\Gamma_1, \Gamma_2\ge0$, $\gamma_1>\frac12$, $\gamma_2>1$ such that for every $(s,t)\in\ms{[S,T]}$ and $u=(s+t)/2$ we have 
	\begin{align}	
		&\|A_{s, t}\|_{L^m(\Omega;H)}\le \Gamma_1(t-s)^{\gamma_1},\label{s-con:s1}	\\
		&\|\E^{s-(t-s)} \delta A_{s,u,t}\|_{L^m(\Omega;H)}\le \Gamma_2(t-s)^{\gamma_2}.\label{s-con:s2}
	\end{align}
\end{enumerate}	
Then there exists a constant $C=C(\gamma_1,\gamma_2,d,m)>0$ such that 
\begin{equation}
\|\A_{T}-\A_{S}\|_{L^m(\Omega;H)} \le C \Gamma_1 (T-S)^{\gamma_1}+
		C \Gamma_2 (T-S)^{\gamma_2}.
		\label{s-est:ssl1}
	\end{equation}
\end{lemma}

The previous lemma combines L\^e's SSL in Banach spaces \cite{le2023stochastic} and Gerencs\'er's shifted SSL \cite{gerencser2023regularisation}. It is well-suited to our setting since, as pointed out in Section \ref{s:proofstr}, equations \eqref{wave}, \eqref{damped} correspond to the regime of ``regular noise'' and are solved on Hilbert spaces. The benefits of the shifted SSL can be seen in \cref{l:l13}; see also \cref{rem:shiftedSSL}. The proof of \cref{lem:shiftedmodifiedSSL} is postponed to \cref{app:SSSL}.

\begin{proposition}
[Taming singularities lemma, 
{\cite[Lemma~3.4]{taming}}, {\cite[Lemma~2.3]{bellingeri2022singular}}]\label{p:bfg}
Let $(E,d)$ be a complete metric space, $T>0$. Suppose there exist constants $\tau,\eta \ge 0$ with $\tau>\eta$, and $\Gamma>0$, such that a function $Y\colon(0,T]\to E$ satisfies
	\begin{equation*}%\label{con.Ysing}
	d(Y_s,Y_t) \le \Gamma s^{-\eta}(t-s)^{\tau}\quad\text{for any $(s,t)\in\Delta_{[0,T]}$.}
\end{equation*}
Then $Y$ can be continuously extended at $0$ and there exists a constant $C=C(\eta,\tau,T)>0$ such that
\begin{equation*}
	d(Y_s,Y_t)\le C \Gamma(t-s)^{\tau- \eta}\quad\text{for any $(s,t)\in\Delta_{[0,T]}$.}
\end{equation*}	    
\end{proposition}

We will frequently use the following simple  bound
\begin{equation}\label{ubound}
|f(a_1)-f(a_2)-f(a_3)+f(a_4)|\leq \|f\|_{\C^2}|a_2-a_1||a_3-a_1|+\|f\|_{\C^1}|a_4-a_3-a_2+a_1|,
\end{equation}
valid for any $f\in\C^2(\R^d;\R)$ and $a_1,a_2, a_3,a_4\in\R^d$.

We collect a number of useful inequalities related to various moment and conditional moment bounds in the next proposition. 
\begin{proposition}\label{p:allcond}
Let $X$ be a random variable taking values  in a separable subspace of a Banach space $E$ such that $\E\|X\|_E<\infty$. Let  $\mathcal{G}\subset\F$ be a $\sigma$-algebra, $m\in[1,\infty)$. Then the following hold:
\begin{enumerate}[(i)]
\item if $(\F_t)_{t\in[0,1]}$ is a complete filtration, $(s,t)\in\Delta_{[0,1]}$, then
\begin{equation}\label{usefulf}
\E^s\|\E^s X-\E^t X\|_E\le \E^s\|\E^s X- X\|_E;
\end{equation}
\item we have 
\begin{equation}
\|\|\|X\|_{E}\|_{L^m_\omega|\mathcal{G}}\|_{L^m(\Omega)}=\|X\|_{L^m(\Omega;E)};\label{condexp3}
\end{equation}
\item for any $\mathcal{G}$-measurable random variable $Y$ with $\E\|Y\|_E<\infty$ taking values  in a separable subspace of a Banach space $E$ we have
\begin{align}\label{condexp1}
&\| X-\E[X|\mathcal{G}]\|_{L^m(\Omega;E)}\leq 2\| X-Y\|_{L^m(\Omega;E)};\\
&\E\big[\|X-  \E[X|\mathcal{G}]\|_E\;  \big|  \mathcal{G}  \big]\leq 2\E\big[\|X-Y\|_E\;| \mathcal{G}];\label{condexp2}
\end{align}
\item Let $X^n$ be a sequence of random variables $\Omega\to E$ 
taking values in a separable subspace of $E$. Suppose that $\P(\|X^n-X\|_E>\eps)\to0$ for any $\eps>0$ and $\sup_{n}\|X^n\|_{L^{1+\delta}(\Omega;E)}<\infty$ for some $\delta>0$.  Let $H\subset E$ be 
a Hilbert space continuously embedded into $E$.   Then we have
\begin{equation*}\label{condfatou}
\| X-\E[X|\mathcal{G}]\|_{L^m(\Omega;H)}\leq \limsup_{n\to\infty}\| X^n-\E[X^n|\mathcal{G}]\|_{L^m(\Omega;H)}.
\end{equation*}
\end{enumerate}
\end{proposition}
\begin{proof}
(i) follows from the inequality 
\begin{equation*}
\E^s\|\E^s X-\E^t X\|_E=\E^s\|\E^t(\E^s X- X)\|_E\le \E^s\|\E^s X- X\|_E.
\end{equation*}
(ii) follows from the tower property of conditional expectation and the definition of $L^m_\omega|\mathcal{G}$ norm. To get (iii) we note that 
\begin{align*}
\| X-\E[X|\mathcal{G}]\|_{L^m(\Omega;E)}&\leq \| X-Y\|_{L^m(\Omega;E)}+\|\E[X|\mathcal{G}]-Y\|_{L^m(\Omega;E)}\\
&=\| X-Y\|_{L^m(\Omega;E)}+\|\E[X-Y|\mathcal{G}]\|_{L^m(\Omega;E)}\\
&\le 2\| X-Y\|_{L^m(\Omega;E)},
\end{align*}
which is \eqref{condexp1}. Inequality \eqref{condexp2} follows by the same argument.

Finally, to show (iv) we note that
since $\sup_{n}\|X^n\|_{L^{1+\eps}(\Omega;E)}<\infty$, by Vitali's convergence theorem (see e.g. \cite[Theorem 4.5.4]{Bogachev2007}) we have 
$\E[X^n|\mathcal{G}]$ converges to
$\E[X|\mathcal{G}]$ in probability.
Therefore, by lower semicontinuity of the functional $E\ni x\mapsto \|x\|_H\in[0,\infty]$ and Fatou's lemma, by passing to a subsequence which converges almost surely, we have
\begin{align*}
\E\|X-\E[X|\mathcal{G}]\|_H^m&\le 
\E \liminf_{k\to\infty}\|X^{n_k}-\E[X^{n_k}|\mathcal{G}]\|_H^m\le 
\liminf_{n\to\infty}\E \|X^{n_k}-\E[X^{n_k}|\mathcal{G}]\|_H^m\\
&\le 
\limsup_{n\to\infty}\E \|X^{n}-\E[X^{n}|\mathcal{G}]\|_H^m.\qedhere
\end{align*} 
\end{proof}

Finally, let us recall the following standard heat kernel bounds.
\begin{proposition}\label{p:heat}[see, e.g., {\cite[Proposition~3.7]{BDG21}}] Let $\gamma_1,\gamma_2\in(-\infty;2]$,  $\nu\in[0,1]$. Then there exists a constant $C=C(\gamma_1,\gamma_2,\nu,d)>0$ such that for any $f\in\S'(\R^d)$ and any $(s,t)\in\Delta_{(0,1]}$ the following hold:
\begin{align}
\label{heatbasic}
&\|P_t f\|_{\C^{\gamma_1}}\le C \|f\|_{\C^{\gamma_2}}t^{\frac{(\gamma_2-\gamma_1)\wedge0}{2}};\\
\label{eq:heat-timeHolderbnd}
&\|P_t f -P_s f\|_{\C^{\gamma_1}}\le C\|f\|_{\C^{\gamma_2}}(t-s)^{\nu}s^{(\frac{\gamma_2-\gamma_1}2-\nu)\wedge0}.
\end{align}
\end{proposition}

It follows directly from \cref{p:heat} that 
for any $\gamma\in(-\infty, 1]$, $\nu\in[0\vee\gamma/2,1]$, $\nu'\in[\gamma\vee 0,1]$ 
there exists a constant $C=C(\gamma, \nu, \nu',d)>0$ such that for any $f\in\C^\gamma(\R^d)$,
 $x,y\in\R^d$, $a_1,a_2>0$,  we have
\begin{align}\label{eq:heat2pointbound}
|P_{a_1}f(x)-P_{a_2}& f(y)|\le |P_{a_2} f(x)-P_{a_2} f(y)|+
|P_{a_1} f(x)-P_{a_2} f(x)|\nn\\
&\le C\|f\|_{\C^\gamma}(a_2\wedge1)^{\frac{\gamma-\nu'}2}|x-y|^{\nu'} +
C\|f\|_{\C^\gamma}(a_1\wedge a_2\wedge1) ^{\frac\gamma2-\nu}|t-s|^\nu.
\end{align}
 
 \section{Well-posedness of stochastic wave and damped wave equations}\label{sec:WP}

To study stochastic wave and damped wave equations and prove the main result we consider the following general model. Later by choosing the driving noise $Z$ and the semigroup $S$ appropriately, we get the well-posedness results for SPDEs \eqref{wave} and \eqref{damped}.

Thus, we fix a probability space $(\Omega,\F,(\F_t)_{t\in[0,1]},\P)$ and  consider the following equation 
\begin{equation}\label{eq:wavemild}
u(t,x)=\int_0^t\Pi_1 S_{t-r} 
 \begin{pmatrix}
0 \\
b(u(r,\cdot))
\end{pmatrix}(x)\,dr +Z(t,x),\quad x\in D, t\in[0,1],
\end{equation}
where $D\subset\R^d$, for $d\in\N$, is a  open bounded connected set with Lipschitz boundary,
$(S_t)_{t\in[0,1]}$ is a semigroup on $\H_1(D)$ (recall its definition in  \eqref{eq:StateSpace}),
$Z\colon\Omega\times[0,1]\to L^2(D)$ is a continuous random process, $b\colon\R\to\R$ is a bounded measurable function.
We say that a function ${u\colon\Omega\times[0,1]\to L^2(D)}$
is a solution to equation \eqref{eq:wavemild} if $u$ is continuous
in time, adapted to $(\F_t)_{t\in[0,1]}$, and, $\P$-a.s.,
identity \eqref{eq:wavemild} holds for all $t\in[0,1]$
and a.e. $x\in D$.

In this section, we work under the following standing assumption.

\begin{assumption}\label{a:main} Suppose that the domain $D\subset \R^d$, the semigroup $(S_t)_{t\in[0,1]}$, the filtration $(\F_t)_{t\in[0,1]}$ and the stochastic process $Z\colon\Omega\times[0,1]\to L^2(D)$
satisfy the following conditions:
\begin{enumerate}[(i)]
\item  
the semigroup 
$(S_t)_{t\in[0,1]}$ is strongly continuous  on $\H_1(D)$. In particular, 
there exists a constant $C>0$ 
such that for any $t\in[0,1]$
\begin{equation}\label{semip}
\| S_{t}\|_{\L(\H_1(D),\H_1(D))}\le C.
\end{equation}
Furthermore, there exists $\delta\in(0,1)$, $C>0$ such that for any $(s,t)\in\Delta_{[0,1]}$, $f\in\H_1(D)$ we have
\begin{equation}\label{semipco}
\| (S_t-S_s)f\|_{\H_{\delta}(D)}\le C(t-s)^{\delta}\|f\|_{\H_1(D)}.
\end{equation}
\item for any $t\in[0,1]$ the random variable $Z(t)$ is $\F_t$-measurable and $\E\|Z_t\|_{L^2(D)}<\infty$;
\item for any $(s,t)\in\Delta_{[0,1]}$, the random variable $Z_t-\E^s Z_t $ is independent of $\F_s$ and for a.e. $x\in D$ the random variable $Z(t,x)-\E^s Z(t,x)$ is Gaussian 
with mean zero;
\item (local non-determinism) there exist constants $C'>0$, $\kappa>0$ such that for any $(s,t)\in\Delta_{[0,1]}$, a.e. $x\in D$ we have 
\begin{equation}\label{varv}
\sigma^2(s,t,x):=\var(Z(t,x)-\E^s Z(t,x))\ge C' (t-s)^{\kappa};
\end{equation}
\item there exists $\ell\in(0,1]$, $C>0$  such that if $(s,t)\in\Delta_{[0,1]}$ and $t-s\le \ell$, then for a.e. $x\in D$
\begin{equation}\label{large}
\var(Z(t,x)-\E^s Z(t,x))\le C (t-s)^{\kappa}.
\end{equation}
\end{enumerate}
\end{assumption}

\begin{remark}\label{rem:initialdata}
Note that $Z_0$ is allowed to be nonzero, and furthermore the initial
$\sigma$-algebra $\F_0$ is allowed to be nontrivial. Thus, the initial data enter  through $Z$, and therefore there is no
separate initial data term in \eqref{eq:wavemild}. When we apply the results of this section to the stochastic wave equation \eqref{wavemild}, we set
$Z_t=\Pi_1 S^{wave}_t(u_0,v_0)+V^{wave}_t$,
where $(u_0,v_0)$ is the initial condition (and we proceed similarly for the
damped wave equation \eqref{dmild}).
\end{remark}

The main goal of the section is to establish the following well-posedness result, which would then imply \cref{thm:SWP}. 
\begin{lemma}\label{l:genuniq}
Suppose that \cref{a:main} holds with $\kappa>1$. Assume that $d\le4$, and let $\gamma\in(0,1)$ satisfy
\begin{equation}\label{condsu}
\gamma>\frac{\kappa-1}{\kappa}
\end{equation}
and let $b\in\C^{\gamma}(\R,\R)$. Then equation \eqref{eq:wavemild} has a unique solution.
\end{lemma}
We prove \cref{l:genuniq} in \cref{s:gswp} and derive from it \cref{thm:SWP} in  \cref{s:prpr}.

Our weak existence result, \cref{thm:WeakExistence} relies on the following tightness bound. Its proof is given in \cref{s:gt}.

\begin{lemma}\label{l:genexist}
Let $H\subset L^2(D)$ be a continuously embedded Hilbert space.
Suppose that the noise $Z$ satisfies \cref{a:main}(ii)-(iv). 
Let $d\in\N$, $M>0$, $m\ge2$, $\Gamma>0$, $\gamma\in(-\infty, 1]$, and $f\colon\R\to\R$  be a bounded continuous function, $b\in\C^\gamma$.
Let $(L_r)_{r\in[0,1]}$ 
be a linear operator $L^2(D)\to H$ with
\begin{equation}\label{newcondL}
\sup_{r\in[0,1]} \|L_r\|_{\mathcal{L}(L^2(D),H)}\le \Gamma.
\end{equation}

Suppose that 
\begin{equation}\label{gammacondd}
\gamma>(\frac12-\frac1\kappa)\wedge0;\quad \|b\|_{\C^\gamma}\le M.
\end{equation}
Let $u=\phi+Z$, where for each $t\in[0,1]$
\begin{equation}\label{phiconditionz}
\bigg\|\int_0^t L_{t-r}[ 
P_{\frac1n}b(u(r,\cdot))]\,dr-\phi(t)    \bigg\|_{L^2(D)}
\to0\quad \text{in probability as $n\to\infty$.}
\end{equation}
Assume that $[\phi]_{\C^{1+\frac{\kappa(\gamma\wedge0)}2}_t L^m_\omega L^2_x([0,1])}<\infty$. Then the following hold:

\begin{enumerate}[(i)]
\item there exists a constant $C=C(\Gamma,\gamma,\kappa, d, m, D,M)>0$,
such that for any  $(s,t)\in\Delta_{[0,1]}$ one has
\begin{equation}\label{eq:globalap1}
\Bigl \|\int_s^t  L_{t-r} 
[
f(u(r,\cdot))]\,dr\Bigr\|_{L^m(\Omega;H)}\le C \|f\|_{\C^\gamma} (t-s)^{1+\frac{\kappa(\gamma\wedge0)}2} ;
\end{equation}

\item there exists a constant $C=C(\Gamma,\gamma,\kappa, d, m, D,M)>0$,
\begin{equation}\label{eq:globalap}
[\phi]_{\C^{1+\frac{\kappa(\gamma\wedge0)}2}_t L^m_\omega H_x([0,1])}\le C\|b\|_{\C^\gamma};
\end{equation}
\end{enumerate}
\end{lemma}

\begin{lemma}\label{secholder}
Suppose that the semigroup $S$ and the noise $Z$ satisfy \cref{a:main}(i)-(iv). Let $u=\phi+Z$, where $\phi$ satisfies \eqref{phiconditionz} with $L=\Pi_1 S(0,\cdot)$. Then
 for any $\eps>0$ there exists a constant $C=C(\gamma, \eps,\kappa, d, m, D,M)>0$,
such that
\begin{equation}\label{eq:uapriori}
\Bigl\|\sup_{t\in[0,1]} \Bigl\|\int_0^t  \Pi_1 S_{t-r} 
\begin{pmatrix}
0 \\
f(u(r,\cdot))
\end{pmatrix}\,dr\Bigr\|_{H^1(D)}\Bigr\|_{L^m(\Omega)}
\le C\|f\|_{\C^{\gamma}}.
\end{equation}
Moreover,  letting $\delta$ be as in \cref{a:main}(i), we have
\begin{equation}\label{eq:uaprioripart}
\Bigl\|\sup_{s,t\in[0,1]}\frac{\|\phi_t-\phi_s\|_{H^\delta(D)}}{|t-s|^{\delta\wedge(1+\frac{\kappa(\gamma\wedge0)}2)-\eps}}
\Bigr\|_{L^m(\Omega)}\le C\|b\|_{\C^{\gamma}}.
\end{equation}
\end{lemma}

We will use both \cref{l:genexist} and \cref{secholder}. However, comparing the corresponding parts of these lemmas, we see once again the advantages of working with conditional seminorms $[\cdot]_{\C^\tau}$ rather than H\"older seminorms as in \cref{secholder}. Indeed, while in the conditional seminorm $u-Z$ has time regularity $1+\frac{\kappa(\gamma\wedge0)}2$, in the H\"older norm it has regularity $\delta\wedge(1+\frac{\kappa(\gamma\wedge0)}2)$, which depends on parameter $\delta$ from \eqref{semipco} and can be only worse. This is due to the fact that bounding the H\"older seminorm requires comparing the actions of the semigroup $S$ at two different times, and thus the final time regularity cannot be better  than $\delta$ from \eqref{semipco}. Such comparison is not needed when bounding the conditional seminorm.

\cref{secholder} allows us to show tightness of solutions to a sequence of equations approximating \eqref{eq:wavemild}. This is crucial for weak existence of solutions to \eqref{eq:wavemild} when $b$ is a distribution. The proof of this result is also put in 
\cref{s:gt}.
\begin{corollary}[Tightness]\label{cor:tightness}
Suppose that \cref{a:main}(i)-(iv) holds. Let $\gamma\in(-\infty, 1]$. Suppose that
\begin{equation*}
\gamma>(\frac{1}{2}-\frac{1}{\kappa})\wedge0.    
\end{equation*}
Let $b$ be a tempered distribution in $\C^\gamma$ and let $(b^n)_{n\in\N}$ be a sequence of smooth functions converging to $b$ in $\C^{\gamma-}$, recall \cref{dfn:CgammaConvergence}. 
For each $n\in\N,$ let $u^n$ be the unique mild solution of \eqref{eq:wavemild} with $b^n$ in place of $b$. 

Then the sequence $(u^n)_{n\in\N}$ is tight in the space $\C([0,1]; L^2(D)).$ \end{corollary}

To establish these results, we first obtain three general bounds
(\cref{l:l13,l:ubound,lem:Z1Z2}) quantifying the regularization-by-noise
effect of $Z$: the irregularity of $Z$ leads to regularity of integral
functionals along its perturbed trajectories. More precisely, these
bounds control integrals along $Z$ plus a perturbation,
differences between such integrals for two perturbations of the same
$Z$, and differences between such integrals for two different driving
processes. We establish these bounds in \cref{s:gib}. Then, in
\cref{s:gswp}, we establish well-posedness of \eqref{eq:wavemild},
and in \cref{s:gt}, we prove the tightness bound from \cref{l:genexist}. Finally, in \cref{s:prpr}, by choosing $Z$ and
$(S_t)$ appropriately, we prove \cref{thm:SWP,thm:WeakExistence}.

\subsection{Bounds on integrals along the trajectories of $Z$}\label{s:gib}

The following formula is a straightforward corollary of \cref{a:main} and will be used throughout the paper.

\begin{proposition}\label{p:formula}
Suppose that \cref{a:main}(ii)-(iii) holds. Let $f\colon\R\to\R$ be a bounded measurable function, $(s,t)\in\Delta_{[0,1]}$. Then for any $\F_s$-measurable random variable $\xi$ and a.e. $x\in D$ we have
\begin{equation}\label{goodformulaz}
\E^s f(Z(t,x)+\xi)=P_{\sigma^2(s,t,x)}f(\E^s Z(t,x)+\xi).
\end{equation}
\end{proposition}
\begin{proof}
Since $Z(t,x)-\E^s Z(t,x)$ is independent of $\F_s$ and Gaussian we have
\begin{align*}
\E^s f(Z(t,x)+\xi)&=\E^s f(Z(t,x)-\E^s Z(t,x)+\E^s Z(t,x)+\xi)\\
&=\E f(Z(t,x)-\E^s Z(t,x)+z)\Big|_{z=\E^s Z(t,x)+\xi}\\
&=P_{\sigma^2(s,t,x)}f(\E^s Z(t,x)+\xi).\qedhere
\end{align*}
\end{proof}

We begin with a technical approximation lemma which will be used later for verification of condition (i) of the stochastic sewing lemmas. The case $j=0$ will correspond to condition (i) of the non-shifted SSL (\cref{T:SSLst}), and the case $j=1$ will correspond to condition (i) of the shifted SSL (\cref{lem:shiftedmodifiedSSL}).

\begin{lemma}\label{lem:SSL(i)} Suppose that \cref{a:main}(ii)-(iii) holds.
Let $(S,T)\in\Delta_{[0,1]}$,
$d\in\N$, $\rho>0$, $p\in[1,\infty]$. Let $b\in \C^\infty(\R)$ and let $\phi\colon\Omega\times [0,1]\to L^2(D)$ be a measurable  function adapted to the filtration $(\F_t)$ satisfying 
\begin{equation}\label{phcondap}
[\phi]_{\C^\rho_tL^1_\omega L^p_x([S,T])}<\infty.
\end{equation}
 Let $E$ be a separable Banach space of martingale type 2 and $L_r:L^2(D)\to E$, where $r\in[0,1]$, be bounded linear operators  with
\begin{equation}\label{lassuu}
\sup_{r\in[0,1]}\|L_r\|_{\mathcal{L}(L^p(D),E)}<\infty.
\end{equation}
Define for each $N\in\N,$ the equidistant partition $\{ t^N_i:= S+i(T-S)/N\}_{i=0}^{N}$ of $[S,T]$.
Then for any $j\in\{0,1\}$ we have
\begin{equation*}
\lim_{N\to\infty}\Bigl\|\int_{S}^{T} L_r
b(Z(r,\cdot)+\phi(r,\cdot))\,dr-\sum_{i=j}^{N-1} \E^{t^N_{i-j}}\int_{t^N_i}^{t^N_{i+1}} L_r
b(Z(r,\cdot)+\E^{t^N_{i-j}}\phi(r,\cdot))\,dr \Bigr\|_E=0,
\end{equation*}
where the limit is in probability and all the integrands are assumed to be progressively measurable.
\end{lemma}
\begin{proof}   
For clarity, we denote $\Gamma:=\max\bigl([\phi]_{\C^\rho_tL^1_\omega L^p_x([S,T])},\sup_{r\in[0,1]}\|L_r\|_{\mathcal{L}(L^p(D),E)}\bigr)$.

Fix $N\in\N$, $j\in\{0,1\}$. For simplicity, we shall drop the superscript $N$ from the notation and write $t_i\equiv t_i^N.$ Denote for $t\in[S,T]$, $i=j,\hdots, N-1$
\begin{equation*}
\A_{t}:=\int_{S}^{t} L_r
b(Z(r,\cdot)+\phi(r,\cdot))\,dr;\quad A_{t_i,t_{i+1}}:=\E^{t_{i-j}}\int_{t_i}^{t_{i+1}} L_r
b(Z(r,\cdot)+\E^{t_{i-j}}\phi(r,\cdot))\,dr.
\end{equation*}
We derive
\begin{align}\label{step1bigappr}
&\Bigl\|\int_{S}^{T} L_r
b(Z(r,\cdot)+\phi(r,\cdot))\,dr-\sum_{i=j}^{N-1} \E^{t^N_{i-j}}\int_{t^N_i}^{t^N_{i+1}} L_r
b(Z(r,\cdot)+\E^{t^N_{i-j}}\phi(r,\cdot))\,dr \Bigr\|_E\nn\\
&\quad =\bigl\|\A_T- \sum_{i=j}^{N-1} A_{t_i,t_{i+1}} \bigr\|_E\nn\\
&\quad \le \bigl\|\sum_{i=j}^{N-1} (A_{t_i,t_{i+1}}-  \E^{t_{i-j}}(\A_{t_{i+1}}-\A_{t_i}))\bigr\|_{E}+\bigl\|\sum_{i=j}^{N-1}(\E^{t_{i-j}}(\A_{t_{i+1}}-\A_{t_i}) -  (\A_{t_{i+1}}-\A_{t_i}))\bigr\|_{E}\nn\\
&\qquad+\|\A_{t_{1}}-\A_{t_0}\|_{E}\nn\\
&\quad:=I_{N,1}+I_{N,2}+I_{N,3}.
\end{align}
First, let us bound $\E I_{N,1}$. Note that for any  $i=j,\dots, N-1$ we have 
\begin{equation*}
\E^{t_{i-j}}(\A_{t_{i+1}}-\A_{t_i})-A_{t_i,t_{i+1}}=\E^{t_{i-j}}\int_{t_i}^{t_{i+1}} L_r\big[
b(Z(r,\cdot)+\phi(r,\cdot))-
b(Z(r,\cdot)+\E^{t_{i-j}}\phi(r,\cdot))\big]\,dr. 
\end{equation*}
Hence, using Minkowski's inequality, \eqref{phcondap} and  \eqref{lassuu}  we deduce
\begin{align}\label{eq:ssslA1b1}
\E I_{N,1}&\le  \sum_{i=j}^{N-1} \E \|A_{t_i,t_{i+1}}-  \E^{t_{i-j}}(\A_{t_{i+1}}-\A_{t_i})\|_{E} \nn\\
&\le \Gamma\|b\|_{\C^1}\sum_{i=j}^{N-1}\int_{t_i}^{t_{i+1}} \E \E^{t_{i-j}}\big\|\phi(r,\cdot)-  \E^{t_{i-j}}\phi(r,\cdot)    \bigr\|_{L^p(D)}\,dr\nn\\&
\leq \Gamma^2\|b\|_{\C^1}\sum_{i=j}^{N-1}(t_{i+1}-t_{i-j})^{1+\rho}
\le C \Gamma^2\|b\|_{\C^1}N^{-\rho},
\end{align}
for $C=C(\rho)>0$.

Next, let us bound $\E I_{N,2}$. We see  that
for any $(s,t)\in\Delta_{[S,T]}$  we have by \eqref{lassuu}
\begin{equation}\label{step2apprhelp}
\|\A_{t}-\A_{s}\|_E\le C\Gamma(t-s)\|b\|_{\C^0},   
\end{equation}
for $C=C(D)$. Note also  that 
if $j=0$, then the sequence 
\begin{equation*}
X_{i}:=\A_{t_{i+1}}-\A_{t_{i}}-\E^{t_{i-j}}(\A_{t_{i+1}}-\A_{t_{i}}),\qquad i=j,\dots, N-1,
\end{equation*}
is a sequence of martingale differences. Similarly, if $j=1,$ $\{X_{i}\}_{\substack{i=j,\dots, N-1;}{i:\mathrm{odd}}}$ and $\{X_{i}\}_{\substack{i=j,\dots, N-1;}{i:\mathrm{even}}}$ are also sequences of martingale differences. Thus, the definition of a martingale type 2 Banach space (recall \eqref{type2bs}) and \eqref{step2apprhelp} yield
\begin{align*}%\label{eq:ssslA1b2}
\E I_{N,2}&\le C
\Bigl\|\sum_{i=j}^{N-1}\|  \A_{t_{i+1}}-\A_{t_i}-\E^{t_{i-j}}(\A_{t_{i+1}}-\A_{t_i})\|_E^2 \Bigr\|_{L^m(\Omega)}^{\frac12}\\&\le  C\Gamma\|b\|_{\C^0} \bigg(\sum_{i=j}^{N-1} (t_{i+1}-t_i)^2\bigg)^{1/2}\leq  C\Gamma\|b\|_{\C^0} N^{-1/2}.\nn
\end{align*}
for $C>0$, where $m$ is the same as in \eqref{type2bs}.

Combining this now with \eqref{eq:ssslA1b1}, \eqref{step2apprhelp} and substituting into \eqref{step1bigappr}, we finally get 
\begin{align*}
&\E \Bigl\|\int_{S}^{T} L_r
b(Z(r,\cdot)+\phi(r,\cdot))\,dr-\sum_{i=j}^{N-1} \E^{t^N_{i-j}}\int_{t^N_i}^{t^N_{i+1}} L_r
b(Z(r,\cdot)+\E^{t^N_{i-j}}\phi(r,\cdot))\,dr\Bigr\|_E\\
&\quad\le C (1+\Gamma^2)\|b\|_{\C^1}N^{-(\rho\wedge\frac12)}\to0
\end{align*}
as $N\to\infty.$ A fortiori, convergence takes place in probability and the proof is complete.
\end{proof}

We continue with the following bound, which also explains the restriction $d\le4$ in \cref{thm:SWP}.

\begin{lemma}\label{l:l13} Suppose that \cref{a:main}(ii)-(iv) holds. Let $m\ge2$, $\rho>0$, $\gamma\le1$,  $\tau\in (0,1], \Gamma,\Gamma_1>0$. Let $b\colon\R\to\R$ be a bounded continuous function and $\phi,\psi\colon\Omega\times [0,1]\to L^2(D)$ be measurable processes adapted to the filtration $(\F_t)$.
Let $E$ be a Banach space, $H$ be a separable Hilbert space, and $L_r:L^2(D)\to H$, where $r\in[0,1]$, be  bounded linear operators  with
\begin{equation}\label{lassuu2}
\sup_{r\in[0,1]}\|L_r\|_{\mathcal{L}(L^2(D);H)}\le \Gamma.
\end{equation}
Suppose that $E,H\hookrightarrow L^2(D)$ and furthermore, for any $f\in E, g\in H$ 
\begin{equation}\label{keything}\|fg\|_{L^2}\le \|f\|_{E}\|g\|_{H}. 
\end{equation}
Assume also that  for any $(s,t)\in\Delta_{[0,1]}$ one has 
\begin{equation}\label{regrho}
\E\|\psi (t)\|_{L^2(D)}<\infty;\quad \E\|\phi (t)\|_{L^2(D)}<\infty;\quad\E^s\|\psi (t) -\E^s\psi (t)\|_{E}\le \Gamma_1(t-s)^{\rho}.
\end{equation}

If
\begin{equation}\label{mc}
\gamma>\frac{\kappa-1}{\kappa}; \quad \frac{\kappa(\gamma-2)}{2}+\rho>0;\quad \frac{\kappa(\gamma-1)}{2}+\tau>0,
\end{equation}
then for any $(S,T)\in\Delta_{[0,1]}$ there exists a constant $C=C(\gamma,\kappa, \rho,\tau, d,m, D)>0$ such that
\begin{align}\label{mainresult}
&\Bigl\| \int_S^T  L_r\big[
b(Z(r,\cdot)+\phi(r,\cdot))-b(Z(r,\cdot)+\psi(r,\cdot))\big]\,dr\Bigr\|_{L^m(\Omega; H)}\nn\\
&\quad\le  C\Gamma(1+\Gamma_1) \|b\|_{\C^\gamma} (T-S)^{1+\frac{\kappa(\gamma-1)}2} \|\phi-\psi\|_{\C^0_t L^m_\omega H_x([S,T])}\nn\\
&\qquad+
C\Gamma\|b\|_{\C^\gamma}(T-S)^{1+\tau+{\frac{\kappa(\gamma-1)}{2}}} [\phi-\psi]_{\C^\tau_tL^m_\omega L^2_x([S,T])},
\end{align}
where the integrand is assumed to be progressively
measurable.
\end{lemma}

Since \cref{l:l13} involves a lot of additional notation, we are aware that, at this point, the reader might feel the urge to understand what is actually going on. \cref{l:l13} is our main workhorse for establishing well-posedness of stochastic PDEs. The left-hand side of \eqref{mainresult} corresponds to the difference between two solutions to our main equation \eqref{eq:wavemild} taken in the $H$ norm. To close a Gr\"onwall-type argument, the terms $\|\phi-\psi\|_{\C^0_t}$ and $[\phi-\psi]_{\C^\tau_t}$ on the right-hand side of \eqref{mainresult} should also be taken in the $H$ norm. The main difficulty comes from estimating $\E^{s-(t-s)} \delta A_{s,u,t}$ as the four-point bound contains a product involving $\phi-\psi$ and a fluctuation/increment of $\psi$ (see \eqref{eq:I1}). Controlling both factors in $L^2(D)$ would of course not suffice to control their product in $H$ (recall that $H\hookrightarrow L^2(D)$).

Therefore, we need to gain something. Our first gain is that we assume that the operator $L_r$ improves regularity from $L^2(D)$ to $H$. Hence, it is enough to bound the product in $L^2(D)$. Next, we assume that the fluctuation of $\psi$ is controlled in some space $E$. Since the difference $\phi-\psi$ is controlled in $H$ (it is the Gr\"onwall term), we need the product of an element of $H$ and an element of $E$ to be controlled in $L^2(D)$. This is precisely the product estimate assumption \eqref{keything}. That is the second gain.

\begin{remark}\label{r:wtf}
Now let us explain precisely how \cref{l:l13} will be applied in this paper.
\begin{enumerate}[(i)]
    \item\label{rwtfw} For the well-posedness of stochastic wave equation \eqref{wave} we would put $L_r=\Pi_1S^{wave}_{T-r}(0,\cdot)$,  $E=H=H^1(D)$. We see that we are seriously profiting here from the fact that the wave operator $\Pi_1S^{wave}_{T-r}(0,\cdot)$ maps $L^2(D)$ to $H^1(D)$.
    \item For the well-posedness of  stochastic damped wave equation \eqref{damped} we use a similar setting, put  $L_r=\Pi_1S^{\mu}_{T-r}(0,\cdot)$,  $E=H=H^1(D)$ and profit from the same regularity improvement of the damped wave operator.
    \item\label{rwtfsk} For one of the terms in the Smoluchowski-Kramers approximation (namely, term $I_2$ in \eqref{bigsplit}) we use $L_r=G_{T-r}$, $E=L^\infty(D)$, $H=L^2(D)$.
    Here we do not need to gain anything from the operator $L_r$ since the drift of the SRDE takes values in $L^\infty(D)$ a.s. and \eqref{keything} holds trivially.
    \item Finally, for  the well-posedness of  the SRDE \eqref{heat} we use the same setup as in \ref{rwtfsk}.    
\end{enumerate}
\end{remark}

\begin{remark}\label{r:four}
We now see from \cref{r:wtf}\ref{rwtfw} why the condition $d\le 4$ appears in \cref{l:genuniq} and eventually in \cref{thm:SWP}. The wave operator $\Pi_1S^{wave}_{t}(0,\cdot)$ regularizes from $L^2(D)$ to $H^1(D)$. Therefore, as explained above, we need to control the product of two $H^1(D)$ functions in the $L^2(D)$ norm, see condition \eqref{keything} with $E=H=H^1(D)$. This product estimate holds only in dimensions $d\le4$, where the Sobolev embedding $H^1(D)\hookrightarrow L^4(D)$ gives the required bound.
\end{remark}
\begin{proof}[Proof of \cref{l:l13}]
Fix $(S,T)\in\Delta_{[0,1]}$. 
We assume additionally that $b\in\C^\infty(\R).$  Note  that this smoothness assumption can be made without loss of generality since the right-hand side of \eqref{mainresult} contains only the weaker $\C^\gamma$-norm. It is thus straightforward to remove this extra assumption by replacing $b$ by $b^n:=P_{\frac{1}{n}}b$ and noting that $b^n$ converges to $b$ pointwise, as $n\to\infty$ and $\|b^n\|_{\C^\gamma}\leq \|b\|_{\C^\gamma}.$ Then after proving \eqref{mainresult} for $b^n,$  Fatou's lemma furnishes
\begin{align*}
 &\Bigl \| \int_S^T L_r\big[
b(Z(r,\cdot)+\phi(r,\cdot))-b(Z(r,\cdot)+\psi(r,\cdot))\big]\,dr\Bigr\|_{L^m(\Omega;H)}\nn\\
&\le \liminf_{n\to\infty} \Bigl \| \int_S^T  L_r\big[
b^n(Z(r,\cdot)+\phi(r,\cdot))-b^n(Z(r,\cdot)+\psi(r,\cdot))\big]\,dr\Bigr\|_{L^m(\Omega;H)}\\
&
\le C\Gamma(1+\Gamma_1) \|b\|_{\C^\gamma} (T-S)^{1+\frac{\kappa(\gamma-1)}2} \|\phi-\psi\|_{\C^0_tL^m_\omega H{[S,T]}}\nn\\&\quad+
C\Gamma\|b\|_{\C^\gamma}(T-S)^{1+\tau+{\frac{\kappa(\gamma-1)}{2}}} [\phi-\psi]_{\C^\tau_tL^m_\omega L^2_x([S,T])}.
\end{align*}
which is the desired estimate.

Thus from now on we assume additionally that $b\in\C^\infty(\R).$
 We would like to apply the shifted stochastic sewing lemma in Hilbert spaces (\cref{lem:shiftedmodifiedSSL}) to the space $H$ and the processes
\begin{align*}
\A_t&:=\int_0^t  L_r
b(Z(r,\cdot)+\phi(r,\cdot))\;dr-\int_0^t  L_rb(Z(r,\cdot)+\psi(r,\cdot))\,dr=:\A^1_t-\A^2_t,\quad t\in[S,T];\\
A_{s,t}&:=\E^{s-(t-s)}\int_s^t  L_r
b(Z(r,\cdot)+\E^{s-(t-s)} \phi(r,\cdot))\;dr\\&-\E^{s-(t-s)}\int_s^t  L_rb(Z(r,\cdot)+\E^{s-(t-s)} \psi(r,\cdot))\,dr
=:A^1_{s,t}-A^2_{s,t},
\end{align*}
where $(s,t)\in\Delta^{shift}_{[S,T]}$ \eqref{eq:SimplexShift}. Since the function $b$ and the domain $D$ are bounded, we see that $\A_t$ and $A_{s,t}$ take values in $H$ thanks to the assumption on the operators $L_r$.

Let us now verify all the conditions of \cref{lem:shiftedmodifiedSSL}.

We start from verification of \eqref{s-limpart}. First we note that \eqref{regrho} and the embedding $E\hookrightarrow L^2(D)$ yield
\begin{equation}\label{psiboundtemp}
[\psi]_{\C^\rho_tL^1_\omega L^2_x([S,T])}<\infty.
\end{equation}
Since $[\phi-\psi]_{\C^\tau_tL^m_\omega L^2_x([S,T])}<\infty$ (otherwise the right-hand side of \eqref{mainresult} is infinite and there is nothing to prove), we get
\begin{equation}\label{phiboundtemp}
[\phi]_{\C^{\rho\wedge\tau}_tL^1_\omega L^2_x([S,T])}<\infty.
\end{equation}
We apply \cref{lem:SSL(i)} separately to the pairs $(A^i,\A^i), i=1,2$ and with $j=1$, $p=2$, $E=H$. We see that thanks to \eqref{psiboundtemp} and \eqref{phiboundtemp}, all assumptions of \cref{lem:SSL(i)} are satisfied. Therefore \cref{lem:SSL(i)} implies that the first condition of \cref{lem:shiftedmodifiedSSL} holds.

It is also clear that for each $(s,t)\in \Delta^{shift}_{[S,T]},$ $A_{s,t}$ is $\F_t-$measurable.
Therefore, assumption (ii) of \cref{lem:shiftedmodifiedSSL} is satisfied.

Now we turn to condition \eqref{s-con:s1}. Since the conditional expectation commutes with the bounded linear operator $L_r:L^2(D)\rightarrow H$, we get by  Minkowski inequality and~\eqref{lassuu2}, 
\begin{align}\label{asth1}
\|A_{s,t}\|_{H}&\le \int_s^t \Bigl\| L_r
\E^{s-(t-s)}\bigl[b(Z(r,\cdot)+\E^{s-(t-s)} \phi(r,\cdot))-b(Z(r,\cdot)+\E^{s-(t-s)} \psi(r,\cdot))\bigr]\Bigr\|_{H}\,dr\nn\\
&\le\Gamma \int_s^t \bigl\| \E^{s-(t-s)}\bigl[b(Z(r,\cdot)+\E^{s-(t-s)} \phi(r,\cdot))-b(Z(r,\cdot)+\E^{s-(t-s)} \psi(r,\cdot))\bigr]
\bigr\|_{L^2(D)}\,dr.
\end{align}
Using \eqref{goodformulaz}, we get for any $(s,t)\in \Delta^{shift}_{[S,T]}$, $r\in[s,t]$, a.e. $x\in D$
\begin{align*}
&\bigl|\E^{s-(t-s)}\bigl[b(Z(r,x)+\E^{s-(t-s)} \phi(r,x))-b(Z(r,x)+\E^{s-(t-s)} \psi(r,x))\bigr]\bigr|
\\
&\quad=|P_{\sigma^2(2s-t,r,x)}b(\E^{2s-t}Z(r,x)+\E^{2s-t} \phi(r,x))-P_{\sigma^2(2s-t,r,x)}b(\E^{2s-t}Z(r,x)+\E^{2s-t} \psi(r,x))|\\
&\quad\le \|P_{\sigma^2(2s-t,r,x)}b\|_{\C^1} |\E^{2s-t} (\phi(r,x)-\psi(r,x))|\\
&\quad\le  C\|b\|_{\C^\gamma} (t+r-2s)^{\frac{\kappa(\gamma-1)}2}\E^{2s-t} |\phi(r,x)-\psi(r,x)|\\
&\quad\le  C\|b\|_{\C^\gamma} (r-s)^{\frac{\kappa(\gamma-1)}2}\E^{2s-t} |\phi(r,x)-\psi(r,x)|,
\end{align*}
for $C=C(\gamma)$, 
where in the penultimate inequality  we used the local non-determinism bound \eqref{varv} and heat kernel bound \eqref{heatbasic}. Substituting this into \eqref{asth1}, we get by Minkowski inequality
\begin{align*}
\|A_{s,t}\|_{L^m(\Omega;H)}& \le C\Gamma \|b\|_{\C^\gamma}\int_s^t (r-s)^{\frac{\kappa(\gamma-1)}2} \|\phi(r)-\psi(r)\|_{L^m(\Omega;L^2(D))}\,dr \\
& \le C \Gamma \|b\|_{\C^\gamma}(t-s)^{1+\frac{\kappa(\gamma-1)}2}\|\phi-\psi\|_{\C^0_tL^m_\omega L^2_x([S,T])}\\
&\le C\Gamma  \|b\|_{\C^\gamma}(t-s)^{1+\frac{\kappa(\gamma-1)}2}\|\phi-\psi\|_{\C^0_tL^m_\omega H_x([S,T])},
\end{align*}
where we used that $\frac{\kappa(\gamma-1)}2>-1$ to ensure that the integral is finite and the embedding $H\hookrightarrow L^2$.
By assumption \eqref{mc}, $\frac{\kappa(\gamma-1)}2+1>1/2$ and thus condition \eqref{s-con:s1} is satisfied. 

We turn to the verification of \eqref{s-con:s2}. This is the place, where we will use condition~\eqref{keything}.
To this end, let 
\begin{equation*}
s_1:=s-(t-s)<s_2:=s-\frac{t-s}2<s_3:=s<s_4:=u=\frac{t+s}2<s_5:=t
\end{equation*}
and note that
\begin{align*}
      \delta A_{s,u,t}&=\delta A_{s_3,s_4,s_5}=A_{s_3,s_5}-A_{s_3, s_4}-A_{s_4, s_5}\\&
  =\E^{s_1}\int_{s_3}^{s_5}  L_r\big[
b(Z(r,\cdot)+\E^{s_1} \phi(r,\cdot))-b(Z(r,\cdot)+\E^{s_1} \psi(r,\cdot))\big]\,dr\\&
\phantom{=}-\E^{s_2}\int_{s_3}^{s_4}  L_r\big[
b(Z(r,\cdot)+\E^{s_2} \phi(r,\cdot))-b(Z(r,\cdot)+\E^{s_2} \psi(r,\cdot))\big]\,dr\\&
\phantom{=}-\E^{s_3}\int_{s_4}^{s_5} L_r\big[
b(Z(r,\cdot)+\E^{s_3} \phi(r,\cdot))-b(Z(r,\cdot)+\E^{s_3} \psi(r,\cdot))\big]\,dr.
\end{align*}
This implies 
\begin{align*}
\E^{s-(t-s)}\delta A_{s,u,t}&=\E^{s_1}\delta A_{s_3,s_4,s_5}\\
&=
        \E^{s_1}\E^{s_2}\int_{s_3}^{s_4}  L_r
F(s_1,s_2,r,\cdot)\,dr
+\E^{s_1}\E^{s_3}\int_{s_4}^{s_5}  L_r
F(s_1,s_3,r,\cdot)\,dr,
\end{align*}
where we put 
\begin{align*}
F(s_1,s_2,r,x)&:=
b\bigl(Z(r,x)+\E^{s_1} \phi(r,x)\bigr)-b\bigl(Z(r,x)+\E^{s_1} \psi(r,x)\bigr)\\
&\phantom{:=}-b\bigl(Z(r,x)+\E^{s_2} \phi(r,x)\bigr)+b\bigl(Z(r,x)+\E^{s_2} \psi(r,x)\bigr),\quad x\in D,
\end{align*}
and defined $F(s_1,s_3,r,x)$ similarly. 

Using the Minkowski inequality and the operator bound \eqref{lassuu2}, we  get
\begin{align}\label{condexb}
\|\E^{s-(t-s)}\delta A_{s,u,t}\|_{H}&\le \Gamma \E^{s_1}\int_{s_3}^{s_4}  \|\E^{s_2} F(s_1,s_2,r,\cdot)\|_{L^2_x}\,dr+ \Gamma \E^{s_1}\int_{s_4}^{s_5}  \|\E^{s_3} F(s_1,s_3,r,\cdot)\|_{L^2_x}\,dr\nn\\
&=: I_1+I_2. 
\end{align}
We apply \cref{p:formula} and \eqref{ubound}   to obtain 
\begin{align}\label{eq:I1}
 I_1&\le C\Gamma\E^{s_1}\int_{s_3}^{s_4}  
\big\|P_{\sigma^2(s_2,r,\cdot)}b(\E^{s_2}Z(r)+\E^{s_1} \phi(r))-P_{\sigma^2(s_2,r,\cdot)}b(\E^{s_2}Z(r)+\E^{s_1} \psi(r))\nn\\
&\qquad\qquad\qquad-P_{\sigma^2(s_2,r,\cdot)}b(\E^{s_2}Z(r)+\E^{s_2} \phi(r))+P_{\sigma^2(s_2,r,\cdot)}b(\E^{s_2}Z(r)+\E^{s_2} \psi(r))\big\|_{L^2_x}dr\nn\\
&\le C\Gamma\int_{s_3}^{s_4}  \esssup_{x\in D}\|P_{\sigma^2(s_2,r,x)}b\|_{\C^2}\E^{s_1}\big\|\big(\E^{s_1} \psi(r)-\E^{s_1} \phi(r)\big)\big(\E^{s_2} \psi(r)-\E^{s_1} \psi(r)\big)\big\|_{L^2_x}dr\nn\\&
\phantom{\le}+C\Gamma\int_{s_3}^{s_4}  \esssup_{x\in D}\| P_{\sigma^2(s_2,r,x)}b\|_{\C^1}\E^{s_1}\big\|\E^{s_1} \big(\phi(r)-\psi(r)\big)-\E^{s_2} \big(\phi(r)-\psi(r)\big)\big\|_{L^2_x}dr.
 \end{align}
By virtue of the product estimate \eqref{keything}, Jensen's inequality in the form of \eqref{usefulf} and condition \eqref{regrho}, we get for any $r\in[s_3, s_4]$
\begin{align*}
\E^{s_1}\big\|\big(\E^{s_1} \psi(r)&-\E^{s_1} \phi(r)\big)\big(\E^{s_2} \psi(r)-\E^{s_1} \psi(r)\big)\big\|_{L^2_x}\\&\le \big\|\E^{s_1}\big[\psi(r)-\phi(r)\big]\big\|_{H}\E^{s_1}\big\|\E^{s_2} \psi(r)-\E^{s_1} \psi(r)\big\|_{E}\\&
\leq \Gamma_1\E^{s_1}\big\|\psi(r)-\phi(r)\big\|_{H} (r-s_1)^\rho.
\end{align*}
Substituting this into \eqref{eq:I1}, and using properties of the heat flow (recall \eqref{heatbasic}), local non-determinism bound \eqref{varv}, and again \eqref{usefulf} to treat the second integrand, we obtain 
\begin{align}\label{singint}
\|I_1\|_{L^m(\Omega)}&\le  C\Gamma \Gamma_1\|b\|_{\C^\gamma}\int_{s_3}^{s_4}(r-s_2)^{\frac{\kappa(\gamma-2)}2}(r-s_1)^\rho\big\|\psi(r)-\phi(r)\big\|_{L^m(\Omega;H)}dr
\\
&\phantom{\le}
    + C\Gamma\|b\|_{\C^\gamma}\int_{s_3}^{s_4}(r-s_2)^{\frac{\kappa(\gamma-1)}2}\big\|\E^{s_1} \big[\phi(r)-\psi(r)\big]- \big(\phi(r)-\psi(r)\big)\big\|_{L^m(\Omega;L^2(D))}dr\nn\\&
    \leq C\Gamma\Gamma_1\|b\|_{\C^\gamma}(s_3-s_2)^{\frac{\kappa(\gamma-2)}{2}}(s_4-s_1)^\rho(s_4-s_3)\|\phi-\psi\|_{\C^0_tL^m_\omega H_x{[S,T]}}\nn\\
 &\phantom{\le} +C\Gamma\|b\|_{\C^\gamma}(s_3-s_2)^{\frac{\kappa(\gamma-1)}{2}}(s_4-s_3)(s_4-s_1)^\tau [\phi-\psi]_{\C^\tau_tL^m_\omega L^2_x([S,T])}\nn\\
 &\le  C\Gamma\Gamma_1\|b\|_{\C^\gamma}(t-s)^{{\frac{\kappa(\gamma-2)}{2}}+\rho+1}\|\phi-\psi\|_{\C^0_tL^m_\omega H{[S,T]}}\nn\\
 &\phantom{\le}
+ C\Gamma\|b\|_{\C^\gamma}(t-s)^{{\frac{\kappa(\gamma-1)}{2}}+\tau+1} [\phi-\psi]_{\C^\tau_tL^m_\omega L^2_x([S,T])},\nn
\end{align}
for $C=C(\gamma,\kappa,\rho, D)$,
where we used that $s_3-s_2=s_4-s_3=(t-s)/2$ and $s_4-s_1=\frac{3}{2}(t-s)$ to obtain the last line. Substituting $s_2$ by $s_3,$ $s_3$ by  $s_4$ and $s_4$ by $s_5$ we can repeat exactly the same argument to obtain the same bound for $I_2.$ 
Consequently, recalling now \eqref{condexb}, we finally deduce
\begin{align*}
\|\E^{s-(t-s)} \delta A_{s,u,t}\|_{L^m(\Omega;H)}&\le C\Gamma\Gamma_1\|b\|_{\C^\gamma}(t-s)^{{\frac{\kappa(\gamma-2)}{2}}+\rho+1}\|\phi-\psi\|_{\C^0_tL^m_\omega H_x{[S,T]}}\\
 &\phantom{\le}
+ C\Gamma\|b\|_{\C^\gamma}(t-s)^{{\frac{\kappa(\gamma-1)}{2}}+\tau+1} [\phi-\psi]_{\C^\tau_tL^m_\omega L^2_x([S,T])}.
\end{align*}
for $C=C(\gamma,\kappa,\rho, D)$. 
By assumption \eqref{mc}, the exponents of $t-s$ are all strictly greater than $1$. Hence 
 \eqref{s-con:s2} is satisfied.
 
Thus, all the conditions of \cref{lem:shiftedmodifiedSSL} hold and the desired bound \eqref{mainresult} follows from \eqref{s-est:ssl1}.
\end{proof}

\begin{remark}\label{rem:shiftedSSL} Notice that the first integral in \eqref{singint} is finite even though $\frac{\kappa(\gamma-2)}{2}$ may be less than $-1.$ This is due to our use of the shifted version of the SSL, \cref{lem:shiftedmodifiedSSL}.
\end{remark}

Next, let us proceed with an integral bound that will be used for the proofs of weak existence for SWE, SDWE (\cref{thm:WeakExistence}), the strong existence of the SRDE \eqref{heat} (Proposition \ref{prop:SHE}) and the Smoluchowski-Kramers approximation (\cref{t:ks}).

\begin{lemma}\label{l:ubound} 
Suppose that $Z$ satisfies \cref{a:main}(ii)-(iv).  Let $d\in\N$, $ 2\leq m\leq n\leq \infty $, $m<\infty,$ $\Gamma,\Gamma_1>,\rho>0$, $\gamma<0$, $p\in[2,\infty]$. Let $b\colon\R\to\R$ be a bounded continuous function. Let $\phi\colon\Omega\times [0,1]\to L^2(D)$ be a continuous process adapted to the filtration $(\F_t)$.
Let $E$ be a separable Banach space of martingale type 2, and $L_r:L^2(D)\to E$, where $r\in[0,1]$, be  bounded linear operators  with
\begin{equation}\label{lassu}
\sup_{r\in[0,1]}\|L_r\|_{\mathcal{L}(L^p(D),E)}\le \Gamma.   \end{equation}
Suppose that  for any $(s,t)\in\Delta_{[0,1]}$ one has 
\begin{equation}\label{regrho-2}
\E\|\phi(t)\|_{L^2(D)}<\infty;\quad  \|\E^s\|\phi (t) -\E^s\phi (t)\|_{L^p(D)}\|_{L^n(\Omega)}\le  \Gamma_1(t-s)^{\rho}.
\end{equation}
If
\begin{equation}\label{lmc}
\gamma>-\frac{1}{\kappa}; \quad  \frac{\kappa(\gamma-1)}{2}+(\rho\wedge1)>0,
\end{equation}
then for any $(S,T)\in\Delta_{[0,1]}$ there exists a constant $C=C(\gamma,\kappa,\rho,d,m,n,D)>0$ such that
\begin{equation}\label{lmainresult}
\bigg\|\Bigl \| \Bigl\|\int_S^T  L_r [b(Z(r,\cdot)+\phi(r,\cdot))]\,dr \Bigr\|_{E}\Bigr\|_{L^m_\omega|\F_S}\bigg\|_{L^n(\Omega)}\le C\Gamma\|b\|_{\C^\gamma}(T-S)^{1+\frac{\kappa\gamma}2}(1+\Gamma_1(T-S)^{\rho-\frac{\kappa}2}),
\end{equation}
where the integrand is assumed to be progressively measurable.
\end{lemma}

\begin{remark}\label{rem:apriorirem} This lemma will be used in the main proofs to get certain a priori bounds. More precisely: 
\begin{enumerate}[(i)]
\item to get the tightness bound and establish \cref{l:genexist}, we take $m=n$, $p=2$. We apply the lemma twice: first with $E=H^1(D)$, $L_r=\Pi_1 S_{T_1-r}(0,\cdot)^\t$ and then with $E=H^\delta(D)$, $L_r=\Pi_1 (S_{T_2-r}-S_{T_1-r})(0,\cdot)^\t$ for some fixed $0\le T\le T_1\le T_2\le1$;
\item to get a (mixed moment) a priori bound for solutions of the SRDE \eqref{heat} and establish Proposition \ref{heatapriori} we take $n=p=\infty, m=1, E=W^{\eps, q}(D), L_r=G_{T_1-r}$ for some fixed $T_1\geq T.$ The proof can be found in Proposition \ref{prop:SHEapriori} of Appendix \ref{app:D}.
\end{enumerate}
\end{remark}

\begin{proof}[Proof of \cref{l:ubound}]
Fix $(S,T)\in\Delta_{[0,1]}$. Since the right-hand side of  \eqref{lmainresult} depends on $b$ only through its $\C^\gamma$ norm, arguing as in the beginning of the proof of \cref{l:l13}, we see that without loss of generality we can assume that $b\in\C^\infty(\R)$.

We would like to apply the (mixed moment) stochastic sewing lemma in Banach spaces (\cref{T:SSLst}) to the Banach space $E$ and the processes
\begin{align*}
\A_t&:=\int_0^t  L_r\bigl[
b(Z(r,\cdot)+\phi(r,\cdot))\bigr]\,dr,\quad t\in[S,T];\\
A_{s,t}&:=\E^{s}\int_s^t  L_r\bigl[
b(Z(r,\cdot)+\E^{s} \phi(r,\cdot))\bigr]\,dr,\quad  (s,t)\in\Delta_{[S,T]}.
\end{align*}

Let us now show that all the conditions of \cref{T:SSLst} hold.

First, we verify \eqref{con:s3}. This condition is satisfied by virtue of  \cref{lem:SSL(i)} with $j=0$. Indeed, \eqref{phcondap} follows from \eqref{regrho-2} and the estimate $\|\|\phi (t) -\E^s\phi (t)\|_{L^p(D)}\|_{L^1(\Omega)}=\E\E^s\|\phi (t) -\E^s\phi (t)\|_{L^p(D)}$ 
 $\leq \|\E^s\|\phi (t) -\E^s\phi (t)\|_{L^p(D)}\|_{L^n(\Omega)}.$ 

Clearly, for each $(s,t)\in \Delta_{[S,T]},$ $A_{s,t}$ is $\F_t-$measurable and therefore condition (ii) of \cref{T:SSLst} is satisfied.

Next, to verify condition \eqref{con:s1}, we use that the conditional expectation can be interchanged with the bounded linear operator $L_r$ and apply Minkowski's inequality, assumption \eqref{lassu} and formula \eqref{goodformulaz}. We derive for any $(s,t)\in\Delta_{[S,T]}$ 
\begin{align}
\|A_{s,t}\|_{E}&\le \int_s^t\Bigl\|L_r\bigl[\E^s b\bigl(Z(r,\cdot)+\E^s \phi(r,\cdot)\bigr)\bigr]\Bigr\|_E\,dr\nn\\
&\le \Gamma\int_s^t\Bigl\|\E^sb\bigl(Z(r,\cdot)+\E^s \phi(r,\cdot)\bigr)\Bigr\|_{L^p(D)}\,dr 
\nn\\
&=  \Gamma\int_s^t \|
P_{\sigma^2(s,r,\cdot)}b(\E^{s}Z(r,\cdot)+\E^{s} \phi(r,\cdot))\|_{L^p(D)}\,dr\nn\\
&
\le C \Gamma \int_s^t\esssup_{x\in D}\|P_{\sigma^2(s,r,x)}b\|_{\C^0}  dr\label{eq:dbound}\\&
\leq C\Gamma\|b\|_{\C^\gamma}\int_s^t\esssup_{x\in D}(\sigma^2(s,r,x))^{\frac{\gamma}{2}}dr\le C\Gamma \|b\|_{\C^\gamma}(t-s)^{1+\frac{\kappa\gamma}2},\nn
\end{align}
for $C=C(\gamma,\kappa,D)>0$. Here in \eqref{eq:dbound}
 we used that the domain $D$ is bounded, the penultimate inequality follows from \eqref{heatbasic}, and in the last inequality we used the LND bound \eqref{varv}.  Since $1+\frac{\kappa\gamma}2>\frac12$ by \eqref{lmc}, condition \eqref{con:s1} is satisfied; note also that the right-hand side is deterministic.

Turning to \eqref{con:s2}, we fix $(s,u,t)\in \Delta^3_{[S,T]}$ and note that
\begin{align*}
 \E^s\delta A_{s,u,t}&= \E^s\E^u  \int_u^t  L_r\bigl[
 b(Z(r,\cdot)+\E^s \phi(r,\cdot))
\bigr]\,dr-\E^s\E^u \int_u^t  L_r\bigl[ 
 b(Z(r,\cdot)+\E^u \phi(r,\cdot))\bigr]\,dr\\
&=\E^s\int_u^t L_r\bigl[\E^u 
b\bigl(Z(r,\cdot)+\E^s \phi(r,\cdot)\bigr)-\E^u b\bigl(Z(r,\cdot)+\E^u \phi(r,\cdot)\bigr)\bigr]\,dr.
\end{align*}
Therefore, by the conditional Minkowski's inequality, \eqref{lassu}, and properties of the heat flow (inequality \eqref{heatbasic}), we get 
\begin{align*}
 &\|\E^s\delta A_{s,u,t}\|_{E}\\
 &\quad\le \E^s \int_u^t \Bigl\|L_r\bigl[\E^u 
b\bigl(Z(r,\cdot)+\E^s \phi(r,\cdot)\bigr)-\E^u b\bigl(Z(r,\cdot)+\E^u \phi(r,\cdot)\bigr)\bigr]\Bigr\|_{E}\,dr\\
 &\quad\le\Gamma 
\E^s\int_u^t  
\bigl \|P_{\sigma^2(u,r,\cdot)} b(\E^u Z(r,\cdot)+\E^s \phi(r,\cdot))-P_{\sigma^2(u,r,\cdot)}b(\E^u Z(r,\cdot)+\E^u \phi(r,\cdot))\bigr\|_{L^p(D)}\,dr\\
&\quad\le  \Gamma \E^s\int_u^t\esssup_{x\in D}\|P_{\sigma^2(u,r,x)}b\|_{\C^1}\|\E^s \phi(r,\cdot)-\E^u \phi(r,\cdot)\|_{L^p(D)}dr\\
&\quad  \le C\Gamma\|b\|_{\C^\gamma}\int_u^t(r-u)^{\frac{\kappa(\gamma-1)}2}\E^s\|\phi(r,\cdot)-\E^s \phi(r,\cdot)\|_{L^p(D)}dr,
\end{align*}
for $C=C(\gamma,\kappa)>0$, where in the last inequality we used conditional Jensen's inequality in the form \eqref{usefulf}.
Therefore,
\begin{align*}
\|\E^s\delta A_{s,u,t}\|_{L^n(\Omega;E)}&\le 
 C\Gamma\|b\|_{\C^\gamma}
\int_u^t(r-u)^{\frac{\kappa(\gamma-1)}2}\|\E^s\|\phi(r,\cdot)-\E^s \phi(r,\cdot)\|_{L^p(D)}\|_{L^n(\Omega)}dr\\
&\le
C\Gamma\Gamma_1\|b\|_{\C^\gamma}(t-s)^\rho\int_u^t(r-u)^{\frac{\kappa(\gamma-1)}2}\,dr\\
&\le C\Gamma \Gamma_1\|b\|_{\C^\gamma}(t-s)^{1+\rho+\frac{\kappa(\gamma-1)}2},
\end{align*}
for $C=C(\gamma,\kappa)>0$, where we  used that $\frac{\kappa(\gamma-1)}2>-1$ by \eqref{lmc}. Since $1+\rho+\frac{\kappa(\gamma-1)}2>1$ by \eqref{lmc}, we see that \eqref{con:s2} is satisfied. Thus all conditions of  \cref{T:SSLst} are satisfied and inequality \eqref{lmainresult} follows from 
 \eqref{est:ssl1}.
\end{proof}

\begin{remark}\label{rem:gamma>=0} In  \cref{l:ubound} we assumed that $\gamma<0.$ If $\gamma\in[0,1],$ then $b$ is bounded and there is nothing to prove.  In this regime, bound \eqref{lmainresult} holds trivially with $(T-S)$ in place of the time-increments on the right-hand side. Indeed, from  \eqref{lassu} we have
\begin{equation*}
 \bigg\|\int_S^TL_r[ b(Z(r,\cdot)+\phi(r,\cdot))]\,dr     \bigg\|_{E}\le \Gamma  \int_S^T\| b(Z(r,\cdot)+\phi(r,\cdot))\|_{L^p(D)}\,dr\leq C\Gamma\|b\|_{\C^0}(T-S),
\end{equation*}
for $C=C(D)>0$.
\end{remark}

We conclude this section with two integral bounds that will be crucial for the proof of  \cref{t:ks} in  \cref{sec:SK}. In particular, the rate of convergence in our Smoluchowski-Kramers approximation follows from the next lemma. As explained in \cref{rem:I3strategy}, the two different estimates \eqref{L12main},\eqref{L12main'} are both necessary to address different regimes in terms of the values of $\gamma$ and $\beta$.

Thus, we fix stochastic processes $Z_1,Z_2:\Omega\times[0,1]\rightarrow L^2(D)$  satisfying  \cref{a:main}(ii)-(iv) with the exponents $\kappa_1,\kappa_2>0$, respectively and  for $(s,t)\in\Delta_{[0,1]}$, $x\in D$ denote $\sigma^2_i(s,t,x):=\var(Z_i(t,x)-\E^s Z_i(t,x))$, where $i=1,2$.

\begin{lemma}\label{lem:Z1Z2} 
Let $m\geq 2$, $\rho\in[0,1]$, $\delta>0$, $\gamma\in(-\infty, 1]$, $\kappa_1>\kappa_2>0$. Let 
$b\colon\R\to\R$ be a bounded continuous function. Let $\psi: \Omega\times[0,1]\to L^2(D)$ be a continuous process adapted to the filtration $(\F_t)$.  Assume that there exist constants $\Gamma_1,\Gamma_2> 0$ such that 
\begin{align}\label{eq:regsigma1}
&\sup_{(s,t)\in\Delta_{[0,1]}}\frac{\|\sigma^2_1(s,t,\cdot)-\sigma^2_2(s,t,\cdot)\|_{L^\infty(D)}}{(t-s)^\delta}\leq\Gamma_1;\\
&\sup_{t\in[0,1]}\|Z_1(t,\cdot)- Z_2(t,\cdot)  \|_{L^{2m}(\Omega;L^\infty(D))}\leq \Gamma_2.\label{eq:regsigma2}
\end{align}

Then the following hold:
\begin{enumerate}[(i)]
\item Let $\nu\in[0, 1]$.
Suppose further that
\begin{align}\label{mc31}
&\gamma>1-\frac{1}{\kappa_2}; \quad
(\frac{\gamma}{2}-\nu)\kappa_1+\frac{1}{2}+\nu\delta>0;\\
&\rho +\frac{(\gamma-2)\kappa_2}{2}>0;\quad \rho +\nu\delta+(\frac{\gamma-1}{2}-\nu)\kappa_1>0.\label{mc32}
\end{align}
Then for any    $0\le S\le T\le T_0\le 1$  there exists $C=C(\gamma, \delta,\kappa_1,\kappa_2,\rho, \nu, d, m, D)>0$ such that 
\begin{align}\label{L12main}
&\bigg\|\int_S^T G_{T_0-r}\big[ b\big(Z_1(r,\cdot)+\psi(r,\cdot)\big)-b\big(Z_2(r,\cdot)+\psi(r,\cdot)\big)       \big]\,dr          \bigg\|_{L^m(\Omega; L^2(D))}\nn\\
&\qquad\leq C(1+[\psi]_{\C^\rho_t L^{2m}_\omega L^2_x})\|b\|_{\C^\gamma}\bigl(\Gamma^{\nu}_1+\Gamma_2)(T-S)^{\frac12}.
\end{align}
\item If $\gamma\in[0,1]$, 
then for any $0\le S\le T\le T_0\le 1$ there exists $C=C( D)>0$ such that
\begin{align}\label{L12main'}
&\bigg\|\int_S^T G_{T_0-r}\big[ b\big(Z_1(r,\cdot)+\psi(r,\cdot)\big)-b\big(Z_2(r,\cdot)+\psi(r,\cdot)\big)       \big]\,dr          \bigg\|_{L^m(\Omega; L^2(D))}\nn\\
&\qquad\leq C\|b\|_{\C^\gamma}\Gamma_2^\gamma(T-S).
    \end{align}
\end{enumerate}
\end{lemma}

\begin{proof} (i). Without loss of generality, we can assume $[\psi]_{\C^\rho_t L^{2m}_\omega L^2_x}<\infty$, since otherwise the right-hand side of \eqref{L12main} is infinite.

Fix $(S,T)\in\Delta_{[0,1]}$. Since the right-hand side of  \eqref{L12main} depends only on the $\C^\gamma$-norm of $b$,  we can assume, as argued in the proof of \cref{l:l13}, without loss of generality that $b\in\C^\infty(\R)$.

We would like to apply the stochastic sewing lemma in Banach spaces (\cref{T:SSLst}), with $m=n\in[2,\infty),$ to the separable Hilbert space $E=L^2(D)$ (which is of martingale type-2 per  \cref{rem:MartType2}) and the processes
\begin{align*}
\A_t&:=\int_0^t  G_{T_0-r}\big[ b\big(Z_1(r,\cdot)+\psi(r,\cdot)\big)\big]\,dr-\int_0^t  G_{T_0-r}\big[b\big(Z_2(r,\cdot)+\psi(r,\cdot)\big)       \big]\,dr\\&
=:\A^1_t-\A^2_t,\quad t\in[S,T];\\
A_{s,t}&:=\E^{s}\int_s^t G_{T_0-r}\big[ b\big(Z_1(r,\cdot)+\E^s\psi(r,\cdot)\big)\big]\,dr-\E^{s}\int_s^t G_{T_0-r}\big[b\big(Z_2(r,\cdot)+\E^s\psi(r,\cdot)\big)       \big]\,dr\\&
=:A^1_{s,t}-A^2_{s,t},\quad  (s,t)\in\Delta_{[S,T]}.
\end{align*}

Let us now show that all the conditions of \cref{T:SSLst} hold. 

 First, we verify \eqref{con:s3}. This condition is satisfied by virtue of  \cref{lem:SSL(i)}, applied separately to the pairs $(\A^i, A^i), i=1,2,$ and with $j=0, p=2,\phi=\psi, L_r=G_{T_0-r}\in\mathcal{L}(L^2(D);L^2(D))$ for $r\in[0,T_0]$ and $L_r\equiv 0$ otherwise. Note that \eqref{phcondap} follows since $[\psi]_{\C^\rho_t L^{2m}_\omega L^2_x}<\infty$ by assumption. 

Clearly, for each $(s,t)\in \Delta_{[S,T]},$ $A_{s,t}$ is $\F_t-$measurable and therefore condition (ii) of \cref{T:SSLst} is satisfied.

In order to check the remaining conditions, we first interchange $\E^s$ and the linear operator $G_{T_0-r}$ and apply \cref{p:formula} to obtain 
\begin{equation*}
    \begin{aligned}
        A_{s,t}=\int_s^t G_{T_0-r}\big[P_{\sigma_1^2(s,r,\cdot)}
b(\E^s Z_1(r,\cdot)+\E^s\psi(r,\cdot))-P_{\sigma_2^2(s,r,\cdot)}b(\E^sZ_2(r,\cdot)+\E^s\psi(r,\cdot))\big]\,dr.
    \end{aligned}
\end{equation*}

Using that $\sup_{t\in[0,1]}\|G_t\|_{\mathcal{L}(L^2(D);L^2(D))}\leq 1$  and \eqref{eq:heat2pointbound} with $a_1=\sigma^2_1(s,r,\cdot)$, $a_2=\sigma_2^2(s,r,\cdot)$, $\nu'=1$ we have
\begin{align*}
&\|A_{s,t}\|_{L^2(D)}\\
&\quad\leq \int_s^t\big\|P_{\sigma_1^2(s,r,\cdot)}
b(\E^sZ_1(r,\cdot)+\E^s\psi(r,\cdot))-P_{\sigma_2^2(s,r,\cdot)}b(\E^sZ_2(r,\cdot)+\E^s\psi(r,\cdot))\big\|_{L^2(D)}dr
\\&\quad\leq C\|b\|_{\C^\gamma} \int_s^t\|(\sigma^2_2(s,r,\cdot)\wedge 1)^{\frac{\gamma-1}{2}}|\E^sZ_1(r,\cdot)-\E^sZ_2(r,\cdot)|\big\|_{L^2(D)}dr\\
&\quad\phantom{\le} +C\|b\|_{\C^\gamma}\int_s^t\big\|(\sigma^2_1(s,r,\cdot)\wedge\sigma^2_2(s,r,\cdot)\wedge1)^{(\frac{\gamma}{2}-\nu)\wedge0}\big|\sigma^2_1(s,r,\cdot)-\sigma^2_2(s,r,\cdot)   \big|^{\nu}\|_{L^2(D)}\,dr. 
\end{align*}
In view of  \cref{a:main}(iv), and since $\kappa_1>\kappa_2,$ it holds for some constant $C>0$ that for all $(s,r)\in\Delta_{[S,T]}$ and a.e. on $D,$ 
\begin{equation}\label{eq:sigma12lb}
\sigma^2_1(s,r,\cdot)\wedge \sigma_2^2(s,r,\cdot)\wedge1\geq C (r-s)^{\kappa_1};\quad
\sigma_2^2(s,r,\cdot)\wedge1\geq C (r-s)^{\kappa_2}.
\end{equation}
Substituting this into the above inequality and using 
\eqref{eq:regsigma1} and \eqref{eq:regsigma2}  we arrive at the estimate
\begin{align}\label{eq:I321stBnd}
\|A_{s,t}\|_{L^m(\Omega;L^2(D))}&\leq C\|b\|_{\C^\gamma}\int_s^t(r-s)^{\frac{(\gamma-1)\kappa_2}{2}}\big\|Z_1(r,\cdot)-Z_2(r,\cdot)\big\|_{L^m(\Omega;L^2(D))}\,dr\nn\\
&\phantom{\le}+C\|b\|_{\C^\gamma}\int_s^t (r-s)^{((\frac{\gamma}{2}-\nu)\kappa_1)\wedge0}\big\|\sigma^2_1(s,r,\cdot)-\sigma^2_2(s,r,\cdot)   \big\|_{L^2(D)}^{\nu}\,dr\nn\\&
\le C\|b\|_{\C^\gamma}\Gamma_2(t-s)^{1+\frac{(\gamma-1)\kappa_2}{2}}+C\|b\|_{\C^\gamma} \Gamma^{\nu}_1(t-s)^{1+((\frac{\gamma}{2}-\nu)\wedge0)\kappa_1+\nu\delta},
\end{align}
and the integration is valid since  $\frac{(\gamma-1)\kappa_2}{2}>-1$ and $(\frac{\gamma}{2}-\nu)\kappa_1+\nu\delta>-1$ thanks to \eqref{mc31}. Furthermore, 
 \eqref{mc31} implies 
\begin{equation*}
1+\frac{(\gamma-1)\kappa_2}{2}>\frac12;\quad 1+((\frac{\gamma}{2}-\nu)\wedge0)\kappa_1+\nu\delta>\frac12.
\end{equation*}
Hence condition \eqref{con:s1} is satisfied.

We turn to the proof of \eqref{con:s2}. To this end, we fix $(s,u,t)\in\Delta^3_{[S,T]}$ and use \cref{p:formula} to obtain
\begin{equation*}
\begin{aligned}
     \E^s&\delta A_{s,u,t}=\E^s\int_u^t G_{T_0-r}P_{\sigma_1^2(u,r,\cdot)}\big[  b(\E^u Z_1(r,\cdot)+\E^s \psi(r,\cdot))-b(\E^u Z_1(r,\cdot)+\E^u \psi(r,\cdot))\big]\,dr\\&\quad- \E^s\int_u^t G_{T_0-r}P_{\sigma^2_2(u,r,\cdot)}\big[b(\E^u Z_2(r,\cdot)+\E^s \psi(r,\cdot))-b(\E^u Z_2(r,\cdot)+\E^u \psi(r,\cdot))\big]\,dr.
\end{aligned}
\end{equation*}

By triangle inequality,
\begin{equation}\label{eq:Z1Z22ndbnd}
\begin{aligned}
 \|\E^s&\delta A_{s,u,t}\|_{L^2(D)}\leq \E^s\int_u^t \big\|P_{\sigma^2_2(u,r,\cdot)}\big[  b(\E^u Z_1(r,\cdot)+\E^s \psi(r,\cdot))-b(\E^u Z_1(r,\cdot)+\E^u \psi(r,\cdot))\\&\qquad\qquad\qquad\qquad-b(\E^u Z_2(r,\cdot)+\E^s \psi(r,\cdot))+b(\E^u Z_2(r,\cdot)+\E^u \psi(r,\cdot))\big]\big\|_{L^2(D)}\,dr\\&
 +\E^s\int_u^t \big\|P_{\sigma_1^2(u,r,\cdot)}\big[  b(\E^u Z_1(r,\cdot)+\E^s \psi(r,\cdot))-b(\E^u Z_1(r,\cdot)+\E^u \psi(r,\cdot))\big]\\&\qquad\qquad-P_{\sigma^2_2(u,r,\cdot)}\big[  b(\E^u Z_1(r,\cdot)+\E^s \psi(r,\cdot))-b(\E^u Z_1(r,\cdot)+\E^u \psi(r,\cdot))\big]\big\|_{L^2(D)}dr\\&
 =:\E^s\int_u^t I_1(s,u,r)\,dr+\E^s\int_u^t I_2(s,u,r)\,dr.
\end{aligned}
\end{equation}
For the first term, we apply \eqref{ubound} (note that second term therein vanishes), along with \eqref{heatbasic} (with $\gamma_1=2$) to obtain 
for $s\le u\le r\le t$
\begin{align*}
 &|I_1(s,u,r)|\\
 &\leq  \big\|\|P_{\sigma_2^2(u,r,\cdot)}b\|_{\C^2}
 |\E^u \psi(r,\cdot)-\E^s \psi(r,\cdot)||\E^u Z_1(r,\cdot)-\E^u Z_2(r,\cdot)  |\big\|_{L^2(D)}\\&
 \leq C\|b\|_{\C^\gamma}  \|\sigma_2^2(u,r,\cdot)\wedge1)^{ \frac{\gamma-2}{2}  }\|_{L^\infty(D)}    \E^u\| Z_1(r,\cdot)- Z_2(r,\cdot)  \|_{L^\infty(D)}           \big\|\E^u \psi(r,\cdot)-\E^s \psi(r,\cdot)\big\|_{L^2(D)}.
\end{align*}
Assumption \ref{a:main}(iv), along with the Cauchy-Schwarz inequality and \eqref{eq:regsigma1}, yield
\begin{align}\label{lotsfori1}
&\|I_1(s,u,r)\|_{L^m(\Omega)}\nn\\
 &
 \leq C\|b\|_{\C^\gamma} (r-u)^\frac{(\gamma-2)\kappa_2}{2}  \| Z_1(r,\cdot)- Z_2(r,\cdot) \|_{L^{2m}(\Omega;L^\infty(D))}        \big\|\psi(r,\cdot)-\E^s \psi(r,\cdot)\big\|_{L^{2m}(\Omega;L^2(D))}\nn\\
&\le C\Gamma_2\|b\|_{\C^\gamma}[\psi]_{\C^\rho_t L^{2m}_\omega L^2_x} (r-u)^\frac{(\gamma-2)\kappa_2}{2}(t-s)^\rho.
\end{align}

As for the term $I_2$  from \eqref{eq:Z1Z22ndbnd}, we apply \eqref{eq:heat-timeHolderbnd} with   $\gamma_1=1$, to derive
for any ${s\le u\le r \le t}$
\begin{align*}
&|I_2(s,u,r)| \nn\\
&\,\,\le C\|b\|_{\C^\gamma}\big\|\big|\sigma_2^2(u,r,\cdot)-\sigma_1^2(u,r,\cdot)\big|^{\nu}\big(\sigma_2^2\wedge \sigma_1^2\wedge1\big)^{\frac{\gamma-1}{2}-\nu}(u,r,\cdot)\big
 |\E^s \psi(r,\cdot)-\E^u \psi(r,\cdot)\big|\big\|_{L^2(D)}\\
 &\,\,\le C
\|b\|_{\C^\gamma}(r-u)^{(\frac{\gamma-1}{2}-\nu)\kappa_1} \big\|\sigma_2^2(u,r,\cdot)-\sigma_1^2(u,r,\cdot)\big\|^{\nu}_{L^\infty(D)}\big\|
 \E^s \psi(r,\cdot)-\E^u \psi(r,\cdot)\big\|_{L^2(D)},
\end{align*}
where we also applied \eqref{eq:sigma12lb}. Therefore, \eqref{eq:regsigma1} yields
\begin{equation*}
\|I_2(s,u,r)\|_{L^m(\Omega)}
 \leq C\Gamma_1^{\nu}\|b\|_{\C^\gamma} (r-u)^{(\frac{\gamma-1}{2}-\nu)\kappa_1+\nu\delta}(t-s)^\rho[\psi]_{\C^\rho_tL^m_\omega L^2_x}.
\end{equation*}
Combining this with \eqref{lotsfori1} and substituting into \eqref{eq:Z1Z22ndbnd}, we finally get
\begin{align}\label{eq:I32lastbnd}
\|\E^s\delta A_{s,u,t}\|_{L^m(\Omega;L^2(D))}&\leq  C[\psi]_{\C^\rho_tL^{2m}_\omega L^2_x}\|b\|_{\C^\gamma}\Gamma_2  (t-s)^{\frac{(\gamma-2)\kappa_2}{2}+1+\rho}\nn\\
&\phantom{\le}+C[\psi]_{\C^\rho_tL^{2m}_\omega L^2_x}\|b\|_{\C^\gamma} \Gamma_1^{\nu} (t-s)^{(\frac{\gamma-1}{2}-\nu)\kappa_1+\rho+\nu\delta+1},
\end{align}
where we used that $\frac12(\gamma-2)\kappa_2>-1$ (which follows from  \eqref{mc32} since $\rho\le1$) and $(\frac{\gamma-1}{2}-\nu)\kappa_1+\nu\delta>-1$ (which again follows from 
 \eqref{mc32}).
In view of \eqref{mc32}, both exponents on the right-hand side are strictly greater than $1.$  Therefore, condition \eqref{con:s2} holds and the desired estimate \eqref{L12main} follows from \eqref{eq:I321stBnd},  \eqref{eq:I32lastbnd} and  \cref{T:SSLst}.

(ii). We just use directly that $b\in\C^\gamma$ to derive
\begin{align*}
&\bigg\|\int_S^T G_{T_0-r}\big[ b\big(Z_1(r,\cdot)+\psi(r,\cdot)\big)-b\big(Z_2(r,\cdot)+\psi(r,\cdot)\big)       \big]\,dr          \bigg\|_{L^m(\Omega; L^2(D))}\nn\\
&\qquad\leq 
\int_S^T \|b\big(Z_1(r,\cdot)+\psi(r,\cdot)\big)-b\big(Z_2(r,\cdot)+\psi(r,\cdot)\big)\|_{L^m(\Omega; L^2(D))}\,dr\\
&\qquad\leq C\|b\|_{\C^\gamma}
\int_S^T \|Z_1(r,\cdot)-Z_2(r,\cdot)\|_{L^m(\Omega; L^2(D))}^\gamma\,dr\\
&\qquad\le C\|b\|_{\C^\gamma}\Gamma_2^\gamma(T-S).
\end{align*}
This shows  \eqref{L12main'}.
\end{proof}

\subsection{Well-posedness}\label{s:gswp}

In this section we show that equation \eqref{eq:wavemild} has a unique solution. While substantial amount of work has been already done in \cref{l:l13}, it still remains  to construct a contractive map. Here we use a trick that we learned from \cite[Theorem 4.6]{friz2021rough} (note though that while the situation there was quite different, the main ideology is the same). Namely,  as follows from  \cref{lem:aprioribbounded}, the difference between any solution to \eqref{eq:wavemild} and $Z$ lies in $\C_t^{1+\frac{\kappa\gamma}2}L^2_\omega H^1_x([0,1])$. However, the corresponding metric is too strong to establish a contraction property. Therefore, we show contraction on a unit ball in this space (to be more precise: a slight modification of this space), but the contraction is with respect to a different, weaker metric.

Let $T\in(0,1]$, $\tau'\in[0,1]$  be the parameters to be fixed later. Consider a metric space 
\begin{equation*}
X_{\tau',T}:=\{\phi\in\C^{\tau'}_tL^2_\omega H^1_x([0,T]): \phi_0\equiv0\}.
\end{equation*}
Let $b\colon\R\to\R$ be a bounded measurable function. Define a map $\Phi\colon X_{\tau',T}\to X_{\tau',T}$ by
\begin{equation}\label{depphi}
\Phi (\phi)_t:=\int_0^t \Pi_1 S_{t-r} 
 \begin{pmatrix}
0 \\
b(Z(r,\cdot)+\phi(r,\cdot))
\end{pmatrix}\,dr,\quad t\in[0,T].  
\end{equation}
We note that $\Phi$ indeed maps $X_{\tau',T}$ to $X_{\tau',T}$ since $\Phi(\phi)_0=0$ and 
thanks to \cref{a:main}(i), for any $(s,t)\in\Delta_{[0,T]}$ we have $\|\Phi (\phi)_t-\E^s \Phi (\phi)_t\|_{H^1_x}\le C(t-s)\|b\|_{\C^0}$ and hence $\Phi (\phi)\in\C^1_tL^\infty_\omega H^1_x([0,T])\subset \C^{\tau'}_tL^2_\omega H^1_x([0,T])$. 
Now let us  show that for any $\gamma'\in(1,1+\frac{\kappa\gamma}2)$ there exists small enough $T>0$ such that the map  $\Phi$ 
leaves the set 
\begin{equation}\label{ball}
\mB_{\gamma',T}:=\bigg\{\phi\in X_{\tau',T}: \sup_{(s,t)\in\Delta_{[0,T]}}\frac{\|\E^s \|\phi_t-\E^s\phi_t\|_{H^1(D)}\|_{L^\infty(\Omega)}}{|t-s|^{\gamma'}}\le1\bigg\}
\end{equation}
invariant and establish other basic properties of $\Phi$.

\begin{lemma}\label{lem:aprioribbounded}  
Assume that \cref{a:main}(i,ii,iii,v) holds. Let $\gamma\in(0,1)$, $b\in\C^\gamma$, $m\in[1,\infty)$. 
\begin{enumerate}[(i)] 
\item Let $T\in(0,1]$, $\phi\in X_{0,T}$. Then a.s. $\Phi(\phi)$ is a continuous function $[0,T]\to L^2(D)$.
\item
Let $T\in(0,1]$, $\theta\ge0$, $\Gamma>0$, $\phi\in X_{0,T}$. Let $\ell$ be as in part (v) of \cref{a:main}. Suppose that for any $(s,t)\in\Delta_{[0,T]}$ a.s.
\begin{equation}\label{thetacond}
\|\|\phi_t-\E^s\phi_t\|_{H^1(D)}\|_{L^m_\omega|\F_s}\le \Gamma|t-s|^{\theta}.   
\end{equation}
Then there exists $C=C(\kappa,\ell,D)$ such  that for any $(s,t)\in\Delta_{[0,T]}$ we have
\begin{equation}\label{regular}
\|\|\Phi(\phi)_t-\E^s\Phi(\phi)_t\|_{\sp}\|_{L^m_\omega|\F_s}\le C\|b\|_{\C^\gamma}(1+\Gamma^\gamma)(t-s)^{1+\gamma(\theta\wedge\frac\kappa2)}.
\end{equation}
\item Let $u:=Z+\phi$ be any solution to equation \eqref{eq:wavemild}. Suppose that \eqref{condsu} holds. Then there exists a constant $C=C(\|b\|_{\C^\gamma},\gamma,\kappa,\ell,D)>0$ such that for any $(s,t)\in\Delta_{[0,1]}$
\begin{equation}\label{thetacondp}
\| \|\phi_t-\E^s\phi_t\|_{H^1(D)}\|\|_{L^m_\omega|\F_s}\le C|t-s|^{1+\frac{\kappa\gamma}2}.   
\end{equation}

\item Suppose that \eqref{condsu} holds. For any $\gamma'\in(1,1+\frac{\kappa\gamma}2)$ there exists small enough $T_0=T_0(\|b\|_{\C^\gamma},\gamma,\gamma',\kappa,\ell,D)>0$ such that 
for any $T\in(0,T_0)$ and any solution $u:=Z+\phi$  to equation \eqref{eq:wavemild}
\begin{equation}\label{phiinv}
\Phi(\mB_{\gamma',T})\subset   \mB_{\gamma',T}\quad \text{and}\quad \phi\in\mB_{\gamma',T}.   
\end{equation}
\end{enumerate}
\end{lemma}  

\begin{proof}
(i). Let $(s,t)\in\Delta_{[0,T]}$, $\phi\in X_{0,T}$. Then by definition of $\Phi$ and \eqref{semip}, \eqref{semipco} we have
\begin{align*}
\|\Phi(\phi)_t-\Phi(\phi)_s\|_{L^2(D)}&\le \int_s^t \Bigl\|\Pi_1 S_{t-r} 
 \begin{pmatrix}
0 \\
b(Z(r,\cdot)+\phi(r,\cdot))
\end{pmatrix}(x)\Bigr\|_{L^2(D)}\,dr\\
&\phantom{\le}+\int_0^s
\Bigl\|\Pi_1 (S_{t-r}-S_{s-r})
 \begin{pmatrix}
0 \\
b(Z(r,\cdot)+\phi(r,\cdot))
\end{pmatrix}(x)\Bigr\|_{L^2(D)}\,dr\\
&\le C|t-s|\|b\|_{\C^0}+C (t-s)^\delta\int_0^s \|
b(Z(r,\cdot)+\phi(r,\cdot))\|_{L^2(D)}\,dr\\
&\le C|t-s|^\delta\|b\|_{\C^0}
\end{align*}
for $C=C(D)>0$. 
Hence $\Phi(\phi)$ is continuous $[0,T]\to L^2(D)$.

(ii). Fix $T\in(0,1]$, $\phi\in X_{0,T}$. 
Note that for $(s,t)\in\Delta_{[0,T]}$ the random variable 
\begin{align*}
\wt\Phi_{s,t}&:=\int_0^s   \Pi_1 S_{t-r}
 \begin{pmatrix}
0 \\
b(Z(r,\cdot)+\phi(r,\cdot))
\end{pmatrix}(x)\,dr\\
&\phantom{:=}+\int_s^t    \Pi_1 S_{t-r}
 \begin{pmatrix}
0 \\
b(\E^sZ(r,\cdot)+\E^s\phi(r,\cdot))
\end{pmatrix}(x)\,dr
\end{align*}
is   $\F_s$-measurable. Hence, using \eqref{condexp2} and then \eqref{semip}, we derive
\begin{align}\label{firststepr}
&\|\|\Phi(\phi)_t-\E^s\Phi(\phi)_t\|_{\sp}\|_{L^m_\omega|\F_s}\nn\\
&\quad\le
2\|\|\Phi(\phi)_t-\wt\Phi_{s,t}\|_{\sp}\|_{L^m_\omega|\F_s}\nn\\
&\quad\le 2  \Bigl\|\Bigl\|    \int_s^t  \Pi_1 S_{t-r}
 \begin{pmatrix}
0 \\
b(Z(r,\cdot)+\phi(r,\cdot))-b(\E^sZ(r,\cdot)+\E^s\phi(r,\cdot))
\end{pmatrix}\,dr\Bigr\|_{\sp}\Bigr\|_{L^m_\omega|\F_s}\nn\\
&\quad\le C     \int_s^t \bigl\|\bigl\| b(Z(r,\cdot)+\phi(r,\cdot))-b(\E^sZ(r,\cdot)+\E^s\phi(r,\cdot))\bigr\|_{\spm}\bigr\|_{L^m_\omega|\F_s}\,dr\nn\\
&\quad\le C \|b\|_{\C^\gamma}    \int_s^t \bigl\|\bigl\| |Z(r,\cdot)-\E^s Z(r,\cdot)|^\gamma+|\phi(r,\cdot)-\E^s\phi(r,\cdot)|^\gamma \bigr\|_{\spm}\wedge1\bigr\|_{L^m_\omega|\F_s}\,dr
\end{align}
for $C=C(D)>0$. 

If $t-s\ge\ell$, then there is nothing to prove. Indeed, in this case \eqref{firststepr} implies 
\begin{align*}
\|\|\Phi(\phi)_t-\E^s\Phi(\phi)_t\|_{\sp}\|_{L^m_\omega|\F_s}&\le
C \|b\|_{\C^\gamma}|t-s|\le C \|b\|_{\C^\gamma}|t-s|^{1+\gamma(\theta\wedge\frac\kappa2)}\ell^{-\gamma(\theta\wedge\frac\kappa2)}\\
&= C \|b\|_{\C^\gamma}|t-s|^{1+\gamma(\theta\wedge\frac\kappa2)}
\end{align*}
for $C=C(\kappa,\ell,D)$, which is the desired bound. Otherwise, we note that thanks to parts (iii,v) of \cref{a:main} we get for any $0\le s\le r\le t$
\begin{align*}
&\bigl\|   \bigl\| |Z(r,\cdot)-\E^s Z(r,\cdot)|^\gamma+|\phi(r,\cdot)-\E^s\phi(r,\cdot)|^\gamma \bigr\|_{\spm}\bigr\|_{L^m_\omega|\F_s}\\
&\quad\le 
C\| \|Z(r,\cdot)-\E^sZ(r,\cdot)\|_{\spm}\|_{L^m_\omega|\F_s}^\gamma
+
C\|   \|\phi(r,\cdot)-\E^s\phi(r,\cdot)\|_{\spm}\|_{L^m_\omega|\F_s}^\gamma\\
&\quad\le C|t-s|^{\frac{\kappa\gamma}2}+C\Gamma^\gamma|t-s|^{\gamma\theta}
\end{align*}
for $C=C(D)$.
Substituting this into \eqref{firststepr}, we finally get \eqref{regular}.

(iii). 
First of all we note that the sequence $\theta_0=0$, $\theta_n=1+\gamma(\theta_{n-1}\wedge \frac\kappa2)$, $n\in\N$, reaches the value $1+\frac{\kappa\gamma}2$ in finitely many steps. This follows from the fact that $\kappa<\frac1{1-\gamma}$ by \eqref{condsu}, and therefore $\frac1{1-\gamma}>1+ \frac{\kappa\gamma}2$.

Since the function $b$ is bounded, it is clear that $\phi$ satisfies \eqref{thetacondp} with $\theta_0:=0$ in place of $1+\frac{\kappa\gamma}2$ in the right-hand side. Since $Z+\phi$ is a solution to \eqref{eq:wavemild}, we see that $\Phi(\phi)=\phi$. Hence, applying \eqref{regular}, we get for any $(s,t)\in\Delta_{[0,1]}$
\begin{equation*}
\|\|\phi_t-\E^s\phi_t\|_{\sp}\|_{L^m_\omega|\F_s}=\|\|\Phi(\phi)_t-\E^s\Phi(\phi)_t\|_{\sp}\|_{L^m_\omega|\F_s}\le C(t-s)^{\theta_1},
\end{equation*}
where $\theta_1:=1+\gamma(\theta_0\wedge\frac\kappa2)$ and $C=C(\|b\|_{\C^\gamma},\ell,D)>0$. Iterating this procedure finitely many times, we get \eqref{thetacondp}.

(iv). Fix $\gamma'\in(1,1+\frac{\kappa\gamma}2)$. Let $T>0$ and let  $\phi\in \mB_{\gamma',T}$. Then by part (ii) applied with $m=1$, $\Gamma=1$ and $\theta=\gamma'$ we have for any $(s,t)\in\Delta_{[0,T]}$
\begin{equation}\label{boundg}
\E^s\|\Phi(\phi)_t-\E^s\Phi(\phi)_t\|_{\sp}\le C\|b\|_{\C^\gamma}(t-s)^{1+\gamma(\gamma'\wedge\frac\kappa2)}\le C\|b\|_{\C^\gamma}(t-s)^{\gamma'}T^{
1+\gamma(\gamma'\wedge\frac\kappa2)-\gamma'},
\end{equation}
for $C=C(\kappa,\ell,D)>0$. Here we used  the positivity of the exponent 
\begin{equation}\label{expg}
1+\gamma(\gamma'\wedge\frac\kappa2)-\gamma'>0.
\end{equation}
Indeed, if $\gamma'\ge\frac\kappa2$, then the left-hand side of \eqref{expg} is $1+\gamma\frac\kappa2-\gamma'$ which is strictly bigger than $0$ by assumption. Otherwise, the left-hand side of \eqref{expg} is $1+\gamma'(\gamma-1)$ and using that $\kappa(\gamma-1)>-1$ by 
\eqref{condsu}, we get
\begin{equation*}
1+\gamma'(\gamma-1)>1+(1+\frac{\kappa\gamma}{2})(\gamma-1)>1+\gamma-1-\frac\gamma2=\frac\gamma2>0
\end{equation*}
and thus \eqref{expg} holds. Therefore, by taking $T=T(\|b\|_{\C^\gamma},\gamma,\gamma',\kappa,\ell,D)>0$ small enough we get from \eqref{boundg} and \eqref{expg}
\begin{equation*}
\sup_{(s,t)\in\Delta_{[0,T]}}\frac{\E^s\|\Phi(\phi)_t-\E^s\Phi(\phi)_t\|_{\sp}}{|t-s|^{\gamma'}}\le1
\end{equation*}
and hence the first part of \eqref{phiinv} is satisfied.

To show the second part of \eqref{phiinv}, we note that \eqref{thetacondp} with $m=1$ implies 
\begin{equation*}
\E^s\|\phi_t-\E^s\phi_t\|_{\sp}\le C(t-s)^{\gamma'}T^{
1+\frac{\kappa\gamma}2-\gamma'},\quad (s,t)\in\Delta_{[0,T]}
\end{equation*}
for $C=C(\|b\|_{\C^\gamma},\gamma,\kappa,\ell,D)>0$.
Picking now $T=T(\|b\|_{\C^\gamma},\gamma,\gamma',\kappa,\ell,D)>0$ small enough, we get $\phi\in\mB_{\gamma',T}$.
\end{proof}

Now we have all the ingredients to show well-posedness of equation \eqref{eq:wavemild}.

\begin{proof}[Proof of \cref{l:genuniq}]

\textbf{Step 1: setting  the stage}. Fix the parameters ${\gamma'\in(1,1+\frac{\kappa\gamma}2)}$ and
${\tau'\in(0,1+\frac{\kappa(\gamma-1)}2)}$ such that
\begin{equation}\label{gammaprime}
\frac{\kappa(\gamma-2)}2+\gamma'>0\quad\text{and}\quad 
\frac{\kappa(\gamma-1)}2+\tau'>0.
\end{equation}
Indeed, this is possible since 
\begin{equation*}
\frac{\kappa(\gamma-2)}2+1+\frac{\kappa\gamma}2>0 
\quad\text{and}\quad\frac{\kappa(\gamma-1)}2+1+\frac{\kappa(\gamma-1)}2>0
\end{equation*}
thanks to \eqref{condsu}. For this $\gamma'$ we fix $T_0>0$ so that \eqref{phiinv} holds. Let $T\in(0,T_0)$ be a parameter to be chosen later. 
We consider the  metric space 
\begin{equation*}
X_{\tau',T}:=\{\phi\in\C^{\tau'}_tL^2_\omega H^1_x([0,T]): \phi_0\equiv0\}.
\end{equation*}
and a ball $\mB_{\gamma',T}$ as defined in \eqref{ball}.

\textbf{Step 2: the ball $\mB_{\gamma',T}$ is nonempty and closed}. It is obvious that $\mB_{\gamma',T}$ is nonempty: indeed, the function $\phi\equiv0$ belongs to $\mB_{\gamma',T}$. Next, let $(\phi_n)_{n\in\Z_+}$ be a sequence of functions converging to $\phi$ in $X_{\tau',T}$ such that $\phi_n\in\mB_{\gamma',T}$. Then for each fixed $(s,t)\in\Delta_{[0,T]}$ we have 
\begin{equation*}
\lim_{n\to\infty}\|(\phi_n(t)-\phi(t))-\E^s[(\phi_n(t)-\phi(t)] \|_{L^2(\Omega;H^1(D))}=0.
\end{equation*}
By passing to a subsequence, if necessary, we get
that $\phi_n(t)-\E^s \phi_n(t)$ converges to  
$\phi(t)-\E^s \phi(t)$ in $H^1(D)$ a.s as $n\to\infty$. Hence, by the conditional Fatou's lemma, we conclude 
\begin{equation*}
\E^s\|\phi(t)-\E^s\phi(t)\|_{H^1(D)}\le\liminf_{n\to\infty}
\E^s\|\phi_n(t)-\E^s\phi_n(t)\|_{H^1(D)}\le |t-s|^{\gamma'}.
\end{equation*}
Thus, $\phi\in\mB_{\gamma',T}$ and therefore the ball $\mB_{\gamma',T}$ is closed in $X_{\tau',T}$.

\textbf{Step 3: contraction}. Let now $\phi,\psi\in  
\mB_{\gamma',T}$. We apply  \cref{l:l13} with $E=H=H^1(D), \rho=\gamma'$, $\Gamma_1=1$, $\tau=\tau',$    $ L_r(\cdot)=\Pi_1S_{T-r}(0,\cdot): L^2(D)\rightarrow H^1(D)$, for $r\in[0, T]$, and $L_r\equiv 0$ for $r\in[T,1]$ (and $\Gamma=C$ as in  \cref{a:main}(i)). We emphasize again that condition \eqref{keything} is true since $d\leq 4$.
Note that condition \eqref{mc} is satisfied due to our choice of $\gamma'$, $\tau'$ in \eqref{gammaprime} and standing assumption \eqref{condsu}. We get for any $(s,t)\in\Delta_{[0,T]}$
\begin{align}\label{phiphi}
&\Bigl \| \int_s^t  \Pi_1 S_{t-r} 
\begin{pmatrix}
0 \\
b(Z(r,\cdot)+\phi(r,\cdot))-b(Z(r,\cdot)+\psi(r,\cdot))
\end{pmatrix}\,dr\Bigr\|_{L^2(\Omega;\sp)}\nn\\
&\quad\le
 C \|b\|_{\C^\gamma}(t-s)^{1+\frac{\kappa(\gamma-1)}2} \|\phi-\psi\|_{\C^0_tL^2_\omega H^1_x([0,T])}\nn\\
&\quad\phantom{\le}+C\|b\|_{\C^\gamma}  (t-s)^{1+\frac{\kappa(\gamma-1)}2+\tau'}[\phi-\psi]_{\C^{\tau'}_tL^2_\omega L^2_x([0,T])}\nn\\
&\quad\le C \|b\|_{\C^\gamma}(t-s)^{1+\frac{\kappa(\gamma-1)}2}\|\phi-\psi\|_{\C^{\tau'}_tL^2_\omega H^1_x([0,T])},
\end{align}
for $C=C(\gamma,\gamma',\kappa,\tau',d,D)>0$. Taking  in \eqref{phiphi} $s=0$, we get after taking the supremum over $t\in[0,T]$
\begin{equation}\label{newsup}
\|\Phi(\phi)-\Phi(\psi)\|_{\C^0_tL^2_\omega H^1_x([0,T])}\le C\|b\|_{\C^\gamma} T^{1+\frac{\kappa(\gamma-1)}2}\|\phi-\psi\|_{\C^{\tau'}_tL^2_\omega H^1_x([0,T])}.
\end{equation}
Note, that for $(s,t)\in\Delta_{[0,T]}$ the random variable 
\begin{equation*}
\wt\Phi_{s,t}:=\int_0^s   \Pi_1 S_{t-r}
 \begin{pmatrix}
0 \\
b(Z(r,\cdot)+\phi(r,\cdot))-
b(Z(r,\cdot)+\psi(r,\cdot))
\end{pmatrix}(x)\,dr
\end{equation*}
is   $\F_s$-measurable. Hence, it follows from  \eqref{condexp1} and the definition of the map $\Phi$ in \eqref{depphi} that for any 
 $(s,t)\in\Delta_{[0,T]}$
\begin{align*}
&\|\Phi(\phi)_t-\Phi(\psi)_t-\E^s [\Phi(\phi)_t-\Phi(\psi)_t]\|_{L^2(\Omega;\sp)}\nn\\
&\,\,\,\le 2\|\Phi(\phi)_t-\Phi(\psi)_t-\wt\Phi_{s,t}\|_{L^2(\Omega;\sp)}\nn\\
&\,\,\, =   2\Bigl \| \int_s^t  \Pi_1 S_{t-r} 
\begin{pmatrix}
0 \\
b(Z(r,\cdot)+\phi(r,\cdot))-b(Z(r,\cdot)+\psi(r,\cdot))
\end{pmatrix}\,dr\Bigr\|_{L^2(\Omega;\sp)}\\
&\le C \|b\|_{\C^\gamma}(t-s)^{1+\frac{\kappa(\gamma-1)}2}\|\phi-\psi\|_{\C^{\tau'}_tL^2_\omega H^1_x([0,T])},
\end{align*}
where the last inequality follows from \eqref{phiphi}.
Dividing both sides of the equation by $(t-s)^{\tau'}$ and  taking the supremum over ${(s,t)\in\Delta_{[0,T]}}$, we get
\begin{equation*}
[\Phi(\psi)-\Phi(\phi)]_{\C^{\tau'}_tL^2_\omega H^1_x([0,T])}\le   C \|b\|_{\C^\gamma}T^{1+\frac{\kappa(\gamma-1)}2-\tau'}\|\phi-\psi\|_{\C^{\tau'}_tL^2_\omega H^1_x([0,T])}.
\end{equation*}
A combination of this with \eqref{newsup} leads to 
\begin{equation*}
\|\Phi(\psi)-\Phi(\phi)\|_{\C^{\tau'}_tL^2_\omega H^1_x([0,T])}\le   C\|b\|_{\C^\gamma}T^{1+\frac{\kappa(\gamma-1)}2-\tau'}\|\phi-\psi\|_{\C^{\tau'}_tL^2_\omega H^1_x([0,T])}.
\end{equation*}
for $C=C(\gamma,\gamma',\kappa,\tau',d,D)>0$. Since
$1+\frac{\kappa(\gamma-1)}2-\tau'>0$ due to our choice of $\tau'$, we see that there exists some $T\in(0,T_0)$ such that 
\begin{equation*}
\|\Phi(\psi)-\Phi(\phi)\|_{\C^{\tau'}_tL^2_\omega H^1_x([0,T])}\le   \frac12\|\phi-\psi\|_{\C^{\tau'}_tL^2_\omega H^1_x([0,T])}.
\end{equation*}

\textbf{Step 4: local well-posedness}. Thus, we have constructed a mapping $\Phi\colon X_{\tau',T}\to X_{\tau',T}$ which is a contraction of $\mathcal B_{\gamma',T}$ into itself (recall \eqref{phiinv}). Hence, by the Banach fixed-point theorem there exists a unique $\phi\in \mB_{\gamma',T}$ such that $\Phi(\phi)=\phi$. Furthermore, by \cref{lem:aprioribbounded}(i), $\Phi(\phi):[0,T]\to L^2(D)$ is  continuous.

By definition of $\Phi$, we see that $u:=Z+\Phi(\phi)$ solves equation \eqref{eq:wavemild} on $[0,T]$ (note that $\Phi(\phi)$ is adapted since any element of $X_{\tau',T}$ is adapted). If $v:=Z+\psi$ is another solution to  \eqref{eq:wavemild} on $[0,T]$, then $\Phi(\psi)=\psi$ and by \eqref{phiinv} we have $\psi\in\mB_{\gamma',T}$. Hence  $\psi=\phi$ a.s.
on $[0,T]$. Therefore, $v=u$ a.s. on $[0,T]$.

\textbf{Step 5: conclusion}. It remains to show that well-posedness on $[0,T]$ implies well-posedness on $[0,1]$. We proceed inductively. Suppose that we have already established well-posedness on $[0,nT]$, $n\in\N$. Let us show well-posedness on $[0,(n+1)T]$.

Thus, let $(u_t)_{t\in[0,nT]}$ be the unique solution of \eqref{eq:wavemild} on $[0,nT]$.
For $t\in[0,T]$ consider the filtration $\wt\F_t:=\F_{nT+t}$, the noise 
\begin{equation*}
\wt Z(t,x):=Z(nT+t,x)+\int_{0}^{nT}\Pi_1 S_{nT+t-r} 
 \begin{pmatrix}
0 \\
b( u(r,\cdot))
\end{pmatrix}(x)\,dr,\quad t\in[0,T], x\in D,
\end{equation*}
and the equation
\begin{equation}\label{eq:newwave}
\wt u(t,x)=\int_{0}^t\Pi_1  S_{t-r} 
 \begin{pmatrix}
0 \\
b(\wt u(r,\cdot))
\end{pmatrix}(x)\,dr +\wt Z(t,x),\quad x\in D, t\in[0,T].
\end{equation}
We see that the  semigroup $( S_t)$, the filtration $(\wt \F_t)$ and the noise $\wt Z$
satisfy \cref{a:main} with exactly the same parameters as the original $(S_t)$, $(\F_t)$, and $Z$. Indeed,  for any $(s,t)\in\Delta_{[0,T]}$
\begin{equation*}
\wt Z(t,x)-\E[\wt Z(t,x)|\wt\F_s]=
 Z(nT+t,x)-\E[ Z(nT+t,x)|\F_{nT+s}]
\end{equation*}
This implies that $\wt Z(t)-\E[\wt Z(t)|\wt\F_s]$ is independent of $\wt \F_s=\F_{nT+s}$ and that conditions \eqref{varv} and \eqref{large} hold for 
$\wt Z$ with the same $C,\ell,\kappa$ as for $Z$.
Since the constant $T$ from Step 4 depends only on the noise only through  $\|b\|_{\C^\gamma}$ and other parameters, it follows that \eqref{eq:newwave}
has a unique  solution $\wt u$ on $[0,T]$. 

Now, if we extend $u$ by putting  $u(t):=\wt u(t-nT)$ for $t\in[nT,(n+1)T]$, we see that $(u(t))_{t\in[0,(n+1)T]}$ solves \eqref{eq:wavemild} on $[0, (n+1)T]$ since for $t\in[nT,(n+1)T]$
\begin{align*}
u(t,x)&=\wt  u(t-nT,x) =\int_{0}^{t-nT}\Pi_1  S_{t-nT-r} 
 \begin{pmatrix}
0 \\
b( u(r+nT,\cdot))
\end{pmatrix}(x)\,dr +\wt Z(t- n T,x)\\
&=\int_{nT}^{t}\Pi_1  S_{t-r} 
 \begin{pmatrix}
0 \\
b( u(r,\cdot))
\end{pmatrix}(x)\,dr + Z(t,x)+\int_0^{nT}\Pi_1  S_{t-r} 
 \begin{pmatrix}
0 \\
b( u(r,\cdot))
\end{pmatrix}(x)\,dr\\
&=\int_{0}^{t}\Pi_1  S_{t-r} 
 \begin{pmatrix}
0 \\
b( u(r,\cdot))
\end{pmatrix}(x)\,dr + Z(t,x).
\end{align*}
Therefore, \eqref{eq:wavemild} has a solution on $[0,(n+1)T].$

We show uniqueness similarly. If $v(t)_{t\in[0,(n+1)T]}$ is another solution to \eqref{eq:wavemild}, then $u(t)=v(t)$ a.s. for any $t\in[0,nT]$ by the induction hypothesis. As above, it follows that $\wt v(t):=v(t+nT)$, $t\in[0,T]$, solves \eqref{eq:newwave}, and hence by uniqueness for \eqref{eq:newwave} and the definition of $u$ on $[nT,(n+1)T]$ we have for any $t\in[nT,(n+1)T]$
\begin{equation*}
v(t)=\wt v(t-nT)=\wt u(t-nT)=u(t).
\end{equation*}
Hence $v(t)=u(t)$ a.s. for any $t\in[0, (n+1)T]$ and uniqueness holds.

Repeating this procedure finitely many times, we get that equation \eqref{eq:wavemild} has a unique solution on $[0,1]$.
\end{proof}

\subsection{Tightness}\label{s:gt}

In this section we prove a tightness bound (\cref{l:genexist}), which is crucial for establishing weak existence for \eqref{wave} and \eqref{damped}. Our main tool will be \cref{l:ubound}. We begin by presenting some corollaries of it.

\begin{corollary}\label{c:ubound} 
Assume that all conditions of \cref{l:genexist} holds. Suppose that $\gamma<0$.
Let $\rho>0$.
Assume  that
\begin{equation}\label{latemc}
\gamma>-\frac1{\kappa};\quad  \frac{\kappa(\gamma-1)}2+(\rho\wedge1)>0.
\end{equation}
Let $f$ be a bounded continuous  function.
Then for any  $0\le S\le T\le T_1\le1$ %\le T_2\le 1$ 
there exists a constant $C=C(\gamma,\kappa,\rho,d,m, D)>0$ such that the following holds:
\begin{align}\label{mainresultcc}
&\Bigl \|\int_S^T  L_{T_1-r}[ 
f(Z(r,\cdot)+\phi(r,\cdot))]\,dr\Bigr\|_{L^m(\Omega;H)}\nn\\
&\qquad\le C\Gamma\|f\|_{\C^\gamma}(T-S)^{1+\frac{\kappa\gamma}{2}}\Bigl(1+    [\phi]_{\C^\rho_t L^m_\omega L^2_x([S,T])}(T-S)^{\rho-\frac{\kappa}2}\Bigr).
\end{align}
\end{corollary}
\begin{proof} 
We apply  \cref{l:ubound} with the following parameters: $f$ in place of $b$, $n=m$, $p=2$, $E=H$,  $L_{T_1-r}$ in place of $L_r$ for $r\in[0,T_1)$ (and $L_r\equiv 0$ for $r\in[T_1,1]$), $\Gamma_1=[\phi ]_{\C^\rho_t L^m_\omega L^2_x([S,T])}$ (provided that the latter is finite; otherwise the desired estimate holds trivially). Inequality \eqref{mainresultcc}  follows now immediately from \eqref{lmainresult}, taking into account \eqref{condexp3}. 
\end{proof}

\begin{remark}\label{rem:TightnessgammaPositive} The bound in the previous corollary holds trivially when $\gamma=0$. Indeed, condition \eqref{newcondL} implies \begin{align*}
\Bigl\|\int_S^T  L_{T_1-r} [
f(Z(r,\cdot)+\phi(r,\cdot))
]\,dr\Bigr\|_{H}\le C\Gamma\|f\|_{\C^0}(T-S).
\end{align*}
for $C=C(D)>0$.
\end{remark}

In the next lemma we establish an a priori bound. Namely, we show that, locally on time intervals of small length, the conditional H\"older seminorm of solutions minus noise can be bounded from above by the $\C^\gamma$ norm of the nonlinearity. Even though $b$ is assumed to be a bounded continuous function, the right-hand side of the a priori bound will depend only on $\C^\gamma$ norm of $b$ and $\gamma$ might be negative.

\begin{lemma}\label{cor:LocCondAPE}
Assume that all conditions of \cref{l:genexist} hold.
Let $f\colon\R\to\R$ be a bounded continuous  function. 
Suppose that 
\begin{equation}\label{agamma}
\gamma>(\frac12-\frac1\kappa)\wedge0;\quad \|b\|_{\C^\gamma}\le M.
\end{equation}
Let $u=Z+\phi$, where $\phi$ satisfies \eqref{phiconditionz}. If 
\begin{equation}\label{normfin}
[\phi]_{\C^{1+\frac{\gamma\kappa}2}_t L^m_\omega L^2_x([0,1])}<\infty,
\end{equation}
then there exist constants $C=C(\Gamma,\gamma, \kappa, d, m, D,M)$,
$\ell_0=\ell_0(\Gamma,\gamma, \kappa, d, m, D, M)$ such that
for any $(s,t)\in\Delta_{[0,1]}$ with $t-s\le \ell_0$, $T\in[t,1]$ we have
\begin{align}\label{bou1}
\Bigl\|\int_s^t L_{T-r}[
f(u(r,\cdot))]\,dr  \Bigr\|_{L^m(\Omega;H)}&\leq 
 C\|f\|_{\C^\gamma}(t-s)^{1+\frac{\kappa(\gamma\wedge0)}2};\\
\label{eq:apriori}
[u-Z]_{\C^{1+\frac{\kappa(\gamma\wedge0)}2}_t L^m_\omega H_x([s,t])}&\le C\|b\|_{\C^\gamma}.
\end{align}
\end{lemma}

\begin{proof}
If $\gamma\ge0$, then both estimates \eqref{bou1} and \eqref{eq:apriori} trivially hold thanks to \cref{rem:TightnessgammaPositive}. Therefore, we concentrate on the case $\gamma<0$. 

Fix $m\ge2$. Denote $b^n:=P_{\frac1n}b$.  We begin by applying  \cref{c:ubound} with $\rho:=1+\frac{\gamma\kappa}{2}<1$ 
(note that condition \eqref{latemc} of \cref{c:ubound} holds for such choice of $\rho$ thanks to our assumption \eqref{agamma}). We get for
any $(s,t)\in\Delta_{[0,1]}$, $T\in[t,1]$
\begin{align}\label{bou}
&\Bigl\|\int_s^t L_{T-r}[
f(Z(r,\cdot)+\phi(r,\cdot))]
\,dr    \Bigr\|_{L^m(\Omega;H)}\nn\\
&\qquad\leq 
 C\Gamma\|f\|_{\C^\gamma}(t-s)^{1+\frac{\kappa\gamma}2}+  C\Gamma\|f\|_{\C^\gamma}[\phi]_{\C^{1+\frac{\gamma\kappa}{2}}_t L^m_\omega L^2_x([s,t])}(t-s)^{2+\kappa\gamma-\frac\kappa2},
\end{align}
where $C=C(\gamma,\kappa,d,m,D)>0$.

In particular this implies that 
\begin{equation*}
\sup_{n\in\N}\Bigl\|\int_0^t L_{T-r}[
b^n(Z(r,\cdot)+\phi(r,\cdot))]
\,dr    \Bigr\|_{L^2(\Omega;H)}<\infty.
\end{equation*}
Therefore, using first \cref{p:allcond}(iv) and then \cref{p:allcond}(iii) with 
 \begin{equation*}
Y:=\wt\phi^n_{s,t}:=\int_0^s L_{t-r}[
b^n(Z(r,\cdot)+\phi(r,\cdot))]\,dr,
\end{equation*}
we derive for any $(s,t)\in\Delta_{[0,1]}$
\begin{align}\label{newnexta}
&\|\phi(t,\cdot)-\E^s\phi(t,\cdot)\|_{L^m(\Omega;H)}\nn\\
&\quad\le \limsup_{n\to\infty}
\Bigl\|\int_0^t L_{t-r}[
b^n(Z(r,\cdot)+\phi(r,\cdot))]
\,dr-\E^s \int_0^t L_{t-r}[
b^n(Z(r,\cdot)+\phi(r,\cdot))]
\,dr\Bigr\|_{L^m(\Omega;H)}
\nn\\
&\quad\le C\limsup_{n\to\infty}
\Bigl\|\int_0^t L_{t-r}[
b^n(Z(r,\cdot)+\phi(r,\cdot))]
\,dr-\wt\phi^n_{s,t}\Bigr\|_{L^m(\Omega;H)}\nn\\
&\quad\le  C\limsup_{n\to\infty}
\Bigl\|\int_s^t L_{t-r}[
b^n(Z(r,\cdot)+\phi(r,\cdot))]
\,dr\Bigr\|_{L^m(\Omega;H)}\nn\\
&\quad\le  C\Gamma\|b\|_{\C^\gamma}(t-s)^{1+\frac{\kappa\gamma}2}+  C\Gamma\|b\|_{\C^\gamma}[\phi]_{\C^{1+\frac{\gamma\kappa}{2}}_t L^m_\omega L^2_x([s,t])}(t-s)^{2+\kappa\gamma-\frac\kappa2},
\end{align}
for $C=C(\gamma,\kappa,d,m,D)>0$, where in the last inequality we applied  \eqref{bou}  with $f=b^n$.

Let now $\ell_0>0$ be a parameter to be fixed later. Let $S\in [0,1-\ell_0]$. Then  dividing the left- and right-hand sides of \eqref{newnexta} by $(t-s)^{1+\frac{\kappa\gamma}2}$ (note that the exponent $1+\frac{\kappa\gamma}2$ is positive by \eqref{agamma}) and taking supremum over all $(s,t)\in\Delta_{[S, S+\ell_0]}$ we get 
\begin{equation}\label{bou2}
[\phi]_{\C^{1+\frac{\kappa\gamma}2}_t L^m_\omega H_x([S, S+\ell_0])}\le C_0\Gamma\|b\|_{\C^\gamma}+C_0\Gamma M[\phi]_{\C_t^{1+\frac{\kappa\gamma}2} L^m_\omega L^2_x([S,S+\ell_0])}\ell_0^{1+\frac{\kappa(\gamma-1)}2},
\end{equation}
where $C_0=C_0(\gamma,\kappa,d,m,D)>0$.
Choose now $\ell_0=\ell_0(\Gamma,\gamma,\kappa,d,m,D,M)\in(0,1)$ small enough such that 
\begin{equation*}
C_0\Gamma M\ell_0^{1+\frac{\kappa(\gamma-1)}2}\leq\frac{1}{2}.  
\end{equation*}
Then recalling that $[\phi]_{\C_t^{1+\frac{\kappa\gamma}2} L^m_\omega L^2_x([S,S+\ell_0])}<\infty$ by \eqref{normfin}, we see from the embedding $H\hookrightarrow L^2(D)$ and \eqref{bou2} that
\begin{equation*}
[\phi]_{\C_t^{1+\frac{\kappa\gamma}2} L^m_\omega H_x([S, S+\ell_0])}\leq C\|b\|_{\C^\gamma}, 
\end{equation*}
for $C=C(\Gamma,\gamma,\kappa,d,m,D,M)>0$
which is \eqref{eq:apriori}. Substituting this back into \eqref{bou} we get the desired bound \eqref{bou1}. 
\end{proof}

We are ready now to prove \cref{l:genexist} and establish a global a priori estimate on the conditional and the unconditional H\"older seminorms. The proof relies on the temporal regularity estimate from  \cref{cor:LocCondAPE}, applied at sufficiently small time intervals.

\begin{proof}[Proof of \cref{l:genexist}]
If $\gamma\ge0$, then the conclusion of the lemma trivially follows from \cref{rem:TightnessgammaPositive}. Therefore, we assume from now that $\gamma<0$.

(i). Let $(S,T)\in\Delta_{[0,1]}$. Let $\ell_0>0$ be as in \cref{cor:LocCondAPE}. Consider a partition $\{S=:s_0<\dots<s_n:=T\},$ with $s_k:=S+\frac{k}{n}(T-S)$ and $n=\lceil 1/\ell_0\rceil$. Then  $s_{k+1}-s_k=\frac{T-S}{n}\le\ell_0$ and we get by \eqref{bou1}
\begin{align*} 
\Bigl\|\int_S^T L_{T-r}[
f(u(r,\cdot))]\,dr\Bigr\|_{L^m(\Omega;H)}&\le C \sum_{k=0}^{n-1}
\Bigl\|\int_{s_k}^{s_{k+1}} L_{T-r}[
f(u(r,\cdot))]
\,dr\Bigr\|_{L^m(\Omega;H)}\\
&\le C \|f\|_{\C^\gamma} (T-S)^{1+\frac{\kappa(\gamma\wedge0)}2},
\end{align*}
for $C=C(\Gamma,\gamma,\kappa,d,m,D,M)>0$. This implies \eqref{eq:globalap1}.

(ii) Follows from (i) by taking $f=P_{\frac1n}b$ and using the inequality 
\begin{equation*}
\|\phi_T-\E^S\phi_T\|_{L^m(\Omega;H)}\le C \limsup_{n\to\infty}
\Bigl\|\int_S^T L_{T-r}[
P_{\frac1n}b(u(r,\cdot))]\,dr\Bigr\|_{L^m(\Omega;H)}
\end{equation*}
for $C>0$ valid thanks to \cref{p:allcond}(iv,iii).
\end{proof}

\begin{proof}[Proof of \cref{secholder}]

Define 
\begin{equation*}
\psi(t):=\int_0^t\Pi_1S_{t-r}\begin{pmatrix}
0 \\
f(Z(r,\cdot)+\phi(r,\cdot))
\end{pmatrix}\,dr,
\end{equation*}
where $\phi=u-Z$ and satisfies \eqref{phiconditionz} with $L_t:=\Pi_1S_t(0,\cdot)$.

Note that for any $(s,t)\in\Delta_{[0, 1]}$, we have  
\begin{align}
\label{eq:psincrement}
\psi(t,\cdot)-\psi(s,\cdot)&=\int_s^t\Pi_1S_{t-r}\begin{pmatrix}
0 \\
f(Z(r,\cdot)+\phi(r,\cdot))
\end{pmatrix}\,dr \nn\\&\phantom{=}
+\int_0^s\Pi_1\big(S_{t-r}-S_{s-r}\big)\begin{pmatrix}
0 \\
f(Z(r,\cdot)+\phi(r,\cdot))
\end{pmatrix}\,dr\nn\\
&=:I_1+I_2.
\end{align}

Let us bound the $L^m(\Omega)$ norms of the terms $I_1$, $I_2$ from \eqref{eq:psincrement}. The first term has already been bounded in \cref{l:genexist}. By taking there $H=H^1(D)$ and using \cref{a:main}(i), we 
have
\begin{equation}\label{globalivan}
\|I_1\|_{L^m(\Omega;H^1(D))}\le 
 C\|f\|_{\C^\gamma}(t-s)^{1+\frac{\kappa\gamma}2}
\end{equation}
for $C=C(\gamma,\kappa,d,m,D,M)>0$.

To estimate $I_2$, we decompose the integral over a partition $\{0=:s_0<\dots<s_n:=s\},$ with $s_k:=\frac{k}{n}s$ and $n=\lceil 1/\ell_0\rceil$, so  that $s_{k+1}-s_k=\frac{s}{n}\le\ell_0$ (with $\ell_0$ chosen once again by  \cref{cor:LocCondAPE}). Thus, for the same $\delta$ as in \cref{a:main}(i), we write
\begin{align}\label{itwoone}
\|I_2\|_{L^m(\Omega;H^\delta(D))})&\le 
  \sum_{k=0}^{n-1}\Bigl\|\int_{s_k}^{s_{k+1}}\Pi_1\big( S_{t-r}-S_{s-r}  \big)\begin{pmatrix}
0 \\
f(Z(r,\cdot)+\phi(r,\cdot))
\end{pmatrix}\,dr \bigg\|_{L^m(\Omega;H^\delta(D))}\nn\\
&\le  C(t-s)^{\delta}\|f\|_{\C^\gamma}\sum_{k=0}^{n-1} 
(s_{k+1}-s_{k})^{1+\frac{\kappa\gamma}2}\bigl(1+[\phi]_{\C_t^{1+\frac{\kappa\gamma}2} L^m_\omega L^2_x([s_k,s_{k+1}])}\bigr),
\end{align}
for $C=C(\gamma,\kappa,d,m,D)>0,$
where in the last inequality we applied 
\eqref{condexp3} and  \cref{l:ubound} by taking there $n=m$, $p=2$, $E=H^\delta(D)$, $L_rf:=\Pi_1 (S_{t-r}-S_{s-r}) (0,f)^\mathsf{T}$  for $r\in[0,s), f\in L^2(D)$ (and $L_r\equiv 0$ for $r\in[s,1]$), $\Gamma=C(t-s)^{\delta}$,
where $C>0$ and $\delta>0$ are  as in \eqref{semipco},
$S:=s_k$, $T:=s_{k+1}$, $\rho=1+\frac{\kappa\gamma}2$.
We see that \eqref{regrho-2} is satisfied with $\Gamma_1=[\phi]_{\C_t^{1+\frac{\kappa\gamma}2} L^m_\omega L^2_x([s_k,s_{k+1}])}$ (provided that it is finite).
Note  that condition \eqref{latemc} holds for such choice of the parameters thanks to \eqref{gammacondd}. 
By the local a priori bound (\cref{cor:LocCondAPE}, inequality \eqref{eq:apriori}) and since $s_{k+1}-s_k\le\ell_0,$  we have
\begin{equation*}
[\phi]_{\C^{1+\frac{\kappa\gamma}2}_t L^m_\omega L^2_x([s_k,s_{k+1}])}\leq C\|b\|_{\C^\gamma}\leq CM
\end{equation*}
for $C=C(\gamma,\kappa,d,m,D)>0$. Therefore, \eqref{itwoone} implies
\begin{equation*}
\|I_2\|_{L^m(\Omega;H^\delta(D))}\le  C(t-s)^{\delta}\|f\|_{\C^\gamma}\lceil 1/\ell_0\rceil (1+M)
\le  C(t-s)^{\delta}\|f\|_{\C^\gamma},
\end{equation*}
for $C=C(\gamma,\kappa,d,m,D,M)>0$. Combining this with \eqref{eq:psincrement} and \eqref{globalivan} we get for all $(s,t)\in\Delta_{[0, 1]}$
\begin{equation*}
\| \psi(t,\cdot)-\psi(s,\cdot)\|_{L^m(\Omega;H^\delta(D))}\le  C\|f\|_{\C^\gamma}(t-s)^{\delta\wedge(1+\frac{\kappa\gamma}2)},
\end{equation*} 
for $C=C(\gamma,\kappa,d,m,D,M)>0$.  Since the parameter $m$ can be arbitrarily large, an application of the Kolmogorov continuity theorem yields the desired estimate \eqref{eq:uapriori} and by taking $f=P_{\frac1n}b$ and passing to the limit as $n\to\infty$ we get  \eqref{eq:uaprioripart}.

\end{proof}

As an immediate corollary of \cref{l:genexist}, we get the tightness statement.

\begin{proof}[Proof of \cref{cor:tightness}]
Let $\delta>0$ be as in \cref{a:main}(i). For $R>0$, $\tau\in(0,1)$ consider the set
\begin{equation*}
\mathcal{K}_{R,\tau}:=\bigl\{f\in \C([0,1];H^\delta(D))\colon \|f\|_{\C^\tau([0,1];H^\delta(D))}\le R      \bigr\}.
\end{equation*}
Since $D$ is bounded with Lipschitz boundary, we see that the embedding $H^\delta(D)\hookrightarrow L^2(D)$ is compact. Therefore, by an infinite-dimensional version of the Arzel\`a-Ascoli theorem (see, e.g., \cite[Lemma 6.1]{gasteratos2023moderate}), the closure of  $\mathcal{K}_{R,\tau}$ in $\C([0,1];L^2(D))$ is compact.

For each $n\in\N$ we apply \cref{l:genexist} with $b^n$ in place of $b$. Note that the first part of condition  \eqref{gammacondd} is satisfied by assumptions of the corollary, and the second part of this condition is  satisfied with $M:=\sup_{n\in\N}\|b^n\|_{\C^{\gamma} }<\infty$. We also have that 
$[u^n-Z]_{\C_t^{1}L^m_\omega L^2_x}<\infty$ since the function $b^n$ is bounded (recall \cref{rem:gamma>=0}). Therefore, all the conditions of the lemma are satisfied and we get that there exist  $\tau>0$ and a constant $C=C(\gamma,\kappa,d,D,M)>0$ such that  
\begin{align*}   
\sup_{n\in\N} \|\,\|u^n-Z\|_{\C^{\tau}([0,1];H^\delta(D))}\|_{L^2(\Omega)} \le C,  
\end{align*}
where we used that since $u^n(0)-Z(0)=0$, the H\"older seminorm in \eqref{eq:uaprioripart} also controls the full H\"older norm.
Therefore, by Chebyshev's inequality it follows that for any $R>0$ we have
\begin{equation*}
\P(u^n-Z\notin \mathcal{K}_{R,\tau})\le CR^{-1}.     
\end{equation*}
Hence the sequence $(u^{n}-Z)_{n\in\N}$ is tight and, since $Z$ does not depend on $n,$ the same is true for $(u^n)_{n\in\N}.$ The proof is complete.
\end{proof}

\subsection{Proof of \cref{thm:SWP,thm:WeakExistence}}\label{s:prpr} 

In this section, we  apply the abstract well-posedness results from \cref{s:gswp} to obtain (probabilistically) strong well-posedness for stochastic wave and damped wave equations \eqref{wave}, \eqref{damped}. Then we apply the tightness result (\cref{cor:tightness}) to get existence of (probabilistically) weak solutions to \eqref{wave}, \eqref{damped} in a broader regime.

\begin{proof}[Proof of \cref{thm:SWP}]
Fix a probability space $(\Omega,\F,(\F_t)_{t\in[0,1]},\P)$ and let $W$ be an $(\F_t)$-cylindrical Wiener process. Fix $(u_0, v_0)\in \H_0$. We would like to apply  \cref{l:genuniq} to the semigroup 
$S:=S^{wave}$, and the noise
\begin{equation*}
Z(t):=\Pi_1S^{wave}_t(u_0, v_0)+V^{wave}(t), 
\end{equation*}
where the stochastic convolution $V^{wave}$ is defined in \eqref{eq:V}. Let us verify that the pair $(S^{wave}, \Pi_1S^{wave}(u_0, v_0)+V^{wave})$ satisfy \cref{a:main}.

It follows from, e.g., \cite[Section~7.4]{pazy} that $S^{wave}$ is a strongly continuous semigroup on $\H_1(D)$. The fact that $S^{wave}$ satisfies \eqref{semipco} with $\delta=1/2$ follows from \cite[Chapter~1, Theorem~2.4(d)]{pazy}. Therefore, $Z$ is a continuous process taking values in $L^2(D)$ and 
\cref{a:main}(i) holds. 

Next, since $V^{wave}$ is a centered Gaussian process adapted to $(\F_t)$, we see that \cref{a:main}(ii) holds. We note also that 
\begin{equation}\label{ZVZ}
Z(t)-\E^s Z(t)=V^{wave}(t)-\E^s V^{wave}(t)=\int_s^t  \Pi_1S^{wave}_{t-r}\begin{pmatrix}
0\\
(I-\Delta)^{-\frac{d-\beta}4}
\end{pmatrix}dW_r
\end{equation}
is Gaussian with mean zero and independent of $\F_s$. Hence \cref{a:main}(iii) holds.

By \cref{l:upperw,l:lndw}, $V^{wave}$ satisfies \cref{a:main}(iv), (v) with $\kappa=3-\beta>1$ and $\ell=1$. Using again the identity \eqref{ZVZ}, we see that the process $\Pi_1S^{wave}(u_0, v_0)+V^{wave}$ also satisfies these assumptions with the same parameters $\kappa$, $\ell$.

Thus, all the conditions of \cref{l:genuniq} are satisfied. Therefore if $b\in\C^\gamma(\R)$, where  $\gamma>\frac{\kappa-1}{\kappa}=\frac{2-\beta}{3-\beta}$ and $d\le 4$, then equation 
\begin{equation*}
   \begin{aligned}
     u(t,x)=&\int_0^t\Pi_1 S_{t-r} 
 \begin{pmatrix}
0 \\
b(u(r,\cdot))
\end{pmatrix}(x)\,dr +Z(t,x)\\&=  \Pi_1S_t^{wave}(u_0,v_0)(x)+\int_0^t\Pi_1 S^{wave}_{t-r} 
 \begin{pmatrix}
0 \\
b(u(r,\cdot))
\end{pmatrix}(x)\,dr+V^{wave}(t,x),  
   \end{aligned} 
\end{equation*}
has a unique solution. Since this equation coincides with \eqref{wavemild}, we see that strong uniqueness holds for \eqref{wavemild}. 
Since the filtration $(\F_t)$ was arbitrary, by setting $\F_t=F_t^W$, we get strong existence of solutions to \eqref{wavemild}. This establishes \cref{thm:SWP} for the stochastic wave equation
 \eqref{wave}. 

The proof for the stochastic damped wave equation \eqref{damped} is almost exactly the same. We fix $\mu\in(0,1]$ and set $S:=S^\mu$, $Z:=\Pi_1S^\mu(u_0, v_0)+ V^\mu$, where $V^\mu$ is the centered Gaussian process specified in \eqref{eq:V}. The first part of \cref{a:main}(i) (strong continuity) is satisfied by \cite[Section~7.4 and Section~3.1]{pazy}, and the second part with $\delta=1/2$ follows as before from \cite[Chapter~1, Theorem~2.4(d)]{pazy}.
\cref{a:main}(ii) follows immediately by definition, and \cref{a:main}(iii) follows from an identity analogous to \eqref{ZVZ}. Finally, by 
\cref{l:upperDW,l:lnddw}, $V^{\mu}$ satisfies \cref{a:main}(iv), (v) with the parameters $\kappa=3-\beta$,  $C'>0$ independent of $\mu,$ $\ell=\sqrt{\mu}$, and $C=c\mu^{\frac{\beta}{2}-2}$ for a constant $c>0$ independent of $\mu.$
As before, we see that this implies that the process $\Pi_1S^\mu(u_0, v_0)+ V^\mu$ satisfies these assumptions. 

Thus, the pair $(S^\mu, \Pi_1S^\mu(u_0, v_0)+ V^\mu)$ satisfies \cref{a:main}. Strong existence and uniqueness of solutions to  \eqref{dmild} follows now by invoking  \cref{l:genuniq}, as we did for SWE, and with $b$ replaced by $b/\mu.$
\end{proof}

\begin{remark}
 As showcased above, the abstract framework of  \cref{s:gswp} allows for simultaneous treatment of equations \eqref{wave}, \eqref{damped}. Despite their similar behavior, we list below some individual characteristics that deserve to be highlighted:
  \begin{enumerate}
      \item In the case of SDWE, the a priori bounds from  \cref{lem:aprioribbounded}(iii) are not uniform over $\mu\in(0,1].$ Indeed, estimate \eqref{thetacond} relies on  \cref{a:main}(v), which, in view of  \cref{l:upperDW}, is satisfied with a constant $C=C(\mu)>0$ that diverges as $\mu\to 0.$ In contrast, the local non-determinism lower bound \eqref{varv} for SDWE is uniform over $\mu\in(0,1]$, see \cref{l:lnddw}.
      \item In contrast to the linear SWE, the conditional regularity estimate \eqref{large}, with $\kappa=3-\beta,$  does not hold for the SDWE for all $(s,t)\in[0,1].$ Indeed, since for large enough times the SDWE behaves like the SHE \eqref{heat}, the latter only holds for  $t-s\leq \ell:=\sqrt{\mu}.$ This ``heat-like'' behavior of the SDWE for large times can also be seen in the local non-determinism bound \eqref{eq:SDWEheatlikeLND} (recall also that the smaller exponent $\kappa=1-\beta/2$ corresponds to SHE, which enjoys better regularization properties).
\end{enumerate}  
\end{remark}

\begin{proof}[Proof of  \cref{thm:WeakExistence}]
In order to avoid repetition, we will only present the proof for SWE \eqref{wave} in full detail. Then, we will highlight the necessary modifications for the case of SDWE \eqref{damped}. 

Fix a probability space $(\Omega,\F,(\F_t)_{t\in[0,1]},\P)$ and let $W$ be an $(\F_t)$-cylindrical Wiener process. Put  $W_k(t):=W_t(e_k)$, $t\in[0,1]$, $k\in\N$, where $(e_k)$ is the basis of $L^2(D)$ fixed in \eqref{eq:eigenpairs} and denote $\mathbb{W}:=(W_k)_{k\in\N}$. As explained in \cite[Section 1.2]{theewis2026yamada}, $\mathbb{W}$ is a  random variable taking values in the Polish space $\C([0,1];\R^{\N})$, where $\R^\N$ is equipped with the product topology:
\begin{equation*}
d_\infty(f,g):=\sum_{k=1}^\infty 2^{-k}(|f_k-g_k|\wedge1),\qquad f,g\in\R^{\N}.    
\end{equation*}

Fix $(u_0, v_0)\in \H_0$. Let $(b^n)_{n\in\N}$ be a sequence of smooth functions converging to $b$ in $\C^{\gamma-}$, recall \cref{dfn:CgammaConvergence}. 
For each $n\in\N,$ let $u^n$ be the unique mild solution of \eqref{eq:wavemild} with $b^n$ in place of $b$. 

We would like to apply \cref{cor:tightness}
to the semigroup $S:=S^{wave}$ and the noise 
$Z(t):=\Pi_1 S^{wave}_t(u_0, v_0)+V^{wave}_t$. As we checked in the proof of \cref{thm:SWP} above, the pair  $(S^{wave}, $ $ \Pi_1 S^{wave}(u_0, v_0)+V^{wave})$
satisfies  \cref{a:main} with the parameters $\ell=1, \kappa=3-\beta.$ 

Thus, all conditions of \cref{cor:tightness} are satisfied. Hence, if $\gamma>(\frac12-\frac1\kappa)\wedge0=(\frac{1-\beta}{2(3-\beta)})\wedge0$, then the sequence $(u^n)_{n\in\N}$ is tight in the separable space $\C([0,1]; L^2(D))$, which in turn implies that the sequence  
$\bigl((u^n,V^{wave},\mathbb{W})\bigr)_{n\in\N}$ is tight in
$\C([0,1]; L^2(D)\times L^2(D)\times  \R^\N)$.

 Thus, Prokhorov's theorem yields a subsequence $\{(u^{n_k},V^{wave}, \mathbb{W})\}_{k\in\N}$ that converges in law in the Polish space $\C([0,1]; L^2(D)\times L^2(D)\times \R^\N).$ By virtue of the Skorokhod representation theorem, there exist a random element $(\wh{u},\wh{V}^{wave}, \wh{\mathbb{W}})$ and a sequence $\{(\wh{u}^n, \wh{V}^{n,wave},\wh{\mathbb{W}}^n)\}_{n\in\N}$ of random elements defined on a common probability space $(\wh{\Omega}, \wh\F, \wh\P)$ such that, for each $n\in\N$ $\law(\wh{u}^n, \wh{V}^{wave},\wh{\mathbb{W}}^{n}  )=\law(u^n,V^{wave}, \mathbb{W})$ and 
 
 \begin{equation}\label{manythanks}
    \lim_{n\to\infty}\|(\wh{u}^n, \wh{V}^{n,wave},\wh{\mathbb{W}}^{n}  )-(\wh{u},\wh{V}^{wave}, \wh{\mathbb{W}})    \|_{\C([0,1]; L^2(D)\times L^2(D)\times \R^\N)}=0\;,\;\;\wh\P-\text{a.s.};
 \end{equation}
here $\wh{\mathbb{W}}=(\wh W_k)_{k\in\N}$ and $\wh{\mathbb{W}^n}=(\wh W^n_k)_{k\in\N}$. 
Put now for $\phi\in L^2(D)$
\begin{equation*}
\wh W_t(\phi)=\sum_{i=1}^\infty \langle \phi, e_i\rangle  \wh W_{i}(t).
\end{equation*}
We claim that $(\wh{u}, \wh{W})$ is a weak solution of \eqref{wavemild}. Indeed, introduce the filtration 
$
\wh \F_t:=\sigma( \wh{u}_s, \wh V^{wave},\wh{\mathbb{W}}_s; s\leq t)$, $t\in[0,1]$.
It is straightforward to check that the pair  $(\wh{u}, \wh{W})$ is adapted to $(\wh \F_t)$ and $\wh W$ is a space-time white noise. Arguing exactly as in \cite[Corollary~5.5]{butkovsky2025stochastic}, we check the independence $\wh W_t(\phi)-\wh W_s(\phi)$ from $\wh\F_s$ for any $(s,t)\in\Delta_{[0,1]}$, $\phi\in L^2(D)$ and thus deduce  that $\wh W$ is an $(\wh \F_t)$-space-time white noise.

It remains to check that $\wh{u}$ solves \eqref{wavemild} according to  \cref{def:ssol}. By \cref{cor:Vconvergence}, we have
\begin{equation*}
\wh V^{wave}(t)=\int_0^t  \Pi_1S^{wave}_{t-r}\begin{pmatrix}
0\\
(I-\Delta)^{-\frac{d-\beta}4}
\end{pmatrix}d\wh W_r.
\end{equation*}
Next, it follows that the process
\begin{equation*}
K(t):=\wh{u}(t)-\wh V^{wave}(t)-\Pi_1 S^{wave}_t(u_0, v_0),\quad t\in[0,1]
\end{equation*}
takes values in $ \C([0,1]; L^2(D))$ and by construction satisfies \cref{def:ssol}(i).

To verify part (ii) of \cref{def:ssol}, define for $n,k\in\N,$ 
\begin{equation*}
K_n(t):=\int_0^t\Pi_1S^{wave}_{t-r}\begin{pmatrix}
0 \\
b^n(\wh{u}(r,\cdot))
\end{pmatrix}\,dr\;,\;\;   K_{n, k}(t):=\int_0^t\Pi_1S^{wave}_{t-r}\begin{pmatrix}
0 \\
b^n(\wh{u}^k(r,\cdot))
\end{pmatrix}\,dr.
\end{equation*}
By triangle inequality we have 
\begin{equation}\label{eq:psidecomp}
    \begin{aligned}
     \|K(t)-K_n(t)\|_{L^2(D)}\leq&    \|K_n(t)-
     K_{n,k}(t)\|_{L^2(D)}+\|K_{n,k}(t)-
     K_{k,k}(t)\|_{L^2(D)}\\&+\|K_{k,k}(t)-
     K(t)\|_{L^2(D)}.
    \end{aligned}
\end{equation}

For the first term we use boundedness of $D$,  Lipschitz continuity of $b^n$ and the fact that $S_t$ is a bounded linear operator  $\H_0$ to $\H_0$   to obtain 
\begin{align}\label{eq:psidecomp1}
\|K_n-
K_{n,k}\|_{\C([0,1];L^2(D))}&\leq C\int_0^1\|b^n(\wh{u}(r,\cdot))-b^n(\wh{u}^k(r,\cdot))\|_{L^2(D)}dr\nn\\&\leq C\|b^n\|_{\C^1(\R)}\|\wh{u}-\wh{u}^k\|_{\C([0,1];L^2(D))},       
\end{align}  
where $C=C(D)>0$, 
which vanishes $\wh\P$ almost surely as $k\to\infty$ for each fixed $n$, thanks to \eqref{manythanks}.
For the third term on the right-hand side of \eqref{eq:psidecomp}, we have that $( \wh{u}^k, \wh{\mathbb{W}}^k )$ solves \eqref{wavemild} with nonlinearity $b^k.$ Thus $K_{k,k}=\wh{u}^k-\wh {V}^{wave,k}-\Pi_1 S^{wave}_t(u_0, v_0)$ and by \eqref{manythanks},
\begin{align}\label{eq:psidecomp2}
    \lim_{k\to\infty}\|K_{k,k}&-
K\|_{\C([0,1],L^2(D))}=\lim_{k\to\infty}\|\wh u-\wh{u}^k-(\wh{V}^{wave,k}-\wh{V}^{wave})\|_{\C([0,1];L^2(D))}\nn\\
     &\le \lim_{k\to\infty}\|\wh u-\wh{u}^k\|_{\C([0,1];L^2(D))}+\lim_{k\to\infty}\|\wh{V}^{wave,k}-\wh{V}^{wave}\|_{\C([0,1];L^2(D))}\nn\\
     &=0,     
\end{align}
$\wh\P$-a.s. thanks again to \eqref{manythanks}.

Finally, let us deal with  the second term on the right-hand side of \eqref{eq:psidecomp}. Pick $\gamma'<\gamma$ such that condition \eqref{gammacondd} still holds. Then using
\cref{l:genexist}(iii) with $f=b^n-b^k$ and $\gamma'$ in place of $\gamma$, we get
\begin{align*}
&\bigl\| \sup_{t\in[0,1]}\|K_{n,k}(t)-K_{k,k}(t)\|_{L^2(D)}\bigr\|_{L^m(\Omega)}\\
&\qquad=
\Bigl\|\sup_{t\in[0,1]}\Bigl\|\int_0^t\Pi_1S^{wave}_{t-r}\begin{pmatrix}
0 \\
(b^n-b^k)(\wh{u}^k(r,\cdot))
\end{pmatrix}\,dr\Bigr\|_{L^2(D)}\Bigr\|_{L^m(\Omega)}\le C\|
b^n-b^k\|_{\C^{\gamma'}}.
\end{align*}
A fortiori, convergence takes place in probability with respect to $\wh{\P}$. Therefore, combining this with \eqref{eq:psidecomp}, \eqref{eq:psidecomp1},
\eqref{eq:psidecomp2}, we pass to the limit  first as $k\to\infty$ and then as $n\to\infty,$ to deduce that 
\begin{equation*}
       \sup_{t\in[0,1]}\bigg\|K(t)-\int_0^t\Pi_1S^{wave}_{t-r}\begin{pmatrix}
0 \\
b^n(\wh{u}(r,\cdot))
\end{pmatrix}\,dr\bigg\|_{L^2(D)}= \|K(t)-K_n(t)\|_{L^2(D)}\to 0 
\end{equation*}
in probability, as $n\to\infty.$ Thus, $(\wh{u},\wh W)$ satisfies \cref{def:ssol} and hence  $(\wh{u}, \wh{W})$ is a weak solution to \eqref{wavemild}. 

Finally, let $\beta>1$. It remains to verify that the constructed weak solution $(\wh{u}, \wh{W})$ belongs to the class $\mathcal{V}^{wave}(1+\frac{\kappa\gamma}2)$, recall  \cref{dfn:Vclass}. To this end, let $(s,t)\in\Delta_{[0,1]}$, $m\geq 2.$ In view of \cref{l:genexist}, applied with $s=0$, $f=b^k$ and $\wh u^k$ in place of $u$, we have 
\begin{equation*}
\sup_{k\in \N}\| K_{k, k}(t)\|_{L^m(\Omega;L^2(D))}=\sup_{k\in\N}\Bigl\|\int_0^t\Pi_1S^{wave}_{t-r}\begin{pmatrix}
0 \\
b^k(\hat{u}^k(r,\cdot))
\end{pmatrix}\,dr\Bigr\|_{L^m(\Omega;L^2(D))}\le 
 C\sup_{n\in\N}\|b^n\|_{\C^{\gamma}}.
\end{equation*}
Since $K_{k,k}(t)$ converges to $K(t)$ a.s. by \eqref{eq:psidecomp2}, as $k\to\infty$, 
Fatou's lemma implies 
$\|K(t)\|_{L^m(\Omega;L^2(D))}<\infty$. By Vitali's convergence theorem, we have for any $m'<m$,
\begin{equation*}
\|\E^s K_{k,k}(t)-\E^s K(t)\|_{L_{m'}(\Omega;L^2(D))}\le
\|K_{k,k}(t)- K(t)\|_{L_{m'}(\Omega;L^2(D))}\to0,
\end{equation*}
as $k\to\infty$.

Invoking \cref{l:genexist}(i) and Fatou's lemma  once again we conclude that
\begin{align*}
&\|\wh{u}(t)-\wh{V}^{wave}(t)-\E^s[\wh{u}(t)-\wh{V}^{wave}(t)]\|_{L^m(\Omega;L^2(D))}
\\&\qquad=\|K(t)-\E^s       K(t)\|_{L^m(\Omega;L^2(D))}\\
&\qquad\leq \liminf_{k\to\infty}\|K_{k,k}(t)-\E^s       K_{k,k}(t)\|_{L^m(\Omega;L^2(D))}\\
&\qquad
\leq C \sup_{k\in\N} \Bigl\|\int_s^t\Pi_1S^{wave}_{t-r}\begin{pmatrix}
0 \\
b^k(\wh{u}^k(r,\cdot))
\end{pmatrix}\,dr\Bigr\|_{L^m(\Omega;L^2(D))}\\
&\qquad\leq C\sup_{k\in\N}\|b^k\|_{\C^\gamma}(t-s)^{1+\frac{\kappa\gamma}{2}}.
\end{align*}
Hence, the weak solution $(\wh{u}, \wh{W})$ is indeed in $\mathcal{V}^{wave}(1+\kappa\gamma/2)$. This concludes the proof for SWE. 

The proof of weak existence for SDWE \eqref{damped}, for some fixed $\mu\in(0,1]$ follows along the exact same lines with $S^{wave}$ replaced by $S^\mu,$  $V^{wave}$ by $V^\mu$ and by checking that $Z=\Pi_1S^\mu_t(u_0, v_0)+V^\mu$ satisfies all the required assumptions (this has already been done in the proof of \cref{thm:SWP} above). The proof is complete.
\end{proof}

\section{Smoluchowski-Kramers approximation}\label{sec:SK}
We present here the proof of  \cref{t:ks}. Throughout this section, we assume that  \cref{twosettings} holds, and fix the parameters $d\in\N$, $\beta\in(0,2)$, $\beta\le d$, $m\geq 2$, $c\in(0,1-\beta/2)$, the initial data $(u_0,v_0)\in\H_{c}$,  $\gamma\in(-\infty, 1]$ with 
\begin{equation}\label{standgamma}
\gamma>\frac{1-\beta}{2(3-\beta)}\wedge0   
\end{equation}
 and the drift  $b\in\C^\gamma(\R)$.

By \cref{thm:WeakExistence} and \cref{rem:WEgirsanov} for any $\mu\in(0,1],$ there exists a weak solution  $(u^\mu, W)$ of the stochastic damped wave equation \eqref{dmild} (in the sense of \cref{def:ssol})  defined on  a complete, filtered probability space $(\Omega, \F, (\F_t)_{t\in[0,1]},\P)$, which belongs to the class $\mathcal{V}^{\mu}(1+\frac{(3-\beta)(\gamma\wedge0)}2)$.

Since, for any $\beta\in(0,2),$ we have 
\begin{equation}\label{gammarecall}
\frac{1-\beta}{2(3-\beta)}>\frac{-\beta}{2-\beta},
\end{equation}
\cref{prop:SHE} allows us to construct, on the same probability space, the strong solution of the  stochastic reaction-diffusion equation \eqref{heatw} $u$ with the initial condition $u_0$ and driven by  the same white noise  $W$, which belongs to the class $\mathcal{V}^{heat}(1+(\frac12-\frac\beta4)\gamma)$.

Writing $u^\mu= \psi^\mu+V^\mu$, $u=\psi+V^{heat}$ we have for any $t\in[0,1]$
\begin{equation}\label{eq:SKdifference}
\|u_t^\mu-u_t\|_{L^m(\Omega;L^2(D))}\le \|\psi_t^\mu-\psi_t\|_{L^m(\Omega;L^2(D))}+\|V_t^\mu-V^{heat}_t\|_{L^m(\Omega;L^2(D))}.
\end{equation}
It is  easy and very standard to bound the second term in the right-hand side of \eqref{eq:SKdifference}. Indeed, 
 using  \cref{lem:VmuVspatial}, we obtain for any $\eps>0$
\begin{equation}\label{eq:SKnoise}
\sup_{t\in[0,1]} \|V_t^\mu-V^{heat}_t\|_{L^m(\Omega;L^2(D))}\leq C\mu^{\frac12-\frac\beta4-\eps}
\end{equation}
for $C=C(\eps)$.

The first term in \eqref{eq:SKdifference} is much more challenging. Indeed, if $b$ is a Lipschitz function, one could immediately bound this term by $C\|b\|_{\C^1}\int_0^t \|u_r^\mu-u_r\|_{L^m(\Omega;L^2(D))}\,dr$ and conclude by an application of Gr\"onwall's lemma. However, in our case  $b$ can be a non-Lipschitz function or even a tempered distribution. Therefore, once again we need to exploit regularization effect of the noise.
We will bound $\|\psi^\mu-\psi\|_{\C^\tau_tL^m_\omega L^2_x}$ 
for some parameter $\tau>0$ by a half of itself plus  good terms which vanish as $\mu$ tends to $0$.

Thus, let us first consider a sequence $b^n:=P_{1/n}b$. Letting $(s,t)\in\Delta_{[0,1]}$ and
\begin{align}\label{psinmud}
\psi_n^\mu(t)&:=\int_0^t\Pi_1S^\mu_{t-r}\begin{pmatrix}
0 \\
\frac{1}{\mu}b^n(u^\mu(r,\cdot))
\end{pmatrix}\,dr +\Pi_1 S_t^\mu(u_0,v_0),\\  \psi_n(t)&:=\int_0^tG_{t-r} b^n(u(r,\cdot))\,dr+G_tu_0,\label{psind}
\end{align}
where $n\in\N$,
we use \eqref{condexp1} to obtain
\begin{align}\label{bigsplit}
&        \big\|(\psi_n^\mu(t)-\psi_n(t))-\E^s(\psi_n^\mu(t)-\psi_n(t))\big\|_{L^m(\Omega;L^2(D))}\nn\\
&\quad\leq 2\bigg\|  \int_s^t \bigg[\Pi_1S^\mu_{t-r}\begin{pmatrix}
0\\
\frac{1}{\mu}b^n(u^\mu(r,\cdot))
\end{pmatrix}- G_{t-r} b^n(u(r,\cdot))\bigg]\,dr  \bigg\|_{L^m(\Omega;L^2(D))}\nn\\
&\quad\le 2\Bigl\|\int_s^t \Bigl(\Pi_1 S^\mu_{t-r} 
 \begin{pmatrix}
0 \\
\frac{1}{\mu} b^n(u^\mu(r,\cdot))
\end{pmatrix} -G_{t-r}b^n(u^\mu(r,\cdot)) \Bigr) \, dr\Bigr\|_{L^m(\Omega;L^2(D))}\nn\\
&\quad\phantom{\le}+2\Bigl\| \int_s^t G_{t-r} \bigg(
b^n(V^{heat}(r,\cdot)+\psi^\mu(r,\cdot))-
b^n(V^{heat}(r,\cdot)+\psi(r,\cdot))\bigg) \, dr\Bigr\|_{L^m(\Omega;L^2(D))}\nn\\
&\quad\phantom{\le}+ 2\Bigl\|\int_s^t G_{t-r}\bigg(
b^n(V^\mu(r,\cdot)+\psi^\mu(r,\cdot))-
b^n(V^{heat}(r,\cdot)+\psi^\mu(r,\cdot))\bigg)  \, dr\Bigr\|_{L^m(\Omega;L^2(D))}\nn\\
&\quad\le I_1+I_2+I_3.
\end{align}

Notice that $I_1, I_3$ contribute to the rate of convergence, while $I_2$ leads to a Gr\"onwall-type argument for the conditional seminorm of $\psi^\mu-\psi.$

The rest of this section is organised as follows: in  \cref{sec:SKprelim} we prove several preliminary estimates for the terms $I_1, I_2, I_3.$
Then, in  \cref{sec:SKproof}, we combine all the necessary estimates and proceed to the main body of the proof.

\subsection{Estimates of the integral terms}\label{sec:SKprelim}
To control the difference of the damped wave and heat semigroups in terms of the mass parameter $\mu$, we use the following result. Even though its proof is standard (see, e.g., \cite[Lemma 4.6]{brehier2026strong} for the case of Dirichlet boundary condition), we have included it in Appendix \ref{App:SGroupBnds} for the sake of completeness.

\begin{proposition}\label{lem:SKv} Let $a\in[0,1]$. Then the following hold.
\begin{enumerate}[(i)]
\item Let  $\delta\in[0,\frac{a}2]$. Then there exists a constant $C=C(a,\delta)>0$ such that for any $\mu\in(0,1]$, $(u,v)^\t\in\H_{a-2\delta}$, $t\in(0,1]$ we have
\begin{equation*} 
\bigg\|\Pi_1 S^\mu_{t} 
 \begin{pmatrix}
u \\ \mu^{-\frac12}v
\end{pmatrix}-G_tu       \bigg\|_{L^2(D)}\leq C \mu^{\frac{a}{2}} t^{-\delta}\|(u,v)^\t\|_{\H_{a-2\delta}}.
\end{equation*}

\item   Let  $\delta\in[\frac{a}2,\frac12]$. Then there exists a constant $C=C(a,\delta)>0$ such that for any $\mu\in(0,1]$, $v\in H^{a-2\delta}(D)$, $t\in(0,1]$ we have
\begin{equation*}
\bigg\|\Pi_1 S^\mu_{t} 
 \begin{pmatrix}
0 \\
\frac{1}{\mu}v
\end{pmatrix} -G_tv        \bigg\|_{L^2(D)}\leq C \mu^{\frac{a}{2}} t^{-\delta}\|v\|_{H^{a-2\delta}(D)}.     
\end{equation*}
\end{enumerate}
\end{proposition}

Before we proceed to estimating the terms $I_1$, $I_2$, $I_3$ in the right-hand side of \eqref{bigsplit},
we need the  uniform bound on the conditional norms of $\psi^\mu$. The regularity of $\psi^\mu$ is different depending on whether the parameter $\gamma$ 
is positive or negative.

Indeed, if $\frac{1}{2}-\frac{1}{3-\beta}<\gamma\leq 0$, then one can show that $\psi^\mu$ has a conditional regularity $1+\frac12(3-\beta)\gamma$. This just follows directly from the property $u^\mu\in\mathcal{V^\mu}(1+\frac12(3-\beta)\gamma)$ (\cref{dfn:Vclass}) and \cref{l:genexist}(ii).

On the other hand, when $\gamma> 0$,
then the expression $1+\frac12(3-\beta)\gamma$ is larger than~$1$. It means that one has to do an expansion similar to the one done in the proof of \cref{lem:aprioribbounded}(ii). However, this expansion relies on the upper bound \eqref{large} with $\kappa=3-\beta$ for the conditional variance of $V^\mu$, which is \textit{not uniform in $\mu$}. The variance of stochastic convolution  $V_t^\mu$ demonstrates a ``wave-like'' behavior (i.e. of order $t^{3-\beta}$) for small times $t\le \sqrt \mu$ and ``heat-like'' behavior (of order  $t^{1-\beta/2}>t^{3-\beta}$) for large times $t\ge \sqrt \mu$. As a result, bound \eqref{large} with $\kappa=3-\beta$ holds for  $V^\mu$ with the constant proportional to $\mu^{\beta/2-2}\rightarrow\infty$ as $\mu\to 0.$ 

Therefore, for $\gamma>0$, we are able to show that $\psi^\mu$ has only a conditional regularity  $1+(1-\beta/2)\gamma$ rather than 
$1+\frac12(3-\beta)\gamma$.

\begin{lemma}\label{l:psimu} There exists a constant $C=C(\|b\|_{\C^\gamma},\beta,\gamma, d, m, D)>0$ such that the following holds uniformly in $\mu\in(0,1]$:
\begin{equation*}
\|\psi^\mu\|_{\C^0_tL^m_\omega L^2_x([0,1])}+[\psi^\mu]_{\C^\tau_tL^m_\omega L^2_x([0,1])}\le C,
\end{equation*}
where $\tau=1+\frac\gamma2(3-\beta)$ for $\gamma\le0$ and $\tau=
1+\frac\gamma2(1-\beta/2)$ for $\gamma\in(0,1]$. 
\end{lemma}
\begin{proof}
First consider the case $\gamma\le0$. Recall that by assumption, we have that the process
$u^\mu\in\mathcal{V}
(1+\frac{(3-\beta)(\gamma\wedge0)}2)
$. We apply \cref{l:genexist} with the operator $L_rf=\Pi_1S^{\mu}_{r}(0,f/\mu)$ and the noise $Z:=\Pi_1 S^{\mu}(u_0, v_0)+V^{\mu}$. 
As we checked in the proof of \cref{thm:SWP} above, the 
noise $\Pi_1 S^{\mu}(u_0, v_0)+V^{\mu}$ 
satisfies  \cref{a:main}(ii-iv) with the parameter $\kappa=3-\beta.$ Furthermore, by \cref{lem:SKv}(ii) applied with $a=\delta=0$, we have
\begin{equation*}
\sup_{r\in[0,1]} \|\Pi_1S^{\mu}_{r}(0,f/\mu)\|_{L^2(D)}\le C \|f\|_{L^2(D)},
\end{equation*}
where the constant $C>0$ is uniform in $\mu$. 
Therefore, since $\gamma>\frac12-\frac1\kappa=\frac12-\frac1{3-\beta}$ and $u^\mu\in\mathcal{V}
(1+\frac{(3-\beta)\gamma}2)$, we see that all the conditions of \cref{l:genexist}(i,ii) are satisfied and we get 
\begin{align*}
&\|\psi^\mu\|_{\C^0_tL^m_\omega L^2_x([0,1])}+[u^\mu-V^{\mu}]_{\C^{1+\frac{(3-\beta)\gamma}2}_tL^m_\omega L^2_x([0,1])}\\
&\qquad =
\|\psi^\mu\|_{\C^0_tL^m_\omega L^2_x([0,1])}+[u^\mu-\Pi_1 S^{\mu}(u_0, v_0)-V^{\mu}]_{\C^{1+\frac{(3-\beta)(\gamma)}2}_tL^m_\omega L^2_x([0,1])}\le C.
\end{align*}
for $C=C(\|b\|_{\C^\gamma},\beta,\gamma, d, m, D)>0$ uniformly in $\mu$. 

Now let $\gamma>0$. As explained above, \cref{l:genexist} is now useless as it implies  
 conditional regularity of $\psi^\mu$ only of order $1$ since $1+\kappa(\gamma\wedge0)/2=1$. To get a better bound we argue as in \cref{lem:aprioribbounded}(iii). However this lemma needs the parameter $\ell$ of condition (v) of \cref{a:main} to be independent of $\mu$. This is the case only for $\kappa=1-\frac\beta2$ which is smaller than $3-\beta$. Note how conveniently \cref{lem:aprioribbounded}(iii) does not need a local non-determinism bound, that is \cref{a:main}(iv), which would not hold for $\kappa=1-\frac\beta2$.

Thus, for any $(s,t)\in\Delta_{[0,1]}$, we derive
using \cref{lem:SKv}(ii)
\begin{align*}
&\|\psi^{\mu}_t-\E^s\psi^{\mu}_t\|_{L^m(\Omega;L^2(D))}\\
&\quad\le 2  \Bigl\|    \int_s^t  \Pi_1 S^\mu_{t-r}
 \begin{pmatrix}
0 \\
\frac1{\mu}b(u^\mu(r,\cdot))-\frac1\mu b(\E^s u^\mu(r,\cdot))
\end{pmatrix}\,dr\Bigr\|_{L^m(\Omega;L^2(D))}\nn\\
&\quad\le C    \int_s^t \bigl\| b(u^\mu(r,\cdot))-b(\E^su^\mu(r,\cdot))\bigr\|_{L^m(\Omega;L^2(D))}\,dr\nn\\
&\quad\le C \|b\|_{\C^\gamma}    \int_s^t \bigl\| (|V^\mu(r,\cdot)-\E^s V^\mu(r,\cdot)|^\gamma+|\psi^\mu(r,\cdot)-\E^s\psi^\mu(r,\cdot)|^\gamma)\wedge1\bigr\|_{L^m(\Omega;L^2(D)}\,dr
\end{align*}
for $C=C(D)>0$. This implies
\begin{equation*}
\|\psi^{\mu}_t-\E^s\psi^{\mu}_t\|_{L^m(\Omega;L^2(D))}\le C|t-s|.
\end{equation*}
Substituting this back in the above inequality, and using 
that 
$$\|V^\mu(r,\cdot)-\E^s V^\mu(r,\cdot)\|_{L^m(\Omega;L^2(D))}\le C(r-s)^{\frac12-\frac\beta4},
$$ which follows from \cref{cor:RegrhoUniform} ,
we finally derive
\begin{align*}
\|\psi^{\mu}_t-\E^s\psi^{\mu}_t\|_{L^m(\Omega;L^2(D))}\le C    \int_s^t ((t-s)^{\gamma(\frac12-\frac\beta4)}+(t-s)^{\gamma})\,dr\le C(t-s)^{1+\gamma(\frac12-\frac\beta4)},
\end{align*}
for $C=C(\|b\|_{\C^\gamma},\beta,\gamma, d, m, D)>0$ uniformly in $\mu$.
\end{proof}

\begin{remark}\label{rem:psimubuckling} Let $\{\lambda_k\}_{k\in\N}$ be the eigenvalues of $-\Delta$ as in \eqref{eq:eigenpairs} and, for each $\mu\in(0, 1]$ and $ t\in[0,1],$ $\{g_k^\mu(t)\}_{t\geq 0}$ be the Fourier coefficients of the damped wave semigroup from \eqref{eq:gmuDamped}. In an intermediate step of the proof of \cref{lem:SKv}(i) (see Appendix \ref{App:SGroupBnds}), we establish the inequality $(1+\lambda_k)^2|g_k^\mu(t)|\leq C/\mu$ for any $k\in\N, \mu\in(0, 1], t\in[0,1]$ and some $C>0.$ In particular, this implies that for any $f\in L^2(D)$ we have 
$$\bigg\|\Pi_1S^\mu_t\begin{pmatrix}
0 \\
\frac{1}{\mu}f
\end{pmatrix}\bigg\|_{H^1(D)}\leq \frac{C}{\sqrt{\mu}}\|f\|_{L^2(D)}.    $$
This estimate explains why the uniform bounds for $\psi^\mu$ in Lemma \ref{l:psimu} are obtained in $L^2(D)$ and not in $H^1(D).$ Indeed, when $\gamma\leq 0,$ it is not possible to a) close the uniform a priori bounds without losing increment regularity $
\tau$ and b) gain in spatial regularity from Proposition \ref{lem:SKv}(ii) at the same time. Thus, we must obtain estimates for $\psi^\mu$ directly in $L^2(D)$ without gaining from the Duhamel operator. This observation also dictates the buckling strategy that we follow for the term $I_2$ in \eqref{bigsplit}: products of the form $\|(\psi_\cdot^\mu-\psi_\cdot-\E^s\psi_\cdot^\mu+\E^s\psi_\cdot)(\psi_\cdot-\E^s\psi_\cdot)\|_{L^2(D)}$ are estimated by the $L^2(D)-$norm of the first factor and $L^
\infty(D)-$norm of the second. 
\end{remark}

Our last ingredient is a similar a priori bound on the solution to the stochastic reaction-diffusion equation $u$.
\begin{lemma}\label{heatapriori}
Let $\eps>0$. Then there exists a constant  $C=C(\beta,\gamma, \eps, d, D, \|b\|_{\C^\gamma})>0$ such that
\begin{equation*}
\|\psi\|_{\C^0_tL^m_\omega L^2_x([0,1])}+\sup_{(s,t)\in \Delta_{[0,1]}}\frac{\|\E^{s}\| \psi(t,\cdot)-\E^{s}\psi(t,\cdot)\|_{L^\infty_x}\|_{L^\infty(\Omega)}}{(t-s)^{1+\frac\gamma2(1-\beta/2)-\eps}}\le C.
\end{equation*} 
\end{lemma}

The proof of Lemma \ref{heatapriori} is postponed to Appendix \ref{app:D} where we develop the well-posedness theory of \eqref{heat}; see Proposition \ref{prop:SHEapriori} and Corollary \ref{cor:SHECondBracket}  therein.

\subsubsection{The term $I_1$}
A bound on the term $I_1$ from \eqref{bigsplit} is a direct corollary of  \cref{l:ubound} and taming singularities lemma \cref{p:bfg}.
\begin{corollary}
\label{cor:I1}
Let $a\in(0,1]$. There exists a constant ${C=C(\|b\|_{\C^\gamma},\beta,\gamma, a, D, d, m)>0}$ such that for any 
$\mu\in(0,1]$, $n\in\N$, $0\leq S<T\leq T_0\le 1$ we have 
\begin{align}\label{eq:I1prebnd}
\Bigl\|&\int_S^T \Bigl(\Pi_1 S^\mu_{T_0-r} 
\begin{pmatrix}
0 \\
\frac{1}{\mu} b^n(u^\mu(r,\cdot))
\end{pmatrix} -G_{T_0-r}b^n(u^\mu(r,\cdot)) \Bigr) \, dr\Bigr\|_{L^m(\Omega;L^2(D))}\nn\\
&\qquad\le
C\mu^{\frac{a}{2}}(T_0-T)^{-a/2}(T-S)^{1+\frac{(\gamma\wedge 0)(3-\beta)}2}.
 \end{align}

\end{corollary}

\begin{proof} 
If $\gamma\geq 0$, the result  follows immediately from \cref{lem:SKv}(ii) applied with $\delta=\frac{a}2$.

Otherwise, if $\gamma<0$, we apply  \cref{l:ubound} with both moments exponents equal to $m$, $E=L^2(D)$, $p=2$, $\kappa=3-\beta$, , $Z=V^\mu$, $\phi=\psi^{\mu}$ and $L_r: L^2(D)\rightarrow E$ defined by \begin{equation*}
L_r:=\Pi_1 S^\mu_{T_0-r} 
 \begin{pmatrix}
0 \\
\frac{1}{\mu}\cdot
\end{pmatrix} -G_{T_0-r},\quad r\in[0, T]
\end{equation*}
and $L_r:= 0,$ for $r\in(T, 1].$
Thanks to \cref{twosettings} and in view of  \cref{l:lnddw}, $Z$ satisfies  \cref{a:main}(ii)-(iv) with constants independent of $\mu$.  It follows from  \cref{lem:SKv}(ii) applied  with $\delta=a/2$, that the operator  $(L_r)_{r\in[0,1]}$ satisfies \eqref{lassu} with $\Gamma:=C\mu^{a/2}(T_0-T)^{-a/2}.$ In addition, \cref{l:psimu} implies 
\begin{equation*}
  \|\E^s\|\phi (t) -\E^s\phi (t)\|_{L^2(D)}\|_{L^m(\Omega)}\le
    \|\phi (t) -\E^s\phi (t)\|_{L^m(\Omega;L^2(D))}\le C(t-s)^{1+\frac\gamma2(3-\beta)}.
\end{equation*}
for $C=C(\|b\|_{\C^\gamma},\beta,\gamma,d,m,D)$. Thus  $\phi=\psi^\mu$ satisfies \eqref{regrho-2} with $\rho={1+\frac\gamma2(3-\beta)}$. 
Furthermore,  thanks to our standing assumption on $\gamma$, namely \eqref{standgamma}, we have
\begin{equation*}
\gamma>\frac{1-\beta}{2(3-\beta)}>-\frac{1}{3-\beta},    
\end{equation*}
and thus the first part of condition \eqref{lmc} is satisfied. Since
\begin{equation*}
\frac{(3-\beta)(\gamma-1)}{2}+ 1+\frac{(3-\beta)\gamma}{2}=\gamma(3-\beta)+\frac{\beta-1}2
>0 
\end{equation*}
thanks to \eqref{standgamma},
we see that the  second part of condition \eqref{lmc} is satisfied. Thus, all conditions of  \cref{l:ubound} hold. Therefore bound  \eqref{eq:I1prebnd} follows  from \eqref{lmainresult}.
\end{proof}

We are now ready to provide the main estimate for $I_1$. In fact, it only remains to deal with the temporal singularity on the right-hand side of \eqref{eq:I1prebnd}. We do so by an appropriate application of \cref{p:bfg}.

\begin{lemma}\label{lem:I1}
Let $a\in[0,1]$.  There exists a constant ${C=C(\|b\|_{\C^\gamma},\beta,\gamma, a, D, d, m)>0}$ such that for any 
$\mu\in(0,1]$, $n\in\N$, $0\leq S<T\leq T_0\le 1$ we have
\begin{equation*}
\Bigl\| \int_S^T \Bigl(\Pi_1 S^\mu_{T_0-r} 
 \begin{pmatrix}
0 \\
\frac{1}{\mu} b^n(u^\mu(r,\cdot))
\end{pmatrix} -G_{T_0-r}b^n(u^\mu(r,\cdot)) \Bigr) dr\Bigr\|_{L^m(\Omega;L^2(D))}\le  C\mu^{\frac{a}{2}}(T-S)^{1+\frac{(\gamma\wedge 0)(3-\beta)-a}2}.
\end{equation*}
\end{lemma}

\begin{proof}
This part of the argument is relatively standard by now.
We apply \cref{p:bfg} to the metric space $E= L^m(\Omega; L^2(D))$ where, for $f,g\in E$ we put $d(f,g):=\|f-g\|_{L^m(\Omega;L^2(D))}$, and consider the process
$$
Y_t=\int_S^{T-t} \Bigl(\Pi_1 S^\mu_{T_0-r} 
 \begin{pmatrix}
0 \\
\frac{1}{\mu} b^n(u^\mu(r,\cdot))
\end{pmatrix} -G_{T_0-r}b^n(u^\mu(r,\cdot)) \Bigr) \, dr,\quad t\in[0,T-S].
$$
In light of \cref{cor:I1}, applied here with $(T-t, T-s, T)$ in place of $(S, T, T_0),$
\begin{align*}
d(Y_s,Y_t)&=\Bigl\| \int_{T-t}^{T-s} \Bigl(\Pi_1 S^\mu_{T_0-r} 
 \begin{pmatrix}
0 \\
\frac{1}{\mu} b^n(u^\mu(r,\cdot))
\end{pmatrix} -G_{T_0-r}b^n(u^\mu(r,\cdot)) \Bigr) \, dr\Bigr\|_{L^m(\Omega;L^2(D))}\\
&\le C\mu^{\frac{a}{2}}s^{-a/2}(t-s)^{1+\frac{(\gamma\wedge0)(3-\kappa)}2}.
\end{align*}
Thanks to \eqref{standgamma}, we have $1+\gamma(3-
\beta)/2>1/2\geq a/2$. Therefore, the desired estimate follows from \cref{p:bfg}.
\end{proof}

\subsubsection{The term $I_2$}
Next, we proceed with an estimate for the second term in \eqref{bigsplit}. The following is a corollary of the integral bound in \cref{l:l13} and  \cref{prop:SHE}.

\begin{corollary} \label{cor:I2} 
Let $\tau\in[0,1]$ satisfy
\begin{equation}\label{cor56cond}
\tau>\frac{(1-\gamma)(1-\frac\beta2)}{2}.
\end{equation}
Then there exists a constant ${C=C(\|b\|_{\C^\gamma},\beta,\gamma, D, d, m)>0}$ such that for any 
$\mu\in(0,1]$, $n\in\N$, $0\leq S<T\leq T_0\le 1$ we have
\begin{align}\label{eq:I2prebnd}
&\Bigl\| \int_S^T G_{T_0-r}  \bigg(
b^n(V^{heat}(r,\cdot)+\psi^\mu(r,\cdot))-
b^n(V^{heat}(r,\cdot)+\psi(r,\cdot))\bigg) \, dr\Bigr\|_{L^m(\Omega;L^2(D))}\nn\\
&\qquad \le  C  (T-S)^{1+\frac{(1-\frac\beta2)(\gamma-1)}2}\Bigl( \|\psi^\mu-\psi\|_{\C^0_t L^m_\omega L^2_x([S,T])} +
(T-S)^{\tau} [\psi^\mu-\psi]_{\C^\tau_tL^m_\omega L^2_x([S,T])}\Bigr).
\end{align}
\end{corollary}

\begin{proof}
Let $\eps>0$. 
We apply \cref{l:l13} with the following parameters: $H=L^2(D), L_r=G_{T_0-r}$ for $ r\in[0, T]$ and $L_r\equiv 0$ for $r\in[T,1]$, $E=L^\infty(D)$,  $Z=V^{heat}$, $\phi=\psi^\mu$. Clearly, under  \cref{twosettings},  conditions \eqref{keything} and \eqref{lassuu2}, with $\Gamma=1,$ are satisfied. Moreover, in view of \cref{l:shelnd}, $V^{heat}$ satisfies \cref{a:main}(ii)-(iv) with $\kappa=1-\beta/2.$ It follows from \cref{heatapriori}, that $\psi$ satisfies 
 \eqref{regrho} for some $C(\beta,\gamma, \eps, d, D, \|b\|_{\C^\gamma})>0$ and $\rho=1+\gamma(1-\beta/2)/2-\eps$. 

Next, by our standing assumption \eqref{standgamma}, for sufficiently
small $\eps>0$ we have
\begin{align*}
&\gamma>\frac{1-\beta}{2(3-\beta)}\wedge0>-\frac{\beta}{2-\beta}
=\frac{\kappa-1}{\kappa};\\
&\frac{\kappa(\gamma-2)}{2}+\rho
=\bigg(1-\frac{\beta}{2}\bigg)
\bigg(\gamma+\frac{\beta}{2-\beta}\bigg)-\eps>0
\end{align*}
Hence the first two conditions in \eqref{mc} are satisfied; the third is satisfied by assumption on $\tau$. Thus all the conditions of \cref{l:l13} are satisfied and \eqref{eq:I2prebnd} follows from \eqref{mainresult}.
    \end{proof}

\subsubsection{The term $I_3$} The term $I_3$ in \eqref{bigsplit} determines the rate of convergence in the small-mass approximation. In contrast to the terms encountered so far, this one contains two sources of noise $V^\mu$, $V^{heat}$. We treat it by studying the cases $\gamma\leq 0, \gamma>0$ separately and applying  \cref{lem:Z1Z2} which is tailored to this setting.

Recall that $\psi^\mu$ had different conditional regularities depending on whether $\gamma$ is positive or negative, see \cref{l:psimu}.

\begin{remark}\label{rem:I3strategy} In view of \cref{l:psimu}, a strategy for estimating the term $I_3$ in \eqref{bigsplit}  distinguishes two cases:

\textbf{Case 1:} $\frac{1-\beta}{2(3-\beta)}<\gamma\leq 0.$ Then we apply  \cref{lem:Z1Z2}(i) with $\psi=\psi^\mu$, $ Z_1(t)=V^\mu_t$, $Z_2(t)=V^{heat}_t$, $\kappa_1=3-\beta$, $\kappa_2=1-\beta/2$ and $\rho=1+(3-\beta)\gamma/2\in(0,1].$

\textbf{Case 2:} $\gamma> 0$. Here we apply  \cref{lem:Z1Z2}(i) with the same $\psi$, $ Z_1$, $Z_2$, $\kappa_1$,$\kappa_2$ as in Case 1 and $\rho=1$. Then we compare this with the rate obtained
by applying  \cref{lem:Z1Z2}(ii) with the same parameters and select the best one.
\end{remark}

\begin{lemma}\label{lem:I3} 
Let $\eps>0$. There exists a constant ${C=C(\|b\|_{\C^\gamma},\beta,\gamma, \eps,  D, d, m)>0}$ such that for any 
$\mu\in(0,1]$, $n\in\N$, $0\leq S<T\leq T_0\le 1$, one has 
\begin{align}\label{eq:I3prebndneg}
&\bigg\|   \int_S^T G_{T_0-r}\big[
b^n(V^\mu(r,\cdot)+\psi^\mu(r,\cdot))-
b^n(V(r,\cdot)+\psi^\mu(r,\cdot)\big]  \, dr\bigg\|_{L^m(\Omega;L^2(D))}\nn\\
&\qquad\leq C \mu^{(\frac12-\frac\beta4)f(\beta,\gamma)-\eps}(T-S)^{\frac12},
\end{align}
where
\begin{equation*}
      f(\beta,\gamma)=  \begin{cases}
                & 2\gamma+\frac{\beta-1}{3-\beta},\;\;\gamma\in (\frac{1-\beta}{2(3-\beta)}, 0],\quad \beta\in[1,2)
             \\&(\gamma+\frac{\beta-1}{3-\beta})\wedge1,\;\;\gamma\in (0, 1],\quad \beta\in[1,2)\\
            & \gamma,\;\;\gamma\in(0,1],\quad \beta\in(0,1).            
            \end{cases}
\end{equation*}
\end{lemma}

\begin{proof} \textbf{Step 1}. Let $(s,t)\in\Delta_{[0,1]}.$  We wish to apply  \cref{lem:Z1Z2}(i) with the following parameters:  $\psi^\mu$ in place of $\psi$, $ Z_1(t)=V^\mu_t$, $Z_2(t)=V^{heat}_t$.
We proceed to check the corresponding necessary conditions.

Fix a parameter $a\in(0,1-\frac\beta2)$ and let $\eps>0$ be small enough such that $a<1-\frac\beta2-\eps$. We will optimize our convergence rate over values of $a$. 

Under  \cref{twosettings},  \cref{l:shelnd,l:lnddw} assert that $Z_1, Z_2$ satisfy  \cref{a:main}(ii)-(iv) with $\kappa_1=3-\beta>\kappa_2=1-\beta/2$ and constants $C_1,C_1'>0$ independent of $\mu.$ Furthermore, it follows from \cref{lem:VmuVtemporal} and \ref{lem:VmuVspatial},  conditions  \eqref{eq:regsigma1},
\eqref{eq:regsigma2} are satisfied with $\Gamma_1=\mu^{a}$, $\delta=1-\beta/2-a$, $\Gamma_2=\mu^{\frac12-\frac\beta4-\eps}.$ Thanks to \cref{l:psimu},
we see that 
\begin{equation*}
[\psi^\mu]_{\C^{\rho}_t L^{2m}_\omega L^2_x([0,1])}\le C
\end{equation*}
uniformly over $\mu\in(0,1]$, for 
$C=C(\|b\|_{\C^\gamma},\beta,\gamma, d, m, D)>0$ 
and  $\rho=1+\frac12(\gamma\wedge0)(3-\beta)$. Thus it remains to check that conditions \eqref{mc31}, \eqref{mc32} are satisfied for some choice of $\nu\in[0,1]$.

First of all we see that thanks to \eqref{standgamma} and recalling \eqref{gammarecall}
\begin{equation*}
  \gamma>\frac{1-\beta}{2(3-\beta)}\wedge0>\frac{-\beta}{2-\beta}=1-\frac{1}{1-\beta/2}=1-\frac{1}{\kappa_2},
\end{equation*}
and thus first condition of \eqref{mc31} holds. Next, using this inequality  we get
\begin{equation*}
\rho+\frac{(\gamma-2)\kappa_2}{2}=\frac\beta2+\frac12(\gamma\wedge0)(3-\beta)+\frac\gamma2(1-\frac\beta2)
>\frac\beta2+\frac{(1-\beta)\wedge0}4-\frac\beta4>0,
\end{equation*}
and thus first condition of \eqref{mc32} holds. 

Rewriting the second condition of \eqref{mc31}, we get
\begin{equation}\label{3rdcond}
2\nu(\kappa_1-\delta)<\gamma\kappa_1+1,
\end{equation}
and the second condition of \eqref{mc32} is
\begin{equation}\label{4thcond}
2\nu(\kappa_1-\delta)<\gamma\kappa_1-\kappa_1+2\rho.   \end{equation}
Since $-\kappa_1+2\rho\le -1+2\le1$, we see that condition \eqref{4thcond} always implies \eqref{3rdcond}, and is satisfied  whenever
\begin{equation*}
0<\nu<\frac{(3-\beta)(\gamma+(\gamma\wedge0))+\beta-1}{4-\beta+2a}=:\nu_0.
\end{equation*}
Since $(3-\beta)(\gamma+(\gamma\wedge0))+\beta-1\le 3-\beta+\beta-1=2$, and $4-\beta+2a\ge2$, we see that $\nu_0\le1$. 

Thus, all the  conditions of \cref{lem:Z1Z2}(i) are met and we get from \eqref{L12main} for any $0\le S\le T\le T_0\le1$   
\begin{align}\label{rhsrate}
&\Bigl\|\int_S^T G_{T_0-r}\bigg[
b^n(V^\mu(r,\cdot)+\psi^\mu(r,\cdot))-
b^n(V^{heat}(r,\cdot)+\psi^\mu(r,\cdot))\bigg]  \, dr\bigg\|_{L^m(\Omega;L^2(D))}\nn\\&\qquad
\leq C(\mu^{\nu a}+\mu^{\frac12-\frac\beta4-\eps})( T-S)^{\frac12}.
\end{align}
for $C=C(\|b\|_{\C^\gamma},\beta,\gamma, d, m, D)>0$.

\textbf{Step 2}.
Now let us choose the best parameters $\nu$ and $a$ to optimize the convergence rate on the right-hand side of the above equation. 

\textbf{Step 2.1}. First, let us deal with the case $\gamma\le0$. Then it is clear that for fixed $a$ the product $\nu a$ is maximized when $\nu$ is as close to $\nu_0$ as possible, that is, we take $\nu:=\nu_0-\eps/a\in[0,1]$. For such choice of $\nu$, we have
\begin{equation*}
\nu a=(2\gamma(3-\beta)+\beta-1)\frac{a}{4-\beta+2a}-\eps.
\end{equation*}
Since the right-hand side of the above expression is increasing with $a$, we must take $a$ as large as possible (recall though that $a<1-\beta/2$). With such choice of $a$ we have
\begin{equation*}
\nu a=(2\gamma(3-\beta)+\beta-1)\frac{1-\frac\beta2}{6-2\beta}-2\eps=\gamma(1-\frac\beta2)+\frac{(\beta-1)(1-\frac\beta2)}{6-2\beta}-2\eps.
\end{equation*}
We see that this expression is less than $\frac12-\frac\beta4$ for all $\gamma\le0$, therefore together with \eqref{rhsrate}, this yields \eqref{eq:I3prebndneg} for the range $\gamma\le0$.

\textbf{Step 2.2}. Now consider the case $\gamma>0$. We see again that for fixed $a$ the product $\nu a$ is maximized when $\nu$ is as close to $\nu_0$ as possible. We get for such choice of $\nu$
\begin{equation*}
\nu a=(\gamma(3-\beta)+\beta-1)\frac{a}{4-\beta+2a}-\eps.
\end{equation*}
Now we see again that the right-hand side of the above identity is increasing with $a$, so choosing $a$ as close as possible to $1-\beta/2$ we get 
\begin{equation}\label{candrate}
\nu a=(\gamma(3-\beta)+\beta-1)\frac{1-\frac\beta2}{6-2\beta}-2\eps=\frac\gamma2(1-\frac\beta2)+\frac{(\beta-1)(1-\frac\beta2)}{6-2\beta}-2\eps.
\end{equation}

\textbf{Step 3}. Now let us deduce the rate we get for $\gamma\ge0$ using 
\cref{lem:Z1Z2}(ii). As mentioned above, condition \eqref{eq:regsigma2} is satisfied 
with $\Gamma_2=\mu^{\frac12-\frac\beta4-\eps}.$ Thus, all the conditions 
of \cref{lem:Z1Z2}(ii) are met and we get from \eqref{L12main'} for any $0\le S\le T\le T_0\le1$   
\begin{align*}
&\Bigl\|\int_S^T G_{T_0-r}\bigg[
b^n(V^\mu(r,\cdot)+\psi^\mu(r,\cdot))-
b^n(V^{heat}(r,\cdot)+\psi^\mu(r,\cdot))\bigg]  \, dr\bigg\|_{L^m(\Omega;L^2(D))}\nn\\&\qquad
\leq C\mu^{\gamma(\frac12-\frac\beta4)-\eps}( T-S)^{\frac12}.
\end{align*}
for $C=C(\|b\|_{\C^\gamma},\beta,\gamma, d, m, D)>0$.

Comparing this with \eqref{candrate}, we see that if $\beta<1$, then this rate is always better, and if $\beta>1$, then the rate given in \eqref{candrate} is better. This implies \eqref{eq:I3prebndneg} in the range when $\gamma\ge0$.
\end{proof}

All the ingredients needed to prove our quantitative Smoluchowski-Kramers approximation with irregular coefficients are now available. We complete the proof in the following section.

\subsection{Proof of \cref{t:ks}}\label{sec:SKproof}

\begin{proof}[Proof of \cref{t:ks}]

\textbf{Step 0: setup}.
Let $\eps>0$. We split the interval $[0,1]$ into subintervals $[T_i,T_{i+1}]$ 
for $T_i=i/N$, where $N\in\N$ is a large enough parameter to be chosen later.
For $i=0,...,N-1]$, we denote
\begin{align*}
X_i&:=\sup_{\substack{t\in[T_i,T_{i+1}]\\T\in[t,1]}}\limsup_{n\to\infty}\bigg\|  \int_0^t \big[\Pi_1S^\mu_{T-r}\begin{pmatrix}
0\\
\frac{1}{\mu}b^n(u^\mu(r,\cdot))
\end{pmatrix}- G_{T-r} b^n(u(r,\cdot))\big]\,dr  \bigg\|_{L^m(\Omega;L^2(D))}\\
&\phantom{:=}+\sup_{t\in[0,1]}\|\Pi_1S_t^\mu(u_0,v_0)-G_t(u_0)\|_{L^2(D)}.
\end{align*}
We will derive a recursive bound for $X_i$ in terms of $X_{i-1}$, where $i=0,...,N-1$, with the convention $X_{-1}:=\sup_{t\in[0,1]}\|\Pi_1S_t^\mu(u_0,v_0)-G_t(u_0)\|_{L^2(D)}$.

\textbf{Step 1: bounding the conditional seminorm of $\psi^\mu-\psi$}.
Recall inequality \eqref{bigsplit} and bounds for each of the error terms $I_1$, $I_2$, $I_3$ in  \cref{lem:I1} (with $a=1-\frac\beta2$), \cref{cor:I2} (with $\tau=\frac12$) and \cref{lem:I3}, correspondingly. We note that if $a=1-\frac\beta2$,
then the corresponding time exponent in \cref{lem:I1}
\begin{equation*}
1+\frac{(\gamma\wedge0)(3-\beta)-a}{2}=\frac12+\frac\beta4+\frac{(\gamma\wedge0)(3-\beta)}{2}>\frac12.
\end{equation*}
We also note that the choice $\tau=1/2$ satisfies condition \eqref{cor56cond} from \cref{cor:I2}. Therefore, we derive that there exists  a constant $C=C(\|b\|_{\C^\gamma},\beta,\gamma, \eps,  D, d, m)>0$, such that 
for any $0\le s \le t \le T\le 1$, $\mu\in(0,1]$, $n\in\N$ we have 
\begin{align}\label{eq:deltapsibnd}
&\bigg\|  \int_s^t \bigg[\Pi_1S^\mu_{T-r}\begin{pmatrix}
0\\
\frac{1}{\mu}b^n(u^\mu(r,\cdot))
\end{pmatrix}- G_{T-r} b^n(u(r,\cdot))\bigg]\,dr  \bigg\|_{L^m(\Omega;L^2(D))}\nn\\
&\quad \le C(t-s)^{\frac12}\bigl(\mu^{(\frac12-\frac\beta4)f(\beta,\gamma)-\eps}+
\|\psi^\mu-\psi\|_{\C^0_t L^m_\omega L^2_x([s,t])}\bigr)\nn\\
&\quad\phantom{\le}+C(t-s)[\psi^\mu-\psi]_{\C^\frac12_t L^m_\omega L^2_x([s,t])},
\end{align}
where the function $f(\beta,\gamma)$ is as in \cref{lem:I3}.
Recalling now the definition of $\psi_n^\mu$ and $\psi_n$ in \eqref{psinmud} and \eqref{psind} we deduce from \eqref{eq:deltapsibnd} with $T=t$ that for any $(s,t)\in\Delta_{[0,1]}$, $\mu\in(0,1]$, $n\in\N$ we have 
\begin{align}\label{psifinspimu}
&\|(\psi^\mu_n(t)-\psi_n(t))-\E^s(\psi^\mu_n(t)-\psi_n(t))\|_{L^m(\Omega;L^2(D))}\nn\\
&\quad \le C(t-s)^{\frac12}\bigl(\mu^{(\frac12-\frac\beta4)f(\beta,\gamma)-\eps}+
\|\psi^\mu-\psi\|_{\C^0_t L^m_\omega L^2_x([s,t])}\bigr)\nn\\
&\quad\phantom{\le}+(t-s)[\psi^\mu-\psi]_{\C^\frac12_t L^m_\omega L^2_x([s,t])},
\end{align}
where $C=C(\|b\|_{\C^\gamma},\beta,\gamma, \eps,  D, d, m)>0$. It  follows from 
 \cref{l:psimu,heatapriori} that for any $t\in[0,1]$ we have
\begin{equation}\label{finitefinite}
\|\psi^\mu\|_{\C^0_t L^m_\omega L^2_x([0,1])}+[\psi^\mu]_{\C^\frac12_t L^m_\omega L^2_x([0,1])}<\infty;\quad  
\|\psi\|_{\C^0_t L^m_\omega L^2_x([0,1])}+[\psi]_{\C^\frac12_t L^m_\omega L^2_x([0,1])}<\infty.    
\end{equation}
Hence by \eqref{eq:deltapsibnd},   we have $\sup_n\|\psi^\mu_n(t)-\psi_n(t)\|_{L^2(\Omega;L^2(D))}<\infty$. 
 Therefore, thanks to \cref{p:allcond}(iv), we can pass to the limit in \eqref{psifinspimu} as $n\to\infty$, divide both sides of the inequality by $(t-s)^{1/2}$ and take supremum over all $(s,t)\in\Delta_{[T_i,T_{i+1}]}$ for $i=0,...,N-1$. We get
\begin{align}\label{condpsipsimu}
[\psi^\mu-\psi]_{\C^{\frac12}_tL^m_\omega L^2_x([T_i,T_{i+1}])}&\le C_0\mu^{(\frac12-\frac\beta4)f(\beta,\gamma)-\eps}+C_0
\|\psi^\mu-\psi\|_{\C^0_t L^m_\omega L^2_x([T_i,T_{i+1}])}\nn\\
&\phantom{\le}+C_0N^{-\frac12}[\psi^\mu-\psi]_{\C^\frac12_t L^m_\omega L^2_x([T_i,T_{i+1}])}, 
\end{align}
where $C_0=C_0(\|b\|_{\C^\gamma},\beta,\gamma, \eps,  D, d, m)>0$. Therefore, taking $N$ large enough so that 
\begin{equation*}
C_0N^{-\frac12}\le \frac12,
\end{equation*}
we move the term $\frac12[\psi^\mu-\psi]_{\C^\frac12_t L^m_\omega L^2_x([T_i,T_{i+1}])}$ (which is finite by \eqref{finitefinite}) 
to the left-hand side of \eqref{condpsipsimu} and derive for any $i=0,...,N-1$
\begin{equation}\label{psiconddif}
[\psi^\mu-\psi]_{\C^{\frac12}_tL^m_\omega L^2_x([T_i,T_{i+1}])}\le C\mu^{(\frac12-\frac\beta4)f(\beta,\gamma)-\eps}+C
\|\psi^\mu-\psi\|_{\C^0_t L^m_\omega L^2_x([T_i,T_{i+1}])},
\end{equation}
where $C_0=C_0(\|b\|_{\C^\gamma},\beta,\gamma, \eps,  D, d, m)>0.$

\textbf{Step 2: bounding $X_i$.} It follows from the definition of $X_i$ and convergence of $\psi_n^\mu$ and $\psi_n$ to $\psi^\mu$ and $\psi$, respectively that 
\begin{equation*}
 \|\psi^\mu-\psi\|_{\C^0_t L^m_\omega L^2_x([T_i,T_{i+1}])}\le X_i.  
\end{equation*}
Next, the definition of $X_i$ and \eqref{eq:deltapsibnd}, \eqref{psiconddif} imply for any $i=0,...,N$
\begin{equation*}
 X_i\le X_{i-1}+ C N^{-\frac12}\mu^{(\frac12-\frac\beta4)f(\beta,\gamma)-\eps}+
  C N^{-\frac12}X_i.
\end{equation*}
Choosing now $N$ even larger if needed so that $CN^{-1/2}\le1/2$, and since $X_i<\infty$ by \eqref{eq:deltapsibnd} and \eqref{finitefinite}, we get
for any $i=0,...,N$
\begin{equation}\label{recursion}
 X_i\le 2X_{i-1}+\mu^{(\frac12-\frac\beta4)f(\beta,\gamma)-\eps}.
\end{equation}

\textbf{Step 3: conclusion.}
Since the constant $N$ depends only on $(\|b\|_{\C^\gamma},\beta,\gamma, \eps,  D, d, m)$, we get from \eqref{eq:SKdifference}, \eqref{eq:SKnoise},  \cref{lem:SKv}(i) and \eqref{recursion} that 
\begin{align*}\label{eq:SKdifference}
\sup_{t\in[0,1]}\|u_t^\mu-u_t\|_{L^m(\Omega;L^2(D))}&\le \sup_{t\in[0,1]}\|\psi_t^\mu-\psi_t\|_{L^m(\Omega;L^2(D))}+\sup_{t\in[0,1]}\|V_t^\mu-V^{heat}_t\|_{L^m(\Omega;L^2(D))}\\
&\le X_{N-1}+C\mu^{\frac12-\frac\beta4-\eps}\\
&\le C \mu^{(\frac12-\frac\beta4)f(\beta,\gamma)-\eps}+CX_{-1}\\
&\le C \mu^{((\frac12-\frac\beta4)f(\beta,\gamma)-\eps)\wedge \frac{c}{2}}(1+ \|(u_0,v_0)\|_{\H_c}),
\end{align*}
for $C=C(\|b\|_{\C^\gamma},\beta,\gamma, \eps,  D, d, m)>0$.
This implies \eqref{eq:SKstatement}.
\end{proof}

\appendix

\section{Semigroup bounds}\label{App:SGroupBnds}

Let $( D, \Delta)$ satisfy Assumption \ref{twosettings}. With $\{\lambda_k\}_{k\in\N}$ as in \eqref{eq:eigenpairs} define, for all $k\in\N, t\geq 0,$
\begin{equation}\label{eq:gWave}
    \begin{aligned}
f_k(t)=\cos(t\sqrt{\lambda_k})\;,\qquad g_k(t)= 
\begin{cases}
&  \frac{\sin(t\sqrt{\lambda_k)}}{\sqrt{\lambda_k}}\;,\;\;k\in\N\setminus\{0 \}\;,\\&
    t\;,\qquad\qquad k=0\;.
\end{cases}
    \end{aligned}
    \end{equation}
Next, for each $\mu\in(0,1],$ let $f^\mu_k, \tilde{g}^\mu_k$ solve the linear ordinary differential equation 
\begin{align}\label{eq:SDWEode}
    \mu \frac{d^2}{dt^2}z(t)+\frac{d}{dt}z(t)+\lambda_kz(t)=0\;,\;\;t>0
\end{align}
with initial data $(z(0),dz/dt(0))=(1,0)^\t$ and $(z(0), dz/dt(0))=(0,1)^\t$ respectively. Letting $g_k^\mu(t)=\mu^{-1}\tilde{g}^\mu_k(t),$ uniqueness of solutions for \eqref{eq:SDWEode} yields the identities
\begin{equation}\label{eq:gmufmurelations}
    f^{\mu}_k=g^{\mu}_k+\mu\frac{d}{dt}g^{\mu}_k\;,\;\;\frac{d}{dt} f^{\mu}_k=-\lambda_k g^{\mu}_k.
\end{equation}
Furthermore, $\tilde{g}^\mu_k$ is explictly given by
\begin{equation}\label{eq:gmuDamped}
    \begin{aligned}
\tilde{g}^\mu_k(t):=\mu  g^\mu_k(t)= 
\begin{cases}
\dfrac{2\mu e^{-t/(2\mu)}}{\sqrt{1-4\mu\lambda_k}}
\sinh\!\left(\dfrac{t}{2\mu}\sqrt{1-4\mu\lambda_k}\right),
& \lambda_k<\frac{1}{4\mu},
\\ \\
te^{-t/(2\mu)},
& \lambda_k=\frac{1}{4\mu},
\\ \\
\dfrac{2\mu e^{-t/(2\mu)}}{\sqrt{4\mu\lambda_k-1}}
\sin\!\left(\dfrac{t}{2\mu}\sqrt{4\mu\lambda_k-1}\right),
& \lambda_k>\frac{1}{4\mu}.
\end{cases}
 \end{aligned}
\end{equation}
For  $\theta\in\R$ and $(u,v)^\t\in \mathcal{H}_\theta,$ with Fourier series expansions $u=\sum_{k\in\N} u_k e_k,$ $ v=\sum_{k\in\N} v_k e_k,$ the action of the wave and damped wave semigroups in the position component is given, for $t\geq 0,$ by 
$$  \Pi_1S_t^{wave}\begin{pmatrix}
    u\\ v
\end{pmatrix} =  \sum_{k\in\N} (f_k(t)u_k+g_k(t)v_k)e_k          $$
and
$$   \Pi_1S_t^\mu\begin{pmatrix}
    u\\ v
\end{pmatrix} =  \sum_{k\in\N}(f_k^\mu(t)u_k+\tilde{g}^\mu_k(t)v_k)e_k.     $$
The following lemma collects several elementary estimates for the Fourier coefficients of the damped wave semigroup, which will be used several times in Appendices \ref{App:SGroupBnds} and \ref{app:B}.
\begin{lemma}\label{lem:dampedWavefourierbnd} For all $t\geq 0, k\in\N, \mu\in(0,1]$ we have 
\begin{equation*}
    |f^\mu_k(t)|\leq 1\;,\;\; |g^\mu_k(t)|\leq 1\;,\;\;\bigg|\frac{d}{dt}\tilde{g}^\mu_k(t)\bigg|\leq 1.
\end{equation*}
Moreover, for any $k\in\N\setminus\{0\}$ we have 
$$ |\tilde{g}^\mu_k(t)|\leq \sqrt{\frac{\mu}{\lambda_k}}.$$
\end{lemma}
\begin{proof} Multiplying \eqref{eq:SDWEode} by $2\frac{d}{dt}z$, integrating and taking into account initial conditions yields 
\begin{equation*}
    \begin{aligned}
        &\mu\bigg|\frac{d}{dt}f^\mu_k(t)\bigg|^2+\lambda_k|f^\mu_k(t)|^2+2\int_0^t\bigg|\frac{d}{dt}f^\mu_k(s)\bigg|^2ds=\lambda_k\;\;;\\&
        \mu^2\bigg|\frac{d}{dt}g^\mu_k(t)\bigg|^2+\mu\lambda_k|g^\mu_k(t)|^2+2\mu\int_0^t\bigg|\frac{d}{dt}g^\mu_k(s)\bigg|^2ds=1.
    \end{aligned}
\end{equation*}
Dropping the nonnegative terms we obtain 
$$   \lambda_k|f^\mu_k(t)|^2\leq \lambda_k\;,\;\;\bigg|\frac{d}{dt}\tilde{g}^\mu_k(t)\bigg|^2=\mu^2\bigg|\frac{d}{dt}g^\mu_k(t)\bigg|^2\leq 1,$$
hence the first and third inequalities hold. Dropping the first and third terms in the second equation we obtain $ \mu\lambda_k|g^\mu_k(t)|^2\leq 1.$ Hence, provided that $k\neq 0,$ the last estimate  holds as well. Finally, the first identity in \eqref{eq:gmufmurelations} and variation of constants yields
\begin{align*}
    g^\mu_k(t)=\frac{1}{\mu}\int_0^t e^{-(t-s)/\mu}f_k^\mu(s) ds.
\end{align*}
Thus the first estimate furnishes $|g^\mu_k(t)|\leq 1-e^{-t/\mu}\leq 1.$ The proof is complete. \end{proof}

\begin{proof}[Proof of Proposition \ref{lem:SKv}] Let $a\in [0,1], \mu, t\in(0,1].$ In view of \cite[Lemma 4.7, (74)-(75)]{brehier2026strong}, applied with $\eps=\sqrt{\mu}, \alpha=a,$ the following hold: for any $\delta\in[0,a/2]$ there exists $C=C(a,\delta)>0$ such that for any $k\in\N$
\begin{equation}\label{eq:SKfourier1}
    \begin{aligned}
    |f^\mu_k(t)-e^{-\lambda_k t}|\leq C\mu^{a/2}t^{-\delta}(1+\lambda_k)^{a/2-\delta}      
    \end{aligned}
\end{equation}
and for any $\delta\in[a/2, 1/2]$
\begin{equation}\label{eq:SKfourier2}
    \begin{aligned}
    |g^\mu_k(t)-e^{-\lambda_k t}|\leq C\mu^{a/2}t^{-\delta}(1+\lambda_k)^{a/2-\delta}.   
    \end{aligned}
\end{equation}
Although these estimates are established therein for the Dirichlet Laplacian, their proofs apply verbatim to all positive eigenvalues (i.e. for $k\geq 1$). Moreover, both estimates are trivially true for $k=0$ since $\lambda_0=0, f^\mu_0=1, g^\mu_0(t)=1-e^{-t/\mu}.$ We proceed now to the main part of the proof.
\begin{itemize}
    \item[$(i)$] Let $\delta\in[0,a/2], (u,v)^\t\in\mathcal{H}_{a-2\delta}.$ Expanding the semigroup difference in the Fourier basis and using \eqref{eq:SKfourier1} we obtain
    \begin{equation*}
        \begin{aligned}
            \bigg\|\Pi_1 S^\mu_{t} 
 \begin{pmatrix}
u \\ 0
\end{pmatrix}-G_tu       &\bigg\|^2_{L^2(D)}=\sum_{k=0}^{\infty}|f^\mu_k(t)-e^{-\lambda_k t}|^2u_k^2\\&
\leq C\mu^{a}t^{-2\delta}\sum_{k=0}^{\infty}(1+\lambda_k)^{a-2\delta}u_k^2=C\mu^{a}t^{-2\delta}\|u\|^2_{H^{a-2\delta}}.
        \end{aligned}
    \end{equation*}
Turning to the velocity component, we use \eqref{eq:SKfourier2} with $a=0, \delta=1/2$ and $t\leq 1$ to obtain
\begin{equation*}
    \begin{aligned}
        |g^\mu_k(t)|\leq |g^\mu_k(t)-e^{-\lambda_k t}|+e^{-\lambda_k t}\leq Ct^{-\frac{1}{2}}(1+\lambda_k)^{-\frac{1}{2}}+e^{t}e^{-(1+\lambda_k)t}\leq Ct^{-\frac{1}{2}}(1+\lambda_k)^{-\frac{1}{2}}.
    \end{aligned}
\end{equation*}
Moreover, from Lemma \ref{lem:dampedWavefourierbnd} we deduce $  |g^\mu_k(t)|\leq C\mu^{-\frac{1}{2}}(1+\lambda_k)^{-\frac{1}{2}}.  $ Interpolating between these two bounds and using that $0\leq 1-a+2\delta\leq 1$ we obtain 
$$  |g^\mu_k(t)|\leq C\mu^{-\frac{1-a}{2}}t^{-\delta}(1+\lambda_k)^{-\frac{1-a}{2}-\delta}.$$
Thus, 
\begin{equation*}
    \begin{aligned}
         \bigg\|\Pi_1 S^\mu_{t} &
 \begin{pmatrix}
0 \\ \mu^{-\frac{1}{2}}v
\end{pmatrix}\bigg\|^2_{L^2(D)}=\sum_{k=0}^{\infty}\mu^2|g^\mu_k(t)|^2\frac{v^2_k}{\mu}\\&\leq Ct^{-2\delta}\mu\mu^{-(1-a)}\sum_{k=0}^{\infty}(1+\lambda_k)^{a-2\delta-1}v_k^2 =Ct^{-2\delta}\|v\|^2_{H^{a-2\delta-1}}.
    \end{aligned}
\end{equation*}
\item[$(ii)$] Let $\delta\in[a/2, 1/2].$ In view of \eqref{eq:SKfourier2} we have 
\begin{equation*}
\begin{aligned}
     \bigg\|\Pi_1 S^\mu_{t} &
 \begin{pmatrix}
0 \\ \frac{1}{\mu}v
\end{pmatrix}-G_tv       \bigg\|^2_{L^2(D)}=\sum_{k=0}^{\infty}|g^\mu_k(t)-e^{-\lambda_k t}|^2v_k^2\\&
\leq Ct^{-2\delta}\mu^{a}\sum_{k=0}^{\infty}(1+\lambda_k)^{a-2\delta}v_k^2= Ct^{-2\delta}\mu^{a}\|v\|^2_{H^{a-2\delta}}.
\end{aligned}
\end{equation*}
\end{itemize}
\end{proof}

\section{Bounds on stochastic convolutions}\label{app:B}

In this section we collect several estimates  for the solutions of the linear stochastic heat, wave and damped wave equations

\begin{align}
  &\d_{t} V^{heat}=\Delta V^{heat}+(I-\Delta)^{-\frac{d-\beta}4}\xi,\label{lSHE}\\&
\d^2_{tt} V^{wave}=\Delta V^{wave}+(I-\Delta)^{-\frac{d-\beta}4}\xi,\label{lSWE}\\&
\mu\d^2_{tt} V^\mu+ \partial_t V^\mu=\Delta V^\mu+(I-\Delta)^{-\frac{d-\beta}4}\xi,\label{lSDWE}
\end{align}
with initial data $V^{heat}(0)=V^{wave}(0)=V^\mu(0)=\partial_tV^{wave}(0)=\partial_tV^\mu(0)=0.$
Under Assumption \ref{twosettings} and for any $t\in[0,1]$, $x\in D$ we have 
\begin{align}\label{eq:lin-SHE}
V^{heat}(t,x)&= \sum_{k=0}^\infty e_k(x)(1+\lambda_k)^{-\frac{d-\beta}4}\int_0^t e^{-\lambda_k(t-s)}dB_k(r),\\
V^{wave}(t,x)&=\sum_{k=0}^\infty e_k(x) (1+\lambda_k)^{-\frac{d-\beta}4}\int_0^t g_k(t-r)dB_k(r), \label{eq:lin-SWE}\\
V^\mu(t,x)&=\sum_{k=0}^\infty e_k(x) (1+\lambda_k)^{-\frac{d-\beta}4}\int_0^t g^\mu_k(t-r)dB_k(r), \label{eq:lin-SDWE}
\end{align}
where $(B_i)_{i\in\N}$ are independent standard Brownian motions and the coefficients $g, g^\mu_k$ are given by \eqref{eq:gWave} and \eqref{eq:gmuDamped} respectively.

\subsection{Conditional variance upper bounds}
In this section we verify that $V^{wave}, V^\mu$ satisfy the upper bound from Assumption \ref{a:main}(v). \begin{lemma}[Verification of \eqref{large} for SWE]\label{l:upperw}
Let $ d\in\N, \beta\in(0,2)$ with $\beta\leq d$ and $V^{wave}$ \eqref{eq:lin-SWE} be the solution of \eqref{lSWE}. There exists $C>0$  such that for all $(s,t)\in\Delta_{[0,1]}$ we have 
\begin{equation*}
\var(V^{wave}(t,x)-\E^s V^{wave}(t,x))\le C (t-s)^{3-\beta}.
\end{equation*}
\end{lemma}
\begin{proof}
Let $(s,t)\in\Delta_{[0,1]}, x\in D.$ By It\^o isometry we have
\begin{equation*}
    \begin{aligned}
         \textnormal{Var}\big( V^{wave}(t,x)&- \E^sV^{wave}(t,x)   \big)\\&
         =\sum_{k=0}^{\infty}e^2_k(x)(1+\lambda_k)^{-\frac{d-\beta}{2}}\int_0^{t-s} g_k^2(r)dr  
         \\&=\sum_{k=0}^{\infty}e^2_k(x)(1+\lambda_k)^{-\frac{d-\beta}{2}}\int_0^{t-s}\frac{\sin^2(r\sqrt{\lambda_k)}}{\lambda_k}dr,
    \end{aligned}
\end{equation*}
where the integrand is understood to be equal to $r^2$ for $k=0.$ Using the elementary inequality $|\sin(x)|\leq |x|\wedge 1$ we obtain 
\begin{equation*}
    \begin{aligned}
         \textnormal{Var}&\big( V^{wave}(t,x)- \E^sV^{wave}(t,x)   \big)\\&= e^2_0(x)\int_0^{t-s}r^2dr+  \sum_{k=1}^{\infty}e^2_k(x)(1+\lambda_k)^{-\frac{d-\beta}{2}}\int_0^{t-s}\frac{\sin^2(r\sqrt{\lambda_k)}}{\lambda_k}dr\\&
         \leq   C\|e_0\|^2_{L^\infty_x}(t-s)^3+ \sum_{k=1}^{\infty}e^2_k(x)(1+\lambda_k)^{-\frac{d-\beta}{2}}\int_0^{t-s}\frac{(\lambda_k r^2\wedge 1)}{\lambda_k}dr\\&
         \lesssim \|e_0\|_{L^\infty_x}(t-s)^3+\sum_{k\geq 1: \lambda_k(t-s)^2\leq 1}e^2_k(x)(1+\lambda_k)^{-\frac{d-\beta}{2}}(t-s)^3\\&+\sum_{k\geq 1: \lambda_k(t-s)^2> 1}e^2_k(x)\lambda_k^{-\frac{d-\beta}{2}-1}(t-s).
    \end{aligned}
\end{equation*}
Turning to the first sum, \eqref{spectrum} furnishes
\begin{align*}
     \sum_{k\geq 1: \lambda_k\leq (t-s)^{-2}}e^2_k(x)(1+\lambda_k)^{-\frac{d-\beta}{2}}\leq \sup_{k\geq 1}\|e_k\|^2_{L^\infty_x}\sum_{k\geq 1: \lambda_k\leq (t-s)^{-2}}\lambda_k^{-\frac{d-\beta}{2}},
\end{align*}
where we recall that $\beta\leq d.$
By integral comparison and the spectral lower bound from Assumption \ref{spectrum} we have 
$$  \sum_{k\geq 1:\lambda_k\leq (t-s)^{-2}}\lambda_k^{-\frac{d-\beta}{2}}\lesssim   \sum_{1\leq k\leq C((t-s)^{-2})^{d/2}}k^{-1+\beta/d}\leq 1+ \int_1^{C(t-s)^{-d}} r^{-1+\beta/d}dr\lesssim (t-s)^{-\beta},     $$
where we used that $\beta\leq d.$
Thus, 
$$   (t-s)^3 \sum_{k\geq 1: \lambda_k\leq (t-s)^{-2}}e^2_k(x)\lambda_k^{-\frac{d-\beta}{2}} \lesssim (t-s)^{3-\beta}.  $$
Similarly, from the upper and lower spectral bounds in Assumption \ref{twosettings} and \eqref{spectrum}, the second sum gives
\begin{equation*}
    \begin{aligned}
          (t-s)&\sum_{k\in\N: \lambda_k> (t-s)^{-2}}e^2_k(x)\lambda_k^{-\frac{d-\beta}{2}-1} \lesssim (t-s)\sum_{k>C (t-s)^{-d}} k^{-\frac{2}{d}(\frac{d-\beta}{2}+1    )}\\&
          \lesssim (t-s)\int_{C(t-s)^{-d}}^{\infty}r^{-\frac{2}{d}(\frac{d-\beta}{2}+1    )}dr\lesssim (t-s)^{1-d(\beta-2)/d}=(t-s)^{3-\beta},
    \end{aligned}
\end{equation*}
where the last integral is finite since $\beta<2.$
Hence \eqref{large} holds with $\kappa=3-\beta$ and $\ell=1.$
\end{proof}

\begin{lemma}[Verification of \eqref{large} for SDWE]\label{l:upperDW}
For each $\mu\in(0,1],$ let  $V^{\mu}$ \eqref{eq:lin-SDWE} be the solution of \eqref{lSDWE} and for any $ d\in\N,$ let  $\beta\in(0,2)$ with $\beta\leq d.$ There exists $C>0$  such that for all $\mu\in (0,1]$ and $(s,t)\in\Delta_{[0,1]}$ with $t-s\leq \sqrt{\mu}$ we have 
\begin{equation*}
\var(V^{\mu}(t,x)-\E^s V^{\mu}(t,x))\le C \mu^{\frac{\beta}{2}-2}(t-s)^{3-\beta}.
\end{equation*}
\end{lemma}

\begin{proof}
Letting $(s,t)\in\Delta_{[0,1]}, \mu\in(0,1]$ and $g_k^\mu$ as in \eqref{eq:gmuDamped} we have 
\begin{equation*}
    \begin{aligned}
         \textnormal{Var}\big( V^\mu(t,x)&- \E^sV^\mu(t,x)   \big)=\sum_{k=0}^{\infty}e^2_k(x)(1+\lambda_k)^{-\frac{d-\beta}{2}}\int_0^{t-s} (g_k^\mu(r))^2dr
    \end{aligned}
\end{equation*}
In view of Lemma \ref{lem:dampedWavefourierbnd} we have, for all $k\geq 1, r\in[0,t-s]$
$$ |g_k^\mu(r)|=\mu^{-1}|\tilde{g}_k^\mu(r)|\lesssim \frac{1}{\sqrt{\lambda_k\mu}}\wedge \frac{r}{\mu},$$ where we also used that $\tilde{g}^\mu_k(0)=0;$ note also that for $k=0$ we have $g^\mu_0(r)=1-e^{r/\mu}\leq r/
\mu.$ Hence, 
\begin{equation*}
    \begin{aligned}
         \textnormal{Var}\big( V^\mu(t,x)&- \E^sV^\mu(t,x)   \big)\lesssim \sum_{k=0}^{\infty}e^2_k(x)(1+\lambda_k)^{-\frac{d-\beta}{2}}\int_0^{t-s}\bigg( \frac{1}{\lambda_k\mu}\wedge \frac{r^2}{\mu^2}\bigg)dr\\&
         \lesssim \sum_{k=0}^{\infty}e^2_k(x)(1+\lambda_k)^{-\frac{d-\beta}{2}}\bigg( \frac{t-s}{\lambda_k\mu}\wedge \frac{(t-s)^3}{\mu^2}\bigg).
    \end{aligned}
\end{equation*}
Taking $\ell=\sqrt{\mu}, t-s\leq \ell,$ we split the sum at $\mu/(t-s)^2\geq 1$ to obtain 
\begin{equation*}
    \begin{aligned}
         \textnormal{Var}\big( V^\mu(t,x)&- \E^sV^\mu(t,x)   \big)\lesssim  \frac{(t-s)^3}{\mu^2}\sum_{k\in\N: \lambda_k\leq \mu/(t-s)^2}e^2_k(x)(1+\lambda_k)^{-\frac{d-\beta}{2}}\\&
         +\frac{t-s}{\mu}\sum_{k\in\N: \lambda_k>\mu/(t-s)^2}e^2_k(x)\lambda_k^{-\frac{d-\beta}{2}-1}.
 \end{aligned}
\end{equation*}
Proceeding exactly as in the case of SWE we obtain
\begin{equation}\label{eq:SDWEub}
    \begin{aligned}
         \textnormal{Var}\big( V^\mu(t,x)&- \E^sV^\mu(t,x)   \big)\lesssim \mu^{\frac{\beta}{2}-2}(t-s)^{3-\beta},
 \end{aligned}
\end{equation}
hence \eqref{large} holds with $\ell=\sqrt{\mu}$ and $\kappa=3-\beta.$
\end{proof}

\begin{remark}[On the constant $\ell$]\label{rem:ell} We remark that the conditional variance of $V^\mu$ is upper bounded by $(t-s)^{3-\beta}$ only for small enough time intervals of size $O(\sqrt{\mu})$. On larger time scales, the solution of linear SDWE \eqref{eq:lin-SDWE} behaves more like the heat equation (i.e. the required upper bound holds with the smaller exponent $1-\beta/2$; recall the heuristics from \eqref{eq:heatscaling}); see also proof of Lemma \ref{l:lnddw} for the corresponding lower bound. However, the sewing estimates employed in Sections \ref{sec:WP}, \ref{sec:SK} rely on the small-scale behavior of the noise. For this reason, Assumption \ref{a:main} (v) is formulated for $t-s\leq\ell$ in order to accommodate this behavior of the SDWE. In contrast, Lemma \ref{l:upperw} shows that for SWE we may take $\ell=1.$
\end{remark}

\begin{corollary}\label{cor:RegrhoUniform} Suppose that Assumption \ref{twosettings} holds. There exists $C>0$ such that for all $(s,t)\in\Delta(0,1)$ and a.e. in $ x\in D,$
$$ \var(V^{heat}(t,x)-\E^sV^{heat}(t,x))+\sup_{\mu\in(0,1]}\var(V^\mu(t,x)-\E^sV^\mu(t,x))\leq C(t-s)^{1-\beta/2}.$$
\end{corollary}

\begin{proof} Let $t-s\leq\mu.$ Since $\mu\leq\sqrt{\mu},$  \eqref{eq:SDWEub} implies \begin{equation*}
    \begin{aligned}
         \sigma_\mu^2(s,t,x)&:=\textnormal{Var}\big( V^\mu(t,x)- \E^sV^\mu(t,x)   \big)\\&\lesssim \mu^{\frac{\beta}{2}-2}(t-s)^{3-\beta}=(t-s)^{1-\beta/2}\bigg( \frac{t-s}{\mu}  \bigg)^{2-\beta/2}\leq (t-s)^{1-\beta/2}.
 \end{aligned}
\end{equation*}
Next, let $t-s>\mu,$ $a<1-\beta/2.$ In view of Lemma \ref{lem:VmuVtemporal} we have
$$   \big\|\sigma_\mu^2(s,t,\cdot)-\sigma^2(s,t,\cdot)     \big\|_{L^\infty_x}\lesssim \mu^a(t-s)^{1-\beta/2-a}\leq(t-s)^{1-\beta/2},     $$ 
where $\sigma^2(s,t,x)=\textnormal{Var}\big( V^{heat}(t,x)- \E^sV^{heat}(t,x)   \big)$ is the conditional variance of the solution $V$ of the linear SHE \eqref{eq:lin-SHE}. By triangle inequality it follows that
\begin{equation*}
    \begin{aligned}
      \sup_{\mu\in(0,1]}\|\var(V^\mu(t,\cdot)-&\E^sV^\mu(t,\cdot))\|_{L^\infty_x}\lesssim  (t-s)^{1-\beta/2}\\&+\sum_{k=0}^{\infty}e^2_k(x)(1+\lambda_k)^{-\frac{d-\beta}{2}}\int_s^t e^{-2\lambda_k(t-r)}dr.
    \end{aligned}
\end{equation*}
Under Assumption \ref{twosettings} (and \eqref{spectrum}), the last sum is upper bounded, up to a constant, by   $$\int_0^{t-s}\sum_{k=0}^\infty (1+k^{2/d})^{-\frac{d-\beta}{2}}\exp(-crk^{2/d})\,dr\lesssim (t-s)^{1-\beta/2}.    $$
The estimate for $V^\mu$ follows from the combination of the last two displays. The estimate for $V^{heat}$ follows from the last bound.
\end{proof}

\subsection{Conditional variance lower bounds}
Here we prove that $V^{wave}, V^\mu, V^{heat}$ satisfy a local non-determinism property that is crucial for the proof of our main results. In particular, we verify that the conditional variance lower bounds from Assumption \ref{a:main}(iv) are satisfied with an appropriate exponent $\kappa.$ Such space-time pointwise estimates for conditional variances are non-standard in the relevant literature and may be of independent interest. For this reason, their proofs are presented below in full detail.

In each case, the value of the exponent $\kappa$ coincides with the constant $2H,$ where $H= H^{heat}$ or $H^{wave},$ that was derived via heuristic scaling arguments in Section \ref{sec:Intro}; see \eqref{eq:heatscaling}, \eqref{eq:wavescaling} therein. In all three cases, we obtain the desired estimates by showing that the conditional variance is lower bounded, up to a constant, by the heat kernel corresponding to the eigenpairs $\{(\lambda_k,e_k)\}_{k\in\N}$ \eqref{eq:eigenpairs}, given by 
\begin{equation}\label{eq:heatkernel}  P_t(x,y):=\sum_{k=0}^{\infty} e_k^2(x)e^{-t\lambda_k},\;x,y\in D,t>0.
\end{equation}
To complete the proofs we use the lower bound
\begin{equation}\label{eq:Plowerbnd}
    P_t(x,x)\geq C t^{-d/2}
\end{equation}
which holds for $C=C(d)>0$ and all $t,x$ and follows from Assumption \ref{a:main}.

\begin{lemma}[Verification of \eqref{varv} for SWE]\label{l:lndw}
Let $ d\in\N, \beta\in(0,2)$ with $\beta\leq d$ and $V^{wave}$ \eqref{eq:lin-SWE} be the solution of \eqref{lSWE}. Under Assumption \ref{twosettings}, there exists $C>0$  such that for all $(s,t)\in\Delta_{[0,1]}, x\in D$ we have 
\begin{equation*}
\var(V^{wave}(t,x)-\E^s V^{wave}(t,x))\ge C (t-s)^{3-\beta}.
\end{equation*}
\end{lemma}

\begin{proof} 
Let $(s,t)\in\Delta_{[0,1]}, x\in D.$ For each $k\geq 1$ we use the bound 
\begin{equation}\label{eq:SWELNDlbound}
    \begin{aligned}
        \int_0^{t-s}\sin^2(r\sqrt{\lambda_k})dr&=(t-s)\int_0^1\sin^2\big(r\sqrt{\lambda_k}(t-s)\big)dr\\&\gtrsim \frac{(t-s)^3\lambda_k}{1+(t-s)^2\lambda_k}\geq \frac{(t-s)^3\lambda_k}{1+(t-s)^2(1+\lambda_k)},
    \end{aligned}
\end{equation}
which holds for all $s<t$.

This estimate, along with It\^o's isometry, furnishes
\begin{equation*}
    \begin{aligned}
          \textnormal{Var}\big( V^{wave}(t,x)&- \E^sV^{wave}(t,x)   \big)\gtrsim (t-s)^3\sum_{k=0}^{\infty} e_k^2(x)\frac{(1+\lambda_k)^{-\frac{d-\beta}{2}}}{1+(t-s)^2(1+\lambda_k)}\\&
          =(t-s)^{3+d-\beta}\sum_{k=0}^{\infty} e_k^2(x)\frac{[(t-s)^{2}(1+\lambda_k)]^{-\frac{d-\beta}{2}}}{1+(t-s)^2(1+\lambda_k)},
    \end{aligned}
\end{equation*}
where we also used the trivial estimate
$ \int_0^{t-s} r^2dr=\frac{(t-s)^3}{3}\geq (t-s)^3/(3(1+(t-s)^2)$ for the term with $k=0.$

Since $\beta\leq d,$ we apply the inequality $y^{-\rho}/(1+y)\geq C_\rho e^{-2y},$ which holds for all $\rho\geq 0$ some constant $C_\rho> 0$ and all $y>0,$ to get
\begin{equation}\label{eq:SWELNDVarlb}
    \begin{aligned}
          \textnormal{Var}\big( V^{wave}(t,x)&- \E^sV^{wave}(t,x)   \big)\gtrsim(t-s)^{3+d-\beta}\sum_{k=0}^{\infty} e_k^2(x) e^{-2(t-s)^2(1+\lambda_k)}\\&
          =(t-s)^{3+d-\beta}e^{-2(t-s)^2}\sum_{k=0}^\infty e_k^2(x) e^{-2(t-s)^2\lambda_k}\\&
          \geq e^{-2}(t-s)^{3+d-\beta} P_{2(t-s)^2}(x,x).
 \end{aligned}
\end{equation}
In view of \eqref{eq:Plowerbnd}, the conclusion follows.
\end{proof}
We proceed now to the case of the SDWE solution $V^\mu.$ Obtaining a lower bound that is uniform in $\mu\in(0,1]$ is more involved since the small and large-time regimes require different estimates and must be considered separately. This feature of the SDWE has already been discussed in Remark \ref{rem:ell}. 

In the proof we shall make use of the bound
\begin{equation}\label{eq:localSpectralEstimate}
  \sum_{\lambda_k\leq L}e_k^2(x)\geq C L^{d/2},\qquad L\geq 1   
\end{equation}
which holds for some $C>0$ independent of $x\in D$ and is valid under Assumption \ref{twosettings}.

\begin{lemma}[Verification of \eqref{varv} for SDWE]\label{l:lnddw}
Let $\mu\in(0,1], d\in\N, \beta\in(0,2)$ with $\beta\leq d$ and $V^{\mu}$ \eqref{eq:lin-SDWE} be the solution of \eqref{lSDWE}. Under Assumption \ref{twosettings}, there exists $C>0$  such that for all $(s,t)\in\Delta_{[0,1]}, x\in D$ we have 
\begin{equation}\label{eq:SDWEheatlikeLND}
\begin{aligned}\inf_{\mu\in(0,1]}\textnormal{Var}\big(V^\mu(t,x)-\E^s V^\mu(t,x)\big)\geq C(t-s)^{3-\beta}. 
\end{aligned}
\end{equation}
\end{lemma}

\begin{proof}
 Let $(s,t)\in\Delta_{[0,1]}, x\in D.$ By It\^o isometry we have 
$$    \textnormal{Var}\big(V^\mu(t,x)-\E^s V^\mu(t,x)\big)= \sum_{k=0}^{\infty} e_k^2(x)(1+\lambda_k)^{-\frac{d-\beta}{2}}\int_s^t  (g^\mu_k(t-r))^2dr,     $$
where $g^\mu_k$ is given in \eqref{eq:gmuDamped}.
We distinguish now the following two cases:\\
 \textit{Case 1: $4\mu\lambda_k>1.$} Letting
$ \omega^\mu_{k}:=\frac{\sqrt{4\mu\lambda_k-1}}{2\mu} $  and arguing exactly as in \eqref{eq:SWELNDlbound} we have
$$ \int_0^{t-s}\sin^2(r \omega^\mu_{k})dr\gtrsim \frac{(t-s)^3 (\omega^\mu_{k})^2}{1+(t-s)^2 (\omega^\mu_{k})^2}, $$
up to a constant independent of $\mu.$ Thus,
\begin{align*}
   \int_s^t(g^\mu_k(t-r))^2 dr&\geq \frac{e^{-(t-s)/\mu}}{\mu^2 (\omega^\mu_{k})^2}\int_0^{t-s}\sin^2(r \omega^\mu_{k})dr\\&
   \geq C e^{-(t-s)/\mu}\frac{(t-s)^3}{\mu^2}\frac{1}{1+\frac{(t-s)^2}{\mu}\lambda_k}.
\end{align*}

 \textit{Case 2: $4\mu\lambda_k\leq 1.$} In this case we use the bound $\sinh(x)\geq x$ that is valid for all $x\geq 0.$ From this, we obtain a lower bound that is identical to the one from Case 1, i.e. 
\begin{align*}
   \int_s^t(g^\mu_k(t-r))^2 dr&\geq C \int_s^t e^{-(t-r)/\mu}
\dfrac{(t-r)^2}{\mu^2} dr\\&\geq C e^{-(t-s)/\mu}\frac{(t-s)^3}{\mu^2}\\&
\geq C e^{-(t-s)/\mu}\frac{(t-s)^3}{\mu^2}\frac{1}{1+\frac{(t-s)^2}{\mu}\lambda_k}.
\end{align*}
Thus, in both cases we have
\begin{align*}
    \textnormal{Var}\big(V^\mu(t,x)&-\E^s V^\mu(t,x)\big)\geq
     C e^{-(t-s)/\mu}\frac{(t-s)^3}{\mu^2}\sum_{k=0}^{\infty}e_k^2(x)\frac{(1+\lambda_k)^{-\frac{d-\beta}{2}}}{1+\frac{(t-s)^2}{\mu}\lambda_k}\\&
     \geq C e^{-(t-s)/\mu}\mu^{-2-\frac{d-\beta}{2}}(t-s)^{3+d-\beta}\sum_{k=0}^{\infty}e_k^2(x)\frac{[\frac{(t-s)^2}{\mu}(1+\lambda_k)]^{-\frac{d-\beta}{2}}}{1+\frac{(t-s)^2}{\mu}(1+\lambda_k)}\\&
     \geq C e^{-(t-s)/\mu}\mu^{-2-\frac{d-\beta}{2}}(t-s)^{3+d-\beta}\sum_{k=0}^{\infty}e_k^2(x)e^{-\frac{2(t-s)^2}{\mu}(1+\lambda_k)},
\end{align*}
where we argued exactly  as in \eqref{eq:SWELNDVarlb}. The heat kernel lower bound \eqref{eq:Plowerbnd} furnishes
\begin{align*}
    \textnormal{Var}\big(V^\mu(t,x)-\E^s V^\mu(t,x)\big)&\geq C e^{-(t-s)/\mu}\mu^{-2-\frac{d-\beta}{2}}(t-s)^{3+d-\beta}e^{-\frac{2(t-s)^2}{\mu}}P_{\frac{2(t-s)^2}{\mu}}(x,x)\\&
    \geq C e^{-3(t-s)/\mu}\mu^{\frac{\beta}{2}-2}(t-s)^{3-\beta}\\&
    \geq C e^{-3(t-s)/\mu}(t-s)^{3-\beta},
\end{align*}
where we used that $t-s\in [0,1],$ $\beta<4$ and $\mu\in(0,1]$ to obtain the last two lines.
We observe now that the last lower bound depends on $\mu$ and, in fact, becomes trivial as $\mu\to 0.$

In order to obtain an independent lower bound, we assume that $t-s\geq C\mu$ for some constant $C>4$ and write
\begin{equation*}
\begin{aligned}    \textnormal{Var}\big(V^\mu(t,x)&-\E^s V^\mu(t,x)\big)\geq \sum_{k\in\N: \lambda_k\leq (t-s)^{-1}} (1+\lambda_k)^{-\frac{d-\beta}{2}} e_k^2(x) \int_{\frac{t-s}{2}}^{t-s} \big| g^\mu_k(r)\big|^2 dr.
 \end{aligned}
\end{equation*}
Notice that, on this domain of summation/integration,
$ \mu\lambda_k\leq \mu/(t-s)\leq 1/C<1/4.$ Thus,
\begin{equation*}
        g^\mu_k(r)=\frac{e^{-\frac{r}{2\mu}(1-\sqrt{1-4\mu\lambda_k})}}{\sqrt{1-4\mu\lambda_k}}\bigg(1-e^{-\frac{r\sqrt{1-4\mu\lambda_k}}{\mu}}\bigg)\geq e^{-\frac{r}{2\mu}(1-\sqrt{1-4\mu\lambda_k})}\bigg(1-e^{-\frac{r\sqrt{1-4\mu\lambda_k}}{\mu}}\bigg).
\end{equation*}
Since $r\in[(t-s)/2,t-s],$ $\lambda_k\leq (t-s)^{-1},$ and $t-s\geq C\mu,$ we have
$$ e^{-\frac{r}{2\mu}(1-\sqrt{1-4\mu\lambda_k})}\geq e^{-2r\lambda_k}\geq e^{-2} $$
and
$$ 1-e^{-\frac{r\sqrt{1-4\mu\lambda_k}}{\mu}}\geq 1-e^{-\frac{C}{2}\sqrt{1-\frac{4}{C}}}. $$
Hence the latter is lower bounded by a constant $C>0.$ Thus, 
\begin{equation*}
\begin{aligned}    \textnormal{Var}\big(V^\mu(t,x)-\E^s V^\mu(t,x)\big)&\geq C\frac{t-s}{2} \sum_{k\in\N: \lambda_k\leq (t-s)^{-1}}e_k^2(x) (1+\lambda_k)^{-\frac{d-\beta}{2}} \\&
\geq C(t-s)^{1-\beta/2+d/2}\sum_{k: \lambda_k\leq (t-s)^{-1}}e_k^2(x)\\&
\geq C(t-s)^{1-\beta/2},
 \end{aligned}
\end{equation*}
where we used that $\lambda_k\leq (t-s)^{-1}\implies 1+\lambda_k\leq 2(t-s)^{-1},$ along with the spectral estimate \eqref{eq:localSpectralEstimate}. 

Putting all estimates together it follows that 
\begin{equation*}
\begin{aligned}\textnormal{Var}\big(V^\mu(t,x)-\E^s V^\mu(t,x)\big)&\geq C(t-s)^{1-\beta/2}\mathds{1}_{\{t-s\geq C\mu\}}+C(t-s)^{3-\beta}e^{-(t-s)/\mu}\mathds{1}_{\{t-s\leq C\mu\}}\\&\geq C(t-s)^{3-\beta}, 
\end{aligned}
\end{equation*}
and the constant $C>0$ is independent of $\mu.$ The proof is complete.
\end{proof}
We conclude this subsection with conditional variance lower bound for the solution of the linear SHE.
\begin{lemma}\label{l:shelnd} Let $ d\in\N, \beta\in(0,2)$ with $\beta\leq d$ and $V^{heat}$ \eqref{eq:lin-SHE} be the solution of \eqref{lSHE}. Under Assumption \ref{twosettings}, there exists $C>0$  such that for all $(s,t)\in\Delta_{[0,1]}, x\in D$ we have 
\begin{equation*}
\var(V^{heat}(t,x)-\E^s V^{heat}(t,x))\ge C (t-s)^{1-\frac{\beta}{2}}.
\end{equation*}
\end{lemma}

\begin{proof}
Let $(s,t)\in\Delta_{[0,1]}, x\in D.$ 
By It\^o isometry we have 
\begin{equation*}
    \begin{aligned}
      \textnormal{Var}\big( &V^{heat}(t,x)- \E^sV^{heat}(t,x)   \big)=\sum_{k=0}^{\infty}e^2_k(x)(1+\lambda_k)^{-\frac{d-\beta}{2}}\int_s^t e^{-2\lambda_k(t-r)}dr\\&
      \geq (t-s)\sum_{k=0}^\infty e^2_k(x)e^{-2\lambda_k(t-s)}(1+\lambda_k)^{-\frac{d-\beta}{2}}\\&
      =(t-s)^{1+\frac{d-\beta}{2}}\sum_{k=0}^\infty\frac{e^2_k(x)e^{-2(1+\lambda_k)(t-s)}}{[(1+\lambda_k)(t-s)]^{\frac{d-\beta}{2}}}
      \geq C_{d,\beta}(t-s)^{1+\frac{d-\beta}{2}}\sum_{k\geq 1}e^2_k(x)e^{-4(1+\lambda_k)(t-s)},
\end{aligned}
\end{equation*}
where we used the elementary inequality $ \frac{e^{-2x}}{x^{a}}\geq C_a e^{-4x},$ valid for all $x>0, a\geq 0.$ Thus, in view of \eqref{eq:heatkernel}, 
\begin{equation*}
    \begin{aligned}
      \textnormal{Var}\big( V^{heat}(t,x)&- \E^sV^{heat}(t,x)   \big)\\&\geq C(t-s)^{1+\frac{d-\beta}{2}}e^{-4(t-s)}P_{4(t-s)}(x,x)\\&\geq Ce^{-4}(t-s)^{1+\frac{d-\beta}{2}}P_{4(t-s)}(x,x)\\&\geq C(t-s)^{1+\frac{d-\beta}{2}}(t-s)^{-d/2}=C(t-s)^{1-\frac{\beta}{2}}.
      \end{aligned}
\end{equation*}
The proof is complete.
\end{proof}

\subsection{Spatial and temporal H\"older estimates}
In this section we provide quantitative convergence estimates for the Smoluchowski-Kramers approximation in the linear case. In particular, we estimate the difference $V^\mu-V^{heat},$ first pointwise in time and in spatial H\"older norm and then at the level of conditional variances. These estimates are used in the proof of Smoluchowski-Kramers approximation (Theorem \ref{t:ks}) in Section \ref{sec:SK} and highlight a trade-off between temporal regularity and rate of convergence in the small-mass limit. This trade-off plays a decisive role in the rate of convergence \eqref{eq:f1exp}.

\begin{lemma}\label{lem:VmuVspatial} Let $\beta\in (0, 2), \beta\leq d, \{e_k\}_{k\in\N}$ as in \eqref{eq:eigenpairs} and $V^\mu$ \eqref{eq:lin-SDWE}, $V^{heat}$ \eqref{eq:lin-SHE} solve the linear SDWE \eqref{lSDWE} and SHE \eqref{lSHE} respectively.  Under Assumption \ref{twosettings} and if there exists $C>0$ such that for all $x,y\in D, k\in\N$
\begin{equation}\label{eq:eigenLip}
    |e_k(x)-e_k(y)|\leq C(1\wedge \sqrt{\lambda_k}|x-y|),
\end{equation}
then for all $m\geq 1, a\in (0, 1-\beta/2)$ we have 
   $$ \sup_{t>0}\| \|V^\mu(t,\cdot)-V^{heat}(t,\cdot)\|_{C^{(1-\beta/2-a)^-}_x}\|_{L^m(\Omega)}\leq C\mu^{a/2}.$$ 
\end{lemma}

\begin{proof} Let $\mu\in(0, 1], t>0,$  $\{g^\mu_k(t)\}_{k\in\N}$ as in \eqref{eq:gmuDamped}. For $ x\in D$ we have 
\begin{equation*}
V^\mu(t,x)-V^{heat}(t,x)=\\\sum_{k=0}^\infty e_k(x) (1+\lambda_k)^{-\frac{d-\beta}4} \int_0^t  \bigl(g^\mu_k(t-r)-
e^{-\lambda_k(t-r)}\bigr)dB_k(r).
\end{equation*}
By It\^o isometry it follows that
\begin{equation}\label{eq:VmuVholder}
\begin{aligned}
    \E |&V^\mu(t,x)-V^{heat}(t,x)|^2=\sum_{k=0}^\infty e^2_k(x) (1+\lambda_k)^{-\frac{d-\beta}2} \int_0^t  \bigl(g^\mu_k(r)-
e^{-\lambda_kr}\bigr)^2\,dr\\&
=\bigg(\sum_{k\in\N: 1-4\lambda_k\mu\leq 0}+\sum_{k\in\N: 1-4\lambda_k\mu>0}\bigg)  e^2_k(x) (1+\lambda_k)^{-\frac{d-\beta}2} \int_0^t  \bigl(g^\mu_k(r)-
e^{-\lambda_kr}\bigr)^2\,dr.
\end{aligned}
\end{equation}
For the high-frequency sum, we have the estimate (see e.g. \cite[pp. 20, proof of Lemma 4.7]{brehier2026strong})
\begin{equation}\label{eq:HighFreqFourierBnc}
    \begin{aligned}
         \bigl(g^\mu_k(r)-
e^{-\lambda_kr}\bigr)^2\leq C\bigg(\frac{1}{\mu \lambda_k} e^{-r/2\mu}+ e^{-2r\lambda_k} \bigg). 
    \end{aligned}
\end{equation}
Using that  $\frac{1}{4}\leq \lambda_k\mu$ and $1+\lambda_k\mu\leq 5\lambda_k\mu$ we obtain
$$   \int_0^t  \bigl(g^\mu_k(r)-
e^{-\lambda_kr}\bigr)^2\,dr\leq C\frac{1}{\lambda_k}\leq C\mu^a\lambda_k^{a-1}\leq C\mu^a(1+\lambda_k)^{a-1},   $$
for any $a\in (0,1).$

A similar estimate can be proved for the low-frequency sum. Indeed, invoking e.g. \cite[pp.21, proof of Lemma 4.7]{brehier2026strong}, we have
\begin{equation}\label{eq:LowFreqFourierBnc}
    \begin{aligned}
         \bigl(g^\mu_k(r)-
e^{-\lambda_kr}\bigr)^2\leq C\bigg( \mu^2\lambda_k^2e^{-2\lambda_k r}+\mu^2\lambda_k^4r^2e^{-2\lambda_k r}+e^{-2r/\mu}   \bigg),
    \end{aligned}
\end{equation}
provided that $1-4\lambda_k\mu>0.$ Consequently, for all such $k$ and any $a\in(0,1),$
\begin{align*}
  \int_0^t  \bigl(g^\mu_k(r)-
e^{-\lambda_kr}\bigr)^2\,dr\leq C\big(\mu^2\lambda_k+\mu^2\lambda^4_k\lambda_k^{-3}+ \mu\big)=C\big(  \mu^2\lambda_k+\mu\big)\leq C\mu\leq C\mu^a(1+\lambda_k)^{a-1},
\end{align*}
where we used that $1+\lambda_k\leq C/\mu$ for some constant $C>0.$

In view of these bounds, \eqref{eq:VmuVholder} yields
\begin{equation*}
    \begin{aligned}
        \E |V^\mu(t,x)-V^{heat}(t,x)|^2\leq C\mu^a\sup_{k\in\N}\|e_k\|^2_{L^\infty_x} \sum_{k=0}^{\infty}  (1+\lambda_k)^{-\frac{d-\beta}2}(1+\lambda_k)^{a-1}.
    \end{aligned}
\end{equation*}
The last sum is finite since $\frac{-d+\beta}{2}+a-1<-d/2\iff a<1-\beta/2.$ Next let $Z^\mu:=V^\mu-V^{heat}.$ For $x,y\in D,$ estimate \eqref{eq:eigenLip} yields 
\begin{align*}
    \E |Z^\mu&(t,x)-Z^{heat}(t,y)|^2= \sum_{k=0}^\infty \big(e_k(x)-e_k(y)\big)^2 (1+\lambda_k)^{-\frac{d-\beta}2} \int_0^t  \bigl(g^\mu_k(r)-
e^{-\lambda_kr}\bigr)^2\,dr\\&\leq C\mu^a\sum_{k=0}^\infty \big(e_k(x)-e_k(y)\big)^2(1+\lambda_k)^{-\frac{d-\beta}2}(1+\lambda_{k})^{a-1}\\&
\leq C\mu^a\sum_{k=0}^{\infty} (1\wedge \lambda_k |x-y|^2)(1+\lambda_k)^{-\frac{d}{2}+a-(1-\frac{\beta}2)}\\&
\leq C\mu^a\sum_{k=0}^\infty (1\wedge k^{2/d})|x-y|^2)k^{-1-\frac{2-\beta-2a}{2}}\leq C\mu^a|x-y|^{2-\beta-2a}.
\end{align*}    
Since, for all $t>0, x\in D,$ $V^\mu(t,x)-V^{heat}(t,x)$ is a Gaussian random variable, the last two estimates imply
\begin{equation*}
    \begin{aligned}
         \sup_{t>0}\bigg(\sup_{x\in D}\|V^\mu(t,x)-V^{heat}(t,x)\|_{L^m(\Omega)}+ \sup_{x\neq y\in D}\frac{\|V^\mu(t,x)-V^{heat}(t,y)\|_{L^m(\Omega)}}{|x-y|^{1-\beta/2-a}}\bigg)\leq C\mu^{a/2},
    \end{aligned}
\end{equation*}
for any $m\in[1,\infty), a\in (0, 1-\beta/2).$
By the Kolmogorov continuity criterion
we conclude that
$$   \sup_{t>0}\| \|V^\mu(t,\cdot)-V^{heat}(t,\cdot)\|_{C^{(1-\beta/2-a)^-}_x}\|_{L^m(\Omega)}\leq C\mu^{a/2}.        $$
The proof is complete.
\end{proof}

\begin{remark}\label{rem:eigenlip} Under \eqref{spectrum}, condition \eqref{eq:eigenLip} holds for the Laplacian on the torus and for the Neumann Laplacian on smooth compact Riemannian manifolds with boundary; see e.g. \cite[Theorem 1.2, Corollary 1.3]{arnaudon2020gradient}. For the Neumann Laplacian on generalized rectangular domains, it follows directly from the explicit representation of the corresponding cosine eigenfunctions.
\end{remark}

In the following lemma we show that conditional variance difference of $V^\mu, V^{heat}$ vanishes uniformly in the spatial variable. This estimate is crucial for the application of the sewing integral bound in Lemma \ref{lem:Z1Z2}. Here we also observe a tradeoff between temporal regularity and rate of convergence in $\mu.$ This observation underlies the convergence rate in Theorem \ref{t:ks}.
\begin{lemma}\label{lem:VmuVtemporal} Let $\beta, \{e_k\}_{k\in\N}, \{\lambda_k\}_{k\in\N}, V^\mu, V^{heat}$ as in Lemma \ref{lem:VmuVspatial} and consider, for $(s,t)\in\Delta_{[0,1]}, x\in D$ and $ \mu\in(0,1],$ the functions
$$\sigma_\mu^2(s,t,x):=\var(V^\mu(t,x)-\E^sV^\mu(t,x))\;,\;\sigma^2(s,t,x):=\var(V^{heat}(t,x)-\E^sV^{heat}(t,x)).      $$
There exists $C>0$ such that for all $\mu\in (0,1], a\in (0, 1-\beta/2), (s,t),$ 
$$   \big\|\sigma_\mu^2(s,t,\cdot)-\sigma^2(s,t,\cdot)     \big\|_{L^\infty_x}\leq C\mu^a(t-s)^{1-\beta/2-a}.     $$
\end{lemma}

\begin{proof} Let $(s,t)\in\Delta_{[0,1]}, \mu\in(0,1], x\in D.$ By independence of the driving Brownian motions and It\^o isometry  we have
\begin{equation*}
\begin{aligned}
      &\sigma_\mu^2(s,t,x)= \var\bigg(  \sum_{k=0}^\infty e_k(x) (1+\lambda_k)^{-\frac{d-\beta}4} \int_s^t g^\mu_k(t-r) dB_k(r)  \bigg)\\&\qquad\qquad=\sum_{k=0}^\infty e^2_k(x) (1+\lambda_k)^{-\frac{d-\beta}2} \int_0^{t -s}(g^\mu_k(r))^2 dr,   \\&
 \sigma^2(s,t,x)=\var\bigg(\sum_{k=0}^\infty e_k(x) (1+\lambda_k)^{-\frac{d-\beta}4} \int_0^t e^{-\lambda_k(t-r)}dB_k(r)\bigg)\\&\qquad\qquad=\sum_{k=0}^\infty e^2_k(x) (1+\lambda_k)^{-\frac{d-\beta}2} \int_0^{t-s} e^{-2\lambda_k r}dr.
\end{aligned}
  \end{equation*}
Thus, 
$$\sigma_\mu^2(s,t,x)- \sigma^2(s,t,x)=\sum_{k=0}^\infty  e^2_k(x) (1+\lambda_k)^{-\frac{d-\beta}2}\int_0^{t-s} \bigg( g^\mu_k(r)-e^{-\lambda_k r}\bigg)\bigg( g^\mu_k(r)+e^{-\lambda_k r}\bigg)dr$$
and using the triangle inequality it follows that 
\begin{equation*}
    \begin{aligned}
     \big|\sigma_\mu^2&(s,t,x)- \sigma^2(s,t,x)\big|\\&\leq  C \sum_{k=0}^\infty  e^2_k(x) (1+\lambda_k)^{-\frac{d-\beta}{2}}
      \int_0^{t-s} \bigg( \big|g^\mu_k(r)-e^{-\lambda_k r}\big|\bigg)\bigg( \big|g^\mu_k(r)-e^{-\lambda_k r}\big|+2e^{-\lambda_k r}\bigg)dr.
    \end{aligned}
\end{equation*}
To proceed, we distinguish once again between the high and low-frequency regimes:
  \textit{Case 1: $k\in\N: 1-4\lambda_k\mu\leq 0.$} In view of \eqref{eq:HighFreqFourierBnc} we have
\begin{equation*}
    \begin{aligned}
   \int_0^{t-s} &\bigg( \big|g^\mu_k(r)-e^{-\lambda_k r}\big|\bigg)\bigg( \big|g^\mu_k(r)-e^{-\lambda_k r}\big|+2e^{-\lambda_k r}\bigg)dr\\&\leq  C\int_0^{t-s} \bigg[ \frac{1}{\mu \lambda_k} e^{-r/2\mu}+ e^{-2\lambda_k r}+2e^{-\lambda_k r}\bigg(\frac{1}{\sqrt{\mu \lambda_k}} e^{-r/4\mu}+ e^{-\lambda_k r}
\bigg)  \bigg]     dr\\&
=C\int_0^{t-s} \bigg( \frac{1}{\mu \lambda_k} e^{-r/2\mu}+ e^{-2r\lambda_k}+\frac{1}{\sqrt{\mu \lambda_k}}e^{-(\lambda_k +\frac{1}{4\mu})r}  \bigg)     dr\\&
\leq C\bigg(\frac{1}{\lambda_k}+\frac{1}{\sqrt{\mu\lambda_k}\big(\lambda_k +\frac{1}{4\mu} \big) }\bigg)\leq C\bigg( \frac{1}{\lambda_k}+\frac{1}{\sqrt{\mu\lambda_k}\lambda_k }\bigg)
\lesssim \frac{1}{\lambda_k}\lesssim \frac{1}{1+\lambda_k},
\end{aligned}
\end{equation*}
where we used that $1+\lambda_k\leq 5\lambda_k$ on the last line.

  \textit{Case 2: $k\in\N: 1-4\lambda_k\mu> 0.$} In view of \eqref{eq:LowFreqFourierBnc}, 
\begin{equation*}
    \begin{aligned}
        |g^\mu_k(r)-
e^{-\lambda_kr}|&\leq C\bigg( \mu\lambda_ke^{-\lambda_k r}+\mu\lambda_k^2re^{-\lambda_k r}+e^{-r/\mu}   \bigg)
\leq C\bigg( \frac{1}{4}+\mu+1\bigg)\leq C,
    \end{aligned}
\end{equation*}
where we used that $\mu\in(0,1],$ along with the elementary inequalities $e^{-x}\leq 1, e^{-x}\leq C x^{-2}$ which hold for $x\geq 0,$ to obtain the last line. Therefore, in this case, 
$$  \int_0^{t-s} \bigg( \big|g^\mu_k(r)-e^{-\lambda_k r}\big|\bigg)\bigg( \big|g^\mu_k(r)-e^{-\lambda_k r}\big|+2e^{-\lambda_k r}\bigg)dr\leq  C(t-s).$$
Combining both cases, we arrive at the estimate
\begin{equation*}
    \begin{aligned}
     \big|\sigma_\mu^2(s,t,x)&- \sigma^2(s,t,x)\big|\\&\leq  C \sum_{k=0}^\infty  e^2_k(x) (1+\lambda_k)^{-\frac{d-\beta}{2}}\bigg( \frac{1}{1+\lambda_k}\wedge (t-s)\bigg)\\&
     \leq C(t-s)^a\sup_{k\in\N}| e_k(x)|^2\sum_{k=0}^{\infty}(1+\lambda_k)^{-\frac{d-\beta}{2}}(1+\lambda_k)^{a-1},
    \end{aligned}
\end{equation*}
where the last sum is finite for any $a<1-\frac{\beta}{2}$ in view of the asymptotic $\lambda_k\sim k^{2/d}$ (which follows from Assumption \ref{twosettings}).

Finally, arguing exactly as in Lemma \ref{lem:VmuVspatial} (with $a=1-\beta/2$) we obtain 
\begin{equation*}
\begin{aligned}
     \sup_{s,t,x}\big|\sigma_\mu^2(s,t,x)&- \sigma^2(s,t,x)\big|\leq  C\mu^{1-\beta/2}.
    \end{aligned}
\end{equation*}
The desired conclusion then follows by interpolating between the last two bounds.
\end{proof}

\subsection{Convergence of Wiener integrals}

\noindent We conclude Section \ref{app:B}  with an elementary convergence lemma for Wiener integrals that is used in the proof of weak existence (Theorem \ref{thm:WeakExistence}); see Section \ref{s:prpr}. 

\begin{lemma}\label{lem:Vconvergence} Let $B$ be a standard, one-dimensional Wiener process and, for each $ k\in\N,$ let $B_k$ be a process, defined on the same probability space and such that $\law(B)=\law(B^k).$ If 
$ \lim_{k\to\infty}\|B^k-B\|_{\C([0,1];\R)}=0,      $
$\P-$almost surely, and $g\in \C^1([0,1];\R)$ then 
$$  \lim_{k\to\infty}\sup_{t\in[0,1]}\bigg|\int_0^t g(t-s)dB(s)-  \int_0^t g(t-s)dB^k(s) \bigg|=0     $$
$\P-$almost surely.
\end{lemma}

\begin{proof}
    Let $t\in[0,1], k\in\N.$ Integration-by-parts for the Wiener integrals yields
    \begin{equation*}
        \begin{aligned}
            \int_0^t g(t-s)d\big(B(s)-B^k(s)\big)=\big(B(t)-B^k(t)\big)g(0)+\int_0^t \big(B(s)-B^k(s)\big)g'(t-s)ds.
        \end{aligned}
    \end{equation*}
Thus, 
\begin{equation*}
    \begin{aligned}
        \sup_{t\in[0,1]}\bigg|\int_0^t g(t-s)d\big(B(s)-B^k(s)\big) \bigg|\leq 
\|g\|_{\C([0,1]\R)}\sup_{t\in[0,1]}\big|B(t)-B^k(t)\big|
    \end{aligned}
\end{equation*}
which yields the desired almost sure convergence.
\end{proof}

\begin{corollary}\label{cor:Vconvergence} Assume that for each $n\in\N,$ $B^k_n, B_n$ satisfy the assumptions of Lemma \ref{lem:Vconvergence}. For each $n\in\N,$ let $g_n\in \C([0,1];\R),$ $\{e_n\}_{n\in\N}\subset L^2(D)$ be an orthonormal basis and define, for $(t,x)\in[0,1]\times D,$
$$  V^k_t(x):=\sum_{n\in\N}e_n(x)\int_0^t g_n(t-s)dB^k_n(s)\;,\;\;V_t(x):=\sum_{n\in\N}e_n(x)\int_0^t g_n(t-s)dB_n(s).$$
If there exists $\bar{V}\in \C([0,1]; L^2(D))$ such that
\begin{equation}\label{eq:VbarVk}
     \lim_{n\to\infty}\|V^k-\bar{V}\|_{\C([0,1]; L^2(D))}=0
\end{equation} 
$\P-$almost surely, then $\P(\|\bar{V}-V\|_{\C([0,1]; L^2(D))}=0)=1.$
\end{corollary}
\begin{proof}
  Let $n\in\N.$ From \eqref{eq:VbarVk} and Lemma \ref{lem:Vconvergence} it follows immediately that
  $$ \langle V^k(\cdot), e_n\rangle_{L^2(D)}=\int_0^\cdot g_n(\cdot-s)dB^k_n(s)     $$
  converges $\P-$almost surely, as $k\to\infty,$ in $\C([0,1];\R)$ to 
  $$ \int_0^\cdot g_n(\cdot-s)dB_n(s)=\langle V_\cdot, e_n\rangle_{L^2(D)}     $$
  and that $\sup_{t\in[0,1]}|\langle V^k, e_n\rangle_{L^2(D)}-\langle \bar{V}, e_n\rangle_{L^2(D)}|\rightarrow 0, $ as $k\to\infty$ $\P-$almost surely.
  Therefore, by uniqueness of the limit and for any $n\in\N$ we must have 
  $$ \P\bigg( \sup_{t\in[0, 1]}|\langle \bar{V}_t-V_t, e_n\rangle_{L^2(D)}|  =0\bigg)=1.   $$
  Since $\{e_n\}_{n\in\N}$ is an orthonormal basis, the conclusion follows.
\end{proof}

\section{Shifted stochastic sewing in Hilbert spaces}\label{app:SSSL}

We provide here a short proof of Lemma \ref{lem:shiftedmodifiedSSL} that is based on the following version of the Burkholder-Davis-Gundy inequality for Banach-valued random elements. Throughout this section we fix a separable Hilbert space $H.$ 

Before we proceed to the proof, we state two preliminary lemmas.

\begin{lemma}[BDG inequality]\label{lem:BDG} Let $E$ be a separable Banach space of martingale type-2. Let $n\in\N,$ $(\Omega, \F, \{\F_i\}_{i=1,\dots, n}, \P)$ be a complete filtered probability space, and $X=\{X_i\}_{i=1,\dots,n}$ be a sequence of martingale differences with values in $E$ i.e., for all $i=1,\dots n,$ $X_i$ is an $\F_i-$measurable random variable taking values in $E$ and  $\E[X_i|\F_{i-1}]=0.$ Then for any $m\geq 1$ there exists $C=C(m)>0$ such that 
$$    \E\bigg\| \sum_{i=1}^{n}X_i   \bigg\|^m_{E}\leq C\E\bigg(\sum_{i=1}^{n} \|X_i\|^2_E\bigg)^{\frac{m}{2}}.    $$
Consequently, 
\begin{equation*}
    \begin{aligned}
\bigg\|\sum_{i=1}^{n}X_i\bigg\|_{L^m(\Omega;E)}\leq C\bigg\|\sum_{i=1}^{n}\|X_i\|^2_E   \bigg\|^{\frac{1}{2}}_{L_{\frac{m}{2}(\Omega)}}\leq C\bigg( \sum_{i=1}^{n}\|X_i\|^2_{L^m(\Omega;E)}  \bigg)^{\frac{1}{2}}.\end{aligned}
\end{equation*}
\end{lemma}
 
The reader is referred to \cite{le2023stochastic} for more details. The following bound is a direct consequence of the BDG and Jensen inequalities. 

\begin{lemma}\label{lem:SSSLcondBDG} Let $E$ as in Lemma \ref{lem:BDG}, $n\in\N$ and $\{X_i\}_{i=0,\dots,n}$ be a sequence of $E-$valued random that is adapted to a filtration $\{F_i\}_{i=0,\dots,n}.$ Then, for any $m\geq 2,$ there exists $C=C(m)>0$ independent of $n$ such that 
 $$ \bigg\|\sum_{i=1}^{n}X_i\bigg\|_{L^m(\Omega;E)}\leq C \bigg( \sum_{i=2}^{n}\|\E[X_i|\F_{i-2}]\|_{L^m(\Omega;E)}  \bigg)+C \bigg( \sum_{i=2}^{n}\|X_i\|^2_{L^m(\Omega;E)}  \bigg)^{\frac{1}{2}}.  $$  
\end{lemma}

These are the main ingredients for the proof of Lemma \ref{lem:shiftedmodifiedSSL}. For the sake of completeness, we sketch its proof below by following the exposition of \cite[Lemma 5.14]{butkovsky2025lectures}.

\begin{proof}{(Lemma \ref{lem:shiftedmodifiedSSL})} Let $m\ge2,$ $0\le S\le T$ and consider the dyadic partition $t^n_i=S+\frac{i}{2^{n}}(T-S)$, $i=0, 1,\hdots, 2^{n}$, $n\in\N$, of $[S,T]$. Letting
\begin{equation*}
A^{(n)}:=\sum_{i=1}^{2^n-1} A_{t^n_i,t^n_{i+1}},\,n\in\N,
\end{equation*}
note that the first term $A_{t_0^n,t_1^n}$ is not included in the sum since $(t_0^n,t_1^n)=(S,S+2^{-n})\notin\ms{[S,T]}.$ On the other hand, if $i\in
\{1,2^n-1\}$ then $(t_i^n,t_{i+1}^n)\in \ms{[S,T]}$ and thus $A^{(n)}$ is well-defined.

By Fatou's lemma and condition~\eqref{s-limpart} we deduce that 
\begin{equation}\label{s-whatwehaveSSL}
\begin{aligned}
    \|\|\A_T-\A_S\|_H\|_{L^m(\Omega)}&\le \lim_{n\to\infty}\|\| A^{(n)}\|_H\|_{L^m(\Omega)}\le \|\|A_{S,T}\|_H\|_{L^m(\Omega)}\\&+ \sum_{n=0}^\infty\| \|A^{(n+1)}-A^{(n)}\|_H\|_{L^m(\Omega)}.
\end{aligned}
\end{equation}
Since every separable Hilbert space has martingale type-2 (recall Remark \ref{rem:MartType2}), we can apply  Lemma \ref{lem:SSSLcondBDG} with $2^n$ in place of $n$, $X_i:=\delta A_{t^n_{i-1},t^{n+1}_{2i-1},t^n_{i}}$  and $\F_{t^n_{i}}$ in place of $\F_i.$ In view of  \eqref{s-con:s1}, \eqref{s-con:s2}, we have 
\begin{align}\label{threesplit}
&\|\|A^{(n+1)}-A^{(n)}\|_H\|_{L^m(\Omega)}\nn\\
&\quad \le\Bigl\|\Bigl\|\sum_{i=2}^{2^n} \delta A_{t^n_{i-1},t^{n+1}_{2i-1},t^n_{i}}\Bigr\|_H\Bigr\|_{L^m(\Omega)}+\|\|A_{t^{n+1}_1,t^{n+1}_2}\|_H\|_{L^m(\Omega)}\nn\\
&\quad\le C\sum_{i=2}^{2^n} \|\E^{t^n_{i-2}}\delta A_{t^n_{i-1},t^{n+1}_{2i-1},t^n_{i}}\|_{L^m(\Omega; H)}+C\Bigl(\sum_{i=2}^{2^n} \|\delta A_{t^n_{i-1},t^{n+1}_{2i-1},t^n_{i}}\|^2_{L^m(\Omega;H)}\Bigr)^{1/2}\\&+\|A_{t^{n+1}_1,t^{n+1}_2}\|_{L^m(\Omega;H)}\le C \Gamma_2 2^{-n(\gamma_2-1)}|t-s|^{\gamma_2}+ C \Gamma_1 2^{-n(\gamma_1-\frac12)}|t-s|^{\gamma_1}+\Gamma_1 2^{-n\gamma_1}|t-s|^{\gamma_1},\nn
\end{align}
where $C=C(d,m)>0.$ For the first term in the last inequality we used that, by construction, 
${t^n_{i-1}-(t^n_{i}-t^n_{i-1})}=t^n_{i-2}$
hence \eqref{s-con:s2} is applicable. For the second term in the last inequality, we used \eqref{s-con:s1} and a simple inequality  
\begin{equation*}
\|\|\delta A_{s,u,t}\|_H\|_{L^m(\Omega)}\le \| \|A_{s,t}\|_H\|_{L^m(\Omega)}+
\|\|A_{s,u}\|_H\|_{L^m(\Omega)}+\| \|A_{u,t}\|_H\|_{L^m(\Omega)}\le 3 \Gamma_1 |t-s|^{\gamma_1},
\end{equation*}
$(s,u,t)\in\Delta^3_{[S,T]}.$
Summing up inequalities \eqref{threesplit} over $n$ and substituting back to \eqref{s-whatwehaveSSL} we arrive at the bound 
\begin{equation*}
\|\|\A_T-\A_S\|_H\|_{L^m(\Omega)}\le C \Gamma_2 |T-S|^{\gamma_2}+C\Gamma_1|T-S|^{\gamma_1}
\end{equation*}
for $C=C(\gamma_1,\gamma_2,d,m)>0$.  Here we used once again \eqref{s-con:s1} to estimate $\|\|A_{S,T}\|_H\|_{L^m(\Omega)}$ in \eqref{s-whatwehaveSSL}.
    
\end{proof}

\section{Well-posedness of \eqref{heat} with irregular drift}\label{app:D}

This section is devoted to the proof of Proposition \ref{prop:SHE}. In particular, we establish strong well-posedness for the Stochastic Reaction-Diffusion Equation (SRDE)
\begin{equation*}
\d_{t} u=\Delta u+ b(u)+(I-\Delta)^{-\frac{d-\beta}4}\xi,
\end{equation*}
where $b\in \C^\gamma(\R),$ $\gamma\in(-\infty, 1], \beta\in (0,2), \beta\leq d.$ The results of this section generalize \cite{athreya2024well}, which treats \eqref{heat} in the case $\beta=d=1,$ to SRDEs in multiple spatial dimensions and driven by spatially colored noise.

The first step in our well-posedness proof is to establish an a priori bound  for the drift term in conditional (mixed moment) norm. This bound is also used in Section \ref{sec:SK} to obtain quantitative estimates in the Smoluchowski-Kramers approximation; see Corollary \ref{cor:I2} therein.

\begin{proposition}[A priori estimate for \eqref{heat}]\label{prop:SHEapriori} Suppose that Assumption \ref{twosettings} holds. Let $\beta\in (0,2), \beta\leq d$, $\gamma>\frac{1}{2}-\frac{2}{2-\beta},$ $b\in\C^\gamma(\R)$ and $\rho\in (0, 1+\tfrac{1}{2}(1-\beta/2)\gamma).$  If $u$ is a solution of \eqref{heat}, according to Definition \ref{def:ssol-heat}, and $\psi:=u-V^{heat}$
satisfies 
\begin{equation}\label{eq:Vshefin}
    \begin{aligned}
[\psi]_{\mathcal{V}^\rho_{1,\infty}L^\infty_x[0,1]}:=\sup_{(s,t)\in \Delta_{[0,1]}}\frac{\esssup_{\omega\in\Omega}\E^{s}\| \psi(t,\cdot)-\E^{s}\psi(t,\cdot)\|_{L^\infty_x}}{(t-s)^{\rho}}<\infty
    \end{aligned}
\end{equation}
then there exists $C=C(\gamma, \beta, d, D, \|b\|_{\C^\gamma})>0$ such that 
\begin{equation}\label{eq:sheapriori} [\psi]_{\mathcal{V}^\rho_{1,\infty}L^\infty_x[0,1]}\leq C\|b\|_{\C^\gamma}.
\end{equation}  
\end{proposition}

\begin{proof} Let $(s,t)\in\Delta_{[0,1]}.$ The case $\gamma\geq 0$ is straightforward since $b$ is bounded; recall the definition of $\C^\gamma$ from Section \ref{sec:MainResults}. Indeed, appealing to \eqref{condexp2}, applied with $E=L^\infty(D), \mathcal{G}=\F_s$ and $Y=\int_0^s G_{t-r}b(u(r,\cdot))dr$ which is $\F_s-$measurable, we have
\begin{equation*}
\begin{aligned}
    \|\E^{s}\| &\psi(t,\cdot)-\E^{s}\psi(t,\cdot)\|_{L^\infty_x}\|_{L^\infty(\Omega)}\leq C\bigg\|\E^s\bigg\|\int_s^tG_{t-r}b(u(r,\cdot))dr\bigg\|_{L^\infty(D)}\bigg\|_{L^\infty(\Omega)}\\&\leq C\int_s^t\|\E^s\big\|b(u(r,\cdot))\|_{L^\infty(D)}\|_{L^\infty(\Omega)}dr\leq C\|b\|_{\C^0}(t-s)\leq C\|b\|_{\C^\gamma}(t-s),
    \end{aligned}
\end{equation*}
where we used that the heat semigroup is contractive in $L^\infty(D)$ (see e.g. \cite[Theorem 1.33]{Dav}) and the penultimate inequality relies on boundedness of $D.$ Furthermore, let $q\geq 2.$  In view of \cref{cor:RegrhoUniform} and independence of the Gaussian random field $V^{heat}_r-\E^sV^{heat}_r$ from $\F^s$ for $r\in[s,t]$ we obtain 
\begin{equation*}
    \begin{aligned}
        \E^s\|V^{heat}_r&-E^sV^{heat}_r\|_{L^q_x}=\E\|V^{heat}_r-E^sV^{heat}_r\|_{L^q_x}\\&
        \leq C_{q,D}\sup_{x\in D}\|V^{heat}_r(x)-E^sV^{heat}_r(x)\|_{L^q_\omega}\\&
        \leq C\sup_{x\in D}\var\big(V^{heat}_r(x)-E^sV^{heat}_r(x)\big)^{\frac{1}{2}
        }\leq C(r-s)^{\frac{1}{2}(1-\beta/2)}.
    \end{aligned}
    \end{equation*}
    From the last two estimates it follows that 
    \begin{equation*}
\begin{aligned}
     \E^s\|u_r-E^s u_r\|_{L^q_x}\leq C(r-s)^{\frac{1}{2}(1-\beta/2)}.
\end{aligned}
    \end{equation*}
    Thus, from the $L^q-L^\infty$ heat semigroup estimate $\|G_t f\|_{L^\infty_x}\leq C t^{-d/2q}\|f\|_{L^q_x},$valid for any $f\in L^q(D), t>0$ and \eqref{condexp2} (applied with $\mathcal{G}=\F_s$ measurable random variable $Y=G_{t-s}\psi_s+\int_s^tG_{t-r}b(\E^su_r)dr$) we deduce 
    \begin{equation*}
        \begin{aligned}
           \E^s\|\psi_r&-\E^s\psi_r\|_{L^\infty_x}\leq C\int_s^t\big\|G_{t-r}\big(b(u(r,\cdot))-b(\E^su(r,\cdot))\big)\big\|_{L^\infty_x}\;dr\\&
           \leq C\int_s^t (t-r)^{-d/2q}\E^s\|b(u(r,\cdot)-b(\E^su(r,\cdot))\|_{L^q_x}\;dr\\&
           \leq C\int_s^t (t-r)^{-d/2q}\E^s\|u(r,\cdot)-\E^su(r,\cdot)\|^\gamma_{L^q_x}\;dr
             \\&
           \leq C\int_s^t (t-r)^{-d/2q}(r-s)^{\frac{\gamma}{2}(1-\beta/2)}\;dr\leq C(t-s)^{1+\frac{\gamma}{2}(1-\beta/2)-d/2q}.
        \end{aligned}
    \end{equation*}
   Since $q$ can be chosen arbitrarily large, the desired estimate \eqref{eq:Vshefin} follows.

Turning to the case $\gamma<0,$ let  $q\in[2,\infty), \eps\in(0,1), n\in\N$ and $b^n:=P_{1/n}b$ be fixed. Proceeding as in the proof of Lemma \ref{cor:LocCondAPE}, we note that for any $N\in\N,$ the random variable 
\begin{equation*}
\wt\psi^N_{s,t}:=\int_0^s G_{t-r}
b^N(V^{heat}(r,\cdot)+\psi(r,\cdot))\,dr
\end{equation*}
is $\F_s$-measurable. Using \eqref{condexp2}, Definition \ref{def:ssol-heat}(ii), Fatou's lemma and the embedding $W^{\eps, q}(D)\hookrightarrow L^\infty(D)$ which holds for all $\eps>d/q,$ we have 

\begin{equation}\label{eq:SHEapriori1}
\begin{aligned}
    \E^s \|\psi(t)&-\E^s \psi(t)\|_{L^\infty_x}\le C\E^s \|\psi(t)-\tilde{\psi}^N_{s,t}\|_{L^\infty_x}
      \\&\leq C\liminf_{n\to\infty}\E^s\bigg \| \int_0^t 
 G_{t-r} b^n(V^{heat}(r,\cdot)+\psi(r,\cdot))\,dr-\tilde{\psi}^N_{s,t}\bigg\|_{L^\infty_x}\\&
 \le C\limsup_{n\to\infty}
\E^s\Bigl\|\int_s^t G_{t-r}
b^n(V^{heat}(r,\cdot)+\psi(r,\cdot))\,dr\Bigr\|_{ W^{\eps, q}_x}\\
&\quad\phantom{\le}+C \limsup_{n\to\infty}
\E^s\Bigl\|\int_0^s G_{t-r}\
(b^n-b^N)(V^{heat}(r,\cdot)+\psi(r,\cdot))\,dr\Bigr\|_{L^\infty_x},
\end{aligned}
\end{equation}
\noindent where $C>0$ is a deterministic constant. Now we estimate the first term by applying \cref{l:ubound}. To this end, we first let $T> t,$  $E=W^{\eps, q}(D),  n=p=\infty, m=1$ and $L_r: L^2(D)\rightarrow E$ given by  $L_r=G_{T-r},$ for $r\in[0,t],$ and $L_r=0$ for $r\in[t, 1].$ Next note that, since $q\geq 2,$  $E$ is a Banach space of martingale type $2$  (see Remark \ref{rem:MartType2}). By standard smoothing properties of the heat semigroup
we have, for any $r\in (s, t),$
\begin{align}\label{eq:SobLinftybnd}
   \|G_rf\|_{W^{\eps, q}}\leq Cr^{-\eps} \|f\|_{L^\infty_x}, 
\end{align}  
hence \eqref{lassu} holds with $\Gamma=(T-t)^{-\eps}.$ Letting $Z=V^{heat}$ \eqref{eq:lin-SHE}, we see that Assumption \ref{a:main}(ii), (iii) are satisfied while Lemma \ref{l:shelnd} asserts that  \cref{a:main}(iv)  is satisfied with $\kappa=1-\beta/2.$ Furthermore, taking $\eps>0$ small enough so that  $\rho:=1+\kappa\gamma/2-\eps\in (0,1),$  
\begin{equation}\label{eq:SHEaprioriGamma1}
    \Gamma_1=[\psi]_{\mathcal{V}^\rho_{1,\infty}L^\infty_x[s,t]}
\end{equation} and $\psi= u-V^{heat}$ we see that \eqref{regrho-2} is satisfied and $\Gamma_1<\infty$ by assumption \eqref{eq:Vshefin} . Finally, from the value of $\kappa$ and since $\gamma>\frac{1}{2}-\frac{1}{\kappa}$ and, for each $n,$ $b^n$ is a continuous bounded function in $\C^\gamma,$ condition \eqref{lmc} is also satisfied. Thus, Lemma \ref{l:ubound}, applied with $b^n$ in place of $b,$ yields
\begin{equation*}
    \begin{aligned}
\esssup_{\omega\in\Omega}\E^s\Bigl\|\int_s^t &G_{T-r}
b^n(V^{heat}(r,\cdot)+\psi(r,\cdot))\,dr\Bigr\|_{ W^{\eps, q}_x}\\&\leq C(T-t)^{-\eps}\|b^n\|_{\C^\gamma}(t-s)^{1+\frac{\kappa\gamma}2}(1+\Gamma_1(t-s)^{\rho-\frac{\kappa}2}).
\end{aligned}
\end{equation*}
In order to replace $T-t$ by $t-s$ we must deal with the singularity in $t$ on the right-hand side. To this end, we apply Proposition \ref{p:bfg} to the metric space $L_{1,\infty}( W^{\eps, q}(D)), $ with the metric defined by
$d(f,g)=\|\E^s\|f-g\|_{W^{\eps, q}}\|_{L^\infty(\Omega)}$ for $f,g\in L_{1,\infty}( W^{\eps, q}(D))),$ and the function 
\begin{equation*}
    \begin{aligned}
        Y_r:=\int_s^{t-r}G_{t-r}
b^n(V^{heat}(r,\cdot)+\psi(r,\cdot))\,dr\;,\;r\in [0,t-s].
    \end{aligned}
\end{equation*}
This metric space is complete; see e.g. \cite[Section 2.2]{friz2021rough} for a proof.
Proceeding exactly as in Lemma \ref{lem:I1}, Proposition \ref{p:bfg} furnishes
\begin{equation}\label{eq:SHEtamingBnd}
    \begin{aligned}
  \esssup_{\omega\in\Omega}\E^s\Bigl\|\int_s^t &G_{t-r}
b^n(V^{heat}(r,\cdot)+\psi(r,\cdot))\,dr\Bigr\|_{ W^{\eps, q}_x}= d(Y_0, Y_{t-s})\\&
\leq C\|b^n\|_{\C^\gamma}(t-s)^{1+\frac{\kappa\gamma}2-\eps}(1+\Gamma_1(t-s)^{\rho-\frac{\kappa}2})\\&
\leq C\|b\|_{\C^\gamma}(t-s)^{1+\frac{\kappa\gamma}2-\eps}(1+\Gamma_1(t-s)^{\rho-\frac{\kappa}2}),
    \end{aligned}
\end{equation}
where we used that $\sup_{n\in\N}\|b^n\|_{\C^\gamma}\leq C\|b\|_{\C^\gamma}$ in the last line.

As for the second term, we first note that the integral is $\F_s-$measurable. By Definition \ref{def:ssol-heat}(ii), we have (passing if necessary to a convergent subsequence) 
\begin{align*}
    \lim_{n\to\infty}\Bigl\|\int_0^s G_{t-r}&
(b^n-b^N)(V^{heat}(r,\cdot)+\psi(r,\cdot))\,dr\Bigr\|_{ L^\infty_x}\\&= \Bigl\|G_{t-s}\bigg(K_s-\int_0^s G_{s-r}b^N(V^{heat}(r,\cdot)+\psi(r,\cdot))\,dr\Bigr\|_{ L^\infty_x}
\end{align*} 
$\P-$almost surely. Taking $N\to\infty$ and using contraction of $G_{\cdot}$ in $L^\infty(D)$ and Definition \ref{def:ssol-heat}(ii) once again we deduce that 
$$ \lim_{N\to\infty}\Bigl\|G_{t-s}\bigg(K_s-\int_0^s G_{s-r}b^N(V^{heat}(r,\cdot)+\psi(r,\cdot))\,dr\Bigr\|_{ L^\infty_x}=0    $$
$\P-$almost surely (along a subsequence).

From these observations,
we may now return to \eqref{eq:SHEapriori1} and take $N\to\infty$ to deduce 
\begin{equation*}
    \begin{aligned}
    \esssup_{\omega\in\Omega}\E^s \|\psi(t)-\E^s \psi(t)&\|_{L^\infty_x}\le C\|b\|_{\C^\gamma}(t-s)^{\rho}(1+\Gamma_1(t-s)^{\rho-\frac{\kappa}2}),
    \end{aligned}
\end{equation*}
where we recall that $\Gamma_1$ was chosen in \eqref{eq:SHEaprioriGamma1}. Dividing by $(t-s)^{\rho}$ and taking supremum over $(s,t)\in\Delta_{[0,\ell_0]},$ for some $\ell_0>0$ to be chosen,  we obtain
$$   [\psi]_{\mathcal{V}^\rho_{1,\infty}L^\infty_x[0,\ell_0]}  \leq C\|b\|_{\C^\gamma}+ C\|b\|_{\C^\gamma}\ell_0^{\rho-\kappa/2}[\psi]_{\mathcal{V}^\rho_{1,\infty}L^\infty_x[0,\ell_0]}. $$
Since $\rho>\kappa/2$ we may now take $\ell_0$ small enough so that $C\|b\|_{\C^\gamma}\ell_0^{\rho-\kappa/2}<1$ and subtract the last term (recall once again that the latter is finite by \eqref{eq:Vshefin}) to obtain the small-time a priori bound
\begin{align}\label{eq:sheaprioriLoc}
[\psi]_{\mathcal{V}^\rho_{1,\infty}L^\infty_x[0,\ell_0]}\leq C\|b\|_{\C^\gamma}. 
\end{align}  
It remains to iterate the a priori bound to time intervals of arbitrary length.

To this end, let $(S, T)\in \Delta_{[0,1]}$ and let $\{t_i\}_{i=0}^{N}$ be a uniform partition of the interval $[S,T]$ with mesh at most equal to $\ell_0.$ For any $i=1,\dots, N-1,$ and $n\in\N$ we have 
\begin{equation*}
\begin{aligned}
\E^{t_i}\bigg\|&\int_{t_i}^{t_{i+1}} G_{T-r}b^n(V^{heat}(r,\cdot)+\psi(r,\cdot))\,dr\bigg\|_{L^\infty(D)}\\&\le  \E^{t_i}\bigg\|G_{T-t_{i+1}}\int_{t_i}^{t_{i+1}} 
 G_{t_{i+1}-r}b^n(V^{heat}(r,\cdot)+\psi(r,\cdot))\,dr\bigg\|_{L^\infty(D)} \\&
 \leq C\E^{t_i}\bigg\|\int_{t_i}^{t_{i+1}} G_{t_{i+1}-r}b^n(V^{heat}(r,\cdot)+\psi(r,\cdot))\,dr\bigg\|_{W^{\eps, q}(D)}\\&
 \leq C\|b\|_{\C^\gamma}(t_{i+1}-t_i)^{\rho}\bigg(1+[\psi]_{\mathcal{V}^\rho_{1,\infty}L^\infty_x[t_i,t_{i+1}]}\big(t_{i+1}-t_i\big)^{\rho-\frac{\kappa}2}\bigg),
    \end{aligned}
\end{equation*} 
where $C>0$ is deterministic and we used the semigroup and contraction properties of $G$ in $L^\infty(D),$ the embedding $W^{\eps, q}(D)\hookrightarrow L^\infty(D),$ monotonicity of conditional expectation, and \eqref{eq:SHEtamingBnd} with $(s,t)=(t_i, t_{i+1})$. Hence, by tower property and the local bound \eqref{eq:sheaprioriLoc} we obtain 
\begin{equation*}
\begin{aligned}
\E^S\bigg\|\int_{S}^{T} &
 G_{T-r} b^n(V^{heat}(r,\cdot)+\psi(r,\cdot))\,dr\bigg\|_{L^\infty(D)}\\&\le \sum_{i=0}^{N-1}
 \E^S\E^{t_{i}}\bigg\|\int_{t_i}^{t_{i+1}} 
 G_{T-r} b(V^{heat}(r,\cdot)+\psi(r,\cdot))\,dr\bigg\|_{L^\infty(D)}\\
 &\le C\|b\|_{\C^\gamma}(1+\|b\|_{\C^\gamma})\sum_{i=0}^{N-1} (t_{i+1}-t_i)^\rho\leq C\|b\|_{\C^\gamma}(T-S)^\rho.
  \end{aligned}
\end{equation*} 
Thus, arguing as in \eqref{eq:SHEapriori1} we deduce
\begin{equation*}
    \begin{aligned}
 \E^S&\|\psi(T)-\E^S \psi(T)\|_{L^\infty_x}\le C\lim_{N\to\infty}\limsup_{n\to\infty}
\E^S\Bigl\|\int_S^T G_{T-r}
b^n(V^{heat}(r,\cdot)+\psi(r,\cdot))\,dr\Bigr\|_{ L^{\infty}(D)}\\
&\quad\phantom{\le}+C \lim_{N\to\infty}\limsup_{n\to\infty}
\E^S\Bigl\|\int_0^S G_{T-r}\
(b^n-b^N)(V^{heat}(r,\cdot)+\psi(r,\cdot))\,dr\Bigr\|_{ W^{\eps, q}_x}\\&
\qquad\qquad\qquad\qquad\qquad\leq C\|b\|_{\C^\gamma}(T-S)^\rho.
\end{aligned}
\end{equation*}
 Dividing throughout by $(T-S)^\rho$ and taking essential supremum over $\omega$ and supremum over $(S,T)\in\Delta_{[0,1]}$ we obtain the desired a priori bound $[ \psi]_{\mathcal{V}^{\rho}_{1,\infty}L^\infty_x[0,1]}\leq C\|b\|_{\C^\gamma}.$ The proof is complete.
\end{proof}

\begin{remark}\label{rem:SHEsobolev} In order to prove the a priori estimate \eqref{eq:sheapriori} in $L^\infty(D),$ we pass through the Sobolev space $W^{\eps, q}(D).$ The reason is that we cannot directly apply the integral bound from Lemma \ref{l:ubound}, which relies on the stochastic sewing lemma (\cref{T:SSLst}), with $E=L^\infty(D).$ Indeed, in contrast to $W^{\eps, q}$ for $q$ large, the latter is not of martingale type $2.$ In order to close the estimate, we pass from $W^{\eps, q}$ back to $L^\infty$ via \eqref{eq:SobLinftybnd}. This comes at the price of introducing a time singularity in the sewing estimate; in turn this leads to an $\eps-$loss of regularity in the bound \eqref{eq:Vshefin}. Fortunately, the singularity can be removed by application of Proposition \ref{p:bfg} and the $\eps-$loss is inconsequential. It is worth noting that these challenges are completely absent from the proof of the corresponding a priori estimate \eqref{eq:apriori} for the SWE (see \cref{cor:LocCondAPE}) which is proved in the martingale-2 Hilbert space $H^1(D).$ 
\end{remark}

For the next step in the well-posedness proof we need moment estimates in $L^2(D)$ for the difference of two solutions and for the drift term of one solution. These are direct corollaries of the main integral bounds developed in Section \ref{s:gib}.

\begin{corollary}\label{cor:she2solutions}  Suppose that Assumption \ref{twosettings} holds. Let $m\in[2,\infty), \beta\in(0,2),\beta\leq d, \rho\in(0, 1+(1-\beta/2)\gamma/2), \kappa=1-\beta/2.$ Next, let $ \gamma>1-\frac{2}{2-\beta}$ and $f\in\C^\gamma(\R)$ be a continuous bounded function. Let $\phi,\psi\colon\Omega\times [0,1]\to L^2(D)$ be measurable processes, adapted to the filtration $(\F_t),$ such that for all $t\in[0,1]$
\begin{equation*}
[\psi]_{\mathcal{V}^{\rho}_{1,\infty}L^\infty_x[0,1]}<\infty\;,\;\;\E\|\psi (t)\|_{L^2(D)}<\infty;\quad \E\|\phi (t)\|_{L^2(D)}<\infty.
\end{equation*}
For any $\tau\in(0,1]$ such that $\frac{\kappa(\gamma-1)}{2}+\tau>0$ and any $(S,T)\in\Delta_{[0,1]}$ there exists $C=C(\gamma, \beta, m, D, \rho, d, \tau)>0$ such that
\begin{align*}
&\Bigl\| \int_S^T  G_{T-r}\big[
f(V^{heat}(r,\cdot)+\phi(r,\cdot))-f(V^{heat}(r,\cdot)+\psi(r,\cdot))\big]\,dr\Bigr\|_{L^m(\Omega; L^2(D))}\nn\\
&\quad\le  C(1+[\psi]_{\mathcal{V}^{\rho}_{1,\infty}L^\infty_x[0,1]}) \|f\|_{\C^\gamma} (T-S)^{1+\frac{\kappa(\gamma-1)}2} \|\phi-\psi\|_{\C^0_t L^m_\omega L^2_x([S,T])}\nn\\
&\qquad\qquad+
C\|f\|_{\C^\gamma}(T-S)^{1+\tau+{\frac{\kappa(\gamma-1)}{2}}} [\phi-\psi]_{\C^\tau_tL^m_\omega L^2_x([S,T])}.
\end{align*}
\end{corollary}

\begin{proof} The desired estimate follows by direct application of Lemma \ref{l:l13} with $f$ in place of $b$.  Indeed, letting $Z=V^{heat}$ (as in \eqref{eq:lin-SHE}) we first check via Lemma \ref{l:shelnd} that Assumption \ref{a:main}(ii)-(iv) is satisfied with $\kappa=1-\beta/2.$ Then we take $E=L^\infty(D), H=L^2(D), (S,T)\in\Delta_{[0,1]},$ and linear operators $L_r: L^2(D)\rightarrow L^2(D)$ given by $L_r=G_{T-r}$ for $r\in[0, T]$ and $L_r=0$ for $r\in[T,1].$ Since the heat semigroup is contractive in $L^2(D),$ condition \eqref{lassuu2} is satisfied with $\Gamma=1.$  Clearly $E, H$ are continuously embedded to $L^2(D)$ and moreover, for any $f\in L^\infty(D), g\in L^2(D),$ it holds that $\|fg\|_{L^2(D)}\leq \|f\|_{L^\infty}\|g\|_{L^2}.$ Hence condition \eqref{keything} is also satisfied. Next, notice that condition \ref{regrho} is satisfied with $\Gamma_1=[\psi]_{\mathcal{V}^{\rho}_{1,\infty}L^\infty_x[0,1]}$ by assumptions on $\psi, \phi.$ Next, note that the choices of $\gamma, \kappa, \rho$ satisfy the first two conditions in \eqref{mc} while the third is satisfied by choice of $\tau.$ Hence, all conditions of Lemma \ref{l:l13} are satisfied and the proof is complete.
\end{proof}

\begin{corollary}\label{cor:she1sol}  Suppose that Assumption \ref{twosettings} holds. Let $m, \beta,\kappa, \psi$ as in Corollary \ref{cor:she2solutions} and $\rho$ as in Proposition \ref{prop:SHEapriori}. Next, let $ \gamma>\frac{1}{2}-\frac{2}{2-\beta}$ and $f\in\C^\gamma(\R)$ be a continuous bounded function. 
For any $(S,T)\in\Delta_{[0,1]}$ there exists $C=C(\gamma, \beta, m, D, \rho, d)>0$ such that
\begin{equation*}
    \begin{aligned}
\Bigl\|\int_S^T G_{T-r}
f(V^{heat}(r,\cdot)+&\psi(r,\cdot))\,dr\Bigr\| _{L^m(\Omega; L^2(D))}
\\&\leq C\|f\|_{\C^\gamma}(T-S)^{\rho}(1+\mathds{1}_{\gamma<0}[\psi]_{\mathcal{V}^{\rho}_{1,\infty}L^\infty_x[0,1]}(T-S)^{\rho-\frac{\kappa}2}).
    \end{aligned}
\end{equation*}
\end{corollary}

\begin{proof} For $\gamma<0,$ the estimate follows immediately from a variation of the bound \eqref{eq:SHEtamingBnd}, with $f$ in place of $b^n, s=S, t=T$ and $\rho=1+\kappa\gamma/2-\epsilon$ for some $\eps\in (0,1)$ arbitrarily small. In particular, if instead of $m=1$ we apply \cref{l:ubound} with $n=p=\infty, E=W^{\eps, q}(D)$ with $q\geq 2$ and $m\geq 1,$ we arrive at 
\begin{equation*}
    \begin{aligned}
 \esssup_{\omega\in\Omega}\Bigl\|\int_S^T G_{T-r}
f(V^{heat}(r,\cdot)+&\psi(r,\cdot))\,dr\Bigr\| _{L^m_\omega|\F_sW^{\eps, q}_x}\\&\leq C\|f\|_{\C^\gamma}(T-S)^{\rho}(1+[\psi]_{\mathcal{V}^{\rho}_{1,\infty}L^\infty_x[0,1]}(T-S)^{\rho-\frac{\kappa}2}).
    \end{aligned}
\end{equation*}
In view of the embeddings $W^{\eps, q}(D)\hookrightarrow L^\infty(D)\hookrightarrow L^2(D),$ for $q$ sufficiently large, we may now take expectation and use the tower property to derive the desired conclusion.
As for $\gamma
\geq 0,$ the conclusion follows directly by boundedness of $f.$    
\end{proof}

From Corollary \ref{cor:she1sol} it is easy to show that conditional H\"older seminorms of any solution in the class $\mathcal{V}^{heat}$ (Definition \ref{dfn:Vheatclass}) are finite. The following is required for the proof of Lemma \ref{lem:SHEstability} below.

\begin{corollary}\label{cor:SHECondBracket} Suppose that Assumption \ref{twosettings} holds. Let $m, \beta,\kappa$ as in Corollary \ref{cor:she2solutions}, $\rho\in (0, 1+\kappa\gamma/2)$ and $u\in \mathcal{V}^{heat}(\rho)$ be a solution of \eqref{heat}, according to Definition \ref{def:ssol-heat}, with drift $b\in \C^\gamma$. Then, for any $m\in[2,\infty),$ we have 
$[u-V^{heat}]_{\C^\rho_tL^m_\omega L^2_x[0,1]}<\infty,    $
where the bracket is defined as in \eqref{norm1}. 
\end{corollary}
 
\begin{proof} Let $(S,T)\in\Delta_{[0,1]}, \psi=u-V^{heat}$ and $b^n$ be a sequence of bounded continuous functions converging to $b$ in $\C^{\gamma'}$ for some $\gamma'<\gamma.$  From Corollary \ref{cor:she1sol} (applied with $f=b^n$), along with \eqref{condexp1} (applied to the $\F_S$ measurable random element $Y=G_{T-S}\psi_S$), Fatou's lemma and Definition \ref{def:ssol-heat}(ii) we obtain
\begin{equation*}
    \begin{aligned}
        \|\psi_T-\E^S\psi_T\|_{L^m_\omega L^2_x}&\leq 2\|\psi_T-G_{T-S}\psi_S\|_{L^m_\omega L^2_x}\\&
\leq2\liminf_{n\to\infty}\bigg\|\int_S^T G_{T-r}
b^n(V^{heat}(r,\cdot)+\psi(r,\cdot))\,dr    \bigg\|_{L^m_\omega L^2_x}\\&
\leq C\sup_{n\in\N}\|b^n\|_{\C^\gamma}(T-S)^{\rho}(1+[\psi]_{\mathcal{V}^{\rho}_{1,\infty}L^\infty_x[0,1]})<\infty.
    \end{aligned}
\end{equation*}
Thus, we may divide throughout by $(T-S)^\rho$ and take supremum over $(S,T)$ to obtain the desired estimate.
\end{proof}

The last remaining ingredient for the proof of Proposition \ref{prop:SHE} is a stability bound for two solutions of \eqref{heat} with respect to the nonlinear term $b.$ To formulate and prove the stability bound we introduce, for $\theta\in(0,1], (S,T)\in\Delta_{[0,1]},$ $\phi:\Omega\times [0,1]\rightarrow L^2(D),$ the auxiliary bracket
$$   [\![\phi]\!]_{\C^\theta_tL^m_\omega L^2_x([S,T])}:=\sup_{(s,t)\in\Delta_{[S,T]}}\frac{ \big\|\phi(t,\cdot)-G_{t-s}\phi(s,\cdot)\big\|_{L^m(\Omega;L^2(D))}  }{  (t-s)^\theta}.   $$
The latter allows us to close the estimate on the difference of two solutions in the next lemma.
\begin{lemma}[Stability estimate]\label{lem:SHEstability} Suppose that Assumption \ref{twosettings} holds. Let $m\in[2,\infty),$ $ \beta\in(0,2),\beta\leq d, \kappa=1-\beta/2, \gamma>1-\frac{2}{2-\beta}.$ Let $u^1, u^2$ solve \eqref{heat}, according to Definition \ref{def:ssol-heat} with drifts $b^1, b^2\in \C^\gamma$ and initial datum $u_0\in L^2(D).$ If, for any $\eps\in(0,1),$ $u^1, u^2\in \mathcal{V}^{heat}(1+\kappa\gamma/2-\eps),$ then there exists $C=C(m, \beta, d, D, \|b^1\|_{\C^\gamma}, \|b^2\|_{\C^\gamma}, \gamma)>0$ such that
\begin{equation*}
    \begin{aligned}    |\!|\!|u^{2,1}|\!|\!|_{\C^\tau_tL^m_\omega L^2_x([0,1])}:= \|u^2-u^1\|_{\C^0_t L^m_\omega L^2_x([0,1])}+ [\![u^2-u^1]\!]_{\C^\tau_tL^m_\omega L^2_x([0,1])}\leq C\|b^2-b^1\|_{\C^\gamma}.
    \end{aligned}
\end{equation*}
    
\end{lemma}

\begin{proof} Let $0\leq S<T\leq 1,$ $(s,t)\in\Delta_{[S,T]}$ and $\gamma'$ such that $1-2/(2-\beta)<\gamma'<\gamma$. In view of Definition \ref{def:ssol-heat} we may write, for $i=1,2,$   $u^i=G_\cdot u_0+K^i+V^{heat}=:\psi^i+V^{heat}.$ For $i=1,2,$  $f^i\in \C^\gamma(\R)$ bounded continuous functions 
\begin{equation*}
    \begin{aligned}
       &\int_s^t G_{t-r}
f^2(u^2(r,\cdot))\,dr- \int_s^t G_{t-r}
f^1(u^1(r,\cdot))\,dr\\&
=\int_s^t G_{t-r}
[f^2-f^1](u^2(r,\cdot))\,dr+\int_s^t G_{t-r}
[f^1(u^2(r,\cdot))-f^1(u^1(r,\cdot))\,dr\\&
=\int_s^t G_{t-r}
[f^2-f^1](V^{heat}(r,\cdot)+\psi^2(r,\cdot))\,dr\\&
+\int_s^t G_{t-r}
[f^1(V^{heat}(r,\cdot)+\psi^2(r,\cdot))-f^1(V^{heat}(r,\cdot)+\psi^1(r,\cdot))]\,dr.
    \end{aligned}
\end{equation*}
In view of Proposition \ref{prop:SHEapriori} we have, for $i=1,2,$ $[\psi^i]_{\mathcal{V}^\rho_{1,\infty}L^\infty_x[0,1]}\leq C\|b^i\|_{\C^\gamma}.$ Thus, applying first Corollary \ref{cor:she1sol}, with $\psi=\psi^2, f=f^2-f^1, \gamma', \rho'$ in place of $\gamma, \rho,$ and then Corollary \ref{cor:she2solutions}, with $\psi=\psi^1, \phi=\psi^2, f=f^1,\gamma', \rho'$ in place of $\gamma, \rho,$ we get
\begin{equation}
    \begin{aligned}
\bigg\|&\int_s^t G_{t-r}
f^2(u^2(r,\cdot))\,dr- \int_s^t G_{t-r}
f^1(u^1(r,\cdot))\,dr\bigg\|_{L^m(\Omega;L^2(D))}\\&\leq C\|f^2-f^1\|_{\C^{\gamma'}}(t-s)^{\rho'}(1+[\psi^2]_{\mathcal{V}^{\rho'}_{1,\infty}L^\infty_x[0,1]}(t-s)^{\rho'-\frac{\kappa}2})
 \\&+C(1+[\psi^1]_{\mathcal{V}^{\rho'}_{1,\infty}L^\infty_x[0,1]}) \|f^1\|_{\C^{\gamma'}} (t-s)^{1+\frac{\kappa(\gamma'-1)}2} \|\psi^2-\psi^1\|_{\C^0_t L^m_\omega L^2_x([s,t])}\nn\\
&\qquad\qquad+
C\|f^1\|_{\C^{\gamma'}}(t-s)^{1+\tau+{\frac{\kappa(\gamma'-1)}{2}}} [\psi^2-\psi^1]_{\C^\tau_tL^m_\omega L^2_x([s,t])}\\&
\leq C\|f^2-f^1\|_{\C^{\gamma'}}(t-s)^{\rho'}(1+\|b^2\|_{\C^{\gamma'}}(t-s)^{\rho'-\frac{\kappa}2})
 \\&+C(1+\|b^1\|_{\C^{\gamma'}}) \|f^1\|_{\C^{\gamma'}} (t-s)^{1+\frac{\kappa(\gamma'-1)}2} \|\psi^2-\psi^1\|_{\C^0_t L^m_\omega L^2_x([s,t])}\nn\\
&\qquad\qquad+
C\|f^1\|_{\C^{\gamma'}}(t-s)^{1+\tau+{\frac{\kappa(\gamma'-1)}{2}}} [\psi^2-\psi^1]_{\C^\tau_tL^m_\omega L^2_x([s,t])},
    \end{aligned}
\end{equation}
where we applied the a priori bound from Proposition \ref{prop:SHEapriori} in the last line. We replace now $f^{i}$ by the smooth approximations $b^{i,n}=P_{1/n}b^i,$ which converge to $b^i$ in $\C^{\gamma'}$ and satisfy $\sup_{n\in\N}\|b^{i,n}\|_{\C^\gamma}\leq \|b^{i}\|_{\C^\gamma}.$ Since $u^2, u^1$ are solutions of \eqref{heat}, Definition \ref{def:ssol-heat}(ii) implies that 
$$\lim_{n\to\infty}\bigg\|\int_s^t G_{t-r}\big[
b^{2,n}(u^2(r,\cdot))-b^{1,n}(u^1(r,\cdot))\big]\,dr-\bigg(\psi^2_t-\psi_t^1-G_{t-s}(\psi^2_s-\psi^1_s)\bigg) \bigg\|_{L^2(D)}=0$$
in probability.
Applying Fatou's lemma and the embedding $\C^{\gamma}\hookrightarrow\C^{\gamma'}$ we obtain
\begin{equation}
    \begin{aligned}
    \big\|\psi^2_t&-\psi_t^1-G_{t-s}(\psi^2_s-\psi^1_s)\big\|_{L^m(\Omega;L^2(D))}\\&\le
C\|b^2-b^1\|_{\C^\gamma}(t-s)^{\rho'}(1+\|b^2\|_{\C^{\gamma}}(t-s)^{\rho'-\frac{\kappa}2})\\&+C(1+\|b^1\|_{\C^{\gamma'}}) \|b^1\|_{\C^{\gamma'}} (t-s)^{1+\frac{\kappa(\gamma'-1)}2} \|\psi^2-\psi^1\|_{\C^0_t L^m_\omega L^2_x([s,t])}\nn\\
&\qquad\qquad+
C\|b^1\|_{\C^{\gamma'}}(t-s)^{1+\tau+{\frac{\kappa(\gamma'-1)}{2}}} [\psi^2-\psi^1]_{\C^\tau_tL^m_\omega L^2_x([s,t])}.
\end{aligned}
\end{equation}
Since $u^1, u^2$ belong to the class $\mathcal{V}^{heat}(\rho')$ (recall that $\kappa/2<\rho'\leq\rho$) we may choose $\tau=1+\kappa(\gamma'-1)/2\leq \rho',$ divide throughout by $(t-s)^{\tau}$ and take supremum over $(s, t)\in\Delta_{[S,T]}$ to obtain
\begin{equation}\label{eq:stability1}
    \begin{aligned}
        [\![\psi^2-\psi^1&]\!]_{\C^\tau_tL^m_\omega L^2_x([S,T])}=\sup_{(s,t)\in\Delta_{[S,T]}}\frac{ \big\|\psi^2_t-\psi_t^1-G_{t-s}(\psi^2_s-\psi^1_s)\big\|_{L^m(\Omega;L^2(D))}  }{  (t-s)^\tau}\\&
        \leq C\|b^2-b^1\|_{\C^\gamma}(T-S)^{\rho'-\tau}+C \|\psi^2-\psi^1\|_{\C^0_t L^m_\omega L^2_x([S,T])}\\&+C(T-S)^{\tau} [\psi^2-\psi^1]_{\C^\tau_tL^m_\omega L^2_x([S,T])}.
    \end{aligned}
\end{equation}
Since $u^i\in \mathcal{V}^{heat}(\rho'),$ we may invoke Corollary \ref{cor:SHECondBracket} to deduce that the right hand side is finite. Moreover, an application of \eqref{condexp1} to the $\F_s-$measurable random variable $G_{t-s}(\psi^2_s-\psi^1_s)$ furnishes
$$ [\psi^2-\psi^1]_{\C^\tau_tL^m_\omega L^2_x([S,T])}\leq 2 [\![\psi^2-\psi^1]\!]_{\C^\tau_tL^m_\omega L^2_x([S,T])}. $$
By triangle inequality and $L^2(D)-$contraction of $G$ we also have
\begin{equation}\label{eq:stability2}
    \|\psi^2-\psi^1\|_{\C^0_t L^m_\omega L^2_x([S,T])}\leq \|\psi^2_S-\psi^1_S\|_{L^m_\omega L^2_x}+(T-S)^\tau [\![\psi^2-\psi^1]\!]_{\C^\tau_tL^m_\omega L^2_x([S,T])}.
\end{equation} 
Letting $\psi^{2,1}:=\psi^2-\psi^1,$ we combine the last two inequalities with \eqref{eq:stability1} to obtain 
\begin{equation}\label{eq:stability3}
    \begin{aligned}
         [\![\psi^{2,1}]\!]_{\C^\tau_tL^m_\omega L^2_x([S,T])}\leq& C\|b^2-b^1\|_{\C^\gamma}+C \|\psi^{2,1}_S\|_{L^m_\omega L^2_x}\\&+C(T-S)^{\tau} [\![\psi^{2,1}]\!]_{\C^\tau_tL^m_\omega L^2_x[S,T]}. 
    \end{aligned}
\end{equation}
As argued after \eqref{eq:stability1}, the right-hand side is finite. Thus, we may choose $T=S+\ell_0$ with $\ell_0$ small enough so that $C\ell_0^\tau<1$ and subtract off the last term to obtain the local stability bound $$ [\![\psi^{2,1}]\!]_{\C^\tau_tL^m_\omega L^2_x([S,S+\ell_0])}\leq  C\|b^2-b^1\|_{\C^\gamma}+C \|\psi^{2,1}_S\|_{L^m_\omega L^2_x}. $$  Furthermore, by contraction of heat semigroup and triangle inequality, this local bound yields 
$$ \|\psi^{2,1}_T\|_{L^m_\omega L^2_x}\leq \|\psi^{2,1}_S\|_{L^m_\omega L^2_x}+(T-S)^\tau [\![\psi^{2,1}]\!]_{\C^\tau_tL^m_\omega L^2_x([S,T])}\leq C(\|\psi^{2,1}_S\|_{L^m_\omega L^2_x}+\|b^2-b^1\|_{\C^\gamma}),  $$
provided that $T-S\leq\ell_0.$ Iterating the last bound over a uniform partition of $[0,1]$ with mesh at most $\ell_0$ and using that $\psi^{2,1}_0=\psi^2_0-\psi^1_0=0$ we obtain $\|\psi^{2,1}_T\|_{L^m_\omega L^2_x}\leq C\|b^2-b^1\|_{\C^\gamma}.$ Plugging the latter back to \eqref{eq:stability2} and  \eqref{eq:stability3}, we obtain the local bound $ |\!|\!|\psi^{2,1}|\!|\!|_{\C^\tau_tL^m_\omega L^2_x([S,T])}\leq C\|b^2-b^1\|_{\C^\gamma},$ valid for intervals of length at most $\ell_0$.  For arbitrary time intervals, the desired conclusion then follows by a standard telescoping argument; see e.g. \cite[proof of Proposition 3.2, eq. (5.10)-(5.11)]{athreya2024well}. The proof is complete.
\end{proof}
We have now obtained all the estimates required for the proof of Proposition \ref{prop:SHE}. A significant part of the remaining steps is by now standard and already covered e.g. in \cite{dareiotis2026regularisation} and \cite{athreya2024well}. In particular, pathwise existence via the stability estimate in Lemma \ref{lem:SHEstability} can already be found in Section 10 of the former. For this reason, we present below a sketch of the proof and omit some technical details in order to avoid repetition.

\begin{proof}[Proof of Proposition \ref{prop:SHE}] We first establish pathwise uniqueness. To this end, let $u^1, u^2$ be solutions of \eqref{heat}, according to Definition \ref{def:ssol-heat}, driven by the same noise and with initial datum $u_0\in L^2(D)$ and drift $b\in\C^\gamma(\R).$ Let $\kappa=1-\beta/2$ and suppose that $u^1, u^2\in\mathcal{V}^{heat}(1+\kappa\gamma/2-\eps)$ for some $\eps\in(0,1)$ that may be chosen to be arbitrarily small. By virtue of Lemma \ref{lem:SHEstability}, applied with $b^1=b^2=b$ we have, for any $m\in[2,\infty),$ 
\begin{equation*}
    \|u^2-u^1\|_{\C^0_t L^m_\omega L^2_x([0,1])}\leq |\!|\!|u^{2,1}|\!|\!|_{\C^\tau_tL^m_\omega L^2_x([0,1])}\leq C\|b^2-b^1\|_{\C^\gamma}=0.
\end{equation*}
  Hence, we obtain uniqueness in $\C^0_t L^m_\omega L^2_x([S,T])$ i.e., for any $t\in[0,1]$ $u^1(t)=u^2(t)$ in $L^2(D)$ $\P-$almost surely. By continuity of the trajectories of \(u^1,u^2\), we conclude that the two processes are indistinguishable.
  
  As for pathwise existence, the argument follows along the lines of \cite[Section 10]{dareiotis2026regularisation} and we shall only sketch the main steps. To this end, let $1-2/(2-\beta)<\gamma'<\gamma$ and, for each $n\in\N,$ $b^n=P_{1/n}b$ be a smooth approximation of $b$ that converges to $b$ in $\C^{\gamma'}.$ Let $u^n$ denote the unique mild solution of \eqref{heat} with drift $b^n$ and initial datum $u_0.$ Since, for fixed $n\in\N,$ $b^n$ is bounded, we may argue as in the proof of Proposition \ref{prop:SHEapriori} for $\gamma=0$ and use the contraction properties of the heat semigroup in $L^2(D)$ and $L^\infty(D)$ to obtain that $u^n\in\mathcal{V}^{heat}(1).$ Next, let $\rho=1+\kappa\gamma/2-\eps$ and $\psi^n= u^n-V^{heat}.$ Using Proposition \ref{prop:SHEapriori} and Corollary \ref{cor:she1sol} (applied with $b^n$ in place of $f$ and $\psi^n$ in place of $\psi$) we deduce the uniform bounds
  $$\sup_{n\in\N}\big( [\psi^n]_{\mathcal{V}^{\rho}_{1,\infty}L^\infty_x[0,1]}+ [ \psi^n]_{\C^\rho_tL^m_\omega L^2_x([0,1])}      \big) \leq C\sup_{n\in\N}\big( [\psi^n]_{\mathcal{V}^{\rho}_{1,\infty}L^\infty_x[0,1]}+ [\![ \psi^n]\!]_{\C^\rho_tL^m_\omega L^2_x([0,1])}      \big)<\infty.       $$ 
  Hence, for any $k,n\in\N,$ Lemma \ref{lem:SHEstability} (applied with $\gamma'$ in place of $\gamma$) yields
  $$ \|u^n-u^k\|_{\C^0_t L^m_\omega L^2_x([0,1])}\leq C\|b^n-b^k\|_{\C^{\gamma'}}\longrightarrow 0,           $$ as $n, k\to\infty.$ Hence the sequence $\{u^n\}_{n\in\N}$ of approximate solutions is Cauchy in the Banach space $\C^0_t L^m_\omega L^2_x([0,1]).$ Letting $u:=\lim_{n\to\infty}u^n$ be the limiting adapted process we may use the  uniform estimates along with Fatou's lemma to obtain $u\in\mathcal{V}^{heat}(\rho).$ It remains to verify that $u$ satisfies Definition \ref{def:ssol-heat}(ii) with $K=u-G_\cdot u_0-V^{heat}.$ To do so it suffices to apply Corollary \ref{cor:she1sol} along any approximation $b^n$ of the drift and the conclusion follows from an approximation argument that is analogous to \cite[Lemma 10.4, Corollary 10.5]{dareiotis2026regularisation}, \cite[ proof of Proposition 3.4, Step 1, (5.22)]{athreya2024well}; see also the proof of Theorem \ref{thm:WeakExistence} in Section \ref{s:prpr}. Therefore, $u\in\mathcal{V}^{heat}(\rho)$ is a strong solution to \eqref{heat} according to Definition \ref{def:ssol-heat}, as desired.
  \end{proof}

\bibliographystyle{alpha}
\bibliography{references-1}

@article{salins2019smoluchowski,
  title={Smoluchowski--{K}ramers approximation for the damped stochastic wave equation with multiplicative noise in any spatial dimension},
  author={Salins, Michael},
  journal={Stochastics and Partial Differential Equations: Analysis and Computations},
  volume={7},
  number={1},
  pages={86--122},
  year={2019},
  publisher={Springer}
}

@article{dareiotis2026regularisation,
  title={Regularisation by multiplicative noise for reaction--diffusion equations},
  author={Dareiotis, Konstantinos and Holland, Teodor and L{\^e}, Khoa},
  journal={Probability Theory and Related Fields},
  pages={1--73},
  year={2026},
  publisher={Springer}
}

@book{dalang2009minicourse,
    AUTHOR = {Dalang, Robert C.},
     TITLE = {The stochastic wave equation},
 BOOKTITLE = {A minicourse on stochastic partial differential equations},
    SERIES = {Lecture Notes in Math.},
    VOLUME = {1962},
     PAGES = {39--71},
 PUBLISHER = {Springer, Berlin},
      YEAR = {2009},
      ISBN = {978-3-540-85993-2},
   MRCLASS = {60H15},
  MRNUMBER = {2508773},
MRREVIEWER = {Nicholas\ Frangos},
       DOI = {10.1007/978-3-540-85994-9\_2},
       URL = {https://doi.org/10.1007/978-3-540-85994-9_2},
}

@article{han2024stochastic,
  title={Stochastic wave equation with {H}{\"o}lder noise coefficient: well-posedness and small mass limit},
  author={Han, Yi},
  journal={Journal of Functional Analysis},
  volume={286},
  number={3},
  pages={110224},
  year={2024},
  publisher={Elsevier}
}

@article{masiero2017well,
  title={Well-posedness of semilinear stochastic wave equations with {H}{\"o}lder continuous coefficients},
  author={Masiero, Federica and Priola, Enrico},
  journal={Journal of Differential Equations},
  volume={263},
  number={3},
  pages={1773--1812},
  year={2017},
  publisher={Elsevier}
}

@article{masiero2024partial,
  title={Partial smoothing of the stochastic wave equation and regularization by noise phenomena},
  author={Masiero, Federica and Priola, Enrico},
  journal={Journal of Theoretical Probability},
  volume={37},
  number={3},
  pages={2738--2774},
  year={2024},
  publisher={Springer}
}

@article{brehier2026strong,
  title={{Strong and weak rates of convergence in the Smoluchowski--Kramers approximation for stochastic partial differential equations}},
  author={Br{\'e}hier, Charles-Edouard and Lei, Ziyi},
  journal={arXiv preprint arXiv:2604.14752},
  year={2026}
}

@article{le2023stochastic,
  title={{Stochastic sewing in Banach spaces}},
  author={L{\^e}, Khoa},
  journal={Electronic Journal of Probability},
  volume={28},
  pages={1--22},
  year={2023},
  publisher={Institute of Mathematical Statistics}
}

@article{cerrai2006smoluchowski,
  title={{On the Smoluchowski-Kramers approximation for a system with an infinite number of degrees of freedom}},
  author={Cerrai, Sandra and Freidlin, Mark},
  journal={Probability theory and related fields},
  volume={135},
  number={3},
  pages={363--394},
  year={2006},
  publisher={Springer}
}

@article{gasteratos2025uniform,
  title={Uniform attraction and exit problems for stochastic damped wave equations},
  author={Gasteratos, Ioannis and Salins, Michael and Spiliopoulos, Konstantinos},
  journal={arXiv preprint arXiv:2502.01783},
  year={2025}
}

@article{conus2008non,
  title={The non-linear stochastic wave equation in high dimensions},
  author={Conus, Daniel and Dalang, Robert},
  journal={Electronic Journal of Probability},
  volume={13},
  pages={629--670},
  year={2008},
  publisher={Institute of Mathematical Statistics and Bernoulli Society}
}

@book{karczewska1997stochastic,
  title={Stochastic PDEs with function-valued solutions},
  author={Karczewska, Anna and Zabczyk, Jerzy},
  year={1997},
  publisher={Scuola Normale Superiore}
}

@article{butkovsky2025stochastic,
  title={{Stochastic equations with singular drift driven by fractional Brownian motion}},
  author={Butkovsky, Oleg and L{\^e}, Khoa and Mytnik, Leonid},
  journal={Probability and Mathematical Physics},
  volume={6},
  number={3},
  pages={857--912},
  year={2025},
  publisher={Mathematical Sciences Publishers}
}

@article{bellingeri2022singular,
  title={Singular paths spaces and applications},
  author={Bellingeri, Carlo and Friz, Peter K and Gerencs{\'e}r, M{\'a}t{\'e}},
  journal={Stochastic Analysis and Applications},
  volume={40},
  number={6},
  pages={1126--1149},
  year={2022},
  publisher={Taylor \& Francis}
}

@article {taming,
    AUTHOR = {L\^e, Khoa and Ling, Chengcheng},
     TITLE = {Taming singular stochastic differential equations: a numerical
              method},
   JOURNAL = {Ann. Probab.},
  FJOURNAL = {The Annals of Probability},
    VOLUME = {53},
      YEAR = {2025},
    NUMBER = {5},
     PAGES = {1764--1824},
      ISSN = {0091-1798,2168-894X},
   MRCLASS = {60H35 (35R60 60H10 60H50 60L90)},
  MRNUMBER = {4962731},
MRREVIEWER = {Ioannis\ S.\ Stamatiou},
       DOI = {10.1214/24-aop1750},
       URL = {https://doi.org/10.1214/24-aop1750},
}

@article{friz2021rough,
  title={Rough stochastic differential equations},
  author={Friz, Peter K. and Hocquet, Antoine and L{\^e}, Khoa},
  journal={arXiv preprint arXiv:2106.10340},
  year={2021}
}

@book {Dav,
    AUTHOR = {Davies, E. B.},
     TITLE = {Spectral theory and differential operators},
    SERIES = {Cambridge Studies in Advanced Mathematics},
    VOLUME = {42},
 PUBLISHER = {Cambridge University Press, Cambridge},
      YEAR = {1995},
     PAGES = {x+182},
      ISBN = {0-521-47250-4},
   MRCLASS = {47F05 (35Pxx 47A10 47B25 81Q10)},
  MRNUMBER = {1349825},
MRREVIEWER = {Peter\ D.\ Hislop},
       DOI = {10.1017/CBO9780511623721},
       URL = {https://doi.org/10.1017/CBO9780511623721},
}

@book {BCD11,
    AUTHOR = {Bahouri, Hajer and Chemin, Jean-Yves and Danchin, Rapha\"el},
     TITLE = {Fourier analysis and nonlinear partial differential equations},
    SERIES = {Grundlehren der mathematischen Wissenschaften [Fundamental
              Principles of Mathematical Sciences]},
    VOLUME = {343},
 PUBLISHER = {Springer, Heidelberg},
      YEAR = {2011},
     PAGES = {xvi+523},
      ISBN = {978-3-642-16829-1},
   MRCLASS = {35-02 (35L72 35Q30 42-02 42B37 76B03 76D03 76N10)},
  MRNUMBER = {2768550},
MRREVIEWER = {Peter\ R.\ Massopust},
       DOI = {10.1007/978-3-642-16830-7},
       URL = {https://doi.org/10.1007/978-3-642-16830-7},
}

@book {Lapti,
    AUTHOR = {Frank, Rupert L. and Laptev, Ari and Weidl, Timo},
     TITLE = {Schr\"odinger operators: eigenvalues and {L}ieb-{T}hirring
              inequalities},
    SERIES = {Cambridge Studies in Advanced Mathematics},
    VOLUME = {200},
 PUBLISHER = {Cambridge University Press, Cambridge},
      YEAR = {2023},
     PAGES = {xiii+507},
      ISBN = {978-1-009-21846-7},
   MRCLASS = {35J10 (46E35 47N20 81Q10)},
  MRNUMBER = {4496335},
       DOI = {10.1017/9781009218436},
       URL = {https://doi.org/10.1017/9781009218436},
}

@article {CF2,
    AUTHOR = {Cerrai, Sandra and Freidlin, Mark},
     TITLE = {Smoluchowski-{K}ramers approximation for a general class of
              {SPDE}s},
   JOURNAL = {J. Evol. Equ.},
  FJOURNAL = {Journal of Evolution Equations},
    VOLUME = {6},
      YEAR = {2006},
    NUMBER = {4},
     PAGES = {657--689},
      ISSN = {1424-3199,1424-3202},
   MRCLASS = {60H35 (35R60 60H15)},
  MRNUMBER = {2267703},
MRREVIEWER = {Fran\c cois\ Delarue},
       DOI = {10.1007/s00028-006-0281-8},
       URL = {https://doi.org/10.1007/s00028-006-0281-8},
}

@book {pazy,
    AUTHOR = {Pazy, A.},
     TITLE = {Semigroups of linear operators and applications to partial
              differential equations},
    SERIES = {Applied Mathematical Sciences},
    VOLUME = {44},
 PUBLISHER = {Springer-Verlag, New York},
      YEAR = {1983},
     PAGES = {viii+279},
      ISBN = {0-387-90845-5},
   MRCLASS = {47D05 (34Gxx 35Fxx 35Gxx 47H20)},
  MRNUMBER = {710486},
MRREVIEWER = {H.\ O.\ Fattorini},
       DOI = {10.1007/978-1-4612-5561-1},
       URL = {https://doi.org/10.1007/978-1-4612-5561-1},
}

@article{HairerSPDE,
  title={{An introduction to stochastic PDEs}},
  author={Hairer, Martin},
  journal={arXiv preprint arXiv:0907.4178},
  year={2009}
}

@article{gerencser2023regularisation,
  title={Regularisation by regular noise},
  author={Gerencs{\'e}r, M{\'a}t{\'e}},
  journal={Stochastics and Partial Differential Equations: Analysis and Computations},
  volume={11},
  number={2},
  pages={714--729},
  year={2023},
  publisher={Springer}
}

@article{butkovsky2025lectures,
  title={Lectures on stochastic sewing with applications},
  author={Butkovsky, Oleg},
  journal={arXiv preprint arXiv:2510.12165},
  year={2025}
}

@article{huang2026three,
  title={{Three-dimensional stochastic wave equation with non-Lipschitz coefficients}},
  author={Huang, Jingyu and Tao, Wenxuan},
  journal={arXiv preprint arXiv:2608.06646},
  year={2026}
}

@article{bechtold2024non,
  title={{Non-linear Young equations in the plane and pathwise regularization by noise for the stochastic wave equation}},
  author={Bechtold, Florian and Harang, Fabian A and Rana, Nimit},
  journal={Stochastics and Partial Differential Equations: Analysis and Computations},
  volume={12},
  number={2},
  pages={857--897},
  year={2024},
  publisher={Springer}
}

@article{athreya2024well,
  title={Well-posedness of stochastic heat equation with distributional drift and skew stochastic heat equation},
  author={Athreya, Siva and Butkovsky, Oleg and L{\^e}, Khoa and Mytnik, Leonid},
  journal={Communications on Pure and Applied Mathematics},
  volume={77},
  number={5},
  pages={2708--2777},
  year={2024},
  publisher={Wiley Online Library}
}

@article{gasteratos2023moderate,
  title={{Moderate deviations for systems of slow--fast stochastic reaction--diffusion equations}},
  author={Gasteratos, Ioannis and Salins, Michael and Spiliopoulos, Konstantinos},
  journal={Stochastics and Partial Differential Equations: Analysis and Computations},
  volume={11},
  number={2},
  pages={503--598},
  year={2023},
  publisher={Springer}
}

@article{cabana1970vibrating,
  title={The vibrating string forced by white noise},
  author={Cabana, Enrique M},
  journal={Zeitschrift f{\"u}r Wahrscheinlichkeitstheorie und verwandte Gebiete},
  volume={15},
  number={2},
  pages={111--130},
  year={1970},
  publisher={Springer}
}

@article{carmona1988random,
  title={Random non-linear wave equations: smoothness of the solutions},
  author={Carmona, Ren{\'e} and Nualart, David},
  journal={Probability Theory and Related Fields},
  volume={79},
  number={4},
  pages={469--508},
  year={1988},
  publisher={Springer}
}

@article{peszat2000nonlinear,
  title={Nonlinear stochastic wave and heat equations},
  author={Peszat, Szymon and Zabczyk, Jerzy},
  journal={Probability Theory and Related Fields},
  volume={116},
  number={3},
  pages={421--443},
  year={2000},
  publisher={Springer}
}

@article{ondrejat2004existence,
  title={{Existence of global mild and strong solutions to stochastic hyperbolic evolution equations driven by a spatially homogeneous Wiener process}},
  author={Ondrej{\'a}t, Martin},
  journal={Journal of evolution equations},
  volume={4},
  number={2},
  pages={169--191},
  year={2004},
  publisher={Springer}
}

@article{dalang1998stochastic,
  title={The stochastic wave equation in two spatial dimensions},
  author={Dalang, Robert C and Frangos, Nicholas E},
  journal={Annals of Probability},
  pages={187--212},
  year={1998},
  publisher={JSTOR}
}

@book{da2014stochastic,
  title={Stochastic equations in infinite dimensions},
  author={Da Prato, Giuseppe and Zabczyk, Jerzy},
  year={2014},
  publisher={Cambridge university press}
}

@article{smoluchowski1916drei,
  title={{Drei Vortr\"age \"uber Diffusion, Brownsche Bewegung und Koagulation von Kolloidteilchen}},
  author={Smoluchowski, M},
  journal={Zeitschrift f\"ur Physik},
  volume={17},
  pages={557--585},
  year={1916}
}

@article{kramers1940brownian,
  title={Brownian motion in a field of force and the diffusion model of chemical reactions},
  author={Kramers, Hendrik Anthony},
  journal={physica},
  volume={7},
  number={4},
  pages={284--304},
  year={1940},
  publisher={Elsevier}
}

@article{freidlin2004some,
  title={{Some remarks on the Smoluchowski--Kramers approximation}},
  author={Freidlin, Mark},
  journal={Journal of Statistical Physics},
  volume={117},
  number={3},
  pages={617--634},
  year={2004},
  publisher={Springer}
}

@article {BDG21,
    AUTHOR = {Butkovsky, Oleg and Dareiotis, Konstantinos and Gerencs\'er,
              M\'at\'e},
     TITLE = {Approximation of {SDE}s: a stochastic sewing approach},
   JOURNAL = {Probab. Theory Related Fields},
  FJOURNAL = {Probability Theory and Related Fields},
    VOLUME = {181},
      YEAR = {2021},
    NUMBER = {4},
     PAGES = {975--1034},
      ISSN = {0178-8051,1432-2064},
   MRCLASS = {60H50 (60H10 65C30)},
  MRNUMBER = {4344136},
MRREVIEWER = {Jorge\ A.\ Le\'on},
       DOI = {10.1007/s00440-021-01080-2},
       URL = {https://doi.org/10.1007/s00440-021-01080-2},
}

@article{cerrai2022smoluchowski,
  title={{A Smoluchowski--Kramers approximation for an infinite dimensional system with state-dependent damping}},
  author={Cerrai, Sandra and Xi, Guangyu},
  journal={The Annals of Probability},
  volume={50},
  number={3},
  pages={874--904},
  year={2022},
  publisher={JSTOR}
}

@article{cerrai2011small,
  title={Small mass asymptotics for a charged particle in a magnetic field and long-time influence of small perturbations},
  author={Cerrai, Sandra and Freidlin, Mark},
  journal={Journal of Statistical Physics},
  volume={144},
  number={1},
  pages={101--123},
  year={2011},
  publisher={Springer}
}

@article{spiliopoulos2007note,
  title={{A note on the Smoluchowski--Kramers approximation for the Langevin equation with reflection}},
  author={Spiliopoulos, Konstantinos},
  journal={Stochastics and Dynamics},
  volume={7},
  number={02},
  pages={141--152},
  year={2007},
  publisher={World Scientific}
}

@article{chen2005smoluchowski,
  title={{Smoluchowski--Kramers approximation and exit problems}},
  author={Chen, Zhiwei and Freidlin, Mark},
  journal={Stochastics and Dynamics},
  volume={5},
  number={04},
  pages={569--585},
  year={2005},
  publisher={World Scientific}
}

@article{freidlin2012smoluchowski,
  title={{Smoluchowski-Kramers approximation in the case of variable friction}},
  author={Freidlin, Mark and Hu, Wenqing},
  journal={arXiv preprint arXiv:1203.0603},
  year={2012}
}

@article{friz2015physical,
  title={{Physical Brownian motion in a magnetic field as a rough path}},
  author={Friz, Peter and Gassiat, Paul and Lyons, Terry},
  journal={Transactions of the American Mathematical Society},
  volume={367},
  number={11},
  pages={7939--7955},
  year={2015}
}

@article{cerrai2016smoluchowski,
  title={{Smoluchowski--Kramers approximation and large deviations for infinite-dimensional nongradient systems with applications to the exit problem}},
  author={Cerrai, Sandra and Salins, Michael},
   journal={The Annals of Probability},
    volume={44},
  number={4},
  pages={2591-2642},
  year={2016},
   publisher={JSTOR}
}

@article{cerrai2017smoluchowski,
  title={{On the Smoluchowski--Kramers approximation for a system with infinite degrees of freedom exposed to a magnetic field}},
  author={Cerrai, Sandra and Salins, Michael},
  journal={Stochastic Processes and their Applications},
  volume={127},
  number={1},
  pages={273--303},
  year={2017},
  publisher={Elsevier}
}

@article{millet2001nonlinear,
  title={{On a nonlinear stochastic wave equation in the plane: existence and uniqueness of the solution}},
  author={Millet, Annie and Morien, Pierre-Luc},
  journal={The Annals of Applied Probability},
  volume={11},
  number={3},
  pages={922--951},
  year={2001},
  publisher={Institute of Mathematical Statistics}
}

@article{addona2026pathwise,
  title={{Pathwise uniqueness for stochastic heat and damped equations with H{\"o}lder continuous drift}},
  author={Addona, Davide and Bignamini, Davide A},
  journal={Stochastics and Partial Differential Equations: Analysis and Computations},
  pages={1--65},
  year={2026},
  publisher={Springer}
}

@article{cerrai2025smoluchowski,
  title={{Smoluchowski--Kramers diffusion approximation for systems of stochastic damped wave equations with nonconstant friction}},
  author={Cerrai, Sandra and Debussche, Arnaud},
  journal={The Annals of Applied Probability},
  volume={35},
  number={6},
  pages={4106--4171},
  year={2025},
  publisher={Institute of Mathematical Statistics}
}

@article{xie2022smoluchowski,
  title={{The Smoluchowski--Kramers limits of stochastic differential equations with irregular coefficients}},
  author={Xie, Longjie and Yang, Li},
  journal={Stochastic Processes and their Applications},
  volume={150},
  pages={91--115},
  year={2022},
  publisher={Elsevier}
}

@article{birrell2018homogenization,
  title={{Homogenization of dissipative, noisy, Hamiltonian dynamics}},
  author={Birrell, Jeremiah and Wehr, Jan},
  journal={Stochastic Processes and their Applications},
  volume={128},
  number={7},
  pages={2367--2403},
  year={2018},
  publisher={Elsevier}
}

@article{zvonkin1974transformation,
  title={{A transformation of the phase space of a diffusion process that removes the drift}},
  author={Zvonkin, Alexander K},
  journal={Mathematics of the USSR-Sbornik},
  volume={22},
  number={1},
  pages={129--149},
  year={1974}
}

@article{veretennikov1981strong,
  title={On strong solutions and explicit formulas for solutions of stochastic integral equations},
  author={Veretennikov, A. Ju.},
  journal={Mathematics of the USSR-Sbornik},
  volume={39},
  number={3},
  pages={387--403},
  year={1981}
}

@inproceedings{galeati2025solution,
  title={{Solution theory of fractional SDEs in complete subcritical regimes}},
  author={Galeati, Lucio and Gerencs{\'e}r, M{\'a}t{\'e}},
  booktitle={Forum of Mathematics, Sigma},
  volume={13},
  pages={e12},
  year={2025},
  organization={Cambridge University Press}
}

@article{catellier2016averaging,
  title={{Averaging along irregular curves and regularisation of ODEs}},
  author={Catellier, R{\'e}mi and Gubinelli, Massimiliano},
  journal={Stochastic Processes and their Applications},
  volume={126},
  number={8},
  pages={2323--2366},
  year={2016},
  publisher={Elsevier}
}

@article{hess2026sharp,
  title={{Sharp pathwise nonuniqueness for additive SDEs}},
  author={Hess-Childs, Elias and Rowan, Keefer},
  journal={arXiv preprint arXiv:2604.23883},
  year={2026}
}

@article{theewis2026yamada,
  title={{The Yamada--Watanabe--Engelbert theorem for SPDEs in Banach spaces}},
  author={Theewis, Esm{\'e}e},
  journal={Electronic Journal of Probability},
  volume={31},
  pages={1--46},
  year={2026},
  publisher={The Institute of Mathematical Statistics and the Bernoulli Society}
}

@book{Bogachev2007,
  author    = {Bogachev, Vladimir I.},
  title     = {Measure Theory},
  publisher = {Springer-Verlag},
  address   = {Berlin, Heidelberg},
  year      = {2007},
  isbn      = {978-3-540-34513-8},
  doi       = {10.1007/978-3-540-34514-5}
}

@article{arnaudon2020gradient,
  title={{Gradient estimates on Dirichlet and Neumann eigenfunctions}},
  author={Arnaudon, Marc and Thalmaier, Anton and Wang, Feng-Yu},
  journal={International Mathematics Research Notices},
  volume={2020},
  number={20},
  pages={7279--7305},
  year={2020},
  publisher={Oxford University Press}
}

@incollection {Walsh,
    AUTHOR = {Walsh, John B.},
     TITLE = {An introduction to stochastic partial differential equations},
 BOOKTITLE = {\'Ecole d'\'et\'e{} de probabilit\'es de {S}aint-{F}lour,
              {XIV}---1984},
    SERIES = {Lecture Notes in Math.},
    VOLUME = {1180},
     PAGES = {265--439},
 PUBLISHER = {Springer, Berlin},
      YEAR = {1986},
      ISBN = {3-540-16441-3},
   MRCLASS = {60H15 (35R60 60G20 60J80)},
  MRNUMBER = {876085},
MRREVIEWER = {Luis\ G.\ Gorostiza},
       DOI = {10.1007/BFb0074920},
       URL = {https://doi.org/10.1007/BFb0074920},
}

@book {DalangSS,
    AUTHOR = {Dalang, Robert C. and Sanz-Sol\'e, Marta},
     TITLE = {Stochastic partial differential equations, space-time white
              noise and random fields},
    SERIES = {Springer Monographs in Mathematics},
 PUBLISHER = {Springer, Cham},
      YEAR = {[2026] \copyright 2026},
     PAGES = {xix+634},
      ISBN = {978-3-032-01649-2; 978-3-032-01650-8},
   MRCLASS = {35-02 (35B40 35D30 35R60 60G60 60H15)},
  MRNUMBER = {5049662},
       DOI = {10.1007/978-3-032-01650-8},
       URL = {https://doi.org/10.1007/978-3-032-01650-8},
}

@book{F11,
	author = {Flandoli, Franco},
	doi = {10.1007/978-3-642-18231-0},
	isbn = {978-3-642-18230-3},
	mrclass = {60H15 (35B40 35Q35 35R60 60H10 76D05 76M35)},
	mrnumber = {2796837},
	mrreviewer = {Peter E. Kloeden},
	note = {Lectures from the 40th Probability Summer School held in Saint-Flour, 2010},
	pages = {x+176},
	publisher = {Springer, Heidelberg},
	series = {Lecture Notes in Mathematics},
	title = {Random perturbation of {PDE}s and fluid dynamic models},
	url = {https://doi.org/10.1007/978-3-642-18231-0},
	volume = {2015},
	year = {2011}}

@article{kr_rock05,
	author = {Krylov, N. V. and R\"ockner, M.},
	fjournal = {Probability Theory and Related Fields},
	issn = {0178-8051},
	journal = {Probab. Theory Related Fields},
	mrclass = {60H20 (35R60 60J60)},
	mrnumber = {2117951},
	mrreviewer = {B. G. Pachpatte},
	number = {2},
	pages = {154--196},
	title = {Strong solutions of stochastic equations with singular time dependent drift},
	url = {https://doi.org/10.1007/s00440-004-0361-z},
	volume = {131},
	year = {2005}}

@article{da2013strong,
  title={{Strong uniqueness for stochastic evolution equations in Hilbert spaces perturbed by a bounded measurable drift}},
  author={Da Prato, Giuseppe and Flandoli, Franco and Priola, Enrico and R{\"o}ckner, Michael},
  year={2013}
}

@article{gyongy1993quasi,
  title={On quasi-linear stochastic partial differential equations},
  author={Gy{\"o}ngy, Istv{\'a}n and Pardoux, Etienne},
  journal={Probability theory and related fields},
  volume={94},
  number={4},
  pages={413--425},
  year={1993},
  publisher={Springer}
}

@article{butkovsky2024weak,
  title={Weak uniqueness for singular stochastic equations},
  author={Butkovsky, Oleg and Mytnik, Leonid},
  journal={arXiv preprint arXiv:2405.13780},
  year={2024}
}

@article{anzeletti2025uniqueness,
  title={{Uniqueness for stochastic differential equations in Hilbert spaces with irregular drift}},
  author={Anzeletti, Lukas and Butkovsky, Oleg and Gerencs{\'e}r, M{\'a}t{\'e} and Shaposhnikov, Alexander},
  journal={arXiv preprint arXiv:2512.25003},
  year={2025}
}

@article{chaudru2022strong,
  title={{Strong regularization by Brownian noise propagating through a weak H{\"o}rmander structure}},
  author={Chaudru de Raynal, Paul-{\'E}ric and Honor{\'e}, Igor and Menozzi, St{\'e}phane},
  journal={Probability Theory and Related Fields},
  volume={184},
  number={1},
  pages={1--83},
  year={2022},
  publisher={Springer}
}

@article{cerrai2004large,
  title={{Large deviations for stochastic reaction-diffusion systems with multiplicative noise and non-Lipschitz reaction term}},
  author={Cerrai, Sandra and R{\"o}ckner, Michael},
  journal={The Annals of Probability},
  volume={32},
  number={1B},
  pages={1100--1139},
  year={2004},
  publisher={Institute of Mathematical Statistics}
}

@article{cerrai2003stochastic,
  title={{Stochastic reaction-diffusion systems with multiplicative noise and non-Lipschitz reaction term}},
  author={Cerrai, Sandra},
  journal={Probability Theory and Related Fields},
  volume={125},
  number={2},
  pages={271--304},
  year={2003},
  publisher={Springer}
}

@article{bass2001stochastic,
  title={{Stochastic differential equations for Dirichlet processes}},
  author={Bass, Richard F and Chens, Zhen-Qing},
  journal={Probability theory and related fields},
  volume={121},
  number={3},
  pages={422--446},
  year={2001},
  publisher={Springer}
}

@article{bass2003brownian,
  title={{Brownian motion with singular drift}},
  author={Bass, Richard F and Chen, Zhen-Qing},
  journal={The Annals of Probability},
  volume={31},
  number={2},
  pages={791--817},
  year={2003},
  publisher={Institute of Mathematical Statistics}
}

@article{zhang2017heat,
  title={{Heat kernel and ergodicity of SDEs with distributional drifts}},
  author={Zhang, Xicheng and Zhao, Guohuan},
  journal={arXiv preprint arXiv:1710.10537},
  year={2017}
}

@article{10.1214/20-EJP442,
author = {Khoa L{\^e}},
title = {{A stochastic sewing lemma and applications}},
volume = {25},
journal = {Electronic Journal of Probability},
publisher = {Institute of Mathematical Statistics and Bernoulli Society},
pages = {1 -- 55},
year = {2020},
doi = {10.1214/20-EJP442},
URL = {https://doi.org/10.1214/20-EJP442}
}
\nocite{}
\end{document}